\documentclass[reqno,10pt]{amsart}

\usepackage{amsmath, amssymb, amsthm, mathtools}
\usepackage{bookmark, booktabs, cancel, caption, diagbox, float, xcolor, enumitem, empheq, graphicx, hyperref, multicol, scalerel, stackengine, tcolorbox, tikz-cd, titlesec}
\usepackage[backend=biber,style=numeric,sorting=nyt,sortcites=true,natbib=true,url=false,doi=false]{biblatex}
\usepackage{colortbl}
\renewbibmacro{in:}{} 
\hypersetup{pdflinkmargin=0.5pt, bookmarksnumbered=true}  
\stackMath   
\titleformat{\section}{\LARGE}{\thesection.}{0.33em}{\centering}
\titleformat{\subsection}{\Large\bfseries}{\thesubsection.}{0.33em}{}
\titleformat{\subsubsection}{\large\bfseries}{\thesubsubsection.}{0.33em}{}
\allowdisplaybreaks
\renewcommand{\comment}[1]{}

\newtheorem{theorem}{Theorem}[section]

\newtheorem{lemma}{Lemma}[section]
\newtheorem{remark}[lemma]{Remark}

\newtheorem{proposition}[lemma]{Proposition}
\newtheorem{assumption}[lemma]{Assumption}
\numberwithin{equation}{section}  

\let\widehat\undefined
\newcommand\widehat[1]{%
\savestack{\tmpbox}{\stretchto{%
  \scaleto{%
    \scalerel*[\widthof{\ensuremath{#1}}]{\kern-.6pt\bigwedge\kern-.6pt}%
    {\rule[-\textheight/2]{1ex}{\textheight}} 
  }{\textheight}%
}{0.5ex}}%
\stackon[2pt]{#1}{\tmpbox}%
}
\newcommand\widecheck[1]{ \savestack{\tmpbox}{\stretchto{\scaleto{
    \scalerel*[\widthof{\ensuremath{#1}}]{\kern-.6pt\bigvee\kern-.6pt}
    {\rule[-\textheight/2]{1ex}{\textheight}} 
  }{\textheight} }{0.5ex}} \stackon[2pt]{#1}{\tmpbox} }
\let\xxrightharpoonup\xrightharpoonup    
\let\xrightharpoonup\undefined  
\newcommand{\xrightharpoonup}[1]{\ifthenelse{\equal{#1}{\star}}
{\xxrightharpoonup{\raisebox{-0.25ex}[0pt][-1.5ex]{\(\scriptstyle \,\,#1\,\,\)}}}
{\xxrightharpoonup{\raisebox{0ex}[0pt][-1.5ex]{\(\scriptstyle \,\,#1\,\,\)}}}}

\title[Stability Threshold]{Stability of Forced 2D Couette Flow at High Reynolds Number}
\author{Nader Masmoudi}
\address[Nader Masmoudi]{Courant Institute of Mathematical Sciences, New York University, 251 Mercer Street, New York, United States of America.\newline \indent Department of Mathematics, New York University Abu Dhabi, Saadiyat Island, P.O. Box 129188, Abu Dhabi, United Arab Emirates.}
\email{nm30@nyu.edu}
\author{Faiq Raees}
\address[Faiq Raees]{Courant Institute of Mathematical Sciences, New York University, 251 Mercer Street, New York, United States of America.\newline \indent Department of Mathematics, New York University Abu Dhabi, Saadiyat Island, P.O. Box 129188, Abu Dhabi, United Arab Emirates.}
\email{fr872@nyu.edu}
\author{Weiren Zhao}
\address[W. Zhao]{Department of Mathematics, New York University Abu Dhabi, Saadiyat Island, P.O. Box 129188, Abu Dhabi, United Arab Emirates.}
\email{zjzjzwr@126.com, wz19@nyu.edu}
\begin{document}

\begin{abstract}  
	We study the nonlinear stability of 2D Couette flow for the incompressible Navier–Stokes equations on \(\mathbb T\times\mathbb R\) under external forcing at high Reynolds number. The forcing may contain a slowly-varying component and components that are integrable in time. When the forcing persists in time, the Couette flow is generally no longer the equilibrium state of the Navier-Stokes equation. In this paper, we construct a quasi-stationary state associated with slowly varying forcing and study its stability. More precisely, under suitable assumptions on the time variation and mean component of the forcing, we prove stability when the nonzero-mode of the vorticity forcing is \(\nu^{2/3}|\log\nu|^{-1/2}\)-small in \(L^\infty_tH^1_{x,y}\) and the initial vorticity is \(\nu^{1/2}\)-small in \(H^{\log}_xL^2_y\). The perturbation, relative to the quasi-stationary state, undergoes weak enhanced dissipation and inviscid damping. We also establish stability thresholds for forcing components that are integrable in time. These results extend the stability threshold problem for shear flows to a setting where external forcing drives a nontrivial background flow.
\end{abstract} 
\maketitle  

\section{Introduction}\label{sec:1.Introduction}
We consider the two-dimensional Navier-Stokes equations in the vicinity of the Couette flow: 
\begin{equation}\label{eq:1.Forced NS on Ũ}
	\begin{cases} \partial_t \tilde{u} + y \partial_x \tilde{u} + (\tilde{u}^2 , 0)  + \tilde{u} \cdot \nabla \tilde{u}  - \nu \Delta \tilde{u} + \nabla P = G, \\
	\nabla \cdot \tilde{u} = 0, \\
\tilde{u}|_{t = 0} = \tilde{u}_{\mathrm{in}} \end{cases}
\end{equation}
Here \( t \in \mathbb{R}_+, (x,y) \in \mathbb{T}\times \mathbb{R}, \nabla ^\perp = ( \partial_y , -\partial_x), G = (G^1, G^2 ) \) and \( \tilde{u} = (\tilde{u}^1 , \tilde{u}^2)\) is the velocity of the perturbation to the Couette flow. We denote the vorticity of the perturbation by \( \tilde{\omega} = \nabla^\perp \cdot \tilde{u}\) and the streamfunction of the perturbation by \( \tilde{\phi} = \Delta^{-1} \tilde{\omega}\). The physical velocity is given by \( (y,0) + \tilde{u}\) and the total vorticity of the flow is \( 1 + \tilde{\omega}\). Taking the curl of the equation \eqref{eq:1.Forced NS on Ũ} gives us the equation of the perturbation vorticity 
\begin{equation}\label{eq:1.Forced NS on ω̃}
	\begin{cases}  \partial_t \tilde{\omega} + y \partial_x \tilde{\omega} - \nu \Delta \tilde{\omega} + \tilde{u} \cdot \nabla \tilde{\omega} = F, \\
		\tilde{u} = \nabla ^\perp \Delta ^{-1} \tilde{\omega},                                                                                    \\
		\tilde{\omega}|_{ t =0} = \tilde{\omega}_{\mathrm{in}}.\end{cases}
\end{equation} 
where \( F := \nabla^\perp \cdot G\) and \( \tilde{\omega}_{\mathrm{in}} = \nabla^\perp \cdot \tilde{u}_{\mathrm{in}}\). The equation has been nondimensionalised so that the background shear rate is one and \(\nu > 0 \) is the inverse Reynolds number \textup{\textbf{Re}}. In particular, \( \nu \ll 1\) is the high-Reynolds number regime, in which the diffusion is weak on constant time scales. The term \( y \partial_x \tilde{\omega}\) describes transport by the background Couette flow, \( \tilde{u} \cdot \nabla \tilde{\omega}\) describes transport by the perturbation itself and \( \nu \Delta \tilde{\omega}\) is the viscous diffusion. As we are interested in the behaviour of \eqref{eq:1.Forced NS on ω̃} for high Reynolds number, without loss of generality, we assume throughout the paper that \( 0 < \nu \leq  e^{ - 3}\). 

\subsection{Linear Analysis}\label{subsec:1.Linear Analysis}
The study of \eqref{eq:1.Forced NS on ω̃} for small perturbations (and zero forcing) is an old problem in hydrodynamic stability, considered by both Rayleigh \cite{R80} and Kelvin \cite{K87} and many modern authors with new perspectives \cite{DR81}, \cite{Y12}. The linearised vorticity, denoted by \( \omega^\mathrm{L}\), satisfies 
\begin{equation}\label{eq:1.Forced LNS}
	\begin{cases}  \partial_t \omega^\mathrm{L} + y \partial_x \omega^\mathrm{L} - \nu \Delta \omega^\mathrm{L} = F, \\
	\omega^\mathrm{L}|_{ t= 0} =  \omega _{\mathrm{in}}.  \end{cases}  
\end{equation}
In the inviscid unforced case, that is with \(\nu = F = 0\), this is a transport equation with the explicit solution 
\[  \omega^\mathrm{L}(t,x,y) =  \omega _{\mathrm{in}}(x -ty,y).  
\] 
Consequently, (the non-zero horizontal modes of) an initial vorticity perturbation get stretched into increasingly thin, tilted structures. Its amplitude is unchanged by this transport but its vertical derivatives can grow. This creation of fine scales by transport is the mixing mechanism in the present problem. 

The same observation admits a simple Fourier analogue. Indeed if we denote by \( \hat{\omega}^\mathrm{L} \) the Fourier transform of \( \omega^\mathrm{L}(t,x,y)\) (note \( k \in \mathbb{Z} , \eta \in \mathbb{R}\)) then it is straightforward to verify Kelvin's solution in the unforced setting 
\begin{equation}\label{eq:1.Kelvin Solution of ω̂}
	\hat{\omega}^\mathrm{L}_k(t,\eta) = \hat{\omega}_{\mathrm{in},k}(\eta + kt) e^{- \nu \int_{0}^t k^2 + (\eta +  k(t - s))^2 \mathrm{\,d} s},
\end{equation}
\begin{equation}\label{eq:1.Kelvin solution of ψ̂}
	\hat{ \phi}  ^\mathrm{L}_k(t,\eta) = - \frac{\hat{\omega}_{\mathrm{in},k}(\eta + kt)}{k^2 + \eta ^2} e^{- \nu \int_{0}^t k^2 + (\eta + k(t - s))^2 \mathrm{\,d} s}.
\end{equation}
We see that for the horizontal frequency \( k  =  0 \) the evolution is that of the one-dimensional heat equation which is damped by the time \(t \gtrsim  \nu^{-1}\) whereas for non-zero modes \( k \neq 0 \), the mode is strongly damped by the viscosity by the time \( t \gtrsim  \nu^{-\frac{1}{3}}\). We say that these non-zero modes experience \textup{\textit{enhanced dissipation}}. For shorter times, the behaviour of \eqref{eq:1.Forced LNS}, in the unforced inviscid setting, was studied in detail by Orr in \cite{O07a}. One of the main observations made by Orr was the \textup{\textit{inviscid damping}} evident in the formula of \eqref{eq:1.Kelvin solution of ψ̂} that holds even when \(\nu = 0\). In particular, Orr noted that if the vorticity is sufficiently regular then the perturbed velocity field \(\tilde{u}\) will return to a shear flow at an algebraic rate. Both enhanced dissipation and inviscid damping are manifestations of the \textup{\textit{vorticity mixing}} noticed in the previous paragraph. 

For a nonzero force, the Kelvin solution \eqref{eq:1.Kelvin Solution of ω̂} is modified with the addition of the Duhamel contribution due to the forcing: 
\[  \hat{\omega}^\mathrm{L}_k  (t,\eta) = \hat{\omega}_{\mathrm{in},k}(\eta + kt) e^{- \nu \int_{0}^t k^2 + (\eta +  k(t - s))^2 \mathrm{\,d} s} +\int_{0}^t e^{- \nu \int_{s}^t k^2 + (\eta +  k(t - r))^2 \mathrm{\,d} r} \hat{F}_k(s, \eta + k(t - s)) \mathrm{\,d} s. 
\] 
The integral therefore records both the time of each forced contribution and the amount of mixing it has experienced. If the forcing stops after some time, its effects persist in the evolving vorticity field. A force which continues to act keeps supplying contributions to the vorticity which has had little time to mix. To describe the latter situation, it is useful to introduce the stationary vorticity field \(\omega ^{\infty}\) which is obtained by balancing the transport and diffusion against the forcing term. In this setting, one can translate the problem of stability for persistent forcing as a problem on stability of flows near Couette. 

\subsection{Historical Comments and Motivation}\label{subsec:1.Historical Comments}
 The starting point of the stability theory of \eqref{eq:1.Forced NS on Ũ} is the Reynolds' experiment \cite{R83} in which Reynolds pumped fluid through a pipe under various conditions and demonstrated that at sufficiently high Reynolds number, the laminar equilibrium becomes spontaneously unstable. 
 \begin{equation}\tag{R}\label{qoute:1.Reynolds}
\begin{minipage}{0.85\linewidth}
	\textup{\textit{it was observed that the critical velocity was \textup{\textbf{very sensitive to disturbance}} in the water before entering the tubes... This showed that the steady motion was \textup{\textbf{unstable for large disturbances}} long before the critical velocity was reached... }}
\end{minipage}
\end{equation}
 
The standard way to model the inherent stability problem is to quantify the permissible size of an initial perturbation in the inviscid limit \( \nu \to 0 \). This leads to the stability-threshold problem, developed from the nonmodal viewpoint in \cite{TTRD93} and later formulated in the nonlinear setting in \cite{BGM19}: 
\begin{quote}
	Given two norms \( X\) and \(Y\), find the smallest exponent \(\beta := \beta(X, Y) \geq  0\) such that the following holds: 
	\[  \lVert  \tilde{\omega}_{\mathrm{in}} \rVert_{X} \ll  \nu ^\beta \implies \begin{cases}  \lVert  \tilde{\omega}(t) \rVert_{Y} \ll  1 & \text{for all } t> 0 , \\
	\lVert  \tilde{\omega}(t)  \rVert_{Y} \to 0 & \text{as }t \to \infty.   \end{cases}   
	\] 
\end{quote}
A lot of literature in the past few years has been dedicated to answering this question in a multitude of settings. In their breakthrough work on the inviscid problem, Bedrossian-Masmoudi \cite{BM15} were able to control echo cascades, an amplification due to the interplay between the Orr mechanism and the nonlinear term, by imposing Gevrey-class regularity. The results were then extended by Bedrossian-Masmoudi-Vicol in \cite{BMV16} to the case of high Reynolds number. At lower regularity, additional smallness is required on the initial data. A non-exhaustive selection of recent stability results is presented in Table 1 below, together with the corresponding threshold exponents, regularity requirements, and domain assumptions. Extensions to channels and more general monotone shears include \cite{WZZ18,IJ20,CWZ22,IJ23,LZ24,MZ24} whereas instability results in \cite{DM23,LMZ24} illustrate the importance of regularity and perturbation size in the inviscid and viscous stability problems, respectively.
\begin{table}[H]
\centering\small
\caption{Representative stability thresholds near two-dimensional Couette flow, with admissible initial vorticity size \(O(\nu^\beta)\).}
\label{tab:1.unforced}
\renewcommand{\arraystretch}{1.3}
\begin{tabular}{@{}llll@{}}
\toprule
Vorticity regularity & Sufficient exponent & Domain/boundary & Reference \\
\midrule
\(H_x^{\log}L_y^2\) & \(\beta = \frac{1}{2}\) & \(\mathbb T\times\mathbb R\) & \cite{MZ20,LMZ24} \\
\(H^2\) & \(\beta \geq  \frac{1}{3}\) & \(\mathbb T\times\mathbb R\) & \cite{MZ22,WZ23} \\
Gevrey order \(<2\) & \(\beta=0\) & \(\mathbb T\times\mathbb R\) & \cite{BMV16} \\
Gevrey order \(1/s\), \(0<s\leq\frac12\) & \(\beta\geq\frac{1-2s}{3(1-s)}\) & \(\mathbb T\times\mathbb R\) & \cite{LMZ25} \\
\(H^1\) & \(\beta\geq\frac12\) & Finite channel, no-slip & \cite{CLWZ20} \\
\bottomrule
\end{tabular}
\end{table}
In contrast to the aforementioned perturbation-stability approach, in this paper, we will take a little more general perspective on the problem presented in the experiment of Reynolds (\ref{qoute:1.Reynolds}). The previous literature has been dedicated to studying the stability of disturbances in the absence of any external persistent excitations. However, transition to turbulence is strongly sensitive to persistent sources of external disturbances such as background noise, free-stream disturbances, and experimental uncertainties. Indeed, the onset of transition to turbulence can be shifted from Reynolds number \textup{\textbf{Re}} = 2000 to \textup{\textbf{Re}} = 13,000 by reducing the inlet disturbance in pipe flow experiments \cite{R83,ABH23}. This motivates a quantitative question analogous to initial data: how small must the external disturbances be for the flow to remain close to the laminar state? For an external force, time is also a parameter so its duration and temporal behaviour must also enter the answer as a persistent input can repeatedly excite a sensitive flow. This question can also be viewed as a generalisation of stability problems with prescribed initial data in different geometries. Initial data can be encoded as a distribution supported at the initial time, while the effects of the domain geometry and boundary conditions can, in suitable formulations, be represented through forces supported on the boundary.

On the forcing side, laboratory experiments make the dependence on the external disturbances a little more explicit. Draad-Kuiken-Nieuwstadt \cite{DKN98} generated a periodic external disturbance in a circular pipe by periodically injecting and withdrawing fluid through the injection flange. This produces a divergence-free boundary input whose amplitude and frequency can be varied independently. They measure the smallest injection velocity leading to transition and propose the following two empirical Reynolds-number scalings for the normalised critical velocity: 
\begin{equation}\label{eq:1.DN conjecture}
	\text{critical normalised injection velocity} \sim \begin{cases}  \mathbf{Re}^{-1}   & \text{for high streamwise frequency}, \\
\mathbf{Re}^{-\frac{2}{3}} &\text{for low streamwise frequency}. \end{cases}   
\end{equation}
The proposed scaling \( \mathbf{Re}^{-\frac{2}{3}}\) is also in agreement with the scaling rules found by Davey \& Nguyen \cite{DN71} and Sen \textup{\textit{et al.}} \cite{SVM85} for axisymmetric and non-axisymmetric disturbances respectively. Similar experiments include varying the duration of an injected pulse \cite{HJM03}, modifying inlet disturbances through fixed obstructions \cite{WC73}, varying the amplitude of time-periodic wall disturbances, or adding stationary jets to modify the mean flow \cite{ETW98}. Similar analyses have been carried out on non-Newtonian fluids (see \cite{DKN98,DN71} and references therein). The question is also relevant to the study of input-output analysis, which is concerned with measuring the response given a body force as an input: Ahmadi and collaborators \cite{AVGP19} used dissipation inequalities to study stability under square-integrable and persistent forcings. Following their work, Rigas, Sipp and Colonius \cite{RSC21} and Poulain \textup{\textit{et al.}} \cite{PCSNRS24} investigated transition under optimised finite-amplitude time-periodic forcing, while Wei and Liu \cite{WL25} obtained sufficient conditions for bounded input–output amplification in a nine-mode shear-flow model. Finally the question is also relevant to motivate further understanding in the initial-data problem: Vanneste \cite{V99} obtained a spatial analogue of the Orr mechanism in Couette flow, by obtaining downstream amplification for a time-periodic forcing when concentrated along a line tilted against the background flow. 

Motivated by these works, we can pose a question, analogous to the transition-threshold problem for initial-data formulated in \cite{BGM19}, for the forced system \eqref{eq:1.Forced NS on ω̃}: 
 \begin{equation}\tag{F}\label{qoute:1.Stability Threshold on Forcing}
\begin{minipage}{0.85\linewidth}
	Given three norms \( X, Y\) and \(Z \subset X \), find the smallest exponents \(\beta := \beta(X, Y, Z ) \geq  0\) and \( \gamma := \gamma(X, Y , Z ) \geq  0 \) such that the following holds: 
	\[  \lVert  \tilde{\omega}_{\mathrm{in}} \rVert_{X} \ll  \nu ^\beta \text{ and } \lVert  F \rVert_{Y} \ll  \nu ^\gamma \implies  \lVert  \tilde{\omega}(t) \rVert_{Z} \lesssim  \nu ^\beta   \qquad \text{for all } t> 0 , 
	\] 
	We say that the data is \textup{\textit{stable}} when the above holds and \textup{\textit{unstable}} when it does not. 
\end{minipage}
\end{equation}
We no longer require that \( \tilde{\omega}(t) \to 0 \) as \( t \to \infty\) since for persistent forcings the equilibrium does not have to be attained by the Couette flow.

In this work, we made a first modest step in the direction of answering this question in the case where the domain is a periodic infinite channel and the forcing is either integrable or persistent. 

Let us outline few results that have studied the above problem:
\begin{itemize}
	\item Zillinger, interested in modeling the echoes and boundary instabilities as general forcings, studied the above problem in \cite{Z19b} where he obtained estimates for the linearised Euler and linearised Navier-Stokes with \textup{\textit{stationary}} forcings and \textup{\textit{resonant}} forcings (of the type \(F(x - ty,y)\)). For the nonlinear viscous problem, he shows that for stationary forcings satisfying \( \lVert  F \rVert_{H^1_{x,y}(\mathbb{T}\times \mathbb{R})} \ll  \nu ^2\), there exists a stationary solution \( \omega ^{\infty}\) of a simplified version of \eqref{eq:1.Forced NS on ω̃}, obtained by projecting onto the non-zero modes, satisfying
	\begin{equation}\label{eq:1.Stationary-Forced NS ω∞ Zil}
		\begin{cases} y \partial_x \omega ^{\infty} +  (u^{\infty} \cdot \nabla \omega ^{\infty})_{\neq} - \nu \Delta \omega ^{\infty} = F_{\neq} , \\
			F_0 = (u^{\infty} \cdot \nabla \omega ^{\infty})_0 ,                                                                          \\
			u^{\infty} = \nabla ^\perp \Delta ^{-1} \omega ^{\infty}.\end{cases}
	\end{equation}
He then proves that \(\omega^\infty\) is an asymptotically stable state for the simplified system: any sufficiently small perturbation of \(\omega^\infty\) decays at least at the ordinary heat-dissipation rate. The simplification is introduced to remove the technical challenges introduced due to the coupling between the forcing and the nonlinearity, particularly for the zero mode. In this work, we will not make such a structural assumption and we will considerably enlarge the size on the forcings from \(\nu ^2\) to \(\nu ^{\frac{2}{3} + }\). 
\item For forcings that are stochastic in nature, recently Arbon-Bedrossian \cite{AB26} studied asymptotic stability in \( \mathbb{T} \times [-1,1]\) under Navier-boundary conditions with forcings random-in-time and colored-in-space of size \( \nu ^{\frac{2}{3} + \alpha}\) and initial data of size \(\nu ^{\frac{1}{2} + \alpha}\) where \(\alpha > \frac{1}{12}\). They prove that an averaging principle holds where the non-zero mode is the fast variable, whose dynamics are dominated by inviscid damping and enhanced dissipation, and the zero-mode is the slow variable.   
\end{itemize} 
We will now detail our decompositions and the strategy we take to study the stability threshold problem. 

\subsection{Problem Set-up}\label{subsec:1.Problem Set-up}
Let us rewrite the system \eqref{eq:1.Forced NS on ω̃} in terms of non-zero modes \( \tilde{\omega}_{\neq}\) being forced by a general forcing \(F_{\neq}(t,x,y)\) and the zero-mode equation for the velocity \(\tilde{u}^1_0\) in \eqref{eq:1.Forced NS on Ũ} being forced by \(  G^1_0(t,y) :=\int_{\mathbb{T}} G^1(t,x,y) \mathrm{\,d} x \)
\begin{equation}\label{eq:1.Forced NS on ω̃≠ + ω̃₀}
	\begin{cases}  \partial_t \tilde{\omega}_{\neq} + y \partial_x \tilde{\omega}_{\neq} - \nu \Delta \tilde{\omega}_{\neq} + (\tilde{u} \cdot \nabla \tilde{\omega})_{\neq}  = F_{\neq}  \\
		\partial_t \tilde{u}^1_0  - \nu \partial_{yy} \tilde{u}^1_0 + \partial_y (\tilde{u}^2_{\neq} \tilde{u}^1_{\neq}) _0 = G^1_0  ,                                          \\
		\tilde{u}_{\neq} = \nabla ^\perp \Delta^{-1} \tilde{\omega}_{\neq},                                                                                                \\
		\tilde{\omega}_{\neq}|_{ t =0} = \tilde{\omega}_{\mathrm{in},\neq},                                                                                                          \\
		\tilde{u}^1_0|_{t = 0} = \tilde{u}_{\mathrm{in},0}.\end{cases}
\end{equation}
where we recall that \( F = \nabla^\perp \cdot G\). We further decompose our forcings into a persistent part and an integrable part 
\[ F_{\neq} = F^{\star}_{\neq} + F^{\mathrm{I}}_{\neq} ,  \qquad G^1_0  : = G^{\star}_0 + G^{\mathrm{I}}_0 . 
\] 

By removing the time-derivative in the equation of \( \tilde{\omega}_{\neq}\), we introduce the quasi-stationary state \((\omega ^{\star}_{\neq} , u^{\star}_0)\) which sees the persistent forcings and the zero mode of the initial data: 
\begin{equation}\label{eq:1.Forced NS of ω*}
	\begin{cases}  y \partial_x \omega ^{\star}_{\neq} - \nu \Delta \omega ^{\star}_{\neq} + (u^{\star} \cdot \nabla \omega ^{\star})_{\neq} = F^{\star}_{\neq} , \\
		\partial_t u^{\star}_0 - \nu \partial_{yy} u^{\star}_0  + \partial_y (u^{\star,2}_{\neq} u^{\star,1}_{\neq})_0  =  G^{\star}_0 ,     \\
		u^{\star}_{\neq} = \nabla^\perp \Delta ^{-1}  \omega ^{\star}_{\neq} ,                                                              \\
		u^{\star}_0 |_{t = 0} = \tilde{u}_{\mathrm{in},0}.
	\end{cases}
\end{equation}
We will study the stability of the quasi-stationary state through estimates for the linearised equation, in the spirit of the resolvent estimates used in the unforced Couette literature like in \cite{CWZ22}.

\begin{remark}[Heat Equation for zero mode]\label{rmk:1.Heat Equation for zero mode}
	A more natural description for the stationary state would be to forget the time-derivative in the equation of \( u^{\star}_0\) in accordance with the non-zero mode. However, this formulation is a bit more robust as we can treat \(u^{\star}_0\) along with the background shear flow and use techniques from the near-Couette literature to treat the perturbation as in \cite{LZ24}.  
\end{remark}

After constructing the quasi-stationary state, we study perturbations around it and obtain weak enhanced dissipation and inviscid damping. 

Let \( \omega_{\neq} := \tilde{\omega}_{\neq}- \omega ^{\star}_{\neq}\) and \( u_0 :=  \tilde{u}_0 - u^{\star}_0\). Then \((\omega_{\neq}, u_0)\) sees the integrable forcings and satisfies 

\begin{equation}\label{eq:1.Forced NS of ω}
	\begin{cases}  \partial_t \omega_{\neq} + y \partial_x \omega_{\neq} - \nu \Delta \omega_{\neq} = F^\mathrm{I}_{\neq} - \partial_t \omega ^{\star}_{\neq} - ( u \cdot \nabla \omega)_{\neq} - (u^{\star} \cdot \nabla \omega)_{\neq} - (u \cdot \nabla \omega ^{\star})_{\neq} , \\
		\partial_t u_0 - \nu \partial_{yy} u_0  =  G^\mathrm{I}_0 - \partial_y ( u^2_{\neq} u^1_{\neq})_0 - \partial_y (u^{\star,2}_{\neq} u^1_{\neq})_0 - \partial_y ( u^2_{\neq} u^{\star,1}_{\neq})_0 ,                                                           \\
		u_{\neq} = \nabla^\perp \Delta ^{-1} \omega _ {\neq}        \\
		\omega_{\neq}|_{t = 0}  =  \omega _{\mathrm{in}},                                                                                                                                                                                            \\
		u_0|_{t = 0} =0.\end{cases}
\end{equation}
where \( \omega _{\mathrm{in}} :=  \tilde{\omega}_{\mathrm{in},\neq} - \omega ^{\star}_{\neq}(0).\) 

To obtain enhanced dissipation and inviscid damping for the perturbed system, the relevant space will be
\begin{equation}\label{eq:1.Def of HlogxL2y}
	\lVert  w \rVert_{H^{\log}_x L^2_y}:=   \lVert  \ln (e +  \lvert D_x \rvert) w \rVert_{L^2_{x,y}(\mathbb{T}\times \mathbb{R})}
\end{equation}
where \( \widehat{(\ln (e +  \lvert D_x \rvert) w)_k}(t,\eta) = \ln (e +  \lvert k \rvert) \hat{w}_k(t,\eta)\). We are now in a position to state our main result. 
\subsection{Main Result}

Our main result is to prove that given persistent forcings small in \(H^1_{x,y}\), there exists a quasi-stationary state \( \omega ^{\star}(t)\) such that perturbations around it satisfy weak enhanced dissipation and inviscid damping provided that the initial vorticity is small in \(H^{\log}_x L^2_y\).

\begin{theorem}[Stability Threshold for slow-varying bounded forcings]\label{thm:1.Stability Threshold}
	Fix \( \nu < e^{-3}\). Let \( \tilde{\omega}\) be the solution to \eqref{eq:1.Forced NS on ω̃≠ + ω̃₀} with initial data \(( \tilde{\omega}_{\mathrm{in},\neq} ,\tilde{u}_{\mathrm{in},0})\) and forcing \(( F_{\neq} , G^1_0)\) decomposed as \( (F_{\neq} , G^1_0) = (F^{\star}_{\neq} ,  G^{\star}_0) + (F^\mathrm{I}_{\neq} ,   G^\mathrm{I}_0).\) Then there exists an absolute constant \(C \geq 1\) and \( \varepsilon _F > 0\) such that for any \(\varepsilon < \varepsilon _F\) if the following conditions are satisfied on the persistent forcings: 
	\begin{itemize}
		\item Smallness of the non-zero mode persistent forcings:
		      \begin{equation}\label{eq:1.Ass:Smallness of F≠}
			      \nu ^{\frac{1}{6}} \lVert  F^{\star}_{\neq} \rVert_{L^{\infty}_t H^1_{x,y}} +  \lVert  \partial_t F^{\star}_{\neq} \rVert_{L^2_t H^1_{x,y}} \leq  \varepsilon \nu ^{\frac{5}{6} }  \lvert  \log  \nu \rvert^{-\frac{1}{2}},
		      \end{equation}
		\item Smallness of the zero-mode persistent forcing: \( G^{\star}_0\) satisfies \(\int_{\mathbb{R}} G^{\star}_0(t,y) \mathrm{\,d}y = 0  \) and 
		      \begin{align}\label{eq:1.Ass:Smallness of G₀}
			      \begin{split}
				   \lVert \langle y \rangle^2  G^{\star}_0 \rVert_{L^{\infty}_t L^2_y}   +  \nu ^{\frac{1}{6}}  \sum_{n = 1}^2 \lVert  (\nu ^{\frac{1}{3}}\partial_y )^n G^{\star}_0 \rVert_{L^{\infty}_t L^2_y}    + \nu ^{\frac{1}{6}}  \lvert  \log  \nu \rvert \lVert  G^{\star}_0 \rVert_{L^{\infty}_t L^2_y}          & \leq \varepsilon \nu ^{\frac{4}{3} }, \\
			\lVert \langle y \rangle^2 \partial_t G^{\star}_0 \rVert_{L^2_{t} L^2_y}     + \nu ^{\frac{1}{6}}\lVert   \partial_t  G^{\star}_0 \rVert_{L^2_{t,y}}         & \leq \varepsilon \nu ^{\frac{3}{2} } .  
			      \end{split}
		      \end{align}
	\end{itemize}
	and the following conditions on integrable forcings: 
	\begin{itemize}
		\item Smallness of non-zero mode integrable forcings: \(F^\mathrm{I}_{\neq}  = F^1_{\neq} + F^2_{\neq} + F^3_{\neq}\) where 
			\begin{equation}\label{eq:1.Ass:Smallness for low-regular integrable}
				 \nu ^{\frac{1}{6}} \lVert F^1_{\neq}	  \rVert_{L^1_t H^{\log}_x L^2_y} + \lVert  F^2_{\neq}  \rVert_{L^{2}_t H^{\log}_x L^2_y } + \nu ^{\frac{1}{6}} \lVert  F^3_{\neq} \rVert_{L^2_t H^{1 + \log }_x H^1_y} \leq  \varepsilon  \nu ^{\frac{2}{3}}  , 
			\end{equation}
		\item  Smallness of the mean integrable forcings: \(G^\mathrm{I}_0 = G^\mathrm{I,1}_0 + G^\mathrm{I,2}_0   \) where \(\int_{\mathbb{R}} G^\mathrm{I,1}_0 (t,y) =\int_{\mathbb{R}} G^\mathrm{I,2}_0  (t,y) = 0  \) and 
			\begin{align}\label{eq:1.Ass:Smallness for low-regular integrable zero mode}
				\begin{split} 
					&\nu ^{\frac{1}{3}}\lVert y G^\mathrm{I,1}_0 \rVert_{L^1_t L^2_y} +  \lVert   G^\mathrm{I,1}_0 \rVert_{L^1_t L^2_y} + \nu ^{\frac{1}{3}}  \lVert \partial_{y} G^\mathrm{I,1}_0  \rVert_{L^1_t L^2_y} \leq  \varepsilon \nu ^{\frac{5}{6}}, \\
					& \lVert yG^\mathrm{I,2}_0  \rVert_{L^2_t L^2_y} + \nu ^{\frac{1}{3}}\lVert  G^\mathrm{I,2}_0  \rVert_{L^2_t L^2_y} +\nu ^{\frac{1}{3}} \lVert  \langle y \rangle^2 G^\mathrm{I,2}_0  \rVert_{L^2_t L^2_y} \leq  \varepsilon \nu ^{\frac{4}{3}}, 
				\end{split}
			\end{align}  
	\end{itemize} 
	and the following conditions on the initial data:
	\begin{itemize} 
		\item  Smallness of the initial data:  
	\begin{equation}\label{eq:1.Ass:Smallness of ω̃in}
		\nu ^{\frac{1}{2}} \lVert  \tilde{u}_{\mathrm{in},0} \rVert_{H^4}  +    \lVert   \tilde{\omega}_{\mathrm{in},\neq}   \rVert_{H^{\log}_x L^2_y} \leq \varepsilon \nu ^{\frac{1}{2} }  . 
	\end{equation}
	\end{itemize} 
	Then the solution \(\tilde{\omega}\) of \eqref{eq:1.Forced NS on ω̃} can be decomposed into \(\tilde{\omega} = \omega ^{\star} + \omega\) where \( \omega ^{\star}\) is a quasi-stationary piece solving \eqref{eq:1.Forced NS of ω*} and satisfying
	\begin{equation}\label{eq:1.Size of ω* in theorem}
		\nu ^{\frac{1}{6}}\lVert \lvert  \partial_x \rvert^{\frac{4}{3}} \omega_{\neq} ^{\star} \rVert_{L^{\infty}_t L^2_{x,y}} + \nu ^{\frac{1}{2}} \lVert \lvert  \partial_x \rvert \partial_y \omega_{\neq} ^{\star} \rVert_{L^{\infty}_t L^2_{x,y}} \leq C \lVert  F^{\star}_{\neq} \rVert_{L^{\infty}_t H^1_{x,y}} , \qquad   \lVert (1, \partial_y , \partial_{yy}) u^{\star}_0 \rVert_{L^{\infty}_{t,y}} \leq C \varepsilon ,
	\end{equation}
	and \(\omega\) is a fast moving piece solving \eqref{eq:1.Forced NS of ω}.
	
	Moreover, \(\omega\) undergoes weak enhanced dissipation and inviscid damping:
	\begin{itemize}
		\item Weak Enhanced Dissipation:
		      \begin{align}\label{eq:1.WED estimate in theorem}
			      \nu ^{\frac{1}{6}}\lVert  \omega_{\neq} \rVert_{L^2_{t}H^{\log}_x L^2_y} + \lVert  \omega_{\neq} \rVert_{L^{\infty}_{t}H^{\log}_x L^2_y} \leq C \varepsilon \nu ^{\frac{1}{2}  } , 
		      \end{align}
		\item Inviscid damping:
		      \begin{align}\label{eq:1.ID estimate in theorem}
			      \lVert  u^2_{\neq} \rVert_{L^2_t L^{\infty}_{x,y}}  + \lVert   \lvert \partial_x \rvert^{\frac{1}{2}} u^2_{\neq} \rVert_{L^2_{t} H^{\log}_x  L^{\infty}_y} + \lVert  \partial_x u^1_{\neq} \rVert_{L^2_{t}H^{\log}_x L^2_y} \leq  C \varepsilon \nu ^{\frac{1}{2}  }. 
		      \end{align}
	\end{itemize}
\end{theorem}

In particular, we are able to answer the stability problem for forcings (\ref{qoute:1.Stability Threshold on Forcing}) with \( X  = Z = H^{\log}_x L^2_y\) and \(\beta \geq  \frac{1}{2}  \) along with a list of different spatial-temporal settings for \( Y\) and the associated exponent \(\gamma : \)
\begin{table}[H]\centering
	\caption{Representative stability thresholds near two-dimensional Couette flow, with admissible zero-mean forcing size \(O(\nu^\gamma)\).}
	\renewcommand{\arraystretch}{2}
	\begin{tabular}{|c|ccc|}
		\hline
		\rowcolor{blue!8}
	     \diagbox{Physical Space}{Integrability}    & \(L^1_t\) & \(L^2_t\) & \(L^{\infty}_t(\mathbb{R}_+ , \mathrm{\,d} t) \cap  \dot{H}^1(\mathbb{R}_+ , \nu^{-\frac{1}{3}} \mathrm{\,d} t)\)  \\[3pt]
		\hline
		 \( H^{1 + \log }_{x} H^1_y\)    & \(\gamma \geq \frac{1}{2}\)     & \(\gamma \geq \frac{1}{2}\)     & \(\gamma \geq \frac{2}{3} + \log _\nu  \lvert  \log  \nu \rvert^{-\frac{1}{2}}\)           \\[3pt]
		  \(H^{\log}_x L^2_y\)      & \( \gamma \geq \frac{1}{2}\)   & \(\gamma \geq \frac{2}{3}\)     & \(\gamma \geq \frac{5}{6}+ \log _\nu  \lvert  \log  \nu \rvert^{-\frac{1}{2}},\)                 \\[3pt] 
		\hline
	\end{tabular}
\end{table}

We now give a few remarks regarding the result:  

\begin{remark}[Forcings in \(L^{\infty}_t H^{\log}_x L^2_y\)]\label{rmk:1.Proof for LinftytHlogxL2y}
	We omit the proof for persistent forcing measured in \(H_x^{\log}L_y^2\), as it follows a similar argument as in \(H_{x,y}^1\) case, with the corresponding compensating factor \(\nu ^{\frac{1}{6}}\) evident from the resolvent-type estimates in Proposition \ref{prop:2.RTE}.
\end{remark}
\begin{remark}[Structural assumptions on mean-forcing]\label{rmk:1.Structure on G}
	Note that \(\int_{\mathbb{R}} G^{\star}_0 (t,y) \mathrm{\,d} y = 0 \) implies that \( \hat{G}^{\star}_{0}(t,0) = 0 \) where the Fourier transform is in \(y\). This lets us define a well-behaved primitive 
	\[  \hat{H}^{\star}_0 (t,\eta)  =\begin{cases}  \frac{\hat{G}^{\star}_0 (t,\eta)}{i \eta}  & \eta \neq 0 , \\ 0 & \eta = 0 .  \end{cases}  
	\] 
	Using \( \hat{G}^{\star}_0 (t,0 ) = 0\), we have 
	\[  \hat{H}^{\star}_0(t,\eta) := \frac{1}{i \eta}\int_{0}^\eta   (\hat{G}^{\star})'(t,\eta') \mathrm{\,d} \eta' = \frac{1}{i}\int_{0}^1 (\hat{G}^{\star}_0)'(t, r \eta ) \mathrm{\,d} r
	\] 
	With this, we have the following Hardy-type inequality
	\[  \lVert  H^{\star}_0(t) \rVert_{L^2_y }   = \lVert  \hat{H}^{\star}_0(t) \rVert_{L^2_{\eta}} \leq \int_{0}^1 \lVert  (\hat{G}^{\star}_0)'(t, r \cdot ) \rVert_{L^2_{\eta}} \mathrm{\,d} r  = \lVert  \partial_{\eta} \hat{G}^{\star}_{0}(t) \rVert_{L^2_{\eta}}\int_{0}^1 r^{-\frac{1}{2}}  \mathrm{\,d}r  = 2 \lVert  y G^{\star}_0\rVert_{L^2_y}. 
	\] 
	As such \( \hat{H}^{\star}_0  \in L^2_{\eta} \) so we can revert the Fourier transform to verify that \( G^{\star}_0 = \partial_y H^{\star}_0\). 

	We can also propagate some spatial decay from \(G^{\star}_0\) onto its primitive. Differentiating the formula for \(\hat{H}^{\star}_0(t)\), we get  
	\[  \partial_{\eta} \hat{H}^{\star}_0(t,\eta) = \frac{1}{i}\int_{0}^1 r (\hat{G}^{\star}_0)''(t , r \eta) \mathrm{\,d} r 
	\] 
	which then implies 
	\[  \lVert  y H^{\star}_0 \rVert_{L^2_y} \leq  \frac{2}{3} \lVert  y^2 G^{\star}_0(t, y) \rVert_{L^2_y} . 
	\] 
	These bounds allow us to pass the assumptions \eqref{eq:1.Ass:Smallness of G₀} onto its primitive \( H^{\star}_0\). Indeed, we obtain 
	\begin{align}\label{eq:1.Ass:Smallness of H*0}
		\begin{split} 
			\lVert  \langle y \rangle H^{\star}_0 \rVert_{L^{\infty}_t L^2_y} + \nu^{-\frac{1}{6}} \sum_{n = 1}^3 \lVert  (\nu ^{\frac{1}{3}} \partial_y)^n H^{\star}_0 \rVert_{L^{\infty}_t L^2_y} + \nu ^{\frac{1}{6}}   \lvert  \log  \nu \rvert \lVert  \partial_y  H^{\star}_0 \rVert_{L^{\infty}_t L^2_y} &\leq  \varepsilon \nu ^{\frac{4}{3}}, \\
				\lVert  \langle  y  \rangle \partial_{t} H^{\star}_0 \rVert_{L^2_t L^2_y} + \nu ^{\frac{1}{6}} \lVert  \partial_t \partial_y H^{\star}_0 \rVert_{L^2_{t,y}} &\leq  \varepsilon \nu ^{\frac{3}{2}}.
		\end{split}
	\end{align} 
	We can do the same process for the integrable mean-forcings \(G^{\mathrm{I,1}}_0\) and \( G^\mathrm{I,2}_0\) by defining their primitives \( H^\mathrm{I,1}_0\) and \( H^\mathrm{I,2}_0\). Then the assumptions \eqref{eq:1.Ass:Smallness for low-regular integrable zero mode} on \(G^\mathrm{I,1}_0\) and \( G^\mathrm{I,2}_0\) can be transferred to their primitives to get 
	\begin{align}\label{eq:Smallness of H^10, H^2_0}
		\begin{split} 
			\nu ^{\frac{1}{3}} \lVert H^\mathrm{I,1}_0 \rVert_{L^1_t L^2_y} + \lVert  \partial_y H^\mathrm{I,1}_0\rVert_{L^1_t L^2_y} + \nu ^{\frac{1}{3}} \lVert  \partial_{yy} H^\mathrm{I,1}_0 \rVert_{L^1_t L^2_y} & \leq \varepsilon \nu ^{\frac{5}{6}}, \\
			\lVert H^\mathrm{I,2}_0 \rVert_{L^2_{t,y}} + \nu ^{\frac{1}{3}} \lVert  \partial_y H^\mathrm{I,2}_0 \rVert_{L^2_{t,y}} + \nu ^{\frac{1}{3}} \lVert  y H^\mathrm{I,2}_0\rVert_{L^2_{t,y}} & \leq \varepsilon \nu ^{\frac{4}{3}}. 
		\end{split}
	\end{align} 
\end{remark}
\begin{remark}[Need for \(\log  \nu\)]\label{rmk:1.Need for α}
	The requirement for \(   \lvert  \log  \nu \rvert^{-\frac{1}{2}}\) arises primarily due to a \( \lvert \log  \nu \rvert\) loss in the term \( \partial_y \omega ^{\star}_0\) caused by integrating the borderline heat-semigroup singularity \(\frac{1}{s}\) over the intermediate times (see Appendix \ref{sec:A.Forced Heat Equation Estimates}). This raises the question whether we can remove the logarithm if we can guarantee a spectral gap by requiring that the forcing is \(T\)-periodic. In the stationary case the logarithm-smallness is not needed as addressed in Remark \ref{rmk:3.Stationary State for Stationary Forcing}. 
\end{remark}

\begin{remark}[Critical Terms for log loss]\label{rmk:1.Critical Terms}
	As mentioned in Remark \ref{rmk:1.Need for α}, the log loss occurs due to the term \( \partial_y \omega ^{\star}_0\). This results in a \( \lvert \log  \nu \rvert\) loss in the system of quasi-stationary state due to the term \( u^{\star,2}_{\neq} \partial_y \omega ^{\star}_0\) and in the perturbation system due to \( u^2_{\neq} \partial_y \omega ^{\star}_0\). To reach the critical size, one must absorb the log loss from both of the terms. 

	We were successful in absorbing the log loss due to the term \(u^{\star,2}_{\neq} \partial_y \omega ^{\star}_0\). This is done by improving the resolvent-type estimate for the quasi-stationary state in the regimes where the logarithm appears which allows us to absorb the log loss. More details can be found in Subsection \ref{subsec:2.RTE with nonlocal term}. 

	The problematic term that remains is \( u^2_{\neq} \partial_y \omega ^{\star}_0\). We believe that an approach that absorbs this term in the linearised semigroup operator would be more precise. This approach may involve better localising this term as the log loss disappears in the Besov space \( B^0_{2,\infty}\). 
\end{remark}

\begin{remark}[Long-time structures]\label{rmk:1.Long-time structures}
	For forcings with persistent behaviour, Couette is generally no longer an exact solution and so the expected scenario is to relax towards a forced stationary shear like \((y + u^{\star}_0 , 0)\) where \( u^{\star}_0\) is forced by \(G^{\star}_0\) and nonlinearities which come from solving a stationary or a quasi-stationary equation \( y \partial_x \omega ^{\star} +  u^{\star} \cdot \nabla \omega ^{\star} - \nu \Delta \omega ^{\star}  = F\). Once we account for this state, the problem essentially reduces to studying the asymptotic stability for flows near Couette and thus we expect enhanced dissipation and inviscid damping, especially if the stationary state is small, despite the additional Rayleigh/Orr-Sommerfeld type effects which are absent in the Couette case. The study of asymptotic stability around monotone shear flows in the unforced setting is quite popular \cite{LZ24,Z25,CWZ22,WZZ18,Z17a,Z16,MZ24}. 
\end{remark}

\begin{remark}[Resonant Forcings]\label{rmk:1.Resonant Forcings}
	For forcings that are stationary in time, they undergo phase-mixing by the background shear. If one considers the linearised vorticity equation
	\begin{equation}\label{eq:1.Linearised-Forced NS}
		\partial_t \omega^\mathrm{S} + y \partial_x \omega^\mathrm{S} - \nu \Delta \omega^\mathrm{S} = F(t,x,y)
	\end{equation}
	with stationary forcing \( F(t,x,y) = \mathfrak{F}(x,y)\), then taking Fourier transform in \(x\) and \(y\), the equation becomes
	\[  \partial_t \hat{\omega}^\mathrm{S}_k - k \partial_{\eta} \hat{\omega}^\mathrm{S} _k+ \nu (k^2 + \eta ^2) \hat{\omega}^\mathrm{S}_k= \hat{\mathfrak{F}}_k(\eta) . 
	\]
	For \( k \neq 0 \) and zero initial data, we can write 
	\[  \hat{\omega}^\mathrm{S}_k(t,\eta) = \frac{1}{k} \int_{\eta}^{\eta + kt} e^{ -\frac{\nu}{k} \int_{\eta}^{\eta'} k^2 + r^2 \mathrm{\,d} r} \hat{\mathfrak{F}}_k(\eta') \mathrm{\,d} \eta'. 
	\]
	Let us now contrast the solution representation with the case of forcings that can be \textup{\textbf{\textup{\textit{resonant}}}} of the type \( F(t,x,y) = \mathfrak{F}(x - ty, y)\). These forcings are not stationary in time, but they become stationary in the sheared coordinate. Indeed, in this case the parabolic equation is 
	\begin{equation}\label{eq:1.Linearised-Forced NS with resonant forcing}
		  \partial_t \hat{\omega}^\mathrm{R}_k - k \partial_{\eta} \hat{\omega}^\mathrm{R}_k + \nu (k^2 + \eta ^2) \hat{\omega}^\mathrm{R}_k = \hat{\mathfrak{F}}_k(\eta + kt) . 
	\end{equation} 
	For \( k \neq 0\) and zero initial data, we can solve as 
	\[  \hat{\omega}^\mathrm{R}_k(t, \eta) = \frac{\hat{\mathfrak{F}}_k(\eta + kt)}{k}  \int_{\eta}^{\eta + kt} e^{ - \frac{\nu}{k} \int_{\eta}^{\eta'} k^2 + r^2 \mathrm{\,d} r} \mathrm{\,d} \eta' \sim \hat{\mathfrak{F}}_k(\eta + kt) \frac{t}{1 + \nu t (k^2 + \eta ^2) + t(\nu k^2)^{\frac{1}{3}}}. 
	\] 

	Such forcings accumulate exactly along the background shear and thus do not experience cancellations due to the usual phase mixing. In particular, their solution representation is quite analogous to the case of initial data which satisfies \eqref{eq:1.Kelvin Solution of ω̂}
	\[  \hat{\omega}_k(t, \eta) = \hat{\omega}_{\mathrm{in},k}(\eta + kt)  e^{ - \frac{\nu}{k} \int_{\eta}^{\eta + kt} k^2 + r^2 \mathrm{\,d} r }. 
	\] 
	We make the following observation: Resonant forcing can first build a much larger response, of order \(\nu ^{-\frac{1}{3}} \lVert  \mathfrak{F} \rVert_{L^2}\) near \(t\sim\nu^{-1/3}\), before it decays. Stationary forcing has less dramatic buildup but leaves a lasting displacement from Couette flow.

	These forcings were also considered by Zillinger in \cite{Z19b} where he derived similar conclusions on the long-time dynamics of the linearised model \eqref{eq:1.Linearised-Forced NS with resonant forcing} with \( F(t,x,y) = \mathfrak{F}(x - ty,y)\). 
\end{remark}

\subsection{Organisation of the Paper}\label{subsec:1.Organisation of the Paper}
The remainder of the paper is organised as follows. In Section \ref{sec:2.RTE}, we establish resolvent-type estimates for the Orr-Sommerfeld operator. Subsequently, using these estimates, we establish unique existence of the quasi-stationary state in Section \ref{sec:3.Existence of Quasi-stationary state}. In Section \ref{sec:4.Nonlinear Enhanced Dissipation and Inviscid Damping}, we study the equation perturbed around the quasi-stationary state and establish inviscid damping and enhanced dissipation for the perturbation. In the appendix \ref{sec:A.Forced Heat Equation Estimates}-\ref{sec:D.Semigroup Estimates}, we collect results involving the forced heat equations, nonlinear estimates and the associated semigroup. 

\section{Resolvent-type Estimate}\label{sec:2.RTE}
The aim of this section is to prove the following proposition.

\begin{proposition}[Resolvent-type Estimate]\label{prop:2.RTE}
	Fix \( k \in \mathbb{Z}_{\neq}\) and \(\nu < e^{-3}\). Let \(w\) be a solution of the linearised Orr-Sommerfeld equation
	\begin{subequations} \label{eq:2.LNS with nonlocal term}
		\begin{equation}\label{eq:2.LNS with nonlocal term Orr-Sommerfeld}
		\begin{cases}  ikVw -\nu (\partial_{yy}-k^2) w = \mathbb{F} +  ik V'' \phi , \qquad y \in \mathbb{R}, \\
			  \phi'' - k^2 \phi = w ,          
		\end{cases}
	\end{equation}
	where \(\mathbb{F} \in H^1_k(\mathbb{R})\) which is defined as \( \lVert  \mathbb{F} \rVert_{H^1_k} := \lVert  (ik , \partial_y) \mathbb{F} \rVert_{L^2}\) and the background shear flow \( V(t,y)\) comes from the following heat equation 
	\begin{equation}\label{eq:2.LNS with nonlocal term Shear flow}
		\begin{cases}          
			\partial_t V - \nu V'' = \mathbb{F}'_0 ,                                         \\
			V|_{ t= 0 } = y + U_{\mathrm{in}} ,\end{cases}
	\end{equation}
	\end{subequations} 
	where \( U_{\mathrm{in}} \in H^3(\mathbb{R})\). 
	Then there exists \( \varepsilon _ \mathrm{R} \in (0,1)\) such that if
	\begin{equation}\label{eq:2.Ass:F0}
		\begin{aligned}
			 & \nu ^{\frac{4}{3}} \lVert  U_{\mathrm{in}} \rVert_{H^3} +  \lVert \mathbb{F}_0 \rVert_{L^\infty_t L^2_y} +  \nu ^{\frac{1}{6}}\lVert \mathbb{F}'_0 \rVert_{L^\infty_t L^2_y} + \nu ^{\frac{1}{2}}\lVert \mathbb{F}_0'' \rVert_{L^\infty_t L^2_y} \leq \varepsilon _ \mathrm{R} \nu^{\frac{4}{3}} ,
		\end{aligned}
	\end{equation}
	then there exists a universal constant \( C_1 \geq 1\) such that
	\begin{equation}\label{eq:2.RTE with nonlocal}
		\lVert  w \rVert_{X_k} \leq  C_1 \min \,  \left\{ \lVert  \mathbb{F} \rVert_{L^2} \, , \,  \nu ^{\frac{1}{6}}  \lvert k \rvert ^{-\frac{2}{3}} \lVert  \mathbb{F} \rVert_{H^1_k}\right\}. 
	\end{equation}
	where the \( X_k\) norm is defined as  
	\begin{equation} \label{eq:2.Definition of Xk}
		\lVert  w \rVert_{X_k} :=   \nu ^{\frac{1}{3}}  \lvert k \rvert^{\frac{2}{3}} \lVert  w \rVert_{L^2} +  \nu ^{\frac{2}{3}}  \lvert k \rvert^{\frac{1}{3}} \lVert  w \rVert_{H^1_k} + \nu \lVert  (k^2, \partial_{yy}) w \rVert_{L^2} + \nu ^{\frac{1}{6}}  \lvert k \rvert^{\frac{4}{3}} \lVert  \phi\rVert_{H^1_k},
	\end{equation}  
	We also have the spatial localisation estimate
	\begin{equation}\label{eq:2.RTE with Vw}
		\lvert k \rvert^2 \lVert   Vw \rVert_{L^2} \leq  C_1 \lVert  \mathbb{F} \rVert_{H^1_k}. 
	\end{equation}
\end{proposition}
\begin{remark}[Norm identification]\label{rmk:2.Norm identification}
	In terms of the Airy scale \( \delta : = (\nu  \lvert k \rvert^{-1})^{\frac{1}{3}}\), the \( X_k\) norm can be written as
\begin{equation}\label{eq:2.Definition of Xk in δ}
	\lVert  w \rVert_{X_k} =   \delta  \lvert k \rvert  \lVert  w \rVert_{L^2} + \delta ^2  \lvert k  \rvert \lVert w \rVert_{H^1_k} + \delta ^3  \lvert k \rvert \lVert  (k^2, \partial_{yy})w \rVert_{L^2}  + \delta ^{\frac{1}{2}}  \lvert k \rvert^{\frac{3}{2}} \lVert \phi  \rVert_{H^{1}_k} .
\end{equation}

\end{remark}
\begin{remark}[Relation with previous resolvent estimates]\label{rmk:2.Relation with previous resolvent estimates}
	This result can be seen as the analogue of resolvent estimates with the nonlocal term proved in \cite{CWZ22}. In \cite{CWZ22}, the authors use energy methods to obtain estimates on the linearised equation for \(y \in [0,1]\) without the nonlocal term and then they absorb the nonlocal term via a compactness argument. The condition pertinent to their argument is the uniform-in-\(\nu\) estimate \( \lVert  V \rVert_{H^3[0,1]} \lesssim 1\). However, we do not have enough smallness for higher derivatives of \(V;\) in particular in our case we only have  \( \lVert V''' - e^{ \nu t \partial_{yy}} U_{\mathrm{in}}''' \rVert_{L^2_y} \gtrsim   \nu ^{-\frac{1}{6}}  \lvert  \log  \nu \rvert\) (see Remark \ref{rmk:A.The log loss is unavoidable}). 

	 In our case, the nonlocal term is handled perturbatively but we exploit the heat structure along the dyadic scales to close the estimates. The heat structure turns out to be crucial as a direct estimation of the quantity \( \lVert  V'' - e^{ \nu t \partial_{yy}} U_{\mathrm{in}}'' \rVert_{L^{\infty}_t L^2}  \lesssim  \varepsilon _{\mathrm{R}}  \nu ^{\frac{1}{6}}  \lvert  \log  \nu \rvert \) loses a \( \lvert \log  \nu \rvert\).
\end{remark} 
Let us first provide some preliminary estimates on the background shear flow.

\begin{lemma}[Estimates on \(V\)]\label{lem:2.Estimates on V}
	For any \(\varepsilon _ \mathrm{R} > 0,\) if \( U_{\mathrm{in}} \in H^3_y\) and \( \mathbb{F}_0 \in L^{\infty}_t H^2_y\) satisfy \eqref{eq:2.Ass:F0} then 
	\begin{equation}\label{eq:2.Representation for V}
		V(t,y) = y + \int_{\mathbb{R}} \frac{e^{ - \frac{ \lvert y-y' \rvert^2}{4\nu t}}}{\sqrt{ 4 \pi \nu t}} U_{\mathrm{in}}(y') \mathrm{\,d}y' + \int_{0}^t \int_{\mathbb{R}} \frac{e^{ - \frac{ \lvert y-y' \rvert^2}{4\nu(t-s)}}}{\sqrt{4 \pi \nu (t - s)}} \mathbb{F}'_0 (s, y') \mathrm{\,d} y' \mathrm{\,d} s 
	\end{equation}
	is a solution of \eqref{eq:2.LNS with nonlocal term Shear flow}. 

	Moreover, there exists a universal constant \( C \geq  1\) such that the following estimates hold:
	\begin{itemize}
		\item Near-Couette Structure: 
			  \begin{align}\label{eq:2.V' is small}
				  \begin{split} 
					  \lVert  V' -1 - e^{ \nu t \partial_{yy}} U_{\mathrm{in}}' \rVert_{L^{\infty}_t L^{\infty}_y} + \nu ^{\frac{1}{4}}\lVert  V'' - e^{ \nu t \partial_{yy}} U_{\mathrm{in}}'' \rVert_{L^{\infty}_t L^{\infty}_y}    &\leq C \varepsilon _ \mathrm{R} \nu ^{\frac{1}{4}},\\
					   \lVert  e^{ \nu t \partial_{yy}} U_{\mathrm{in}} \rVert_{L^{\infty}_t H^3_y}  &\leq C \varepsilon _ \mathrm{R}. 
				  \end{split}
			  \end{align} 
		\item \(L^2_y\) estimate: 
		      \begin{equation}\label{eq:2.V'' L2 estimate}
			        \lVert  V'' - e^{ \nu t \partial_{yy}} U_{\mathrm{in}}'' \rVert_{L^{\infty}_t L^{2}_y}  \leq C \varepsilon _ \mathrm{R} \nu ^{\frac{1}{6}}  \lvert  \log  \nu \rvert. 
		      \end{equation} 
	\end{itemize}
\end{lemma}
\begin{proof}
	Let us first prove the representation \eqref{eq:2.Representation for V}. Since \( V - y\) solves the forced heat equation 
	\[  \begin{cases}  \partial_t (V -y) - \nu \partial_{yy} (V - y) = \mathbb{F}_0' , \\
	V-y|_{t =0} = U_{\mathrm{in}} \end{cases}   
	\] 
	from the Duhamel principle, we have that 
	\[  V - y = e^{ \nu t \partial_{yy}} U_{\mathrm{in}} + \int_{0}^t e^{ \nu (t - s) \partial_{yy}} \mathbb{F}'_0(s) \mathrm{\,d} s  
	\] 
	which is precisely the representation in Equation \eqref{eq:2.Representation for V}. 

	We will now prove \eqref{eq:2.V' is small}. 
	Define \( \tilde{V} := V - y - e^{ \nu t \partial_{yy}}U_{\mathrm{in}}\). Then \( \tilde{V}'\) satisfies
	\[  \begin{cases} \partial_t \tilde{V}' - \nu \partial_{yy} \tilde{V}' = \mathbb{F}_0'' , \\
			\tilde{V}'|_{t = 0} = 0.\end{cases}
	\]
	Then setting \( w = \tilde{V}'\) and \( f = \mathbb{F}_0\) in \eqref{eq:A.FHE L∞L∞} along with the smallness assumptions in \eqref{eq:2.Ass:F0} implies
	\[  \lVert  \tilde{V}'  \rVert_{L^{\infty}_{t,y}}  \leq  2 \nu ^{-1} \lVert  \mathbb{F}_0 \rVert_{L^{\infty}_t L^2_y}^{\frac{1}{2}} \lVert  \mathbb{F}_0' \rVert_{L^{\infty}_t L^2_y}^{\frac{1}{2}} \leq  2  \varepsilon _ \mathrm{R} \nu ^{-1 + \frac{2}{3} + \frac{7}{12}} \leq  2 \varepsilon _ \mathrm{R} \nu ^{\frac{1}{4}}. 
	\]
	Similarly, \( \tilde{V}''\) satisfies
	\[  \begin{cases} \partial_t \tilde{V}'' - \nu \partial_{yy} \tilde{V}'' = \mathbb{F}_0''' , \\
			\tilde{V}''|_{t = 0} = 0.\end{cases}
	\]
	Then setting \( w = \tilde{V}''\) and \( f = \mathbb{F}_0'\) in \eqref{eq:A.FHE L∞L∞} along with the smallness assumptions in \eqref{eq:2.Ass:F0} implies
	\[  \lVert  \tilde{V}'' \rVert_{L^{\infty}_{t,y}}  \leq  2  \nu ^{-1} \lVert  \mathbb{F}_0' \rVert_{L^{\infty}_t L^2_y}^{\frac{1}{2}} \lVert  \mathbb{F}_0'' \rVert_{L^{\infty}_t L^2_y}^{\frac{1}{2}} \leq  2 \varepsilon _ \mathrm{R} .
	\]
	Combining the above two estimates we have 
	\begin{equation}\label{eq:2.Inter Vtd estimate}
		 \lVert  \tilde{V}' \rVert_{L^{\infty}_{t,y}}  + \nu ^{\frac{1}{4}}\lVert  \tilde{V}'' \rVert_{L^{\infty}_{t,y}} \leq 4 \varepsilon _ \mathrm{R} \nu ^{\frac{1}{4}}. 
	\end{equation} 
	The estimate on the heat involution of \( U_{\mathrm{in}}\) follows from the Fourier representation of the heat kernel as 
	\[  \lVert  e^{ \nu t \partial_{yy}} U_{\mathrm{in}}  \rVert_{H^3_y} = \lVert  \langle \xi \rangle^3 e^{ - \nu t \xi ^2} \hat{U}_{\mathrm{in}} \rVert_{L^2_{\xi}} \leq \lVert  \langle  \xi \rangle^3 \hat{U}_{\mathrm{in}} \rVert_{L^2_{\xi}}  = \lVert  U_{\mathrm{in}} \rVert_{H^3} . 
	\] 
	Plugging in the smallness of \(U_{\mathrm{in}}\) from \eqref{eq:2.Ass:F0}, we get 
	\begin{equation}\label{eq:2.Inter Uin estimate}
		\lVert  e^{ \nu t \partial_{yy}} U_{\mathrm{in}} \rVert_{H^3} \leq \varepsilon _ \mathrm{R}. 
	\end{equation}
	The estimate \eqref{eq:2.V' is small} then follows from \eqref{eq:2.Inter Vtd estimate} and \eqref{eq:2.Inter Uin estimate}. 

	Finally, the estimate \eqref{eq:2.V'' L2 estimate} follows by setting \( w = \tilde{V}'\) and \( f = \mathbb{F}_0\) in \eqref{eq:A.FHE L∞H1} which, along with the smallness assumptions in \eqref{eq:2.Ass:F0}, implies 
 	\begin{align*}
		\lVert  \tilde{V}'' \rVert_{L^{\infty}_t L^2_y} & \leq  \nu ^{-\frac{2}{3}} \lVert  \mathbb{F}_0'' \rVert_{L^{\infty}_t L^2_y} + \nu ^{-1} \lVert  \mathbb{F}_0' \rVert_{L^{\infty}_t L^2_y} \log  \nu ^{-\frac{1}{3}} + \nu ^{-\frac{7}{6}} \lVert  \mathbb{F}_0 \rVert_{L^{\infty}_t L^2_y} \\
		&\leq  2\varepsilon _ \mathrm{R} \nu ^{\frac{1}{6}} + \varepsilon _ \mathrm{R}\nu ^{\frac{1}{6}} \log  \nu ^{-\frac{1}{3}} \leq  \varepsilon _ \mathrm{R} \nu ^{\frac{1}{6}}  \lvert  \log  \nu   \rvert
	\end{align*}
	where we have used that \(2 + \log  \nu ^{-\frac{1}{3}} \leq  \log  \nu ^{-1} \) since \( \nu \leq  e^{-3}\).

\end{proof}

\subsection{Resolvent-type Estimates for general forcing}\label{subsec:2.RTEs for general forcing}
We first consider the linearised equation without the nonlocal term
\begin{equation}\label{eq:2.LNS for general forcing}
	\begin{cases}  ik Vw -   \nu \Delta _k   w  = \mathbb{F}   , \\
	 \Delta _k \phi    = w. \end{cases}
\end{equation}
where \( \Delta _k := \partial_{yy} - k^2\) and obtain resolvent-type estimates for \( w\). In this subsection, we only require that \(V\) is real-valued and close to the Couette flow: 
\begin{equation}\label{eq:2.|V'-1|<1/2}
	\lVert  V' - 1 \rVert_{L^{\infty}_{y}} + \lVert  V'' \rVert_{L^{\infty}_{y}} \leq \frac{1}{2}.  
\end{equation}
To obtain the resolvent estimates, we will use the following lemma which comes from Lemma 4.2 in \cite{CWZ24} and Lemma 3.12 in \cite{DZZ20}. We reproduce the proof in Appendix: \nameref{sec:B.Properties of χ} for completeness.

\begin{lemma}\label{lem:2.Estimate on〈f,χ〉}
	Denote \( \chi(y):= (V(y)- i \lambda) ^{-1} \) for any fixed \( \lambda > 0\). Then it holds that
	\begin{align*}
		 & \lVert  \chi \rVert_{L^{\infty}_{y}} \leq  C \lambda  ^{-1} ,        &  & \lVert  \chi \rVert_{L^2_y} \leq C \lambda  ^{-\frac{1}{2}} ,          \\
		 & \lVert  \partial_y  \chi \rVert_{L^{\infty}_{y}} \leq  C \lambda  ^{-2} , &  & \lVert  \partial_y \chi \rVert_{  L^2_y} \leq C \lambda  ^{-\frac{3}{2}} .
	\end{align*}
	In particular, this implies for \( f,h \in H^1(\mathbb{R}) : \)
	\begin{align}\label{eq:2.Estimate on〈f,χ〉and〈fh,χ〉}
		 & \lvert  \langle  f, \chi \rangle \rvert \leq C  \lvert k \rvert ^{-\frac{1}{2}} \lVert  f \rVert_{H^1_k} &  & \lvert  \langle  fh, \chi \rangle \rvert \leq C  \lvert k \rvert ^{-1} \lVert  f \rVert_{H^1_k} \lVert  h \rVert_{H^1_k}.
	\end{align}
\end{lemma}

Using this lemma we can obtain the stability estimate for the linearised equation. The method is basically Proposition 3.1 in \cite{CWZ22} adapted to the whole line case. We also produce the \(L^{\infty}\)-\(L^{\infty}\) resolvent estimate which requires a new argument. 

\begin{lemma}\label{lem:2.RTE without nonlocal term}
	Fix \( k \in \mathbb{Z}_{\neq} , \nu \in (0,1)\) and \( \mathbb{F} \in H^1_k\). 
	
	If \(V(y)\) satisfies \eqref{eq:2.|V'-1|<1/2} then the solution \( w \) to \eqref{eq:2.LNS for general forcing} satisfies 
	\begin{equation}\label{eq:2.RTE without nonlocal term}
		\lVert  w \rVert_{X_k}  \leq C  \min\left\{\lVert  \mathbb{F} \rVert_{L^2} \,,\, \nu ^{\frac{1}{6}} \lvert k \rvert^{-\frac{2}{3}} \lVert  \mathbb{F} \rVert_{H^1_k}\right\}
	\end{equation}
	where the \(X_k\)-norm is defined in \eqref{eq:2.Definition of Xk}. 

	Moreover, we have the localisation estimate 
	\begin{equation}\label{eq:2.RTE without nonlocal term Vw}
			\lvert k \rvert \lVert  Vw \rVert_{L^2} \leq C \lVert  \mathbb{F} \rVert_{L^2} ,
	\end{equation}
	and the uniform estimate
	\begin{equation}\label{eq:2.RTE without nonlocal term for F in L∞}
		\nu ^{\frac{1}{3}}  \lvert k \rvert^{-\frac{1}{3}}\lVert  w \rVert_{L^{\infty}}  + \nu  \lvert k \rvert^2 \lVert  w \rVert_{L^{\infty}}+ \nu ^{\frac{2}{3}}  \lvert k \rvert^{-\frac{1}{3}}\lVert w' \rVert_{L^{\infty}}\leq  C \lVert  \mathbb{F} \rVert_{L^{\infty}}.
	\end{equation}
\end{lemma}
\begin{remark}\label{rmk:2.RTE without nonlocal comparison}
	We would like to remark that the estimates \eqref{eq:2.RTE without nonlocal term} and \eqref{eq:2.RTE without nonlocal term Vw} follow similarly as in \cite{CWZ22}. The uniform-in-\(y\) estimate \eqref{eq:2.RTE without nonlocal term for F in L∞} is new.
\end{remark}
\begin{proof}
	Let us fix \( \nu \in (0,1), k \neq 0 \) and denote \(\delta := \nu ^{\frac{1}{3}}  \lvert k \rvert^{-\frac{1}{3}}\). 

	\textup{\textbf{Case 1:}} \(\mathbb{F} \in L^2. \) \medskip

	We begin by taking the inner-product of \eqref{eq:2.LNS for general forcing} with \(w\) and then take the real part to get
	\begin{equation}\label{eq:2.LSEWN ∇ₖw L2}
		\nu \lVert  \nabla _k w \rVert_{L^2}^2 \leq  \lvert \mathbb{R}{\rm e\,} \langle  \mathbb{F}, w \rangle \rvert.
	\end{equation}
	Taking the inner-product of \eqref{eq:2.LNS for general forcing} with \(Vw\) and taking the imaginary part, we get
	\begin{align*}
		\lvert k \rvert \lVert  Vw \rVert_{L^2}^2 & \leq \lVert  \mathbb{F} \rVert_{L^2} \lVert  Vw \rVert_{L^2} + \nu \lVert V' \rVert_{L^{\infty}} \lVert  w \rVert_{L^2} \lVert  w' \rVert_{L^2}                                     \\
		                                          & \leq \frac{1}{2  \lvert k \rvert}   \lVert  \mathbb{F} \rVert_{L^2}^2  + \frac{ \lvert k \rvert}{2} \lVert  Vw \rVert_{L^2}^2 +C \nu \lVert  w \rVert_{L^2} \lVert  w' \rVert_{L^2}
	\end{align*}
	where we have used \( V' \sim 1\) and Cauchy's inequality \( ab = (  \lvert k \rvert^{-\frac{1}{2}}a) ( \lvert k \rvert ^{\frac{1}{2}}b) \leq \frac{a^2}{2\lvert k \rvert}  + \frac{ \lvert k \rvert b^2}{2}\). Moving the second term on the left-hand side and plugging in \eqref{eq:2.LSEWN ∇ₖw L2}, we get
	\begin{equation}\label{eq:2.LSEWN Vw L2}
		\lvert k \rvert \lVert  Vw \rVert_{L^2} \lesssim     \lVert  \mathbb{F} \rVert_{L^2} + \delta  \lvert k \rvert \lVert  w \rVert_{L^2}.
	\end{equation}
	Using \( \lVert  V' - 1 \rVert_{L^{\infty}}   \leq \frac{1}{2}\), we get by integration by parts
	\[ 2 \lVert  Vw \rVert_{L^2} \lVert w' \rVert_{L^2} \geq - 2 \mathbb{R}{\rm e\,} \langle  Vw, w' \rangle  = \langle V' ,  \lvert w \rvert^2 \rangle \geq \frac{1}{2} \lVert  w \rVert_{L^2}^2.
	\]
	Thus plugging in \eqref{eq:2.LSEWN ∇ₖw L2} and \eqref{eq:2.LSEWN Vw L2}, we obtain
	\[ \lVert  w \rVert_{L^2}^2 \leq  C (  \lvert k \rvert^{-1} \lVert  \mathbb{F} \rVert_{L^2} + \delta \lVert  w \rVert_{L^2})(\nu ^{-\frac{1}{2}} \lVert  \mathbb{F} \rVert_{L^2}^{\frac{1}{2}} \lVert  w \rVert_{L^2}^{\frac{1}{2}}) \leq C(\delta k )^{-2} \lVert  \mathbb{F} \rVert_{L^2}^2 + \frac{1}{2} \lVert w \rVert_{L^2}^2.
	\]
	Moving the second term on the right-hand side, we obtain the estimate on \( w: \)
	\begin{equation}\label{eq:2.LSEWN w L2}
		\delta  \lvert k \rvert\lVert  w \rVert_{L^2}  \lesssim  \lVert  \mathbb{F} \rVert_{L^2}.
	\end{equation}
	Plugging \eqref{eq:2.LSEWN w L2} in \eqref{eq:2.LSEWN ∇ₖw L2} and \eqref{eq:2.LSEWN Vw L2}, we can conclude
	\begin{equation}\label{eq:2.LSEWN w,w',Vw L2}
		\delta   \lVert  w \rVert_{L^2} + \delta ^2   \lVert w '\rVert_{L^2} +  \lVert  Vw \rVert_{L^2} \lesssim   \lvert k \rvert ^{-1}  \lVert  \mathbb{F} \rVert_{L^2}.
	\end{equation}
	For \( \Delta _k w\),  we take the inner-product of \eqref{eq:2.LNS for general forcing} with \( \Delta _k w \)
	\[ \nu \lVert  \Delta_k w \rVert_{L^2}^2 \leq  C \nu ^{-1} \lVert  \mathbb{F} \rVert_{L^2}^2 + C \nu ^{-1} \lVert  kV w \rVert_{L^2}^2 + \frac{1}{2} \nu \lVert  \Delta _k w \rVert_{L^2}^2   .
	\]
	Using \eqref{eq:2.LSEWN w,w',Vw L2}, we conclude
	\begin{equation}\label{eq:2.LSEWN Δₖw L2}
		\nu \lVert  \Delta _k w \rVert_{L^2} \lesssim  \lVert  \mathbb{F} \rVert_{L^2}.
	\end{equation}
	For the \(L^1_y\) norm of \(w\), we recall \( \chi = (V - i \delta)^{-1}  \) along with Lemma \ref{lem:2.Estimate on〈f,χ〉} and \eqref{eq:2.LSEWN w,w',Vw L2} to get
	\begin{equation}\label{eq:2.LSEWN wL1 L2}
		\lVert  w \rVert_{L^1} = \lVert  w  \chi(V - i \delta)  \rVert_{L^1} \lesssim   \delta ^{-\frac{1}{2}}\lVert  Vw \rVert_{L^2} + \delta ^{\frac{1}{2}} \lVert  w \rVert_{L^2} \lesssim  \delta ^{-\frac{1}{2}}  \lvert k \rvert ^{-1} \lVert  \mathbb{F} \rVert_{L^2} .
	\end{equation}
	For the estimates on the stream-function \(   \Delta _k \phi = w\), we use Sobolev embedding \( \lVert  f \rVert_{L^{\infty}} \leq \lVert f \rVert_{L^2}^{\frac{1}{2}} \lVert  f' \rVert_{L^2}^{\frac{1}{2}} \leq  \lvert k \rvert ^{-\frac{1}{2}} \lVert  \nabla_k f \rVert_{L^2}\) to get
	\[ \lVert  \nabla_k \phi \rVert_{L^2}^2 = \lvert \langle  \phi , w \rangle \rvert \leq \lVert  \phi \rVert_{L^{\infty}} \lVert  w \rVert_{L^1}  \leq \frac{1}{2}\lVert  \nabla_k \phi \rVert_{L^2}^2 + \frac{1}{2  \lvert k \rvert} \lVert  w \rVert_{L^1}^2 .
	\]
	Taking the first term on the left-hand side and plugging in \eqref{eq:2.LSEWN wL1 L2} we obtain
	\begin{equation}\label{eq:2.LSEWN ∇ₖϕ L2}
		\lVert  \nabla_k \phi \rVert_{L^2} \lesssim   \delta ^{-\frac{1}{2}}  \lvert k \rvert^{-\frac{3}{2}}\lVert  \mathbb{F} \rVert_{L^2}.
	\end{equation}
	Combining \eqref{eq:2.LSEWN w,w',Vw L2}, \eqref{eq:2.LSEWN wL1 L2} and \eqref{eq:2.LSEWN ∇ₖϕ L2} with \(\delta = (\nu  \lvert k \rvert^{-1})^{\frac{1}{3}}\) along with \eqref{eq:2.Definition of Xk} proves \eqref{eq:2.RTE without nonlocal term}.

	\medskip
	\textup{\textbf{Case 2:}} \(\mathbb{F} \in H^1_k. \) \medskip

	We reduce to the case \( \nu k^2 \leq 1\) since when \( \nu k^2 \geq 1\), we have
	\[  \lVert  \mathbb{F} \rVert_{L^2} =  \lvert k \rvert ^{-1} \lVert  k \mathbb{F} \rVert_{L^2} \leq (\nu k^2)^{\frac{1}{6}}   \lvert k \rvert^{-1} \lVert  k \mathbb{F} \rVert_{L^2} \leq \nu ^{\frac{1}{6}}  \lvert k \rvert^{-\frac{2}{3}} \lVert  \mathbb{F} \rVert_{H^1_k}
	\]
	and so the estimate follows from the case of \(\mathbb{F} \in L^2\). 

	Moreover, via conjugation, we can reduce to the case of \(k \in \mathbb{Z}_+\). Let us then fix \( \nu > 0\) and \( \nu k^2 \leq 1 \). Taking the inner product of \eqref{eq:2.LNS for general forcing} with \( \chi w\) where \(\chi\) is as in Lemma \ref{lem:2.Estimate on〈f,χ〉} for \( \lambda := \delta\) gives us
	\begin{equation}\label{eq:2.LSEWN <eq,χw>}
		i k \langle  w, V \chi w \rangle + \nu k^2 \langle  w, \chi w \rangle + \nu \langle  w', (\chi w)' \rangle = \langle  \mathbb{F}, \chi w  \rangle.
	\end{equation}
	Using
	\begin{align}\label{eq:2.Identity for Vχ}
		 & \chi  = (V + i \delta)  \lvert \chi \rvert^2, &  & V \chi = 1 + i \delta \chi = 1 + i \delta(V + i \delta)  \lvert \chi \rvert^2 = 1   -  \lvert \delta \chi \rvert^2 + i \delta V  \lvert \chi \rvert^2
	\end{align}
	on the imaginary part of \eqref{eq:2.LSEWN <eq,χw>} gives us
	\begin{equation}\label{eq:2.LSEWN Im<eq,χw>}
		k \lVert  w \rVert_{L^2}^2 - k \delta ^2 \lVert  \chi w \rVert_{L^2}^2  -\nu k^2 \delta  \lVert \chi  w\rVert_{L^2}^2  \lesssim  \lVert  \chi \mathbb{F} \rVert_{L^2} \lVert  w \rVert_{L^2} + \nu \lVert  w' \rVert_{L^2} \lVert  (\chi w )'\rVert_{L^2}.
	\end{equation}
	We need to now estimate the \( \lVert  \chi \mathbb{F} \rVert_{L^2} , \lVert  \chi w \rVert_{L^2}\) and \( \lVert  (\chi w)'  \rVert_{L^2}\).

	Using Sobolev embedding \( \lVert  f \rVert_{L^{\infty}}^2 \leq \lVert  f \rVert_{L^2} \lVert  f' \rVert_{L^2} \lesssim  k^{-1} \lVert  f \rVert_{H^1_k}^2\), we get
	\begin{align*}
		\lVert  \chi \mathbb{F} \rVert_{L^2} & \lesssim  \lVert  \chi \rVert_{L^2} \lVert  \mathbb{F} \rVert_{L^{\infty}} \lesssim  \delta ^{-\frac{1}{2}} k^{-\frac{1}{2 }} \lVert  \mathbb{F} \rVert_{H^1_k} ,                                                \\
		\lVert \chi w   \rVert_{L^2}         & \lesssim  \lVert  \chi  \rVert_{L^2} \lVert  w \rVert_{L^{\infty}} \lesssim  \delta ^{-\frac{1}{2}}  \lVert  w \rVert_{L^2}^{\frac{1}{2}} \lVert  w' \rVert_{L^2}^{\frac{1}{2}} ,                                                            \\
		\lVert  (\chi w)' \rVert_{L^2}       & \lesssim \lVert  \chi' \rVert_{L^{\infty}} \lVert  w \rVert_{L^2} + \lVert  \chi \rVert_{L^{\infty}} \lVert  w' \rVert_{L^2} \lesssim  \delta ^{-2} \lVert w \rVert_{L^2} + \delta ^{-1} \lVert  w' \rVert_{L^2}
	\end{align*}
	where we have used Lemma \ref{lem:2.Estimate on〈f,χ〉} and \(  \lvert \chi' \rvert \leq \frac{ \lvert V' \rvert}{ V^2 + \delta ^2} \lesssim \delta ^{-2}\). Plugging these in \eqref{eq:2.LSEWN Im<eq,χw>} gives us
	\begin{equation}\label{eq:2.LSEWN w H1}
		\lVert w \rVert_{L^2} \lesssim  \delta ^{-\frac{1}{2}} k^{-\frac{3}{2}} \lVert  \mathbb{F} \rVert_{H^1_k} + \delta \lVert  w' \rVert_{L^2}.
	\end{equation}
	We will now estimate \( \lVert w' \rVert_{L^2} \) and \( \lVert  w'' \rVert_{L^2}\). Equation \eqref{eq:2.LSEWN ∇ₖw L2} implies that we need to gain on the right-hand side. To that end, we take the imaginary part of inner-product \eqref{eq:2.LNS for general forcing} with \( \chi \mathbb{F}\) and use \eqref{eq:2.Identity for Vχ} to get
	\begin{equation}\label{eq:2.LSEWN Im<eq,χF>}
		- k \mathbb{R}{\rm e\,} \langle  w, (1 + i \delta \chi) \mathbb{F} \rangle - \nu k^2  \mathrm{Im\,} \langle  w, \chi \mathbb{F} \rangle + \nu \mathrm{Im\,} \langle  w'', \chi \mathbb{F} \rangle = \delta \lVert  \chi \mathbb{F} \rVert_{L^2}^2.
	\end{equation}
	This implies
	\[     k  \lvert  \mathbb{R}{\rm e\,} \langle  \mathbb{F}, w \rangle \rvert \leq \lVert  \chi \mathbb{F} \rVert_{L^2} \left( \nu k^2 \lVert  w \rVert_{L^2} + \delta k \lVert  w \rVert_{L^2} + \nu \lVert  w'' \rVert_{L^2} + \delta \lVert  \chi \mathbb{F} \rVert_{L^2}\right)
	\]
	Using Sobolev Embedding to get \( \lVert  \chi \mathbb{F} \rVert_{L^2} \lesssim  \delta ^{-\frac{1}{2}}k^{-\frac{1}{2}} \lVert  \mathbb{F} \rVert_{H^1_k}\) and \( \nu k^2 \leq 1\) to get \( \nu k^2 \leq (\nu k^2)^{\frac{1}{3}} = \delta k \), we obtain
	\begin{equation}\label{eq:2.LSEWN Re<F,w>}
		k  \lvert  \mathbb{R}{\rm e\,} \langle  \mathbb{F}, w \rangle \rvert\lesssim  \delta ^{-\frac{1}{2}} k^{-\frac{1}{2}} \lVert  \mathbb{F} \rVert_{H^1_k}\left( \delta k \lVert  w \rVert_{L^2} + \nu \lVert  w'' \rVert_{L^2} + \delta ^{\frac{1}{2}} k^{-\frac{1}{2}} \lVert  \mathbb{F} \rVert_{H^1_k}\right).
	\end{equation}
	Let us now estimate \( \lVert  w'' \rVert_{L^2}\). Taking inner-product of \eqref{eq:2.LNS for general forcing} with \( w''\) and taking real part, we obtain
	\begin{align*}
		\nu \lVert  \nabla_k w' \rVert_{L^2}^2  \leq \lVert  \mathbb{F}' \rVert_{L^2} \lVert  w' \rVert_{L^2} + k \lVert  w \rVert_{L^2} \lVert V' w' \rVert_{L^2}.
	\end{align*}
	Plugging in \eqref{eq:2.LSEWN w H1} and using \( \lVert  V' \rVert_{L^{\infty}} \lesssim 1\) and \( \nu k^2 \leq 1\), we obtain
	\begin{equation}\label{eq:2.LSEWN w'' H1}
		\nu \lVert  w'' \rVert_{L^2} ^2 \lesssim  \delta ^{-2} k^{-2} \lVert  \mathbb{F} \rVert_{H^1_k}^2 + \delta k \lVert w' \rVert_{L^2}^2.
	\end{equation}
	We plug in \eqref{eq:2.LSEWN w H1} and \eqref{eq:2.LSEWN w'' H1} in \eqref{eq:2.LSEWN Re<F,w>} to get
	\begin{equation}\label{eq:2.LSEWN Re<F,w> improved}
		\lvert  \mathbb{R}{\rm e\,} \langle  \mathbb{F},w \rangle \rvert \leq \frac{1}{2} \nu \lVert  w' \rVert_{L^2}^2 + C k^{-2} \lVert  \mathbb{F} \rVert_{H^1_k}^2.
	\end{equation}
	Plugging \eqref{eq:2.LSEWN Re<F,w> improved} in \eqref{eq:2.LSEWN ∇ₖw L2} and combining terms gives us
	\begin{equation}\label{eq:2.LSEWN w' H1 improved}
		(\nu k^2)^{\frac{1}{2}} \lVert  \nabla_k w \rVert_{L^2} \lesssim  \lVert  \mathbb{F} \rVert_{H^1_k}
	\end{equation}
	and plugging this in \eqref{eq:2.LSEWN w H1} and \eqref{eq:2.LSEWN w'' H1} gives
	\begin{equation}\label{eq:2.LSEWN w,w'' H1 improved}
		(\delta k^3)^{\frac{1}{2}} \lVert w \rVert_{L^2} +  ( \nu \delta ^2 k^2)^{\frac{1}{2}} \lVert  w'' \rVert_{L^2} \lesssim  \lVert  \mathbb{F} \rVert_{H^1_k}.
	\end{equation}
	Since \((\delta k^3)^{\frac{1}{2}} = \nu ^{\frac{1}{6}}  k^{\frac{4}{3}}\) and as \( \nu k^2 \leq  1\), we get 
	\[  \nu k^2 \lVert  w \rVert_{L^2_y}  \lesssim  \nu ^{\frac{5}{6}} k^{\frac{2}{3}} \lVert  \mathbb{F} \rVert_{H^1_k} \leq (\nu ^{\frac{2}{3}} k^{\frac{4}{3}}) \nu ^{\frac{1}{6}} k^{-\frac{2}{3}} \lVert \mathbb{F} \rVert_{H^1_k} \leq \nu ^{\frac{1}{6}} k^{-\frac{2}{3}} \lVert  \mathbb{F} \rVert_{H^1_k}. 
	\] 
	Finally for \(\phi\), we inner-product the equation for \( w\) in \eqref{eq:2.LNS for general forcing} with \( \chi \phi\) and use \( \langle  ik V w, \chi \phi \rangle = ik  \langle  w, (1 + i \delta \chi) \phi \rangle = - ik \lVert  \nabla_k \phi \rVert_{L^2}^2 + \delta k \langle  w, \chi \phi \rangle \) to obtain from the imaginary part that
	\begin{equation}\label{eq:2.LSEWN Im<eq,χϕ>}
			k \lVert  \nabla_k \phi \rVert_{L^2}^2 \lesssim \delta k \lVert  w \rVert_{L^2} \lVert  \chi \phi \rVert_{L^2} + \nu \lVert  w' \rVert_{L^2} \lVert  (\chi \phi)' \rVert_{L^2} +  \nu k^2 \lVert  w \rVert_{L^2} \lVert  \chi \phi \rVert_{L^2} +  \lvert  \langle \mathbb{F},  \chi \phi \rangle \rvert.
	\end{equation}
	As before, we will estimate \( \lVert  \chi \phi \rVert_{L^2} \) and \( \lVert  (\chi \phi)' \rVert_{L^2}\) using the estimates on \( \chi \) in Lemma \ref{lem:2.Estimate on〈f,χ〉} and \eqref{eq:2.Estimate on〈f,χ〉and〈fh,χ〉} to estimate \( \langle  \chi \mathbb{F} , \phi \rangle\). We have
	\begin{align*}
		 & \lVert  \chi \phi \rVert_{L^2}  \lesssim  \lVert  \chi \rVert_{L^2} \lVert  \phi \rVert_{L^{\infty}} \lesssim  k^{-\frac{1}{2}} \delta ^{-\frac{1}{2}} \lVert  \phi \rVert_{H^1_k } ,                                                          \\
		 & \lVert  (\chi \phi)' \rVert_{L^2}  \lesssim  \delta ^{-1} \lVert  \phi' \rVert_{L^2} + \delta ^{-\frac{3}{2}}k^{-\frac{1}{2}}  \lVert  \phi \rVert_{H^1_k} \lesssim  \delta ^{-\frac{3}{2}} k^{-\frac{1}{2}} \lVert  \phi \rVert_{H^1_k}, \\
		 & \lvert  \langle  \chi \mathbb{F}, \phi \rangle \rvert  \lesssim  k^{-1} \lVert  \mathbb{F} \rVert_{H^1_k} \lVert  \phi \rVert_{H^1_k} , \\
		 &\nu k^2 \lVert  w \rVert_{ L^2} \lVert  \chi \phi \rVert_{L^2}  \leq \delta k \lVert  w \rVert_{L^2} \lVert  \chi \phi \rVert_{L^2} , 
	\end{align*}
	where we have used \( \delta \leq k^{-1}\). Plugging these inequalities in \eqref{eq:2.LSEWN Im<eq,χϕ>} and collecting like terms, we obtain
	\begin{equation}\label{eq:2.LSEWN ∇ₖϕ H1}
		k^2 \lVert  \nabla_k \phi \rVert_{L^2}  \lesssim \lVert  \mathbb{F} \rVert_{H^1_k}.
	\end{equation}
	We conclude by adding \eqref{eq:2.LSEWN w' H1 improved}, \eqref{eq:2.LSEWN w,w'' H1 improved} and \eqref{eq:2.LSEWN ∇ₖϕ H1} which implies \eqref{eq:2.RTE without nonlocal term}.

	\textup{\textbf{Case 3: \(\mathbb{F} \in L^{\infty} \cap H^1_k\).}}
	Since \( \mathbb{F} \in H^1_k\), we have
	\[  \lVert  w \rVert_{L^{\infty}}^2 \leq \lVert  w \rVert_{L^2} \lVert w' \rVert_{L^2}  \lesssim  (\delta k) ^{-1} (\delta ^2 k)^{-1} \lVert \mathbb{F} \rVert_{L^2}^2
	\]
	using \eqref{eq:2.RTE without nonlocal term} and similarly for \( w'\). This implies \( w ,w' \in L^{\infty}\). We first prove
	\begin{equation}\label{eq:2.δk|w|L∞≲|F|L∞}
		\delta k \lVert  w \rVert_{L^{\infty}} \lesssim  \lVert \mathbb{F} \rVert_{L^{\infty}}.
	\end{equation}

	Pick \( y_0 :  \lvert w(y_0) \rvert > \frac{1}{2} \lVert  w \rVert_{L^{\infty}}\) and let \(\bar{\chi}\) be a smooth bump function of length \( L \delta\) around this point \( y_0\) given by
	\[  \bar{\chi}(y) = {\rm exp}\left(  - \left\langle  \frac{y - y_0}{L \delta} \right\rangle\right)
	\]
	where \( \delta = (\nu  \lvert k \rvert^{-1})^{\frac{1}{3}}\) and \( L\) is some large number to be chosen later. 

	Then \( \bar{\chi} \) satisfies \(  \lvert \bar{\chi}' \rvert \lesssim  \frac{1}{ L \delta} \bar{\chi}\) and \(  \lvert \bar{\chi}'' \rvert \leq \frac{1}{(L \delta)^2} \bar{\chi}\).
	Note that \( \bar{\chi} w\) satisfies
	\begin{equation}\label{eq:2.LNS for general forcing with χ̅}
		ik V \bar{\chi} w -  \nu \Delta _k (\bar{\chi} w)  = \bar{\chi} \mathbb{F}  - 2\nu \bar{\chi}' w' - \nu \bar{\chi}'' w.
	\end{equation}
	The resolvent estimate \eqref{eq:2.RTE without nonlocal term} applied to \eqref{eq:2.LNS for general forcing with χ̅} gives us
	\begin{equation}
		\delta k \lVert  \bar{\chi} w \rVert_{L^2} + \delta ^2 k \lVert  \nabla_k (\bar{\chi} w) \rVert_{L^2} + \nu \lVert (\bar{\chi} w)''  \rVert_{L^2}  \lesssim  \lVert  \bar{\chi} \mathbb{F} \rVert_{L^2} + \frac{\nu}{L \delta} \lVert  \bar{\chi} w '\rVert_{L^2} + \frac{\nu}{ L^2 \delta ^2} \lVert  \bar{\chi} w \rVert_{L^2}.
	\end{equation}
	Using the properties of the bump function, we have
	\begin{align*}
		\lVert  \bar{\chi} \mathbb{F} \rVert_{L^2} &\lesssim  \lVert  \bar{\chi} \rVert_{L^2} \lVert  \mathbb{F} \rVert_{L^{\infty}}\lesssim  (L \delta)^{\frac{1}{2}} \lVert  \mathbb{F} \rVert_{L^{\infty}}, \\
		\lVert  \bar{\chi} w' \rVert_{L^2}  & \lesssim \lVert  \nabla_k (\bar{\chi} w) \rVert_{L^2}+ (L \delta)^{-1} \lVert  \bar{\chi} w \rVert_{L^2}	
	\end{align*} 
	 which implies  
	 \begin{equation}\label{eq:2.LSEWN χ̅w}
		 \delta k \lVert  \bar{\chi}w \rVert_{L^2}+ \delta ^2 k \lVert  \nabla_k (\bar{\chi} w) \rVert_{L^2}+ \nu \lVert (\bar{\chi} w)''  \rVert_{L^2} \lesssim  (L \delta)^{\frac{1}{2}}  \lVert  \mathbb{F} \rVert_{L^{\infty}} + \nu (L \delta )^{-1} \lVert  \nabla_k (\bar{\chi} w) \rVert_{L^2} + \nu (L \delta)^{-2} \lVert  \bar{\chi} w \rVert_{L^2}. 
	 \end{equation} 
	Writing \( \nu = \delta ^ 3 k\) and taking \( L\) large enough, we can absorb the latter two terms on the right hand side into the left. 
	Finally, using the definition of \( y_0\) and Sobolev embedding and \eqref{eq:2.LSEWN χ̅w}, we obtain
	\begin{equation}\label{eq:2.Inter wLinfty-FLinfty}
		 \delta k \lVert  w \rVert_{L^{\infty}} \lesssim  \delta k  \lvert w (y_0) \rvert \lesssim  \delta k \lVert  \bar{\chi} w \rVert_{L^{\infty}} \lesssim  \delta k \lVert  \bar{\chi} w \rVert_{L^2}^{\frac{1}{2}} \lVert  (\bar{\chi}w)' \rVert_{L^2}^{\frac{1}{2}} \lesssim  \lVert  \mathbb{F} \rVert_{L^{\infty}}.
	\end{equation}

	Now we will prove
	\begin{equation}\label{eq:2.δ2k|w'|L∞≲|F|L∞}
		\delta ^2 k \lVert  w' \rVert_{L^{\infty}} \lesssim  \lVert \mathbb{F} \rVert_{L^{\infty}}.
	\end{equation}
	Pick \( y_1 :  \lvert w'(y_1) \rvert > \frac{1}{2} \lVert  w' \rVert_{L^{\infty}}\) and define the associated cutoff \(\bar{\chi}_1\). Then we have 
	\begin{align*}
		\delta k  \lvert w'(y_1) \rvert \lesssim  \delta k  \lVert \bar{\chi}_1  w' \rVert_{L^{\infty}} & \leq    \delta k \lVert  (\bar{\chi}_1 w)' \rVert_{L^{\infty}}   + \delta k\lVert  \bar{\chi}_1' w \rVert_{L^{\infty}} \\
		& \lesssim \delta k \lVert  (\bar{\chi}_1 w)' \rVert_{L^2}^{\frac{1}{2}} \lVert (\bar{\chi}_1 w)'' \rVert_{L^2}^{\frac{1}{2}} + \frac{\delta k}{L \delta} \lVert \bar{\chi}_1 w \rVert_{L^{\infty}} \\
		                                                      & \lesssim  k^{\frac{1}{2}} \delta ^{\frac{1}{2}} \nu ^{-\frac{1}{2}} \lVert  \mathbb{F} \rVert_{L^{\infty}} + \delta ^{-1} \lVert  \mathbb{F} \rVert_{L^{\infty}}.
	\end{align*}
	Using \( \nu = \delta ^3 k\), we conclude
	\[  \delta ^2 k \lVert  w' \rVert_{L^{\infty}}  \lesssim  \lVert  \mathbb{F} \rVert_{L^{\infty}}.  
	\] 

	Lastly, we will prove 
	\begin{equation}\label{eq:2.vk^2|w|Linfty≤|F|Linfty}
		\nu k^2 \lVert  w \rVert_{L^{\infty}} \lesssim  \lVert \mathbb{F} \rVert_{L^{\infty}}.  
	\end{equation} 
	Multiplying the equation \eqref{eq:2.LNS for general forcing} with the conjugate \(\bar{w}\), and taking real parts, we obtain 
	\[ -  \frac{\nu}{2} ( \lvert w \rvert^2)''  + \nu  \lvert w' \rvert^2 + \nu k^2 |w|^2 = \mathbb{R}{\rm e\,}(\mathbb{F}\bar{w}), 
	\] 
	where we have used \(\mathbb{R}{\rm e\,}(w'' \bar{w}) = \frac{1}{2}  ( \lvert w \rvert^2)'' -  \lvert w' \rvert^2 \). Since \( w \in H^1(\mathbb{R}) \) so is \( \lvert w \rvert\) implying that it is continuous and decays at infinity. In particular, \( \lvert w \rvert\) admits a maximum, say at the point \( y_0\), and thus, so does \( \lvert w \rvert^2\) implying 
	\[   \lvert w(y_0) \rvert^2 = \lVert  w \rVert_{L^{\infty}}^2,  \qquad  ( \lvert w \rvert^2)''(y_0) \leq  0 .  
	\] 
	Consequently, the first two terms are positive and thus 
	\[  \nu k^2 \lVert  w \rVert_{L^{\infty}}^2 \leq  \lVert  \mathbb{F} \rVert_{L^{\infty}} \lVert  w \rVert_{L^{\infty}} . 
	\] 
	We thus conclude 
	\[  \nu k^2 \lVert  w \rVert_{L^{\infty}} \lesssim  \lVert  F \rVert_{L^{\infty}}.  
	\] 
	\end{proof}

\subsection{Resolvent-type Estimate with nonlocal term}\label{subsec:2.RTE with nonlocal term}
In this subsection, we will extend the resolvent estimate to the full system \eqref{eq:2.LNS with nonlocal term}. To that end, we introduce \(\tilde{V}''(t,y) :=  V''(t,y) - e^{ \nu t \partial_{yy}} U_{\mathrm{in}} ''\) to remove the initial data contribution to the nonlocal term as that piece is larger in size but more regular so it needs a different argument. We will thus study the following generalisation: 
\begin{equation}\label{eq:2.LNS with generalised nonlocal term}
	\begin{cases}  ik V w -  \nu (\partial_{yy} - k^2) w =  \Psi \tilde{V}'' , \\
		 \phi'' - k^2 \phi  = w                             \\
		\partial_t V - \nu V'' = \mathbb{F}_0' ,          \\
		V|_{t = 0} = y + U_{\mathrm{in}}
	\end{cases}
\end{equation}
where \( k\in \mathbb{Z}_{\neq},  \nu \in (0,1), \Psi \in L^{\infty}_t H^1_k\) and \(\mathbb{F}_0\) satisfies \eqref{eq:2.Ass:F0}. 

Let us first elaborate the issue in estimating the term on the right-hand side naively.  We see that \(\tilde{V}''\) satisfies
\[ \begin{cases} \partial_t \tilde{V}'' - \nu \partial_{yy} \tilde{V}''  = \mathbb{F}_0''', \\
\tilde{V}''|_{t = 0} =0 \end{cases}  
\]
Thus the Duhamel formulation of \(\tilde{V}''(t,y) \) is given as 
\[ \tilde{V}''(t,y) =   \int_{0}^t e^{ \nu (t - s)\partial_{yy}} \mathbb{F}_0'''(s) \mathrm{\,d} s 
\] 
so \eqref{eq:2.V'' L2 estimate} implies 
\[  \lVert \tilde{V}'' \rVert_{L^{\infty}_t L^2_y} \lesssim     \varepsilon \nu ^{\frac{1}{6}} \log  \nu ^{-\frac{1}{3}}  = C \varepsilon \nu ^{\frac{1}{6}}  \lvert  \log  \nu \rvert.
\]
We need to gain at least \(\nu ^{\frac{1}{6}}\) as per \eqref{eq:2.RTE without nonlocal term} so the log loss needs to be handled. The logarithm comes from adding comparable contributions over many dyadic time scales: the \(s^{-1}\) heat estimate gives the same bound on each scale, and the number of scales grows like \(\log(1/\nu)\) (see Remark \ref{rmk:A.The log loss is unavoidable}). However, it turns out that a bit more delicate handling of the equation is sufficient to capture this loss. We now give a brief sketch of the argument below.  

Let us precise the situations where we do not incur the log loss. 
\begin{itemize}
	\item Near \(V =0\), we can use the \(L^2\) embedding \( \lVert  f \rVert_{L^2(  \lvert V \rvert \leq  \nu ^{\frac{1}{3}})} \lesssim \nu ^{\frac{1}{6}} \lVert  f \rVert_{L^{\infty}}\) and then obtain the result using \eqref{eq:2.RTE without nonlocal term for F in L∞} (See Lemma \ref{lem:2.Resolvent-type estimate for inner regime}). 
	\item For high frequencies in \(k\), we have from the resolvent estimate \eqref{eq:2.RTE without nonlocal term} and the uniform bound on \( \tilde{V}''\) per \eqref{eq:2.V' is small}
	\[  \lVert  w \rVert_{X_k} \lesssim  \lVert  \tilde{V} ''  \rVert_{L^{\infty}} \lVert  \Psi \rVert_{L^{2}}  \lesssim \varepsilon _ \mathrm{R} k^{-1} \lVert  \Psi \rVert_{H^1_k}.
	\] 
	Then for \(  \nu k^{3} \geq  1\), we get the desired \(\nu ^{\frac{1}{6}}\) gain. 
	\item For short time, since \( \tilde{V}''\) is heat-evolved, it cannot develop a lot of size: More precisely for \( t \leq (\delta k)^{-1}\) 
	\[  \lVert \tilde{V}''_{<}(t) \rVert_{L^2_y} \lesssim    \int_{0}^{t} \lVert  e^{ \nu s \partial_{yy}} \mathbb{F}_0'''(t - s) \rVert_{L^2_y} \mathrm{\,d} s \lesssim     \int_{0}^{(\delta k)^{-1}} (\nu s)^{-\frac{1}{2}} \lVert  \mathbb{F}''_0  \rVert_{L^{\infty}_t L^2_y} \mathrm{\,d} s .
\]
Then \eqref{eq:2.Ass:F0} implies
\begin{equation}\label{eq:2.V'' estimate sketch}
	\sup_{t \leq (\delta k)^{-1} }\,   \lVert \tilde{V}''_{<}(t)\rVert_{L^2_y} \lesssim  \nu ^{-\frac{1}{2}}(\delta k)^{-\frac{1}{2}}   \lVert   \mathbb{F}''_0  \rVert_{L^{\infty}_{t}L^2_y} \lesssim  \varepsilon \nu ^{\frac{1}{6}}  .
\end{equation}
\end{itemize}

Thus we restrict our attention to the long-time \(t \geq  (\delta k )^{-1}\) and far-critical regime \(\{ \lvert V(y) \rvert\geq M \delta\}\). In particular, we write \( w = w_< + w_>\) where

\begin{subequations} \label{eq:2.w=w>+w<}
\begin{empheq}[left={\empheqlbrace}]{align}
&   ik Vw_< - \nu \Delta _k w_< =  \Psi (t,y)\int_{0}^{(\delta k)^{-1}}e^{ \nu s \partial_{yy} }\mathbb{F}'''_0(t - s) \mathrm{\,d}s,     \label{eq:2.w=w>+w<:a} \\
&      ik Vw_> - \nu \Delta _k w_> =  \Psi (t,y)\int_{(\delta k)^{-1}}^{t}e^{ \nu s \partial_{yy} }\mathbb{F}'''_0(t - s)\mathrm{d}s .\label{eq:2.w=w>+w<:b}
\end{empheq}
\end{subequations}

Then \eqref{eq:2.V'' estimate sketch} and \eqref{eq:2.RTE without nonlocal term} implies
\[  \lVert w_< \rVert_{X_k} \lesssim  \varepsilon \nu ^{\frac{1}{6}} \lVert   \Psi \rVert_{L^{\infty}_{t,y}}.
\]

For a fixed \(t \geq (\delta k)^{-1}\), we reframe the problem on \(w_>\) as
\[  \int_{(\delta k )^{-1}}^t \left(ik V(t,y)   - \nu (\partial_{yy}-k^2)\right)w_s(y) \mathrm{\,d} s  = \int_{(\delta k )^{-1}}^t   \Psi (t,y) e^{ \nu s \partial_{yy}} \mathbb{F}_0'''(t -s) \mathrm{\,d} s
\]
where \( w_s\) is defined as a family of functions indexed by \( s \in [(\delta k)^{-1},t]\) satisfying \( \int_{(\delta k )^{-1}}^t w_s(y) \mathrm{\,d} s = w_>(t,y)\). As such, we have reduced the problem \eqref{eq:2.LNS with generalised nonlocal term} on \(w\) to a problem on \(w_s\)
\begin{equation}\label{eq:2.LNS on ws}
	ik V(t,y) w_s- \nu (\partial_{yy}-k^2) w_s =  f_s(t,y)
\end{equation}
where \(f_s(t,y) :=  \Psi (t,y) e^{ \nu s \partial_{yy}}\mathbb{F}'''_0 (t - s,y). \) For simplicity, we forget \( \Psi \) in the following discussion.

Note that the control due to the transport term is better than the diffusion term when \( V(t,y) \) is large. More precisely, if we fix a cutoff \(\chi _\rho \) on the set \( \{y : \rho \leq  \lvert V(t,y) \rvert \leq 2 \rho\}\) where \( \rho \gg  \delta \) then we have the heuristic
\begin{equation}\label{eq:2.Heursitic Sketch estimate}
	 \lVert  \chi _\rho w_s \rVert_{L^2} \lesssim  \frac{1}{k \rho} \lVert  \chi _\rho f_s \rVert_{L^2} + \text{low order terms}.
\end{equation}
This is better than the transport-blind resolvent-type control \( \lVert w_s \rVert_{L^2} \lesssim  \frac{1}{\delta k} \lVert  f_s \rVert_{L^2}\) and it turns out that this \(\rho\) gain is enough to absorb the \(\log \) loss. Indeed, the heuristic \eqref{eq:2.Heursitic Sketch estimate} implies 
\begin{align*}
	\delta k \lVert \chi _\rho  w_> (t)\rVert_{L^2_y} & \lesssim \delta k \int_{(\delta k)^{-1}}^t \lVert \chi _\rho  w_s \rVert_{L^2_y} \mathrm{\,d} s \lesssim   \frac{\delta}{\rho}  \int_{(\delta k)^{-1}}^t \lVert  \chi _\rho f_s \rVert_{L^2} \mathrm{\,d} s  \lesssim \frac{\delta}{\rho} \int_{(\delta k)^{-1}}^{\infty} \lVert  \chi _\rho e^{ \nu s \partial_{yy}}\mathbb{F}'''_0(t -s) \rVert_{L^2_y}\mathrm{d} s  ,
\end{align*}
where we have ignored the low order terms for simplicity.

Using the heat semigroup estimates, we have
\begin{align*}
	 & \lVert  \chi _\rho e^{ \nu s \partial_{yy}} \mathbb{F}'''_0 \rVert_{L^2_y} \lesssim  \lVert  e^{ \nu s \partial_{yy}}\mathbb{F}'''_0 (t - s)\rVert_{L^2} \lesssim  (\nu s)^{-1} \lVert  \mathbb{F}_0' \rVert_{L^{\infty}_t L^2},                                           \\
	 & \lVert  \chi _\rho e^{ \nu s \partial_{yy}} \mathbb{F}'''_0 \rVert_{L^2_y} \lesssim  \sqrt{\rho} \lVert  e^{ \nu s \partial_{yy}}\mathbb{F}'''_0 (t - s)\rVert_{L^{\infty}} \lesssim \sqrt{ \rho}  (\nu s)^{-\frac{5}{4}} \lVert  \mathbb{F}'_0 \rVert_{L^{\infty}_t L^2}.
\end{align*}
We write \( (\delta k)^{-1} = \frac{\delta ^2}{\nu}\) and use the two inequalities above and \eqref{eq:2.Ass:F0} to imply
\[ \frac{\delta}{\rho}  \int_{\frac{\delta ^2}{\nu}}^{\infty} \lVert  \chi _\rho e^{ \nu s \partial_{yy}}\mathbb{F}'''_0(t -s) \rVert_{L^2_y}\mathrm{d} s  \lesssim \nu ^{-1}  \frac{\delta}{\rho}\lVert  \mathbb{F}'_0 \rVert_{L^{\infty}_t L^2} \left( \int_{\delta ^2}^{\rho ^2} s ^{-1} \mathrm{\,d} s + \int_{\rho ^2}^{\infty} \sqrt{ \rho} s ^{-\frac{5}{4}}  \mathrm{\,d} s\right) \lesssim  \nu ^{\frac{1}{6}} \frac{\delta}{\rho}(1 + \ln  \frac{\rho}{\delta}) .
\]
As such, the \(\log \) growth can be absorbed by the \( \frac{\delta}{\rho}\) factor and the full \(\nu ^{\frac{1}{6}}\) growth is attained after summing on the dyadic scales \( \rho \sim 2^j  \delta\) for \(j \in \mathbb{N} \). A similar argument holds for \(H^1_k\) of \(w\) and \( \phi\) although some care has to be given to the derivatives of the cutoff functions as they leak outside the support of their primitives. We make this argument precise in the remaining section.

To that end, we first make the near-critical regime precise.

\begin{lemma}[Resolvent-type estimate for inner regime]\label{lem:2.Resolvent-type estimate for inner regime}
	Fix \( \nu \leq  1 \leq  k \) and suppose that \( f \in H^1_k\) and \( V(y)\) satisfies \eqref{eq:2.|V'-1|<1/2}. Then any solution \(w\) to 
	\[ ik V w - \nu (\partial_{yy}-k^2) w = f. 
	\]
	satisfies for any fixed \( M \geq  1 : \)
	\begin{equation}\label{eq:2.Resolvent-Type estimate for inner}
		\lVert  \chi _{\mathrm{in}}^M  w \rVert_{X_k}\lesssim   \sqrt{M} \nu ^{\frac{1}{6}}  \lvert k \rvert^{-\frac{1}{6}}  \lVert  f\rVert_{L^{\infty}_y}  , 
	\end{equation}
	where \( \chi _{\mathrm{in}}^M(y) = \chi(\frac{ V(y)}{M \nu ^{\frac{1}{3}}  \lvert k \rvert^{-\frac{1}{3}} })\) and \( \chi\) is a fixed cutoff supported in \([-2,2]\). 
\end{lemma}
\begin{proof}
	Multiplying the cutoff to the equation of \(w\) gives us 
	\[  ik V \chi _{\mathrm{in}} w  - \nu (\partial_{yy}-k^2)(\chi _{\mathrm{in}} w) = \chi _{\mathrm{in}} f -2 \nu \chi _{\mathrm{in}}' w' - \nu \chi ''_{\mathrm{in}}w . 	\] 
	Applying the \(L^2\)-resolvent estimate from Lemma \ref{lem:2.RTE without nonlocal term} gives us 
	\[   \lVert  \chi _{\mathrm{in}} w \rVert_{X_k} \lesssim  \lVert  \chi _{\mathrm{in}} f \rVert_{L^2} + \nu \lVert  \chi _{\mathrm{in}}' w' \rVert_{L^2} + \nu \lVert  \chi''_{\mathrm{in}}w  \rVert_{L^2} 
	\] 
	where the stream-function associated is defined by \( (\partial_{yy} - k^2) \phi _{\mathrm{in}} = \chi _{\mathrm{in}} w\). 

	Let us estimate the terms on the right. For the forcing term, we have from Cauchy-Schwarz and the definition of the cutoff that 
	\[  \lVert  \chi _{\mathrm{in}} f \rVert_{L^2} \lesssim  \lVert  \chi _{\mathrm{in}}  \rVert_{L^2} \lVert  f \rVert_{L^{\infty}} \lesssim  (M \delta)^{\frac{1}{2}}  \lVert  f \rVert_{L^{\infty}} 
	\] 
	where \(\delta = (\nu  \lvert k \rvert^{-1})^{\frac{1}{3}}\). 
	Similarly 
	\[  \nu \lVert \chi'_{\mathrm{in}} w '\rVert_{L^2} + \nu \lVert  \chi''_{\mathrm{in}} w \rVert_{L^2} \lesssim  \nu ( M \delta)^{-\frac{1}{2}}  \lVert  w' \rVert_{L^{\infty}} + \nu (M \delta)^{-\frac{3}{2}} \lVert  w \rVert_{L^{\infty}}  + \nu \lVert  V'' \rVert_{L^{\infty}} ( M \delta)^{-\frac{1}{2}} \lVert  w \rVert_{L^{\infty}}
	\] 
	where we note 
	\[  \chi''_{\mathrm{in}} = \partial_y \left(\frac{V'}{M \delta} \chi'( \frac{V}{M \delta})\right) = \frac{V''}{M \delta} \chi'(\frac{V}{ M \delta})  + \left(\frac{V'}{M \delta}\right)^2 \chi''(\frac{V}{M \delta}). 
	\] 
	Combining this with the \(L^{\infty}\)-resolvent estimate from Lemma \ref{lem:2.RTE without nonlocal term} applied to the equation of \(w\) and the smallness of \(V''\) from \eqref{eq:2.|V'-1|<1/2} gives us 
	\[    \nu \lVert \chi'_{\mathrm{in}} w '\rVert_{L^2} + \nu \lVert  \chi''_{\mathrm{in}} w \rVert_{L^2} \lesssim   \nu ( M \delta)^{-\frac{1}{2}}  (\delta ^2 k)^{-1} \lVert  f \rVert_{L^{\infty}} + \nu (M \delta)^{-\frac{3}{2}}  (\delta k )^{-1} \lVert  f \rVert_{L^{\infty}} \lesssim  \delta ^{\frac{1}{2}}( M^{-\frac{1}{2}} + M^{-\frac{3}{2}})\lVert  f \rVert_{L^{\infty}}. 
	\] 
	Since \( M \geq  1\), we can conclude 
	\[  \lVert  \chi _{\mathrm{in}} w \rVert_{X_k} \lesssim  \sqrt{ M \delta}\lVert  f \rVert_{L^{\infty}}. 
	\] 
\end{proof}

We now combine the previous estimate to obtain the estimate for the full region. 
\begin{lemma}[Resolvent-type estimate for full region]\label{lem:2.Resolvent-type estimate for full region}
	Fix \(0 <  \nu \leq  1 \leq  k \). Then there exists \( \varepsilon _ {\mathrm{R}}\) small enough such that for \(U_{\mathrm{in}} \in H^3\) and \(\mathbb{F}_0 \in L^{\infty}_t H^3_y\) satisfying \eqref{eq:2.Ass:F0} and \( \Psi \in L^{\infty}_t H^1_k\), there exists a universal constant \( C \geq  1\) such that any solution \(w\) to the equation \eqref{eq:2.LNS with generalised nonlocal term} satisfies  
	\begin{equation}\label{eq:2.Resolvent-type estimate for outer}
		\lVert  w \rVert_{L^{\infty}_t X_k} \leq C \varepsilon _ \mathrm{R}  \nu ^{\frac{1}{6}} k^{-\frac{1}{2}} \lVert  \Psi \rVert_{L^{\infty}_t H^1_k}
	\end{equation}
	where the \(X_k\) norm is defined in \eqref{eq:2.Definition of Xk}. 
\end{lemma}
\begin{proof}
	\textup{\textbf{Step 1: Problem Reduction and Analytical tools.}} 

	As per the discussion in the beginning of Subsection \ref{subsec:2.RTE with nonlocal term}, we will restrict to the case \(1 \leq  k \leq  \nu^{-\frac{1}{3}}\) and \( t \geq (\delta k)^{-1}\) for \(\delta := (\nu k^{-1})^{\frac{1}{3}}\) so we can consider the equation on \( w_>\) introduced in \eqref{eq:2.w=w>+w<:b}
	\[  ik V w _>(t,y) - \nu \Delta _k w_>(t,y) = \Psi(t,y) \int_{(\delta k)^{-1}}^t e^{ \nu s \partial_{yy}} \mathbb{F}'''_0(t - s) \mathrm{\,d} s  
	\]
	which can be reduced to an equation on \(w_s\) given by
	\begin{equation}\label{eq:2.Eq of ws}
		 ik V w_s (y) -  \nu \Delta _k w_s (y)= f_s (t,y)
	\end{equation}
	where \( f_s(t,y) = \Psi(t,y) e^{ \nu s \partial_{yy}} \mathbb{F}'''_0 (t-s)\). 
	\medskip

	Let us now define our partition of unity. Fix \(\chi\) to be an even bump function that is unit on \( [-1,1]\) and supported in \([-2,2]\) satisfying \( 0 \leq  \chi \leq  1.\) Define 
	\begin{equation}\label{eq:2.Definition of cutoff}
		\chi _{0}(y) := \chi\left(\frac{V(y)}{M \delta}\right) , \qquad \chi _{\rho} (y) :=  \chi\left( \frac{V(y)}{\rho}\right) - \chi\left(\frac{2V(y)}{ \rho }\right)
	\end{equation}
	for some \(M\) large enough to be fixed later. 

	We also define the following enlargement of the cutoff 
	\begin{equation}\label{eq:2.Definition of enlarged cutoff}
		 \tilde{\chi} _{\rho} =  \begin{cases} \chi( \frac{V(y)}{2 M \delta}) &\text{for } \rho =0 ,\\  
		\chi\left( \frac{ V(y)}{2\rho }\right) - \chi\left( \frac{4 V(y)}{\rho}\right)  &\text{for } \rho > 0.   \end{cases}  
	\end{equation}
	One can also write this as 
	\begin{equation}\label{eq:2.Sum identity for enlarged cutoff}
		 \tilde{\chi} _{\rho} =  \begin{cases} \chi _0 + \chi _{2 M \delta} &\text{for } \rho =0 ,\\  
		\chi _{\frac{\rho}{2}} + \chi _\rho + \chi _{2 \rho} &\text{for } \rho > 0.   \end{cases}  
	\end{equation}

	We make note of the following properties of these cut-off families: 
	\begin{itemize}
		\item (Partition of Unity): \( \{\chi _0\} \cup  \{ \chi _{\rho}\}_{\rho \in 2^j M \delta  } \) is a partition of unity. Indeed we have 
		\begin{equation}\label{eq:2.Partition of Unity}
			\chi _{0} + \sum_{j \geq  1} \chi _{ 2^j M \delta}   = \chi _{0} +  \sum_{j \geq  1 } \chi\left( \frac{V(y)}{2^jM \delta}\right)  - \chi\left(\frac{V(y)}{2^{j-1} M \delta}\right) = \lim_{j \to \infty} \chi\left(\frac{V(y)}{2^j M \delta}\right) = 1. 
		\end{equation}
		\item (Derivative Relations): The derivative of one family is controlled by the other.  
		Indeed for \( \rho > 0 : \)
		\begin{align*}
			 \lvert  \chi _{\rho}' \rvert  &=  \left\lvert \frac{ V'}{ \rho} \chi'\left( \frac{ V(y)}{ \rho }\right) -\frac{2 V'}{\rho}  \chi'\left( \frac{2 V(y)}{\rho}\right)   \right\rvert \\
			 &\leq  \frac{3}{\rho} \lVert  V' \rVert_{L^{\infty}}  \lVert  \chi' \rVert_{L^{\infty}} \tilde{\chi}_{\rho}.
		\end{align*} 
		Then using \(  \lvert V' - 1 \rvert \leq \varepsilon\) from Lemma \ref{lem:2.Estimates on V}, we get 
		\begin{equation}\label{eq:2.Derivative of Cutoff}
			 \lvert  \chi _{\rho}' \rvert   \lesssim  \begin{cases} ( M \delta)^{-1} \tilde{\chi} _{0} & \rho =0, \\ \rho^{-1} \tilde{\chi} _{\rho} & \rho > 0 .  \end{cases}  
		\end{equation}  

		Similarly for the second derivative we have 
\begin{align*}
			  \chi _{\rho}'' (y) &=  \partial_y \left( \frac{V'}{\rho}  \left(\chi'\left( \frac{ V(y)}{ \rho }\right) -2  \chi'\left( \frac{2 V(y)}{\rho}\right)\right)\right) \\
			  &= \frac{V''}{\rho}\left(\chi'\left( \frac{ V(y)}{ \rho }\right) -2 \chi'\left( \frac{2 V(y)}{\rho}\right)\right)\\
			  &\qquad\qquad + \left(\frac{V'}{\rho}\right)^2 \left(\chi''\left( \frac{ V(y)}{ \rho }\right) - 4 \chi''\left( \frac{2 V(y)}{\rho}\right)\right) \\
			  &\leq \frac{3}{\rho}\lVert  V'' \rVert_{L^{\infty}} \lVert  \chi' \rVert_{L^{\infty}} \tilde{\chi} _{\rho} + \frac{5}{\rho ^2} \lVert  V' \rVert_{L^{\infty}}^2 \lVert  \chi'' \rVert_{L^{\infty}} \tilde{\chi} _{\rho} . 
\end{align*} 
		Then using the smallness estimate on \( V''\) from Lemma \ref{lem:2.Estimates on V}, we get 
		\begin{equation}\label{eq:2.Second Derivative of Cutoff}
			 \lvert   \chi _{\rho}'' (y) \rvert \lesssim  \begin{cases} \left(\varepsilon _R (M \delta )^{-1} +  ( M \delta)^{-2} \right)\tilde{\chi} _{0}  & \rho =0 ,  \\ \left(\varepsilon _ \mathrm{R} \rho^{-1}   + \rho^{-2}\right)\tilde{\chi} _{\rho}, & \rho > 0 . \end{cases} 
		\end{equation}
	\end{itemize} 

	We also define a reduced norm \(\tilde{X}_k\) to control the leaking when the derivative hits the cutoffs:
	\begin{equation}\label{eq:2.Def of Xtilde_k}
		 \lVert  w \rVert_{\tilde{X}_k} := \delta k \lVert   w \rVert_{L^2} + \delta ^2 k \lVert    w' \rVert_{L^2}
	\end{equation}

	\textup{\textbf{Step 2: Localised Estimate.}} 

	We now aim to prove the following localised estimate for the solution of Equation \eqref{eq:2.Eq of ws}: For any \(M  \geq  1 \) and \( \rho \in [M \delta, \infty) :\)
	\begin{equation}\label{eq:2.ws Xk localised estimate}
		\lVert  \chi_{\rho} w_s \rVert_{X_k}  \lesssim  \left(\frac{\delta}{\rho}\right)^{\frac{1}{4}} \delta \lVert  \chi _\rho f_s \rVert_{H^1_k} +\left(\frac{\delta}{\rho}\right)^{\frac{1}{4}}\lVert  \chi _\rho f_s \rVert_{L^2} +  \frac{\delta}{\rho} \lVert  \tilde{\chi}_\rho w_s \rVert_{\tilde{X}_k}. 
	\end{equation}

	Multiplying \(\chi_{\rho}\) to \eqref{eq:2.LNS on ws}, we get
	\begin{equation}\label{eq:2.LNS on χwₛ}
		ik V \chi_{\rho} w_s - \nu \Delta _k(\chi_{\rho} w_s) = \chi_{\rho}f_s - 2 \nu \chi_{\rho}' w_s' - \nu \chi_{\rho}'' w_s.
	\end{equation}
	Then the resolvent estimate \eqref{eq:2.RTE without nonlocal term} implies
	\begin{equation}\label{eq:2.w_s L2-resolvent estimate}
		 \lVert  \chi_{\rho} w_s \rVert_{X_k} + \lvert k \rvert \lVert  \chi_{\rho} V w_s \rVert_{L^2}  \lesssim   \lVert  \chi_{\rho} f_s \rVert_{L^2} + \frac{\nu}{\rho} \lVert  (\tilde{\chi}_{\rho} w_s)' \rVert_{L^2} + \frac{\nu(\varepsilon _ \mathrm{R} + \rho ^{-1})}{\rho } \lVert  \tilde{\chi}_{\rho} w_s \rVert_{L^2}
	\end{equation}
	where we have used the identity \( \chi _\rho' w_s' =\chi _\rho'(\tilde{\chi}_\rho w_s)' \) and the estimates \eqref{eq:2.Derivative of Cutoff} and \eqref{eq:2.Second Derivative of Cutoff} for the derivatives of the cutoffs. 

	Multiplying the energy weights and recalling the numerology \(\nu = \delta ^3k, \varepsilon \leq 1, \delta = (\nu k^{-1})^{\frac{1}{3}} \leq 1, \rho \geq \delta,\) we obtain
	\begin{equation}\label{eq:2.Vws L2 estimate}
		\lVert  \chi_{\rho} w_s \rVert_{X_k}  +   \lvert k \rvert \lVert  \chi_{\rho} V w_s \rVert_{L^2}   \lesssim  \lVert  \chi_{\rho} f_s \rVert_{L^2} + \frac{\delta}{\rho} \lVert  \tilde{\chi}_{\rho} w_s \rVert_{\tilde{X}_k} .
	\end{equation}
	Since \(   \lvert \chi_{\rho} V \rvert \sim \rho  \lvert \chi _{\rho} \rvert\) we get from the second term on the left-hand side: 
	\begin{equation}\label{eq:2.Inter:ws L2 estimate}
	  	\lVert  \chi_{\rho}w_s \rVert_{L^2} \lesssim  \frac{1}{  k  \rho} \lVert  \chi_{\rho} f_s \rVert_{L^2}   + \frac{\delta  }{ k \rho ^2} \lVert  \tilde{\chi}_{\rho} w_s \rVert_{\tilde{X}_k} .
	\end{equation}

	To estimate \( (\chi _\rho w_s)'\), we take inner-product of \eqref{eq:2.LNS on χwₛ} with \( \chi_{\rho}w_s\) and take the real part to get
	\begin{align*}
		 \nu \lVert  \nabla_k ( \chi_{\rho}w_s) \rVert_{L^2}^2 & \lesssim  \lVert  \chi_{\rho}f_s \rVert_{L^2} \lVert  \chi_{\rho}w_s \rVert_{L^2} + \frac{\nu}{\rho} \lVert  (\tilde{\chi}_{\rho} w_s)' \rVert_{L^2} \lVert  \chi_{\rho}w_s \rVert_{L^2} + \frac{\nu(\varepsilon _ \mathrm{R} + \rho ^{-1})}{\rho} \lVert \tilde{\chi}_{\rho}w_s \rVert_{L^2} \lVert \chi_{\rho}w_s \rVert_{L^2}                                                                                             \\
			   &\lesssim  k \rho \lVert  \chi _\rho w_s \rVert_{L^2}^2 + \frac{1}{k \rho}\left( \lVert  \chi_{\rho}f_s \rVert_{L^2} ^2 + \frac{\nu ^2}{\rho ^2} \lVert  (\tilde{\chi}_{\rho} w_s)' \rVert_{L^2} ^2+ \frac{\nu ^2 (\varepsilon _ \mathrm{R} + \rho ^{-1})^2}{\rho ^2} \lVert \tilde{\chi}_{\rho}w_s \rVert_{L^2} ^2   \right) \\
			   &\lesssim  \frac{1}{k \rho } \lVert  \chi _\rho f_s \rVert_{L^2}^2  +( \frac{\delta ^2}{k \rho ^3} + \frac{\nu ^2 }{\delta ^4 k^3 \rho ^3}  + \frac{\nu ^2}{\delta ^2 k^3 \rho ^5} )\lVert  \tilde{\chi}_\rho w_s \rVert_{\tilde{X}_k} ^2 
 	\end{align*}
	where we have used \((\varepsilon _ \mathrm{R} + \rho^{-1})^2 \lesssim  \varepsilon _R^2 +   \rho^{-2}\lesssim  1 + \rho^{-2}\).  Then using \( \nu = \delta ^3 k\), we obtain
	\begin{equation}\label{eq:2.Inter:ws H1 estimate}
		\lVert  \nabla_k (\chi_{\rho}w_s) \rVert_{L^2} \lesssim  \frac{1}{\sqrt{\nu k \rho}} \lVert  \chi_{\rho}f_s \rVert_{L^2} + \frac{1}{ \sqrt{\delta k^2 \rho ^3}} \lVert  \tilde{\chi}_{\rho}w_s \rVert_{\tilde{X}_k}.
	\end{equation} 

	We now turn to estimate \( \Delta _k (\chi _\rho w_s)\). Inner-producting \eqref{eq:2.LNS on χwₛ} with \( \Delta _k (\chi _\rho w_s)\) and taking real parts gives 
	\begin{align*}
		\nu \lVert  \Delta _k (\chi _\rho w_s) \rVert_{L^2}^2 &\leq \lVert  \nabla_k (\chi _\rho f_s) \rVert_{L^2} \lVert  \nabla_k (\chi _\rho w_s) \rVert_{L^2} +   \lvert k \rvert \lVert  V' \rVert_{L^{\infty}} \lVert  \chi _\rho w_s \rVert_{L^2} \lVert  \nabla_k(\chi _\rho w_s) \rVert_{L^2} + \frac{1}{2} \nu \lVert  \Delta _k(\chi _\rho w_s) \rVert_{L^2} ^2 \\
		& \qquad\qquad + C \nu \lVert \chi _\rho' (\tilde{\chi}_\rho w_s)' \rVert_{L^2}^2  + C \nu \lVert  \chi''_\rho w_s \rVert_{L^2}^2. 
	\end{align*} 
	Collecting the like terms with the appropriate weight and plugging in \eqref{eq:2.Inter:ws L2 estimate} and \eqref{eq:2.Inter:ws H1 estimate} 
\begin{align*}
\nu \lVert \Delta_k(\chi_\rho w_s)\rVert_{L^2}^2&\lesssim \frac{\lVert \chi_\rho f_s\rVert_{H^1_k}}{\sqrt{\nu k\rho}}\left(\lVert \chi_\rho f_s\rVert_{L^2}+\frac{\delta}{\rho}\lVert \tilde\chi_\rho w_s\rVert_{\tilde X_k}\right)+\frac{1}{\rho\sqrt{\nu k\rho}}\left(\lVert \chi_\rho f_s\rVert_{L^2}+\frac{\delta}{\rho}\lVert \tilde\chi_\rho w_s\rVert_{\tilde X_k}\right)^2\\
&\qquad\quad +\left(\frac{\nu}{\rho^2\delta^4k^2}+\frac{\nu(\varepsilon_{\mathrm R}+\rho^{-1})^2}{\rho^2\delta^2k^2}\right)\lVert \tilde\chi_\rho w_s\rVert_{\tilde X_k}^2 
\end{align*}
	Using \((\varepsilon _ \mathrm{R} + \rho^{-1})^2 \lesssim   \varepsilon _R^2 +   \rho^{-2}\lesssim 1 + \rho^{-2}\) and \( \rho \geq  \delta \) and \(\delta \leq  1\), we have 
	\[  \nu  \lVert \Delta _k ( \chi _\rho w_s) \rVert_{L^2}^2 \lesssim   \frac{\delta}{\sqrt{\nu k\rho}}\lVert \chi_\rho f_s\rVert_{H^1_k}^2+\frac{1}{\delta\sqrt{\nu k\rho}}\lVert \chi_\rho f_s\rVert_{L^2}^2+\frac{\delta^2}{\nu\rho^2}\lVert \tilde\chi_\rho w_s\rVert_{\tilde X_k}^2.
	\] 
	Thus we have 
	\begin{equation}\label{eq:2.Inter ws H2 estimate}
		\lVert  \Delta _k(\chi _\rho w_s) \rVert_{L^2} \lesssim  \frac{1}{\nu} \left(\frac{\delta}{\rho}\right)^{\frac{1}{4}}\left( \lVert  \chi _\rho f_s \rVert_{L^2} + \delta \lVert  \chi _\rho f_s \rVert_{H^1_k}\right) + \frac{\delta}{\nu \rho } \lVert  \tilde{\chi}_\rho w_s \rVert_{\tilde{X}_k}. 
	\end{equation}

	Multiplying by the relevant weight in \eqref{eq:2.Inter:ws L2 estimate}, \eqref{eq:2.Inter:ws H1 estimate} and \eqref{eq:2.Inter ws H2 estimate}, we obtain 

	\begin{equation}\label{eq:2.ws L2 estimate}
		\delta k \lVert  \chi _\rho w_s \rVert_{L^2} \lesssim  \frac{\delta}{\rho} \lVert  \chi _\rho f_s \rVert_{L^2} + \frac{\delta ^2}{\rho ^2} \lVert  \tilde{\chi}_\rho w_s \rVert_{\tilde{X}_k} ,
	\end{equation}
	\begin{equation}\label{eq:2.ws H1 estimate}
		\delta ^2 k \lVert  \nabla_k(\chi _\rho w_s) \rVert_{L^2} \lesssim  \sqrt{\frac{\delta}{\rho}} \lVert  \chi _\rho f_s \rVert_{L^2} + \left(\frac{\delta}{\rho}\right)^{\frac{3}{2}} \lVert  \tilde{\chi}_\rho w_s \rVert_{\tilde{X}_k},
	\end{equation}
	\begin{equation}\label{eq:2.ws H2 estimate}
		 \delta ^3 k \lVert  \Delta _k (\chi _\rho w_s) \rVert_{L^2} \lesssim  \left(\frac{\delta}{\rho}\right)^{\frac{1}{4}} \delta \lVert  \chi _\rho f_s \rVert_{H^1_k} +\left(\frac{\delta}{\rho}\right)^{\frac{1}{4}}\lVert  \chi _\rho f_s \rVert_{L^2} +  \frac{\delta}{\rho} \lVert  \tilde{\chi}_\rho w_s \rVert_{\tilde{X}_k}. 
	\end{equation} 

	For the \(H^1_k\)-norm of the associated stream-function, we first define it by the elliptic equation
	\begin{equation}\label{eq:2.Def of stream phi_j,s}
		(\partial_{yy} - k^2) \phi _{\rho,s} = \chi _\rho w_s
	\end{equation}
	Since \( \lVert  \phi _{\rho,s} \rVert_{H^1_k} = \lVert  \chi _{\rho} w_s	 \rVert_{H^{-1}_k}\) by definition, we use Sobolev Embedding and Holder's inequality to reduce the problem to the \(L^2\) space  
	\[ \lVert \chi_{\rho}w_s \rVert_{H^{-1}_k} \lesssim k^{-\frac{1}{2}}  \lVert  \chi_{\rho}w_s \rVert_{L^1} \lesssim   k^{-\frac{1}{2}} \lVert  \chi_{\rho} w_s \rVert_{L^1}  \leq k^{-\frac{1}{2}}  \lVert  \mathbf{1}_{\mathrm{supp}\,  \chi_{\rho}}  \rVert_{L^2} \lVert  \chi_{\rho} w_s \rVert_{L^2} \lesssim  \sqrt{ \frac{\rho}{k}} \lVert \chi_{\rho}w_s \rVert_{L^2}. 
	\]
	We can then invoke the improved \(L^2\) estimate \eqref{eq:2.Inter:ws L2 estimate} to get
	\[ \lVert \chi_{\rho}w_s \rVert_{H^{-1}_k}  \lesssim  \frac{1}{ k^{\frac{3}{2}} \sqrt{\rho}} \lVert  \chi_{\rho}f_s \rVert_{L^2} + \frac{\delta}{\sqrt{k^3 \rho ^3}}   \lVert  \tilde{\chi}_{\rho} w_s \rVert_{\tilde{X}_k}.
	\]
	Finally we can multiply the relevant weight to obtain 
		\begin{equation}\label{eq:2.ws H-1 estimate}
			  \delta ^{\frac{1}{2}}  k^{\frac{3}{2}} \lVert  \phi _{\rho, s} \rVert_{H^1_k} \lesssim  \sqrt{\frac{\delta}{\rho}} \lVert  \chi _{\rho}f_s \rVert_{L^2} + \left(\frac{\delta}{\rho}\right)^{\frac{3}{2}}\lVert  \tilde{\chi}_\rho w_s \rVert_{\tilde{X}_k}. 
	\end{equation}

	Combining \eqref{eq:2.ws L2 estimate}, \eqref{eq:2.ws H1 estimate}, \eqref{eq:2.ws H2 estimate} and \eqref{eq:2.ws H-1 estimate}, we obtain \eqref{eq:2.ws Xk localised estimate}.
	\medskip

	\textup{\textbf{Step 3: Absorption of leakage term.}}

	We like to now accumulate these local estimate on the dyadic scale \( \rho \sim  \lvert V \rvert \) to an estimate valid on the full space. More precisely, let us fix \( \rho _0 = 0\) and \( \rho _j := 2^j M \delta\) for \( j \in \mathbb{Z}_+\) and for an \(M\) to be chosen later. Then \(\{\chi _{\rho _j}\}\) forms a partition of unity \eqref{eq:2.Partition of Unity} and we have
	\begin{equation}\label{eq:2.Comparision of norms}
		 \lVert  w_s \rVert_{X_k} = \lVert  \sum_{j \geq  0} \chi _{\rho _j}w_s \rVert_{X_k} \leq \sum_{j \geq  0}  \lVert \chi _{\rho _j} w_s \rVert_{X_k}
	\end{equation} 
	where for the Sobolev spaces this inequality follows from triangle inequality whereas for the nonlocal \(H^1_k\)-norm of the stream function, it follows from the identification 
	\[  \lVert  \phi _s \rVert_{H^1_k}  = \lVert  w_s \rVert_{H^{-1}_k}  = \lVert   \sum_{j \geq  0} \chi _{\rho _j} w_s  \rVert_{H^{-1}_k} \leq \sum_{j \geq  0}   \lVert  \chi _{\rho _j}w_s \rVert_{H^{-1}_k} = \sum_{j \geq  0}  \lVert  \phi _{j,s} \rVert_{H^1_k}
	\] 
	where \( (\partial_{yy}-k^2) \phi _{j,s} = \chi _j w_s\) is defined as in \eqref{eq:2.Def of stream phi_j,s}. 

	Let us now mention the leaking term in the localised estimate \eqref{eq:2.ws Xk localised estimate}. We recall the localised estimate  
	\[ 	\lVert  \chi_{j} w_s \rVert_{X_k}  \lesssim  \left(\frac{1}{2^j M}\right)^{\frac{1}{4}} \delta \lVert  \chi _j f_s \rVert_{H^1_k} +\left(\frac{1}{2^j M}\right)^{\frac{1}{4}}\lVert  \chi _j f_s \rVert_{L^2} +  \frac{1}{2^j M } \lVert  \tilde{\chi}_j w_s \rVert_{\tilde{X}_k}
	\] 
	where \( \chi _j := \chi _{\rho _j}\). The enlarged cutoff \(\tilde{\chi}_{\rho _j} = \chi _{\frac{1}{2}\rho _j} + \chi _{\rho _j} + \chi _{2 \rho _j}\) contributes only a finite overlap:
\begin{align*}
		   \sum_{j \geq  0} 	\lVert  \chi_{j} w_s \rVert_{X_k}  &\lesssim  \sum_{j \geq  0}  \left(\frac{1}{2^j M}\right)^{\frac{1}{4}} \delta \lVert  \chi _j f_s \rVert_{H^1_k} + \sum_{j \geq  0} \left(\frac{1}{2^j M}\right)^{\frac{1}{4}}\lVert  \chi _j f_s \rVert_{L^2} + \lVert  \chi _0 w_s \rVert_{X_k} +   \sum_{j \geq  0} \frac{1}{2^j M } \lVert  \tilde{\chi}_j w_s \rVert_{\tilde{X}_k} \\
		     &\lesssim  \sum_{j \geq  0}  \left(\frac{1}{2^j M}\right)^{\frac{1}{4}} \delta \lVert  \chi _j f_s \rVert_{H^1_k} + \sum_{j \geq  0} \left(\frac{1}{2^j M}\right)^{\frac{1}{4}}\lVert  \chi _j f_s \rVert_{L^2} +  \lVert  \chi _0 w_s \rVert_{X_k} +  \frac{1}{M}\sum_{j \geq  0}   \lVert  \chi_j w_s \rVert_{\tilde{X}_k} . 
\end{align*} 
	Taking \( M\) large enough, we can absorb the leaking term on the right
	\[   \sum_{j \geq  0} 	\lVert  \chi_{j} w_s \rVert_{X_k} \lesssim  \sum_{j \geq  0}  \left(\frac{1}{2^j M}\right)^{\frac{1}{4}} \delta \lVert  \chi _j f_s \rVert_{H^1_k} + \sum_{j \geq  0} \left(\frac{1}{2^j M}\right)^{\frac{1}{4}}\lVert  \chi _j f_s \rVert_{L^2} +  \lVert  \chi _0 w_s \rVert_{X_k}. 
	\] 
	Finally, from the decomposition of the norm \eqref{eq:2.Comparision of norms}, we obtain 
	\begin{equation}\label{eq:2.Comparision of norms Xk}
		 \lVert  w_s \rVert_{X_k} \lesssim \frac{\delta}{M^{\frac{1}{4}}}  \sum_{j \geq  0}  2^{-\frac{j}{4}} \lVert  \chi _j f_s \rVert_{H^1_k} + \frac{1}{M^{\frac{1}{4}}}  \sum_{j \geq  0}  2^{-\frac{j}{4}} \lVert  \chi _j f_s \rVert_{L^2} +  \lVert  \chi _0 w_s \rVert_{X_k}. 
	\end{equation}

	\begin{remark}[Comparison with the resolvent estimate]\label{rmk:2.Comparison with the resolvent estimate}
		Note that an application of the resolvent estimate \eqref{eq:2.RTE without nonlocal term Vw} on the equation of \(w_s\) \eqref{eq:2.Eq of ws} gives us 
		\[   \lvert k \rho \rvert \lVert  \chi _{\rho }w_s \rVert_{L^2} \lesssim  \lvert k \rvert \lVert  Vw _s \rVert_{L^2} \lesssim  \lVert  f_s \rVert_{L^2}
		\] 
		which is comparable to \eqref{eq:2.Inter:ws L2 estimate}. Then one can propagate this inequality like done in the preceding step to obtain 
		\[    \lVert  w_s \rVert_{X_k} \lesssim \frac{\delta}{M^{\frac{1}{4}}}  \sum_{j \geq  0}  2^{-\frac{j}{4}} \lVert    f_s \rVert_{H^1_k} + \frac{1}{M^{\frac{1}{4}}}  \sum_{j \geq  0}  2^{-\frac{j}{4}} \lVert   f_s \rVert_{L^2} +  \lVert  \chi _0 w_s \rVert_{X_k}. 
		\] 
		The improvement in our estimate \eqref{eq:2.Comparision of norms Xk} is that it retains spatial localisation on the forcing \(f_s\) which is later needed to get time-integrability. 
	\end{remark}

	\medskip

	\textup{\textbf{Step 4: Time-integration.}}

	Let us integrate the inequality \eqref{eq:2.Comparision of norms Xk} in time for \( t \geq (\delta k)^{-1} : \)
	\begin{align*}
		\lVert  w_> \rVert_{X_k} &\leq \int_{(\delta k)^{-1}}^t \lVert  w_s \rVert_{X_k}  \mathrm{\,d} s \\
				&  \lesssim   \frac{\delta}{M^{\frac{1}{4}}}  \sum_{j \geq  0}  2^{-\frac{j}{4}} \int_{(\delta k)^{-1}}^t \lVert  \chi _j f_s \rVert_{H^1_k} \mathrm{\,d} s + \frac{1}{M^{\frac{1}{4}}}  \sum_{j \geq  0}  2^{-\frac{j}{4}} \int_{(\delta k)^{-1}}^t \lVert  \chi _j f_s \rVert_{L^2} \mathrm{\,d} s + \int_{(\delta k)^{-1}}^t   \lVert  \chi _0 w_s \rVert_{X_k} \mathrm{\,d} s \\
				&= \mathrm{I}_1 + \mathrm{I}_2 + \mathrm{I}_3. 
	\end{align*}  
	We begin by estimating \(\mathrm{I}_2\). 
	Recall that \( f_s(t,y) = \Psi(t,y)e^{ \nu s \partial_{yy}} \mathbb{F}'''_0(t - s)\). We have the following control via the heat semigroup
	\[ 	\lVert  \chi _j f_s(t) \rVert_{L^2_y} \lesssim  \min\{ \sqrt{\rho _j}(\nu s)^{-\frac{5}{4}} \,,\, (\nu s)^{-1}\} \lVert   \Psi \rVert_{L^{\infty}_{t,y}} \lVert  \mathbb{F}'_0 \rVert_{L^{\infty}_t L^2_y} , \qquad \text{ for } j \geq  1 . 
	\] 
	which is obtained by keeping \( \chi _j\) in \(L^2\) and in \(L^{\infty}_y\). We write \( (\delta k )^{-1} = \delta ^2 / \nu\) and split the integration in region \( [ \delta ^2 / \nu , \rho _j ^2 / \nu]\) and \( [ \rho _j ^2 / \nu , \infty)\)
	\begin{align*}
		\mathrm{I}_2 & \lesssim    \sum_{j}2^{-\frac{j}{4}} \int_{\frac{\delta ^2}{\nu}}^{\frac{\rho _j^2}{\nu}} \lVert  \chi _{\rho_j}f_s \rVert_{L^2}  \mathrm{\,d} s+ \sum_{j}2^{-\frac{j}{4}} \int_{\frac{\rho _j ^2}{\nu}}^{\infty} \lVert  \chi _{\rho _j}f_s \rVert_{L^2}   \mathrm{\,d}s                                                                     \\
		                                                                                            & \lesssim \lVert  \Psi \rVert_{L^{\infty}_{t,y}}  \lVert  \mathbb{F}'_0 \rVert_{L^{\infty}_t L^2_y}\sum_{j} 2^{-\frac{j}{4}} \left( \int_{\frac{\delta ^2}{\nu}}^{\frac{\rho _j^2}{\nu}}(\nu s)^{-1} \mathrm{\,d} s + \int_{\frac{\rho _j ^2}{\nu}}^{\infty}\sqrt{\rho _j }(\nu s)^{-\frac{5}{4}} \mathrm{\,d}s  \right) \\
		                                                                                            & \lesssim  \nu^{-1}  \lVert  \Psi \rVert_{L^{\infty}_{t,y}} \lVert  \mathbb{F}'_0 \rVert_{L^{\infty}_t L^2_y}  \sum_{j} 2^{-\frac{j}{4}}  \left(\log  \frac{\rho _j}{\delta}   + 1\right).
	\end{align*} 
	Writing \( \rho _j = 2^j M \delta\) and recalling the assumptions on \(\mathbb{F}'_0\) in \eqref{eq:2.Ass:F0}, we get 
	\begin{equation}\label{eq:2.Inter I2 estimate}
		\mathrm{I}_2 \lesssim  \varepsilon _ \mathrm{R} \nu ^{\frac{1}{6}} \lVert  \Psi \rVert_{L^{\infty}_{t,y}} \sum_{j} 2^{-\frac{j}{4}}(1 + \log  2^j M)  \lesssim  \varepsilon _ \mathrm{R} \nu ^{\frac{1}{6}} \lVert  \Psi \rVert_{L^{\infty}_{t,y}} \log  M. 
	\end{equation}
	For \( \mathrm{I}_1\), we recall the expression of \( f_s = \Psi(t,y) e^{ \nu s \partial_{yy}} \mathbb{F}'''_0(t - s)\) and decompose the integral as 
		\begin{align*}
			\mathrm{I}_1 &\leq  \frac{\delta k}{M^{\frac{1}{4}}}  \sum_{j \geq  0}  2^{-\frac{j}{4}} \int_{(\delta k)^{-1}}^t   \lVert  \chi _j f_s \rVert_{L^2} \mathrm{\,d}s+  \frac{\delta}{M^{\frac{1}{4}}}  \sum_{j \geq  0}  2^{-\frac{j}{4}}\int_{(\delta k)^{-1}}^t  \lVert  \chi'_j f_s \rVert_{L^2} \mathrm{\,d}s \\
			&  +  \frac{\delta}{M^{\frac{1}{4}}}  \sum_{j \geq  0}  2^{-\frac{j}{4}} \int_{(\delta k)^{-1}}^t  \lVert  \chi _j \Psi'e^{ \nu s \partial_{yy}} \mathbb{F}'''_0(t - s)  \rVert_{L^2}  \mathrm{\,d}s +  \frac{\delta}{M^{\frac{1}{4}}}  \sum_{j \geq  0}  2^{-\frac{j}{4}} \int_{(\delta k)^{-1}}^t  \lVert  \chi _j\Psi(t,y) e^{ \nu s \partial_{yy}} \mathbb{F}''''_0(t - s)  \rVert_{L^2} \mathrm{\,d}s \\
				&=: \mathrm{I}_{11} + \mathrm{I}_{12} + \mathrm{I}_{13} + \mathrm{I}_{14}. 
		\end{align*} 
 
	The estimate for \( \mathrm{I}_{11}\) follows the same as for \( \mathrm{I}_2\) 
	\begin{equation}\label{eq:2.Inter I11 estimate}
		\mathrm{I}_{11} = \delta  k \mathrm{I}_2 \leq k^{-\frac{1}{3}}\mathrm{I}_2 \lesssim  \varepsilon _ \mathrm{R} \nu ^{\frac{1}{6}} k^{-\frac{1}{3}} \lVert  \Psi \rVert_{L^{\infty}_{t,y}} \log  M
	\end{equation}
	as \(k \leq  \nu ^{-\frac{1}{3}}\) implies \( \delta k \leq  k^{-\frac{1}{3}}\). 

	For \( \mathrm{I}_{12}\), we write \(\chi'_j f_s =  \chi'_j (\tilde{\chi}_j f_s)\) and thus \(  \lvert \chi'_j f_s \rvert \lesssim  \delta^{-1}  \lvert  \tilde{\chi}_j f_s \rvert  \) and run a similar argument as \( \mathrm{I}_2\) to get 
	\begin{equation}\label{eq:2.Inter I12 estimate}
		\mathrm{I}_{12}  \lesssim   \frac{\delta \delta^{-1}}{M^{\frac{1}{4}}}  \sum_{j \geq  0}  2^{-\frac{j}{4}}\int_{(\delta k)^{-1}}^t  \lVert  \tilde{\chi}_j f_s \rVert_{L^2} \mathrm{\,d}s \lesssim  \varepsilon _ \mathrm{R} \nu ^{\frac{1}{6}} \lVert  \Psi \rVert_{L^{\infty}_{t,y}} \log  M. 
	\end{equation}
	For \( \mathrm{I}_{13}\), we use the heat-semigroup estimate 
	\[ 	  \lVert  \chi _j \Psi'e^{ \nu s \partial_{yy}} \mathbb{F}'''_0(t - s)  \rVert_{L^2}   \lesssim (\nu s)^{-\frac{5}{4}} \lVert  \Psi' \rVert_{L^{\infty}_{t} L^2_y}   \lVert  \mathbb{F}_0' \rVert_{L^{\infty}_t L^2_y} , 
	\] 
	to get 
	\[  \mathrm{I}_{13} \lesssim   \frac{\delta}{M^{\frac{1}{4}}}  \sum_{j \geq  0}  2^{-\frac{j}{4}}  \lVert  \Psi' \rVert_{ L^2_y}   \lVert  \mathbb{F}_0' \rVert_{L^{\infty}_t L^2_y} \int_{(\delta k)^{-1}}^{\infty}( \nu s)^{-\frac{5}{4}} \mathrm{\,d} s \lesssim   \frac{\delta \nu^{-1} \delta^{-\frac{1}{2}}}{ M^{\frac{1}{4}}} \lVert  \Psi \rVert_{H^1_k} \lVert  \mathbb{F}'_0 \rVert_{L^{\infty}_t L^2_y}. 
	\] 
	Using the assumptions on \( \mathbb{F}_0\) from \eqref{eq:2.Ass:F0} and \( \delta k \leq  k^{-\frac{1}{3}}\), we get 
	\begin{equation}\label{eq:2.Inter I13 estimate}
		\mathrm{I}_{13} \lesssim  \varepsilon _ \mathrm{R} \delta ^{\frac{1}{2}} \nu ^{\frac{1}{6}} \lVert  \Psi \rVert_{H^1_k} \lesssim \varepsilon _ \mathrm{R}   \nu ^{\frac{1}{6}}k^{-\frac{2}{3}}\lVert  \Psi \rVert_{H^1_k} . 
	\end{equation}  
	For \(\mathrm{I}_{14}\), we use the heat semigroup estimate  
	\[ 	\lVert  \chi _j \Psi e^{ \nu s \partial_{yy}} \mathbb{F}''''_0(t - s)  \rVert_{L^2_y} \lesssim  \min\{ \sqrt{\rho _j}(\nu s)^{-\frac{5}{4}} \,,\, (\nu s)^{-1}\} \lVert   \Psi \rVert_{L^{\infty}_{t,y}} \lVert  \mathbb{F}''_0 \rVert_{L^{\infty}_t L^2_y} 
	\] 
	and running an argument similar to \(\mathrm{I}_2\) along with the size of \(\mathbb{F}''_0\) from \eqref{eq:2.Ass:F0}, we get 
	\begin{equation}\label{eq:2.Inter I14 estimate}
		\mathrm{I} _{14} \lesssim  \delta  \varepsilon _ \mathrm{R} \nu ^{-\frac{1}{6}} \lVert  \Psi \rVert_{L^{\infty}_{t,y}}   \sum_{j} 2^{-\frac{j}{4}}  \left(\log  \frac{\rho _j}{\delta}   + 1\right) \lesssim  \varepsilon _ \mathrm{R} \nu ^{\frac{1}{6}} k^{-\frac{1}{3}} \lVert  \Psi \rVert_{L^{\infty}_{t,y}} \log  M . 
	\end{equation}
	Finally, combining \eqref{eq:2.Inter I11 estimate}, \eqref{eq:2.Inter I12 estimate}, \eqref{eq:2.Inter I13 estimate} and \eqref{eq:2.Inter I14 estimate} and using \( \lVert  \Psi \rVert_{L^{\infty}_y} \leq k^{-\frac{1}{2}} \lVert  \Psi \rVert_{H^1_k}\), we conclude 
	\begin{equation}\label{eq:2.Inter I1 estimate}
		\mathrm{I}_1 \lesssim  \varepsilon _ \mathrm{R} \nu ^{\frac{1}{6}} k^{-\frac{1}{2}} \lVert  \Psi \rVert_{H^1_k} \log  M . 
	\end{equation}
	The estimate for \( \mathrm{I}_3\) follows from Lemma \ref{lem:2.Resolvent-type estimate for inner regime} and the heat-semigroup estimate 
	\[ \lVert  \chi _{0}w_s(t) \rVert_{X_k}  \lesssim  \sqrt{M \delta}  \lVert  \Psi \rVert_{L^{\infty}_{y}} \lVert  e^{ \nu s \partial_{yy}} \mathbb{F}'''_0(t - s) \rVert_{L^{\infty}} \lesssim \sqrt{M \delta}    (\nu s)^{-\frac{5}{4}} \lVert  \Psi \rVert_{L^{\infty}_{t,y}}   \lVert  \mathbb{F}_0' \rVert_{L^{\infty}_t L^2_y} , 
	\] 
	implying 
	\begin{equation}\label{eq:2.Inter I3 estimate}
		\mathrm{I}_3 \lesssim \sqrt{ M \delta}\int_{(\delta k)^{-1}}^{\infty}   \lVert  f_s(t) \rVert_{L^{\infty}}  \mathrm{\,d} s \lesssim  \sqrt{M} \nu^{-1} \lVert  \Psi \rVert_{L^{\infty}_{t,y}}   \lVert  \mathbb{F}_0' \rVert_{L^{\infty}_t L^2_y}  \lesssim \sqrt{M}  \varepsilon _ \mathrm{R} \nu ^{\frac{1}{6}} \lVert  \Psi \rVert_{L^{\infty}_{t,y}}. 
	\end{equation}
	Combining \eqref{eq:2.Inter I1 estimate}, \eqref{eq:2.Inter I2 estimate} and \eqref{eq:2.Inter I3 estimate} along with Sobolev embedding \(\lVert  \Psi \rVert_{L^{\infty}_{t,y}} \leq k^{-\frac{1}{2}} \lVert  \Psi \rVert_{H^1_k}\), we obtain 
	\[  \lVert  w_> \rVert_{X_k} \lesssim  \sqrt{M} \varepsilon _ \mathrm{R} \nu ^{\frac{1}{6}}  k^{-\frac{1}{2}}  \lVert  \Psi \rVert_{H^1_k}. 
	\] 
\end{proof}

We will now combine the above lemmas to produce a proof of Proposition \ref{prop:2.RTE}.

\begin{proof}[Proof of Proposition \ref{prop:2.RTE}]
	We split \(w = w_1 + w_2 \) where
	\[  \begin{cases}  ik V w_1 - \nu \Delta _k w_1 = \mathbb{F}  + ik e^{ \nu t \partial_{yy}}U_{\mathrm{in}}'' ( \phi _1 + \phi _2), \\
			ik V w_2 - \nu \Delta _k w_2 =   ik (V'' - e^{ \nu t \partial_{yy} }U''_{\mathrm{in}} )(\phi _1 + \phi _2),    \\
			\Delta _k \phi _i = w_{i}, \qquad\qquad i = 1,2.\end{cases}
	\] 
	First note that we can control \( \lVert  w_2 \rVert_{X_k}\) by \(\lVert w_1 \rVert_{X_k}\). Indeed, using Lemma \ref{lem:2.Resolvent-type estimate for full region} and the definition of \(X_k\) norm \eqref{eq:2.Definition of Xk}, we get
	\[  \lVert  w_2 \rVert_{X_k} \lesssim  \varepsilon _ \mathrm{R} \nu ^{\frac{1}{6}} k^{-\frac{1}{2}} \lVert k \phi _1\rVert_{H^1_k} + \varepsilon_ \mathrm{R} \nu ^{\frac{1}{6}} k^{-\frac{1}{2}} \lVert k \phi _2 \rVert_{H^1_k}\lesssim  \varepsilon_ \mathrm{R}  \lvert k \rvert^{-\frac{5}{6}} \lVert  w_1 \rVert_{X_k} + \varepsilon_ \mathrm{R}  \lvert k \rvert^{-\frac{5}{6}}\lVert  w_2 \rVert_{X_k}.
	\]
	For \(\varepsilon _ \mathrm{R}\) small enough, we have \( \lVert  w_2 \rVert_{X_k}  \leq  k^{-\frac{5}{6}}  \lVert  w_1 \rVert_{X_k}\). 

	For \(w_1\), using Lemma \ref{lem:2.RTE without nonlocal term}, we obtain 
\[ 		\lVert  w_1 \rVert_{X_k} \lesssim  \min\{\lVert \mathbb{F} \rVert_{L^2}   \,,\, \nu ^{\frac{1}{6}}   \lvert k \rvert^{-\frac{2}{3}} \lVert   \mathbb{F}\rVert_{H^1_k} \}  + \nu ^{\frac{1}{6}}   k^{\frac{1}{3}} \lVert  e^{ \nu t \partial_{yy}}U_{\mathrm{in}}'' ( \phi _1 + \phi _2) \rVert_{H^1_k}.  
\] 
	The latter quantity can be estimated via Lemma \ref{lem:C.Estimate on Uψ} to get   
	\[ \lVert  w_1 \rVert_{X_k} \lesssim   \min\{\lVert \mathbb{F} \rVert_{L^2}   \,,\, \nu ^{\frac{1}{6}}   \lvert k \rvert^{-\frac{2}{3}} \lVert   \mathbb{F}\rVert_{H^1_k} \}  + k^{-1} \lVert  U_{\mathrm{in}}'' \rVert_{H^1} (\lVert  w_1 \rVert_{X_k} + \lVert  w_2 \rVert_{X_k}). 
	\] 
	Using the controllability \( \lVert  w_2 \rVert_{X_k}  \leq k^{-\frac{5}{6}} \lVert w_1 \rVert_{X_k}  \) and the smallness of \(U_{\mathrm{in}}\) from \eqref{eq:2.Ass:F0} we obtain 
		\begin{equation}\label{eq:2.w1 resolvent estimate}
		\lVert  w_1 \rVert_{X_k} \lesssim  \min\{\lVert \mathbb{F} \rVert_{L^2}   \,,\, \nu ^{\frac{1}{6}}   \lvert k \rvert^{-\frac{2}{3}} \lVert   \mathbb{F}\rVert_{H^1_k} \} 
	\end{equation}
	Thus we have for the full solution \( w = w_1 + w_2\)
	\[ \lVert  w \rVert_{X_k} \leq \lVert  w_1 \rVert_{X_k} + \lVert  w_2 \rVert_{X_k} \lesssim  \min\{\lVert \mathbb{F} \rVert_{L^2}   \,,\, \nu ^{\frac{1}{6}}   \lvert k \rvert^{-\frac{2}{3}} \lVert   \mathbb{F}\rVert_{H^1_k} \} 
	\]
	Finally, using \eqref{eq:2.RTE without nonlocal term} on \eqref{eq:2.LNS with nonlocal term} and treating the right-hand side in \(L^2\), we get
	\begin{align*}
		\lvert k \rvert \lVert  Vw \rVert_{L^2} & \lesssim  \lVert  \mathbb{F} \rVert_{L^2} +   \lVert  k V'' \phi \rVert_{L^2}  \lesssim  \lVert  \mathbb{F} \rVert_{ L^2} + \lVert  V'' \rVert_{L^{\infty}} \lVert  \phi \rVert_{H^1_k} .
	\end{align*}
	Then with \eqref{eq:2.V' is small} and \eqref{eq:2.w1 resolvent estimate}, we conclude 
	\[ \lVert  k Vw \rVert_{L^2} \lesssim  \lVert  \mathbb{F} \rVert_{L^2} + \varepsilon \nu ^{-\frac{1}{6}}  \lvert k \rvert ^{-\frac{4}{3}} \lVert  w \rVert_{X_k} \lesssim   (  \lvert k \rvert^{-1}  + \varepsilon _ \mathrm{R}  \lvert k \rvert^{-2}) \lVert  \mathbb{F} \rVert_{H^1_k}. \qedhere \]
\end{proof}

\section{Existence of Quasi-stationary state}\label{sec:3.Existence of Quasi-stationary state}

The purpose of this section is to prove the existence of a quasi-stationary state satisfying \eqref{eq:1.Forced NS of ω*}. We define the following norm 
\begin{equation}\label{eq:3.Def of l2Xk}
	\lVert  w \rVert_{\ell^2_k X_k}^2 := \sum_{k \neq 0 } \lVert  w_k \rVert_{X_k}^2
\end{equation}
{where \( w_k =\frac{1}{ \lvert \mathbb{T} \rvert} \int_{\mathbb{T}} w(x,y) e^{ -  i k x} \mathrm{\,d} x  \) for \( k \in \mathbb{Z}\)} and the \(X_k\) norm is defined as in \eqref{eq:2.Definition of Xk}. 

We will now prove the following proposition:
\begin{proposition}[Existence of Quasi-stationary State]\label{prop:3.Existence of Quasi-stationary State}
	Fix \(\nu < e^{-3}\). There exists a universal constant \( C_2 \geq 1\) such that for any \(\varepsilon \leq \varepsilon _F\sim \frac{1}{C_1^2 C_2^3} \varepsilon _ \mathrm{R}\) where \(C_1\) and \(\varepsilon _ \mathrm{R}\) are from Proposition \ref{prop:2.RTE} if the assumptions \eqref{eq:1.Ass:Smallness of F≠}, \eqref{eq:1.Ass:Smallness of G₀} and \eqref{eq:1.Ass:Smallness of ω̃in} hold then there exists a unique quasi-stationary state \( (\omega ^{\star}_{\neq}(t,x,y), u^{\star}_0(t,y))\) solving \eqref{eq:1.Forced NS of ω*} satisfying
	\begin{equation}\label{eq:3.Main.Main.RTE Estimate on ω*}
		\lVert  \lvert \partial_x \rvert^{\frac{2}{3}} \omega_{\neq} ^{\star} \rVert_{L^{\infty}_t \ell^2 X_k}   + \nu ^{\frac{1}{6}} \lVert  y \partial_x u^{\star}_{\neq} \rVert_{L^{\infty}_t L^2_{x,y}} \leq C_2 \nu ^{\frac{1}{6}} \lVert  F^{\star}_{\neq} \rVert_{L^{\infty}_t H^1_{x,y}}, 
	\end{equation}
	and the zero mode satisfies
	\begin{equation}\label{eq:3.Main.Main.RTE Estimate on ω0}
		\lVert u ^{\star}_0 \rVert_{L^{\infty}_{t,y}} + \lVert  \partial_y \omega ^{\star}_0 \rVert_{L^{\infty}_{t,y}} + \nu^{-\frac{1}{6}} \lVert  \partial_y \omega ^{\star}_0 - e^{ \nu t \partial_{yy}} \tilde{u}_{\mathrm{in},0}'' \rVert_{L^{\infty}_t L^2_y} \leq C_2\varepsilon .
	\end{equation}
	Moreover, the time derivative of the non-zero mode satisfies
	\begin{equation}\label{eq:3.Main.Main.RTE on ∂ₜw*}
		\lVert \partial_t  \omega ^{\star}_{\neq} \rVert_{L^2_t \ell^2 X_k} + \nu ^{\frac{1}{6}} \lVert  y\partial_{x} \partial_t  u_{\neq} ^{\star}  \rVert_{L^2_{t,x,y}} \leq C_2\varepsilon  \nu   \lvert \ln \nu \rvert^{-\frac{1}{2}}
	\end{equation}
	and the time derivative of the zero mode satisfies
	\begin{equation}\label{eq:3.Main.Main.RTE on ∂ₜw0}
		\lVert \partial_t u ^{\star}_0 \rVert_{L^{2}_{t}L^{\infty}_y} +\nu ^{\frac{1}{6}} \lVert  \partial_y \partial_t  \omega ^{\star}_0 \rVert_{L^{2}_{t,y}} \leq C_2 \varepsilon \nu ^{\frac{1}{2}} .
	\end{equation}
\end{proposition}
\begin{remark}[Stationary State for Stationary Forcing]\label{rmk:3.Stationary State for Stationary Forcing}
	The time-varying behaviour of \( \omega ^{\star}_{\neq}\) comes essentially from the time-varying behaviour of \( F^{\star}(t,x,y)\). If we require \( F^{\star}_{\neq}\) and \(G^{\star}_0\) to be stationary then the stationary state is given by \((\omega ^{\infty}_{\neq}, u^{\infty}_0)\) solving
	\begin{equation}\label{eq:3.Forced NS for stationary ω∞}
		\begin{cases}  y \partial_x \omega ^{\infty}_{\neq} - \nu \Delta \omega ^{\infty}_{\neq} = F^{\star}_{\neq}(x,y) - (u^{\infty} \cdot \nabla \omega ^{\infty})_{\neq} , \\
			- \nu \partial_{yy} u^{\infty}_0 =   G^{\star}_0 - \partial_y (u^{\infty,2}_{\neq} u^{\infty,1}_{\neq})_0 .\end{cases}
	\end{equation}
	In this case, the problematic terms \( \partial_t \omega ^{\star}\) and \( \partial_t u^{\star}_0\) disappear as \( \omega ^{\infty}_{\neq}\) and \(u^{\infty}_0\) are time-independent. In this case, one can remove the log-factor required in Assumption \ref{eq:1.Ass:Smallness of F≠}. 
\end{remark} 

We first provide estimates for \(\omega ^{\star}\). To that end, we obtain estimates on the commutator \( [ V, \nabla^\perp_k \Delta _k ^{-1}]\).
\begin{lemma}\label{lem:3.Commutator [V,∇ₖΔₖ⁻¹]}
	For \(k \neq 0\), we have
	\begin{equation}\label{eq:3.Commutator [V,∇ₖΔₖ⁻¹]}
		\lvert k  \rvert \lVert [ V, \nabla^\perp_k \Delta _k ^{-1}]f \rVert_{L^2} \leq\lVert  V' \rVert_{L^{\infty}} \lVert  \nabla^\perp _k \Delta _k ^{-1} f \rVert_{L^2}.
	\end{equation}
	Moreover if \(V(t,y)\) satisfies \( \lVert  V' - 1 \rVert_{L^{\infty}_{t,y}} \leq  \frac{1}{2}\) then 
	\begin{equation}\label{eq:3.Main.Commutator Vf}
	 \lVert  y \nabla^{\perp}_k \Delta _k ^{-1} f_{\neq} \rVert_{L^2} \leq 2  \lvert k \rvert ^{-1} \lVert  V f \rVert_{L^2}  + 2 \lvert k \rvert ^{-1}   \lVert V' \rVert_{L^{\infty}_{t,y}} \lVert  \nabla^\perp_k \Delta _k ^{-1} f \rVert_{L^2} +2\lVert  V|_{y =0} \rVert_{L^{\infty}_t}  \lVert  \nabla^\perp_k \Delta _k ^{-1} f \rVert_{L^2}. 
	\end{equation}
\end{lemma}
\begin{proof}
	The commutator can be calculated as
	\begin{align*}
		[ V(y), \nabla^\perp_k \Delta _k ^{-1}] f & =  V \nabla^\perp_k \psi  - \nabla_k^\perp \Delta _k ^{-1} ( V f)                                                      \\
		                                          & =    V \nabla^\perp_k \psi  -  \nabla_k ^\perp[ V \psi  -  \Delta _k ^{-1}( ( V' \psi )' + V' \psi ' ) ]                \\
		                                          & = ( -  V' \psi , 0 )  + \nabla_k ^\perp \Delta _k ^{-1} (  (V' \psi)' + V' \psi')                                      \\
		                                          & = (  -V' \psi, 0) + \nabla_k^\perp \Delta _k ^{-1} \partial_y ( V' \psi)  + \nabla_k^\perp \Delta _k ^{-1} (V' \psi')
	\end{align*}
	where \(  \Delta _k \psi = f\) and
	\[   \Delta _k ( V \psi) =    V \Delta _k \psi + 2 V' \psi ' + V'' \psi = V f +( V' \psi )' + V' \psi '.
	\]
	Using \( \lVert \nabla_k^\perp \Delta _k ^{-1}  f  \rVert_{L^2_y} \leq  \lvert k \rvert ^{-1} \lVert  f \rVert_{L^2_y}\), we obtain
	\[  \lVert  [ V, \nabla_k^\perp \Delta _k ^{-1} ] f \rVert_{L^2_y} \leq  \lvert k \rvert ^{-1} \lVert V' \rVert_{L^{\infty}_y} \lVert  \nabla^\perp_k \Delta _k ^{-1} f \rVert_{L^2}.
	\]
	This implies
	\begin{equation}\label{eq:3.Step for V∇ₖΔₖ⁻¹f}
		\lVert  V \nabla^{\perp}_k \Delta _k ^{-1} f  \rVert_{L^2} \leq \lVert  \nabla^\perp_k \Delta _k ^{-1} ( Vf ) \rVert_{L^2} + \lVert [V , \nabla^\perp_k \Delta _k ^{-1}]f \rVert_{L^2} \leq   \lvert k \rvert^{-1} \lVert  Vf  \rVert_{L^2} +  \lvert k \rvert^{-1} \lVert  V' \rVert_{L^{\infty}_y} \lVert  \nabla^\perp_k \Delta _k ^{-1} f \rVert_{L^2}.
	\end{equation}
	To compare \(V\) with \(y\), we first note
	\[   \lvert V - V(t,0)  \rvert =  \lvert  \int_{0}^y 1 + (V' -1)  \rvert \geq  \lvert y \rvert - \int_{0}^{ \lvert y \rvert} \lVert  V' - 1 \rVert_{L^{\infty}_y} \geq \frac{1}{2}  \lvert y \rvert.
	\]
	Thus we get \(   \lvert y \rvert \leq 2  \lvert V \rvert + 2 \lVert  V|_{y =0} \rVert_{L^{\infty}_t} \). Plugging this in \eqref{eq:3.Step for V∇ₖΔₖ⁻¹f}, we obtain
	\[   \lVert  y \nabla^{\perp}_k \Delta _k ^{-1} f_{\neq} \rVert_{L^2} \leq 2  \lvert k \rvert ^{-1} \lVert  V f \rVert_{L^2}  + 2 \lvert k \rvert ^{-1} \lVert  V' \rVert_{L^{\infty}_{t,y}}\lVert  \nabla^\perp_k \Delta _k ^{-1} f \rVert_{L^2} +2 \lVert  V|_{y =0} \rVert_{L^{\infty}_t}  \lVert  \nabla^\perp_k \Delta _k ^{-1} f \rVert_{L^2}. \qedhere
	\]
\end{proof}

\begin{remark}\label{rmk:3.Commutator for yu}
	We will use the above lemma for \( f = \omega ^{\star}_k\). Then taking \(\ell^2_k\) norm on \eqref{eq:3.Main.Commutator Vf} implies  
	\begin{equation}\label{eq:3.Commutator for yu}
		  \lVert  y \partial_x u^{\star}_{\neq} \rVert_{L^2_{x,y}} \leq 2 \lVert  V \omega^{\star}_{\neq} \rVert_{L^2_{x,y}} +2\lVert  V' \rVert_{L^{\infty}_{t,y}} \lVert  u^{\star}_{\neq} \rVert_{L^2_{x,y}} + 2 \lVert  V|_{y =0} \rVert_{L^{\infty}_t} \lVert  \partial_x u^{\star}_{\neq} \rVert_{L^2_{x,y}}. 
	\end{equation}
	For \(V = y + u^{\star}_0\) and using the definition of \(\ell^2X_k\) \eqref{eq:3.Def of l2Xk}, we get 
	\begin{equation}\label{eq:3.Commutator for yu with V}
		\lVert  y \partial_x u^{\star}_{\neq} \rVert_{L^{\infty}_t L^2_{x,y}} \leq 2 \lVert  V \omega ^{\star}_{\neq} \rVert_{L^{\infty}_t L^2_{x,y}} + 2(1 +  \lVert  u^{\star}_0 \rVert_{L^{\infty}_{t,y}}  +  \lVert  \omega ^{\star}_0 \rVert_{L^{\infty}_{t,y}}) \nu ^{-\frac{1}{6}} \lVert  \omega ^{\star}_{\neq} \rVert_{L^{\infty}_t \ell^2 X_k}. 
	\end{equation}
\end{remark}

\subsection{Estimates for \texorpdfstring{\(\omega^\star\)}{ω*}}\label{subsec:3.Estimates for ω*}

\begin{lemma}\label{lem:3.Estimate for ω*}
	Fix \( \nu < e^{-3}\) and let \( (\omega ^{\star}_{\neq}, u^{\star}_0)\) be a solution to \eqref{eq:1.Forced NS of ω*}. Then there exists a universal constant \( \mathcal{C}_2 \geq 1\) and \( 0 < \varepsilon _F \sim \frac{1}{C_1} \varepsilon _{ \mathrm{R}}\) from Proposition \ref{prop:2.RTE} such that if the assumptions \eqref{eq:1.Ass:Smallness of F≠}, \eqref{eq:1.Ass:Smallness of G₀} and \eqref{eq:1.Ass:Smallness of ω̃in} hold then \(\omega ^{\star}_{\neq}\) satisfies
	\begin{equation}\label{eq:3.Main.Non-zero mode estimate for ω*}
		\lVert  \lvert \partial_x \rvert^{\frac{2}{3}} \omega_{\neq} ^{\star} \rVert_{L^{\infty}_t \ell^2 X_k} + \nu ^{\frac{1}{6}} \lVert  V \partial_x \omega ^{\star}  \rVert_{L^{\infty}_t L^2_{x,y}}  + \nu ^{\frac{1}{6}} \lVert  y \partial_x u^{\star}_{\neq} \rVert_{L^{\infty}_t L^2_{x,y}} \leq C_1 \mathcal{C}_2 \nu ^{\frac{1}{6}}\lVert  F^{\star}_{\neq} \rVert_{L^{\infty}_t H^1_{x,y}}, 
	\end{equation}
	and \(\omega ^{\star}_0\) satisfies
	\begin{equation}\label{eq:3.Main.Linfty_t estimate for ω₀*}
		\lVert u^{\star}_0 \rVert_{L^{\infty}_{t,y}} +\lVert  \omega ^{\star}_0 \rVert_{L^{\infty}_{t,y}} +  \lVert  \partial_y \omega ^{\star}_0 \rVert_{L^{\infty}_{t,y}} + \nu ^{-\frac{1}{6}} \lVert  \partial_y \omega ^{\star}_0 - e^{ \nu t \partial_{yy}} \tilde{u}_{\mathrm{in},0}'' \rVert_{L^{\infty}_t L^2_y} \leq \mathcal{C}_2  \varepsilon.  
	\end{equation} 
\end{lemma}
\begin{proof}
	We will use the resolvent estimate developed in Proposition \ref{prop:2.RTE}. To that end, let us first express the equation on the \(k\)-th mode of \(\omega ^{\star}_{\neq}\) in a more amenable form. We have
	\[     \begin{cases} ik (y + u^{\star}_0) \omega ^{\star}_k - \nu(\partial_{yy}-k^2) \omega ^{\star}_k = F^{\star}_k - (u^{\star}_{\neq} \cdot \nabla \omega ^{\star}_{\neq})_k - u^{\star,2}_k \partial_y \omega ^{\star}_0, \\
			\partial_t u^{\star}_0 - \nu \partial_{yy} u^{\star}_0 =  G^{\star}_0 - \partial_y (u^{\star,2}_{\neq} u^{\star,1}_{\neq})_0 ,                                                        \\
			u^{\star}_0|_{ t = 0} = \tilde{u}_{\mathrm{in},0}.\end{cases}
	\]
	Let \(V = y + u^{\star}_0\) and recall that \( G^{\star}_0\) admits a primitive \(H^{\star}_0\) in view of Remark \ref{rmk:1.Structure on G}. Then we can write
	\begin{equation}\label{eq:3.Forced NS on ω*k}
		\begin{cases}  ik V \omega ^{\star}_k -\nu(\partial_{yy}-k^2)  \omega ^{\star}_k = F^{\star}_k - (u^{\star}_{\neq} \cdot \nabla \omega ^{\star}_{\neq})_k  + ik V'' \phi ^{\star}_k , \\
			(\partial_{yy}-k^2)  \phi ^{\star}_k = \omega ^{\star}_k ,                                                                                                       \\
			\partial_t V - \nu V'' =    \partial_y  ( H^{\star}_0  - (u^{\star,2}_{\neq} u^{\star,1}_{\neq})_0) ,                                                      \\
			V|_{t = 0} =y + \tilde{u}_{\mathrm{in},0}.\end{cases}
	\end{equation}
	We will now bootstrap the following two estimates: 
	\begin{equation}\label{eq:3.Bootstrap ω*}
		\lVert k^{\frac{2}{3}} \omega ^{\star} \rVert_{L^{\infty}_t \ell^2 X_k} \leq 4 C_1  \nu ^{\frac{1}{6}} \lVert F^{\star}_{\neq} \rVert_{L^{\infty}_t H^1_{x,y}}, 
	\end{equation}
	\begin{equation}\label{eq:3.Bootstrap on yu*}
		  \lVert y \partial_x u^{\star} \rVert_{L^{\infty}_t L^2_{x,y}} \leq 9 C_1^2 \lVert  F^{\star}_{\neq} \rVert_{H^1_{x,y}}. 
	\end{equation}
	To use Proposition \ref{prop:2.RTE}, we will first calculate the size of the forcing on \(V\) to verify the presumption \eqref{eq:2.Ass:F0}. 

	For \(\mathbb{F}_0 :=   H^{\star}_0 - (u^{\star,2}_{\neq} u^{\star,1}_{\neq})_0 ,\) using \eqref{eq:1.Ass:Smallness of G₀} and \eqref{eq:C.Zero nonlinearity Estimate}, we have
	\[ \lVert  \mathbb{F}_0 \rVert_{L^{\infty}_t L^2_y}  \leq   \lVert  H^{\star}_0 \rVert_{L^{\infty}_t L^2_y} + \lVert  (u^{\star,2}_{\neq} u^{\star,1}_{\neq})_0  \rVert_{L^{\infty}_t L^2_y} \leq \varepsilon \nu ^{\frac{4}{3}} + C\nu ^{-\frac{1}{3}} \lVert  \omega ^{\star} \rVert_{\ell^2 X_k}^2 .
	\]
	Similarly, we have
	\[ \lVert \mathbb{F}_0' \rVert_{L^{\infty}_t L^2_y} \leq \lVert  \partial_y H^{\star}_0 \rVert_{L^{\infty}_t L^2_y} + \lVert \partial_y (u^{\star,2}_{\neq} u^{\star,1}_{\neq})_0  \rVert_{L^{\infty}_t L^2_y} \leq \varepsilon \nu ^\frac{7}{6} + C \nu ^{-\frac{1}{2}} \lVert  \omega ^{\star} \rVert_{\ell^2 X_k}^2 ,
	\]
	and
	\[ \lVert \mathbb{F}''_0 \rVert_{L^{\infty}_t L^2_y} \leq \lVert  \partial_{yy} H^{\star}_0 \rVert_{L^{\infty}_t L^2_y} + \lVert \partial_{yy} (u^{\star,2}_{\neq} u^{\star,1}_{\neq})_0  \rVert_{L^{\infty}_t L^2_y} \leq \varepsilon  \nu ^{\frac{5}{6}} +C \nu ^{-\frac{5}{6}} \lVert  \omega ^{\star} \rVert_{\ell^2 X_k}^2.
	\]
	Summing the above three inequalities, we get
	\[   \lVert  \mathbb{F}_0 \rVert_{L^{\infty}_t L^2_y} + \nu ^{\frac{1}{6}} \lVert  \mathbb{F}'_0 \rVert_{L^{\infty}_t L^2_y} + \nu ^{\frac{1}{2}} \lVert  \mathbb{F}''_0 \rVert_{L^{\infty}_t L^2_y} \leq 3 \varepsilon \nu ^{\frac{4}{3}} + C \nu ^{-\frac{1}{3}} \lVert  \omega ^{\star} \rVert_{\ell^2 X_k}^2.
	\]
	Plugging in the bootstrap for \(\omega ^{\star}\) from \eqref{eq:3.Bootstrap ω*}, we have 
	\[  \lVert  \mathbb{F}_0 \rVert_{L^{\infty}_t L^2_y}  + \nu ^{\frac{1}{6}} \lVert  \mathbb{F}'_0 \rVert_{L^{\infty}_t L^2_y} + \nu ^{\frac{1}{2}} \lVert  \mathbb{F}''_0 \rVert_{L^{\infty}_t L^2_y} \leq 3 \varepsilon \nu ^{\frac{4}{3}} + 48 C C_1^2  \lVert  F^{\star}_{\neq} \rVert_{L^{\infty}_t H^1_{x,y}}^2. 
	\] 
	Requiring \(\varepsilon _{F} \leq \frac{1}{10C C_1} \varepsilon _ \mathrm{R} \) where \(\varepsilon _{\mathrm{R}}\) is as in Proposition \ref{prop:2.RTE} and plugging in \eqref{eq:1.Ass:Smallness of F≠} along with \( \nu \leq e^{-3}\) which implies \(  \lvert  \ln  \nu \rvert^{-\frac{1}{2}} \leq 1\) to get 
	\begin{equation}\label{eq:3.Satisfaction of F0 assumption}
		  \lVert  \mathbb{F}_0 \rVert_{L^{\infty}_t L^2_y} + \nu ^{\frac{1}{6}} \lVert  \mathbb{F}'_0 \rVert_{L^{\infty}_t L^2_y} + \nu ^{\frac{1}{2}} \lVert  \mathbb{F}''_0 \rVert_{L^{\infty}_t L^2_y} \leq \varepsilon _{\mathrm{R}} \nu ^{\frac{4}{3}} .
	\end{equation}
	Then \eqref{eq:2.Ass:F0} is satisfied so setting \( \mathbb{F}_1 =(u^{\star}_{\neq} \cdot \nabla \omega ^{\star}_{\neq})_k\) and \( \mathbb{F}_2 = F^{\star}_k \) gives us
	\[ \lVert  \omega ^{\star}_k \rVert_{X_k} \leq  C_1 \nu ^{\frac{1}{6}}  \lvert k \rvert^{-\frac{2}{3}} \lVert  F^{\star}_k \rVert_{H^1_k} +C_1  \lVert (u^{\star}_{\neq} \cdot \nabla \omega ^{\star}_{\neq})_k \rVert_{L^2} .
	\]
	Taking the \(\ell^2_k\) norm and using \eqref{eq:C.Nonzero nonlinearity estimate}, we obtain
	\[ \lVert k^{\frac{2}{3}} \omega ^{\star} \rVert_{\ell^2 X_k} \leq C_1 \nu ^{\frac{1}{6}}  \lVert    F^{\star}_k \rVert_{\ell^2_k H^1_k}  +C C_1  \nu ^{-\frac{5}{6}}  \lVert k^{\frac{2}{3}}  \omega ^{\star} \rVert_{\ell^2 X_k}^2 \leq C _1 \nu ^{\frac{1}{6}} \lVert  F^{\star}_{\neq} \rVert_{H^1_{x,y}} + C C_1 \nu ^{-\frac{5}{6}} \lVert k^{\frac{2}{3}}   \omega ^{\star} \rVert_{\ell^2 X_k}^2.
	\]
	Plugging in the assumptions on \(F^{\star}_{\neq}\) \eqref{eq:1.Ass:Smallness of F≠} in the bootstrap \eqref{eq:3.Bootstrap ω*} gives us
	\begin{equation}\label{eq:3.Step in bootstrap of ω*}
		\lVert  k^{\frac{2}{3}}\omega ^{\star} \rVert_{\ell^2 X_k} \leq  C_1 \nu ^{\frac{1}{6}} \lVert  F^{\star}_{\neq} \rVert_{H^1_{x,y}} + \varepsilon _F C C_1 \lVert  k^{\frac{2}{3}}\omega ^{\star} \rVert_{\ell^2 X_k}. 
	\end{equation}
	Since \( C C_1 \varepsilon _F \leq \frac{1}{10} \varepsilon _{\mathrm{R}} \leq \frac{1}{2}\), we obtain  
	\begin{equation}\label{eq:3.Bootstrapped ω* estimate}
		\lVert k^{\frac{2}{3}} \omega ^{\star} \rVert_{\ell^2 X_k} \leq  2 C_1 \nu ^{\frac{1}{6}} \lVert  F^{\star}_{\neq} \rVert_{H^1_{x,y}}
	\end{equation}
	completing the bootstrap of \eqref{eq:3.Bootstrap ω*}. 

	To bootstrap \eqref{eq:3.Bootstrap on yu*}, we first obtain the spatial localisation estimate. We apply the vorticity localisation estimate \eqref{eq:2.RTE with Vw} to the equation of \( \omega ^{\star}_k\) \eqref{eq:3.Forced NS on ω*k} to get
	\[ \lVert  k V \omega ^{\star}_k \rVert_{L^2_y} \leq C_1 \lVert  F^{\star}_k \rVert_{H^1_k} + C_1 \nu ^{-\frac{1}{6}} \lVert  (u^{\star}_{\neq} \cdot \nabla \omega ^{\star}_{\neq})_k \rVert_{L^2_y}.
	\]
	Taking the \(\ell^2_k\) norm and using \eqref{eq:C.Nonzero nonlinearity estimate} and the bootstrapped estimate \eqref{eq:3.Bootstrapped ω* estimate}, we obtain
	\[ \lVert  V \partial_x \omega ^{\star} \rVert_{L^2_{x,y}}  \leq C_1 \lVert  F^{\star}_{\neq} \rVert_{H^1_{x,y}}+ C C_1 \nu ^{-1} \lVert  \omega ^{\star}_{\neq} \rVert_{\ell^2 X_k}^2 \leq C_1 \lVert  F^{\star}_{\neq} \rVert_{H^1_{x,y}} + 4 C C_1^3 \nu ^{-\frac{2}{3}} \lVert F^{\star}_{\neq} \rVert_{H^1_{x,y}}^2. 
	\]
	Finally the smallness assumption for \(F^{\star}_{\neq}\) in \eqref{eq:1.Ass:Smallness of F≠} and \(\varepsilon _F \leq \frac{1}{10 C C_1}\) gives us 
	\begin{equation}\label{eq:3.Bootstrapped Vw* estimate}
		\lVert V \partial_x \omega ^{\star}_{\neq} \rVert_{L^2_{x,y}} \leq 2 C_1^2 \lVert  F^{\star}_{\neq} \rVert_{H^1_{x,y}}. 
	\end{equation}
	Now	from Remark \ref{rmk:3.Commutator for yu}, we have 
	\begin{equation}\label{eq:3.Prelim yu* estimate}
		 \lVert  y \partial_x u^{\star}_{\neq} \rVert_{L^{\infty}_t L^2_{x,y}}  \leq 2 \lVert  V \omega ^{\star}_{\neq} \rVert_{L^{\infty}_t L^2_{x,y}} + 2 \lVert  V' \rVert_{L^{\infty}_{t,y}}\lVert  u^{\star}_{\neq} \rVert_{L^{\infty}_t L^2_{x,y}} + 2 \lVert V' \rVert_{L^{\infty}_{t,y}} \lVert  V|_{y=0} \rVert_{L^{\infty}_t} \lVert  \partial_x u^{\star}_{\neq} \rVert_{L^{\infty}_t L^2_{x,y}}
	\end{equation}
	Since the forcing on \( V\) satisfies \eqref{eq:3.Satisfaction of F0 assumption}, we have from Lemma \ref{lem:2.Estimates on V} 
	\begin{equation}\label{eq:3.V'-1 + V'' is small}
		\lVert  V' - 1 \rVert_{L^{\infty}_{t,y}}  + \lVert  V'' \rVert_{L^{\infty}_{t,y}} \leq C \varepsilon . 
	\end{equation} 
	Since \( V' -1 = \omega ^{\star}_0\) and \( V'' = \partial_y \omega ^{\star}_0\), we obtain 
	\begin{equation}\label{eq:3.Estimate on w*0 + par_y w*0}
		\lVert \omega ^{\star}_0 \rVert_{L^{\infty}_{t,y}} + \lVert  \partial_y \omega ^{\star}_0 \rVert_{L^{\infty}_{t,y}} \leq  C \varepsilon. 
	\end{equation}
	Moreover, since \( V = y + u^{\star}_0\) and \( u^{\star}_0(t) \in  H^1_y\) so it admits a \(y\)-continuous representative and thus we have 
	\[ \lVert  V|_{y =0} \rVert_{L^{\infty}_t} \leq \lVert  u^{\star}_0|_{y =0} \rVert_{L^{\infty}_t} \leq  \lVert  u^{\star}_0 \rVert_{L^{\infty}_{t,y}} .  
	\] 
	Let us then move onto estimating \( u^{\star}_0\). We recall the equation for \(u^{\star}_0\) in \eqref{eq:1.Forced NS of ω*}
	\[ \begin{cases} \partial_t u^{\star}_0 - \nu \partial_{yy} u^{\star}_0 = \partial_y H^{\star}_0 - \partial_y (u^{\star,2}_{\neq} u^{\star,1}_{\neq})_0 , \\
			u^{\star}_0|_{t = 0} = \tilde{u}_{\mathrm{in},0}.\end{cases}
	\]
	Then \eqref{eq:A.FHE L∞L∞ u} implies
	\[ \lVert u^{\star}_0 \rVert_{L^{\infty}_{t,y}} \leq  \lVert \tilde{u}_{\mathrm{in},0} \rVert_{L^{\infty}_y}+ C\nu ^{-1} \lVert  H^{\star}_0 \rVert_{L^{\infty}_t L^2_y}^{\frac{1}{2}}  \lVert  y H^{\star}_0 \rVert_{L^{\infty}_t L^2_y}^{\frac{1}{2}} +C \nu ^{-1} \lVert  (u^{\star,2}_{\neq} u^{\star,1}_{\neq})_0 \rVert_{L^{\infty}_tL^2_y}^{\frac{1}{2}}\lVert y (u^{\star,2}_{\neq} u^{\star,1}_{\neq})_0 \rVert_{L^{\infty}_tL^2_y}^{\frac{1}{2}}.
	\]
	Using \eqref{eq:C.Zero nonlinearity Estimate} implies
	\[ \lVert u^{\star}_0 \rVert_{L^{\infty}_{t,y}} \leq \lVert \tilde{u}_{\mathrm{in},0}  \rVert_{L^{\infty}_y}+ C \nu ^{-1} \lVert  H^{\star}_0 \rVert_{L^{\infty}_t L^2_y}^{\frac{1}{2}}  \lVert  y H^{\star}_0 \rVert_{L^{\infty}_t L^2_y}^{\frac{1}{2}} +C \nu ^{-\frac{7}{6}} \lVert  \omega ^{\star}_{\neq} \rVert_{\ell^2 X_k} \lVert u^{\star,2}_{\neq} \rVert_{L^2_{x}L^{\infty}_y}^{\frac{1}{2}} \lVert  y u^{\star,1}_{\neq} \rVert_{L^2_{x,y}}^{\frac{1}{2}}.
	\]
	Using the assumptions \eqref{eq:1.Ass:Smallness of H*0}, \eqref{eq:1.Ass:Smallness of F≠}, \eqref{eq:1.Ass:Smallness of ω̃in}, and the definition of \(X_k\) norm \eqref{eq:2.Definition of Xk} and the bootstrapped estimate on \( \omega ^{\star}\) \eqref{eq:3.Bootstrapped ω* estimate} and the bootstrap assumption on \(yu^{\star}\) \eqref{eq:3.Bootstrap on yu*}, we have
	\begin{align}\label{eq:3.Linftyt L2y estimate for u*0}
		\begin{split} 
				\lVert u^{\star}_0 \rVert_{L^{\infty}_{t,y}} & \leq \lVert  \tilde{u}_{\mathrm{in},0}  \rVert_{L^{\infty}_y}+ C\nu ^{-1} \lVert  H^{\star}_0 \rVert_{L^{\infty}_t L^2_y}^{\frac{1}{2}}  \lVert  y H^{\star}_0 \rVert_{L^{\infty}_t L^2_y}^{\frac{1}{2}} +C \nu ^{-\frac{7}{6}} \lVert  \omega ^{\star}_{\neq} \rVert_{\ell^2 X_k} \lVert u^{\star,2}_{\neq} \rVert_{L^2_{x}L^{\infty}_y}^{\frac{1}{2}} \lVert  y u^{\star,1}_{\neq} \rVert_{L^2_{x,y}}^{\frac{1}{2}}                 \\
		                                             & \leq \varepsilon + C\varepsilon \nu ^{\frac{1}{3}  } +C \nu ^{-\frac{5}{4}} \lVert  \omega ^{\star}_{\neq} \rVert_{\ell^2 X_k}^{\frac{3}{2}} \lVert  yu^{\star,1}_{\neq} \rVert_{L^2_{x,y}}^{\frac{1}{2}} \\
													 &\leq  \varepsilon+  C \varepsilon \nu ^{\frac{1}{3}   } + 9C C_1^3 \varepsilon ^2 \nu ^{\frac{1}{3}  } \leq 11 C C_1 \varepsilon  .
		\end{split}
	\end{align}  

	Plugging this and \eqref{eq:3.V'-1 + V'' is small} in \eqref{eq:3.Prelim yu* estimate} along with \eqref{eq:2.Definition of Xk}, we obtain 
	\[ 	  \lVert  y \partial_x u^{\star}_{\neq} \rVert_{L^{\infty}_t L^2_{x,y}} \leq 2 \lVert  V \omega ^{\star}_{\neq} \rVert_{L^{\infty}_t L^2_{x,y}} +(2 + 22 C C_1 \varepsilon (1 + C \varepsilon)) \nu ^{-\frac{1}{6}} \lVert  k^{\frac{2}{3}} \omega ^{\star}_{\neq} \rVert_{L^{\infty}_t \ell^2 X_k}
	\]
	Inserting the estimates \eqref{eq:3.Bootstrapped ω* estimate} and \eqref{eq:3.Bootstrapped Vw* estimate} and \(\varepsilon _ F \leq \frac{1}{10 C C_1} \) completes the bootstrap for \( y \partial_x u^{\star} \)
	\begin{equation}\label{eq:3.Bootstrapped yu* estimate}
		  \lVert  y \partial_x u^{\star}_{\neq} \rVert_{L^{\infty}_t L^2_{x,y}} \leq 4 C_1^2 \lVert  F^{\star}_{\neq} \rVert_{L^{\infty}_t H^1_{x,y}} +(2 C_1 + 25 C C_1^2 \varepsilon) \lVert  F^{\star}_{\neq} \rVert_{L^{\infty}_t H^1_{x,y}}  \leq 8.5 C_1^2 \lVert  F^{\star}_{\neq} \rVert_{L^{\infty}_tH^1_{x,y}}. 
	\end{equation}
	We have thus completed the bootstrap \eqref{eq:3.Bootstrap on yu*}. 
	Combining \eqref{eq:3.Bootstrapped ω* estimate}, \eqref{eq:3.Bootstrapped Vw* estimate} and \eqref{eq:3.Bootstrapped yu* estimate} completes the estimates for the non-zero modes. Combining \eqref{eq:3.Linftyt L2y estimate for u*0} and \eqref{eq:3.Estimate on w*0 + par_y w*0} gives us the uniform estimates on the zero modes. 

	\medskip
	\medskip

	Lastly, we will estimate \( \partial_y \omega ^{\star}_0 - e^{ \nu t \partial_{yy}} \tilde{u}_{\mathrm{in},0}''\). 

	Hitting the equation of the zero mode in \eqref{eq:1.Forced NS of ω*} by \(\partial_{yy}\) and recalling \( \partial_y u^{\star}_0 = \omega ^{\star}_0\) gives us
	\begin{equation}\label{eq:3.Forced NS for ω₀*}
		\begin{cases}  \partial_t \partial_y  \omega ^{\star}_0 - \nu \partial_{yyy} \omega ^{\star}_0 = \partial_{yyy} H^{\star}_0 - \partial_{yyy} (u^{\star,2}_{\neq} u^{\star,1}_{\neq})_0, \\
		\partial_y 	\omega ^{\star}_0|_{t = 0} = \partial_{yy} \tilde{u}_{\mathrm{in},0}.\end{cases}
	\end{equation}
	We have from \eqref{eq:A.FHE L∞H1} and \eqref{eq:C.Zero nonlinearity Estimate} 
	\begin{align*}
		\lVert  \partial_y \omega ^{\star}_0 &- e^{ \nu t \partial_{yy}} \tilde{u}_{\mathrm{in},0}'' \rVert_{L^{\infty}_t L^2_y}  \lesssim \nu ^{-\frac{2}{3}} \lVert \partial_{yy} H^{\star}_0  \rVert_{L^{\infty}_t L^2} + \nu ^{-\frac{7}{6 }} \lVert H^{\star}_0 \rVert_{L^{\infty}_t L^2_y} + \nu^{-1} \log  \nu ^{-\frac{1}{3}}\lVert  \partial_y H^{\star}_0  \rVert_{L^{\infty}_t L^2_y} \\
		& + \nu ^{-\frac{2}{3}} \lVert  \partial_{yy} (u^{\star,2}_{\neq} u^{\star,1}_{\neq})_0 \rVert_{L^{\infty}_t L^2} + \nu ^{-\frac{7}{6 }} \lVert  (u^{\star,2}_{\neq} u^{\star,1}_{\neq})_0 \rVert_{L^{\infty}_t L^2_y} + \nu^{-1} \log  \nu ^{-\frac{1}{3}}\lVert  \partial_y (u^{\star,2}_{\neq} u^{\star,1}_{\neq})_0 \rVert_{L^{\infty}_t L^2_y} \\
		&\lesssim  \nu ^{-\frac{2}{3}} \lVert \partial_{yy} H^{\star}_0  \rVert_{L^{\infty}_t L^2} + \nu ^{-\frac{7}{6 }} \lVert H^{\star}_0 \rVert_{L^{\infty}_t L^2_y} + \nu^{-1} \log  \nu ^{-\frac{1}{3}}\lVert  \partial_y H^{\star}_0  \rVert_{L^{\infty}_t L^2_y} + \nu ^{-\frac{3}{2}} (1 + \log  \nu ^{-\frac{1}{3}}) \lVert  \omega ^{\star}_{\neq} \rVert_{\ell^2 X_k}^2 . 
	\end{align*}
	Plugging in the bootstrapped estimate for \( \omega ^{\star}\) from \eqref{eq:3.Bootstrapped ω* estimate} along with the sizes of \(F^{\star}_{\neq}\) and \(H^{\star}_0\) from \eqref{eq:1.Ass:Smallness of F≠} and \eqref{eq:1.Ass:Smallness of H*0} gives us 
	\begin{equation}\label{eq:3.Linftyt L2y estimate for pary w*0}
		\lVert  \partial_y \omega ^{\star}_0 - e^{ \nu t \partial_{yy}} \tilde{u}_{\mathrm{in},0}'' \rVert_{L^{\infty}_t L^2_y}  \leq C \varepsilon \nu ^\frac{1}{6} + C \varepsilon ^2 \nu ^{\frac{1}{6}} \leq 2 C \varepsilon \nu ^\frac{1}{6}.
	\end{equation}
	We have thus completed the estimates for the zero modes. 
\end{proof}

\begin{remark}
	Note that in the above proof, the extra \( \lvert \log  \nu \rvert\) size in the forcing assumptions \eqref{eq:1.Ass:Smallness of F≠} and \eqref{eq:1.Ass:Smallness of G₀} is not needed to close the bootstrap for \(\omega ^{\star}.\) It is only used to improve the size of the \(\partial_y \omega ^{\star}_0 - e^{ \nu t \partial_{yy}} \tilde{u}_{\mathrm{in},0}'' \) term. 
\end{remark}

\subsection{Estimates for \texorpdfstring{\(\partial_t\omega^\star\)}{∂ₜω*}}\label{subsec:3.Estimates for ∂ₜω*}
Let us now provide estimates on the time-derivative \( \partial_t \omega ^{\star}\).
 
\begin{lemma}\label{lem:3.Estimate for ∂ₜω*}
	Fix \( \nu < e^{-3}\) and let \( (\omega ^{\star}_{\neq}, u^{\star}_0)\) be a solution to \eqref{eq:1.Forced NS of ω*}. Then there exists a universal constant \( \mathcal{C}_3 \geq 1\) and there exists \( \varepsilon _F \sim \frac{1}{C_1^2 \mathcal{C}_2 \mathcal{C}_3} \varepsilon _ \mathrm{R} \) such that if the assumptions \eqref{eq:1.Ass:Smallness of F≠}, \eqref{eq:1.Ass:Smallness of G₀} and \eqref{eq:1.Ass:Smallness of ω̃in} hold then \(\omega ^{\star}_{\neq}\) satisfies
	\begin{equation}\label{eq:3.Main.Non-zero mode estimate for ∂ₜω*}
		\lVert \partial_t  \omega ^{\star}_{\neq} \rVert_{L^2_t \ell^2 X_k} + \nu ^{\frac{1}{6}} \lVert  y\partial_{x} \partial_t  u_{\neq} ^{\star}  \rVert_{L^2_{t,x,y}} \leq \mathcal{C}_3 C_1 \varepsilon  \nu   \lvert \log  \nu \rvert^{-\frac{1}{2}}  ,
	\end{equation}
	and \(u ^{\star}_0\) satisfies
	\begin{equation}\label{eq:3.Main.Linfty_t estimate for ∂ₜω₀*}
		\lVert \partial_t u ^{\star}_0 \rVert_{L^{2}_{t}L^{\infty}_y} +\nu ^{\frac{1}{6}} \lVert  \partial_y \partial_t \omega ^{\star}_0 \rVert_{L^{2}_{t,y}} \leq \mathcal{C}_3 C_1 \varepsilon \nu ^{\frac{1}{2} }.
	\end{equation}
\end{lemma}
\begin{proof}
	Taking the time-derivative of the equation for \(\omega ^{\star}_k\) in \eqref{eq:3.Forced NS on ω*k}, we have
	\begin{equation}\label{eq:3.Forced NS on ∂ₜω*k}
		\begin{cases} ik V \partial_t \omega ^{\star}_k + \nu (k^2 - \partial_{yy} ) \partial_t \omega ^{\star}_k = \partial_t F^{\star}_k - \partial_t (u^{\star}_{\neq} \cdot \nabla \omega ^{\star}_{\neq})_k - ik V_t \omega ^{\star}_k + ik V''_t \phi ^{\star}_k+ ik V'' \partial_t \phi ^{\star}_k , \\
			V_t - \nu V'' = \partial_y H^{\star}_0 - \partial_y (u^{\star,2}_{\neq} u^{\star,1}_{\neq})_0 ,                                                                                                                                                            \\
			V|_{t = 0} = y + \tilde{u}_{\mathrm{in},0},                                                                                                                                                                                                                                    \\
			ik V \omega ^{\star}_k|_{t = 0} + \nu(k^2 - \partial_{yy} ) \omega ^{\star}_k|_{t =0} = F^{\star}_k(0) - (u^{\star}_{\neq} \cdot \nabla \omega ^{\star}_{\neq})_k(0) + ik V'' \phi ^{\star}_k(0) .\end{cases}
	\end{equation}
	We will bootstrap the following quantities:
	\begin{equation}\label{eq:3.Bootstrap ∂ₜω*}
		\lVert  \partial_t \omega ^{\star}_{\neq} \rVert_{L^2_t\ell^2 X_k} \leq 4 C_1 \varepsilon \nu \lvert \log  \nu \rvert^{-\frac{1}{2}} ,
	\end{equation}
	\begin{equation}\label{eq:3.Bootstrap y∂ₜu*}
		 \lVert  y\partial_x \partial_{t} u ^{\star}_{\neq} \rVert_{L^2_t L^2_{x,y}} \leq 16 C_1 \varepsilon \nu ^{\frac{5}{6} }  \lvert \log  \nu \rvert^{-\frac{1}{2}} .
	\end{equation}
	Let us first obtain estimates on the terms appearing on the right. To that end, we will estimate \( V_t\) and \(V''_t\). 
	
	For \(V_t\), we use \eqref{eq:A.FHE L²L∞ ∂ₜu} to obtain
	\begin{align*}
		\lVert  V_t \rVert_{L^2_t L^{\infty}_y} & \leq  \nu ^{\frac{1}{2}} \lVert  \tilde{u}_{\mathrm{in},0} \rVert_{H^2_y} +  \nu ^{-\frac{1}{2}} \lVert  H^{\star}_0(0) \rVert_{H^1_y} + 6\nu ^{-1} \lVert  \partial_t H^{\star}_0 \rVert_{L^2_{t,y}}^{\frac{1}{2}} \lVert  y \partial_t H^{\star}_0 \rVert_{L^2_{t,y}}^{\frac{1}{2}}                                                                                                                                                                \\
		                                        & \qquad +\nu ^{-\frac{1}{2}} \lVert  (u^{\star,2}_{\neq} u^{\star,1}_{\neq})_0(0) \rVert_{L^2_y}^{\frac{1}{2}}\lVert \partial_y (u^{\star,2}_{\neq} u^{\star,1}_{\neq})_0(0) \rVert_{L^2_y}^{\frac{1}{2}} +6 \nu ^{-1}\lVert \partial_t  (u^{\star,2}_{\neq} u^{\star,1}_{\neq})_0 \rVert_{L^2_{t,y}}^{\frac{1}{2}}\lVert y \partial_t  (u^{\star,2}_{\neq} u^{\star,1}_{\neq})_0 \rVert_{L^2_{t,y}}^{\frac{1}{2}} .
	\end{align*}
	For the \(H^{\star}_0\) term, we use \eqref{eq:1.Ass:Smallness of H*0} to get
	\[   \nu ^{-\frac{1}{2}}   \lVert  H^{\star}_0(0) \rVert_{H^1_y} + 6\nu ^{-1} \lVert  \partial_t H^{\star}_0 \rVert_{L^2_{t,y}}^{\frac{1}{2}} \lVert  y \partial_t H^{\star}_0 \rVert_{L^2_{t,y}}^{\frac{1}{2}} \leq  7 \varepsilon \nu ^{\frac{1}{2} }.
	\]
	and the latter two terms are estimated via \eqref{eq:C.Zero nonlinearity Estimate}
	\[  \nu ^{-\frac{1}{2}} \lVert  (u^{\star,2}_{\neq} u^{\star,1}_{\neq})_0(0) \rVert_{L^2}^{\frac{1}{2}}\lVert \partial_y (u^{\star,2}_{\neq} u^{\star,1}_{\neq})_0(0) \rVert_{L^2}^{\frac{1}{2}}  \lesssim   \nu ^{- \frac{11}{12}} \lVert  \omega ^{\star}_{\neq} \rVert_{L^{\infty}_t \ell^2 X_k}^2,
	\]
	and
	\begin{align*}
		 & \nu ^{-1}\lVert \partial_t  (u^{\star,2}_{\neq} u^{\star,1}_{\neq})_0 \rVert_{L^2_y}^{\frac{1}{2}}\lVert y \partial_t  (u^{\star,2}_{\neq} u^{\star,1}_{\neq})_0 \rVert_{L^2_y}^{\frac{1}{2}}                                                                                                                                                                                                                                                                                  \\
		 & \qquad\qquad \lesssim  \nu ^{-\frac{5}{4}} \lVert  \omega ^{\star}_{\neq} \rVert_{L^{\infty}_t\ell^2X_k}^{\frac{1}{2}} \lVert  \partial_t \omega ^{\star}_{\neq} \rVert_{\ell^2X_k}^{\frac{1}{2}} \left( \lVert  \omega ^{\star}_{\neq} \rVert_{L^{\infty}_t\ell^2 X_k}^{\frac{1}{2}} \lVert  y \partial_t u^{\star,1}_{\neq} \rVert_{L^2_y}^{\frac{1}{2}} + \lVert  yu^{\star,1}_{\neq} \rVert_{L^{\infty}_tL^2_y}^{\frac{1}{2}}\lVert  \partial_t \omega ^{\star}_{\neq} \rVert_{\ell^2 X_k}^{\frac{1}{2}}\right).
	\end{align*}
	Plugging in \eqref{eq:3.Main.Non-zero mode estimate for ω*} and \eqref{eq:3.Bootstrap ∂ₜω*} and \eqref{eq:3.Bootstrap y∂ₜu*} and \(\varepsilon _F \leq \frac{1}{10 C C_1}\) and \(\nu < 1\), we obtain 

	\begin{equation}\label{eq:3.Estimate on V_t}
		\lVert  V_t \rVert_{L^2_t L^{\infty}_y} \leq \varepsilon \nu ^{\frac{1}{2}} + 8 \varepsilon \nu ^{\frac{1}{2}} + 4 C C_1^2  \varepsilon ^2 \nu ^{\frac{3}{4} } + 72 C C_1^2 \varepsilon ^2 \nu ^{\frac{1}{2} } \leq  32  C_1 \varepsilon \nu ^{\frac{1}{2}}. 
	\end{equation}

	For \(V''_t\), we first take a derivative on the equation for \( V\) in \eqref{eq:3.Forced NS on ∂ₜω*k}
	\[ \begin{cases}  \partial_t V' - \nu \partial_{yy} V' = \partial_{yy} H^{\star}_0 - \partial_{yy} (u^{\star,2}_{\neq} u^{\star,1}_{\neq})_0 , \\
			V'|_{t =0} = 1 + \tilde{u}_{\mathrm{in},0}'\end{cases}
	\]
	The forced heat estimates in \eqref{eq:A.FHE L∞L² L²L² ∂ₜw} gives  
\begin{align*}
		 \lVert \partial_t V'' \rVert_{L^2_{t,y}} &\leq 2 \nu ^{\frac{1}{2}}  \lVert  \tilde{u}_{\mathrm{in},0} \rVert_{H^3_y} +  2 \nu ^{-\frac{1}{2}}  \lVert \partial_{yy} H^{\star}_0(0) \rVert_{L^2} + \nu ^{-1} \lVert  \partial_{ty} H^{\star}_0 \rVert_{L^2_{t,y}}\\
		 & \qquad\qquad\qquad\qquad +2 \nu ^{-\frac{1}{2}} \lVert  \partial_{yy}(u^{\star,2}_{\neq} u^{\star,1}_{\neq})(0) \rVert_{L^2}  + \nu ^{-1} \lVert  \partial_{ty} (u^{\star,2}_{\neq} u^{\star,1}_{\neq})_0 \rVert_{L^2_{t,y}}.
\end{align*} 
	For the last two terms we use \eqref{eq:C.Zero nonlinearity Estimate} to get
	\[ \nu ^{-\frac{1}{2}}  \lVert  \partial_{yy} (u^{\star,2}_{\neq} u^{\star,1}_{\neq})_0(0) \rVert_{L^2}  \lesssim  \nu ^{-\frac{4}{3}} \lVert  \omega_{\neq} ^{\star} \rVert_{\ell^2 X_k}^2
	\]
	and
	\[ \nu ^{-1} \lVert  \partial_{ty} (u^{\star,2}_{\neq} u^{\star,1}_{\neq})_0 \rVert_{L^2_{t,y}} \lesssim  \nu ^{-\frac{3}{2}} \lVert  \omega ^{\star}_{\neq} \rVert_{\ell^2 X_k} \lVert  \partial_t \omega ^{\star}_{\neq} \rVert_{L^2_t \ell^2 X_k}.
	\]
	The first two terms are handled by \eqref{eq:1.Ass:Smallness of G₀} and using \eqref{eq:3.Bootstrapped ω* estimate} and the bootstrap estimate \eqref{eq:3.Bootstrap ∂ₜω*}, we get
	\begin{equation}\label{eq:3.Estimate on V''_t}
		\lVert \partial_t V'' \rVert_{L^2_{t,y}}   \leq 2 \varepsilon \nu ^{\frac{1}{2}} + 2 \varepsilon \nu ^{\frac{1}{2}} +   \varepsilon \nu ^{\frac{1}{3}}+  8 C C_1^2 \varepsilon ^2 \nu ^{\frac{1}{3}  } +8 C C_1^2 \varepsilon ^2 \nu ^{\frac{1}{3}}  \leq 8 C_1 \varepsilon \nu ^{\frac{1}{3} }.
	\end{equation}
	We now apply Proposition \ref{prop:2.RTE} on \eqref{eq:3.Forced NS on ∂ₜω*k} noting that \eqref{eq:2.Ass:F0} is satisfied per \eqref{eq:3.Satisfaction of F0 assumption}. So setting \( \mathbb{F} _ 1 :=  - \partial_t (u^{\star}_{\neq} \cdot \nabla \omega ^{\star}_{\neq})_k  - ik V_t \omega ^{\star}_k + ik V''_t \phi ^{\star}_k \) and \( \mathbb{F} _ 2 := \partial_t F^{\star}_k\), we obtain from \eqref{eq:2.RTE with nonlocal}
	\[ \lVert \partial_t \omega ^{\star}_k \rVert_{X_k} \leq C_1 \lVert  \partial_t (u^{\star}_{\neq} \cdot \nabla \omega ^{\star}_{\neq})_k \rVert_{L^2_y}  + C_1\lVert  k V_t \omega ^{\star}_k \rVert_{L^2}+C_1 \lVert  k V''_t \phi ^{\star}_k \rVert_{L^2_y} +C_1 \nu ^{\frac{1}{6}}  \lvert k \rvert^{-\frac{2}{3}} \lVert  \partial_t F^{\star}_k \rVert_{H^1_k}.
	\]
	Using \eqref{eq:C.Nonzero nonlinearity estimate} and Sobolev embedding of \(H^1_k\) in \(L^{\infty}\) we obtain
	\begin{align*}
		\lVert \partial_t \omega ^{\star}_{\neq} \rVert_{L^2_t \ell^2 X_k} & \leq  C C_1 \nu ^{-\frac{5}{6}} \lVert  \omega ^{\star}_{\neq} \rVert_{L^{\infty}_t\ell^2 X_k} \lVert  \partial_t \omega ^{\star}_{\neq} \rVert_{L^2_t \ell^2 X_k} + C_1 \nu ^{-\frac{1}{3}}  \lVert  V_t \rVert_{L^2_t L^{\infty}_y}   \lVert  k^{\frac{1}{3}} \omega ^{\star}_{\neq} \rVert_{L^{\infty}_t\ell^2 X_k} \\
		                                                                   & \qquad\qquad+ C_1 \nu ^{-\frac{1}{6}} \lVert  V_t'' \rVert_{L^2_{t,y}} \lVert  \omega ^{\star}_{\neq} \rVert_{L^{\infty}_t\ell^2 X_k} + C_1 \nu ^{\frac{1}{6}} \lVert \partial_t  F^{\star}_{\neq} \rVert_{L^2_t H^1_{x,y}}
	\end{align*}
	Plugging in \eqref{eq:3.Bootstrapped ω* estimate}, \eqref{eq:3.Estimate on V_t}, \eqref{eq:3.Estimate on V''_t}, \eqref{eq:1.Ass:Smallness of F≠} we have
	\[  \lVert \partial_t \omega ^{\star}_{\neq} \rVert_{L^2_t \ell^2 X_k} \leq \varepsilon  \nu \lvert \log  \nu \rvert^{-\frac{1}{2}}\left(8C C_1^3 \varepsilon + 64  C_1^3\varepsilon + 16 C_1^3 \varepsilon + C_1 \right)  \leq\varepsilon  \nu \lvert \log  \nu \rvert^{-\frac{1}{2}}\left( 88 C C_1^3 \varepsilon +  C_1 \right)
	\]
	We further restrict \(  \varepsilon _F \leq \frac{1}{100 C C_1^2}\) so we can conclude 
	\begin{equation}\label{eq:3.Bootstrapped ∂ₜω* estimate}
		\lVert  \partial_t \omega ^{\star}_{\neq} \rVert_{L^2_t \ell^2X_k} \leq 2 C_1 \varepsilon \nu \lvert \log  \nu \rvert^{-\frac{1}{2}}. 
	\end{equation}
	Similarly, we also have the spatial localisation estimate from \eqref{eq:2.RTE with Vw} to get
	\begin{align*}
		\lVert V \partial_{tx}  \omega ^{\star}_{\neq} \rVert_{L^2_t L^2_{x,y}} & \leq  C C_1 \nu ^{-1} \lVert  \omega ^{\star}_{\neq} \rVert_{\ell^2 X_k} \lVert  \partial_t \omega ^{\star}_{\neq} \rVert_{L^2_t \ell^2 X_k} + C_1 \nu ^{-\frac{1}{2}}  \lVert  V_t \rVert_{L^2_t L^{\infty}_y}   \lVert  k^{\frac{1}{3}} \omega ^{\star}_{\neq} \rVert_{\ell^2 X_k} \\
		                                                                         & \qquad\qquad+ C_1 \nu ^{-\frac{1}{3}} \lVert  V_t'' \rVert_{L^2_{t,y}} \lVert  \omega ^{\star}_{\neq} \rVert_{L^{\infty}_t\ell^2 X_k} + C_1   \lVert \partial_t  F^{\star}_{\neq} \rVert_{L^2_t H^1_{x,y}}
	\end{align*}
	and plugging in \eqref{eq:3.Bootstrapped ω* estimate}, \eqref{eq:3.Estimate on V_t}, \eqref{eq:3.Estimate on V''_t}, \eqref{eq:1.Ass:Smallness of F≠} and \(\varepsilon _F \leq \frac{1}{100 C C_1^2}\) to get 
	\begin{equation}\label{eq:3.Bootstrapped V∂ₜω* estimate}
		\lVert  V \partial_{tx} \omega ^{\star}_{\neq} \rVert_{L^2_{t,x,y}} \leq 2 C_1 \varepsilon \nu ^{\frac{5}{6}} \lvert \log  \nu \rvert^{-\frac{1}{2}}.
	\end{equation}
	Finally, we complete the bootstrap for \( y \partial_t u^{\star}\) \eqref{eq:3.Bootstrap y∂ₜu*} using the remark under Lemma \ref{lem:3.Commutator [V,∇ₖΔₖ⁻¹]} the estimate on \(u^{\star}_0\) \eqref{eq:3.Main.Linfty_t estimate for ω₀*} and the bootstrapped estimate for \( V \partial_{tx} \omega ^{\star} \) \eqref{eq:3.Bootstrapped V∂ₜω* estimate} to get
	\begin{align*}
		\lVert  y \partial_x  \partial_{t} u^{\star}_{\neq} \rVert_{L^2_{t,x,y}} & \leq  2  \lVert V \partial_t \omega ^{\star} \rVert_{L^2_{t,x,y}} + 2\lVert  \partial_t u^{\star}_{\neq} \rVert_{L^2_{t,x,y}} + 2(1 + \mathcal{C}_2 \varepsilon)\mathcal{C}_2 \varepsilon \lVert  \partial_{tx} u^{\star}_{\neq} \rVert_{L^2_{t,x,y}}                      \\
		                                                                 & \leq 2   \lVert V \partial_{tx} \omega ^{\star}_{\neq} \rVert_{L^2_tL^2_{x,y}} + (2 + 2\mathcal{C}_2 \varepsilon + 2 \mathcal{C}_2^2 \varepsilon ^2)\nu ^{-\frac{1}{6}}\lVert  \partial_t \omega^{\star}_{\neq} \rVert_{L^2_t\ell^2X_k }  .
	\end{align*}
	Plugging in the bootstrapped estimates \eqref{eq:3.Bootstrapped ∂ₜω* estimate} and \eqref{eq:3.Bootstrapped V∂ₜω* estimate} and using \( \varepsilon _F \leq \frac{1}{50 C C_1^2 \mathcal{C}_2}\) lets us conclude 
	\begin{equation}\label{eq:3.Bootstrapped y∂ₜu* estimate}
		\lVert  y \partial_{tx}u^{\star}_{\neq} \rVert_{L^2_{t,x,y}} \leq 12 C_1 \varepsilon \nu ^{\frac{5}{6}}\lvert \log  \nu \rvert^{-\frac{1}{2}}. 
	\end{equation}
\end{proof}

With the estimates in our hand, we will now prove the existence of \(\omega ^{\star}\) and obtain the estimates on the time-derivatives.
\begin{proof}[Proof of Proposition \ref{prop:3.Existence of Quasi-stationary State}]
	We will first prove the existence of the non-zero modes \( \omega ^{\star}_{\neq}\) and then construct \( u^{\star}_0 \) via the Duhamel formulation.

	The proof for \(\omega ^{\star}_{\neq}\) relies on the fixed point theorem for the contraction map. Let us denote by \(\mathfrak{X}\) the set
	\[ \mathfrak{X} := \left\{ \omega_{\neq} ^{\star} \in L^{\infty}_t  \ell^2_k X_k: \lVert  \lvert \partial_x \rvert^{\frac{2}{3}} \omega ^{\star}_{\neq} \rVert_{L^{\infty}_t \ell^2 X_k} \leq   4 C_{1} \nu ^{\frac{1}{6}}\lVert  F^{\star}_{\neq} \rVert_{L^{\infty}_t H^1_{x,y}},   \lVert  y \partial_x u^{\star}_{\neq} \rVert_{L^{\infty}_t L^2_{x,y}} \leq 4 C_{1}  \lVert  F^{\star}_{\neq} \rVert_{L^{\infty}_t H^1_{x,y}} \right\}
	\]
	where we have defined \( u^{\star}_{\neq} = \nabla^\perp \Delta ^{-1} \omega ^{\star}_{\neq}\). We impose the metric 
	\[    \lVert \omega ^{\star}_{\neq} \rVert_{\mathfrak{X}} := \lVert  \omega ^{\star}_{\neq} \rVert_{L^{\infty}_t \ell^2_k X_k} + \nu ^{\frac{1}{6}} \lVert  y \partial_x \nabla^\perp \Delta ^{-1} \omega ^{\star}_{\neq} \rVert_{L^{\infty}_t L^2_{x,y}} . 
	\] 
	Then \( \mathfrak{X}\) is a closed convex set under this norm. Let us construct the relevant fixed point map and show that it is contractive under this norm. 

	Fix an \( \omega ^{\star}_{\neq} \in \mathfrak{X} \). We define the zero mode from the Duhamel formulation of the corresponding heat problem: 
	\[  u^{\star}_0(t,y) = e^{ \nu t \partial_{yy}} \tilde{u}_{\mathrm{in},0}  + \int_{0}^t e^{ \nu (t - s) \partial_{yy}} \partial_y ( H^{\star}_0 - (u^{\star,2}_{\neq} u^{\star,1}_{\neq})_0)(s) \mathrm{\,d} s  
	\] 
	Following the treatment in Lemma \ref{lem:3.Estimate for ω*} and using the smallness assumptions \eqref{eq:1.Ass:Smallness of G₀}, \eqref{eq:1.Ass:Smallness of ω̃in} we get 
	\[  \lVert  u^{\star}_0 \rVert_{L^{\infty}_t W^{2,\infty}_y}  \leq C \varepsilon . 
	\] 
	
	Now define the map \(\mathfrak{S} [\omega ^{\star}_{\neq}] = \Omega_{\neq}\) as the solution to the linear problem
	\begin{align}
		\begin{split} 
			 (y + u^{\star}_0 )\partial_x \Omega _{\neq} - \nu \Delta \Omega  _{\neq} &= F^{\star}_{\neq}     - u^{\star,2}_{\neq} e^{ \nu t \partial_{yy}} \tilde{u}_{\mathrm{in},0}''- ( u^{\star}_{\neq}  \cdot \nabla \omega ^{\star}_{\neq} )_{\neq}   - u^{\star,2}_{\neq} (\partial_y \omega ^{\star}_0 - e^{ \nu t \partial_{yy}} \tilde{u}_{\mathrm{in},0}'').  
		\end{split}
	\end{align} 
	Taking the Fourier transform in \(x\), the \(k\)-th mode \( \Omega _k\) satisfies 
	\begin{align}
		\begin{split} 
			ik (y + u^{\star}_0)  \Omega _{k} - \nu \Delta _k \Omega  _{k} &= F^{\star}_{k}     - u^{\star,2}_{k} e^{ \nu t \partial_{yy}} \tilde{u}_{\mathrm{in},0}''- ( u^{\star}_{\neq}  \cdot \nabla \omega ^{\star}_{\neq} )_{k} - u^{\star,2}_{k} (\partial_y \omega ^{\star}_0 - e^{ \nu t \partial_{yy}} \tilde{u}_{\mathrm{in},0}'').  
		\end{split}
	\end{align} 
	We have the following estimates for the terms on the right-hand side: Lemma \ref{lem:C.Estimate on Uψ} and the smallness on the initial condition \eqref{eq:1.Ass:Smallness of ω̃in} imply  
	\[ \lVert  u^{\star,2}_k e^{ \nu t \partial_{yy}} \tilde{u}_{\mathrm{in},0}''  \rVert_{H^1_k} \leq C \nu ^{-\frac{1}{6}}   \lvert k \rvert ^{-\frac{1}{3}}  \lVert  \tilde{u}_{\mathrm{in},0}'' \rVert_{H^1_y} \lVert  \omega ^{\star}_k  \rVert_{X_k} \leq C \nu ^{-\frac{1}{6}}  \varepsilon \lVert  \omega ^{\star}_k \rVert_{X_k}. 
	\] 
	Lemma \ref{lem:C.Estimate on Nonzero nonlinearity} implies 
	\[  \lVert  \lvert k \rvert^{\frac{2}{3}} (u^{\star}_{\neq} \cdot \nabla \omega ^{\star}_{\neq})_k \rVert_{\ell^2_k L^2_y} \leq C \nu ^{-\frac{5}{6}} \lVert  \lvert \partial_x \rvert^{\frac{2}{3}}  \omega ^{\star}_{\neq} \rVert_{\ell^2 X_k}^2. 
	\]  
	Similarly as in Lemma \ref{lem:3.Estimate for ω*} using the assumptions on \(H^{\star}_0\) \eqref{eq:1.Ass:Smallness of H*0}, we get 
	\[  \lVert  \partial_y \omega ^{\star}_0 - e^{ \nu t \partial_{yy}} \tilde{u}_{\mathrm{in},0}'' \rVert_{L^{\infty}_t L^2_y} \leq \varepsilon \nu ^{\frac{1}{6}} + 2\nu ^{-\frac{3}{2}}  \log  \nu ^{-\frac{1}{3}} \lVert  \omega ^{\star}_{\neq} \rVert_{L^{\infty}_t\ell^2 X_k}^2. 
	\] 
	Combining these estimates and invoking the norm-smallness of \(\omega ^{\star} \in \mathfrak{X}\) along with the smallness assumption on \( F^{\star}_{\neq}\) \eqref{eq:1.Ass:Smallness of F≠}, we obtain for the nonlinear terms 
	\begin{align*}
		\lVert  \lvert k \rvert^{\frac{2}{3}} ( u^{\star}_{\neq}  \cdot \nabla \omega ^{\star}_{\neq} )_{k} &+   \lvert k \rvert^{\frac{2}{3}} u^{\star,2}_{k} (\partial_y \omega ^{\star}_0 - e^{ \nu t \partial_{yy}} \tilde{u}_{\mathrm{in},0}'')\rVert_{L^{\infty}_t \ell^2_k L^2_y}\\
		& \leq C \varepsilon \lVert  \lvert \partial_x \rvert^{\frac{2}{3}} \omega ^{\star}_{\neq} \rVert_{L^{\infty}_t \ell^2_k X_k} +   C \varepsilon \nu ^{\frac{1}{6}} \lVert  \lvert k \rvert^{\frac{2}{3}}  u^{\star,2}_{\neq} \rVert_{L^{\infty}_t\ell^2_k L^{\infty}_y} \leq C \varepsilon \lVert \lvert \partial_x \rvert^{\frac{2}{3}} \omega ^{\star}_{\neq} \rVert_{L^{\infty}_t\ell^2_k X_k}. 
	\end{align*} 
	Then the resolvent estimate Lemma \ref{lem:2.RTE without nonlocal term} with \( V := y + u^{\star}_0\) gives us 
	\[  \lVert  \lvert k \rvert^{\frac{2}{3}}  \Omega_{\neq} \rVert_{L^{\infty}_t\ell^2_k X_k} + \nu ^{\frac{1}{6}} \lVert  V \Omega_{\neq} \rVert_{L^{\infty}_tL^2_{x,y}}  \leq C_1 \nu ^\frac{1}{6} \lVert  F^{\star}_{\neq} \rVert_{L^{\infty}_tH^1_{x,y}} + C \varepsilon \lVert \lvert \partial_x \rvert^{\frac{2}{3}}  \omega ^{\star}_{\neq} \rVert_{L^{\infty}_t\ell^2_k X_k} + C \varepsilon \lVert \lvert \partial_x \rvert^{\frac{2}{3}}  \omega ^{\star}_{\neq} \rVert_{L^{\infty}_t\ell^2_k X_k}. 
	\] 
	As \( \varepsilon \leq \varepsilon _F \leq \frac{1}{50 C}\) we get 
	\[  \lVert  \lvert \partial_x  \rvert^{\frac{2}{3}}  \Omega_{\neq} \rVert_{L^{\infty}_t\ell^2_k X_k} + \nu ^{\frac{1}{6}} \lVert  V \Omega_{\neq} \rVert_{L^{\infty}_tL^2_{x,y}}  \leq \frac{3}{2} C_1 \nu ^\frac{1}{6} \lVert  F^{\star}_{\neq} \rVert_{L^{\infty}_tH^1_{x,y}} . 
	\] 
	The estimate on \( y \partial_x u^{\star}\) follows via Remark \ref{rmk:3.Commutator for yu} and similar calculation for the zero modes as in Lemma \ref{lem:3.Estimate for ω*}
\begin{align*}
		  \lVert  y \partial_x \nabla^\perp \Delta ^{-1} \Omega \rVert_{L^{\infty}_t L^2_{x,y}}  &\leq 2 \lVert  V \Omega _{\neq} \rVert_{L^{\infty}_t L^2_{x,y}} + 2(1 + \lVert  u^{\star}_0  \rVert_{L^{\infty}_{t,y}} +  \lVert \omega ^{\star}_0 \rVert_{L^{\infty}_{t,y}}) \nu ^{-\frac{1}{6}} \lVert  \Omega_{\neq} \rVert_{L^{\infty}_t \ell^2_k X_k} \\
		  &\leq  2 \nu ^{-\frac{1}{6}} (\nu ^{\frac{1}{6}}\lVert  V \Omega_{\neq} \rVert_{L^{\infty}_t L^2_{x,y}} +  \lVert  \Omega_{\neq} \rVert_{L^{\infty}_t \ell^2 X_k} ) + 4 C \varepsilon \nu ^{-\frac{1}{6}} \lVert  \Omega_{\neq} \rVert_{L^{\infty}_t \ell^2 X_k} \\
		  &\leq 3.5 C_1 \lVert  F^{\star}_{\neq} \rVert_{L^{\infty}_t H^1_{x,y}}
\end{align*} 
where we have again used \( \varepsilon \leq \varepsilon _F \leq \frac{1}{50 C}\). 

We have thus shown that \(\mathfrak{S} : \mathfrak{X} \to \mathfrak{X}\) is a well-defined mapping. 
	\par\noindent\rule{\textwidth}{0.4pt}\par

	Let us verify \(\mathfrak{S}\) is a contraction on \(\mathfrak{X}\) equipped with the \(\mathfrak{X}\)-norm. 
	Fix \(\omega ^{\star}_{\neq} , \tilde{\omega}^{\star}_{\neq} \in \mathfrak{X}\) and define 
	\[  u^{\star}_0 =e^{ \nu t \partial_{yy}} \tilde{u}_{\mathrm{in},0} +   \int_{0}^t e^{ \nu (t - s)\partial_{yy}} \partial_y  ( H^{\star}_0 - (u^{\star,2}_{\neq} u^{\star,1}_{\neq}))_0(s ) \mathrm{\,d} s
	\] 
	and 
		\[  \tilde{u}^{\star}_0 =e^{ \nu t \partial_{yy}} \tilde{u}_{\mathrm{in},0} +   \int_{0}^t e^{ \nu (t - s)\partial_{yy}} \partial_y  ( H^{\star}_0 - (\tilde{u}^{\star,2}_{\neq} \tilde{u}^{\star,1}_{\neq}))_0(s ) \mathrm{\,d} s
	\] 
	where \( u^{\star}_{\neq} = \nabla^\perp \Delta ^{-1} \omega ^{\star}_{\neq}\) and \( \tilde{u}^{\star}_{\neq} = \nabla^\perp \Delta ^{-1} \tilde{\omega} ^{\star}_{\neq}. \)
	
	Now consider the equation on the difference \( \Omega ^e :=  \Omega - \tilde{\Omega} := \mathfrak{S}(\omega ^{\star} ) - \mathfrak{S}(\tilde{\omega}^{\star}  ) \)
\begin{align*}
		  (y + u^{\star}_0) \partial_x \Omega ^e_{\neq} - \nu \Delta \Omega ^e_{\neq} &= -(u^{\star}_0 - \tilde{u}^{\star}_0) \partial_x \tilde{\Omega}  - (u^{\star,2}_{\neq} - \tilde{u}^{\star,2}_{\neq}) e^{ \nu t \partial_{yy}} \tilde{u}_{\mathrm{in},0}''  \\
		  & \qquad- ((u^{\star} - \tilde{u}^{\star})_{\neq} \cdot \nabla (\omega ^{\star}  - e^{ \nu t \partial_{yy}} \tilde{u}'_{\mathrm{in},0}))_{\neq} - (\tilde{u}^{\star}_{\neq} \cdot \nabla (\omega ^{\star} - \tilde{\omega}^{\star}))_{\neq} . 
\end{align*} 
	Since \(u^{\star}_0 - \tilde{u}^{\star}_0\) satisfies 
	\[  \begin{cases}  \partial_t (u^{\star}_0 - \tilde{u}^{\star}_0) - \nu \partial_{yy} (u^{\star}_0 - \tilde{u}^{\star}_0) = - \partial_y ((u^{\star,2}_{\neq} - \tilde{u}^{\star,2}_{\neq}) u^{\star,1}_{\neq} )_0 - \partial_y (\tilde{u}^{\star,2}_{\neq} (u^{\star,1}_{\neq} - \tilde{u}^{\star,1}_{\neq}) )_0, \\
	 (u^{\star}_0 - \tilde{u}^{\star}_0)|_{t = 0} = 0  \end{cases}   
	\] 
	we have from heat equation estimate \eqref{eq:A.FHE L∞L∞ u} 
\begin{align*}
		  \lVert  u^{\star}_0 - \tilde{u}^{\star}_0 \rVert_{L^{\infty}_{t,y}}  &\leq  4\nu ^{-1} \lVert ((u^{\star,2}_{\neq} - \tilde{u}^{\star,2}_{\neq}) u^{\star,1}_{\neq} )_0\rVert_{L^{\infty}_t L^2_y}^{\frac{1}{2}} \lVert  y((u^{\star,2}_{\neq} - \tilde{u}^{\star,2}_{\neq}) u^{\star,1}_{\neq} )_0 \rVert_{L^{\infty}_t L^2_y}^{\frac{1}{2}} \\
		  & \qquad\qquad +4\nu ^{-1} \lVert (\tilde{u}^{\star,2}_{\neq} (u^{\star,1}_{\neq} - \tilde{u}^{\star,1}_{\neq}) )_0  \rVert_{L^{\infty}_t L^2_y}^{\frac{1}{2}} \lVert  y(\tilde{u}^{\star,2}_{\neq} (u^{\star,1}_{\neq} - \tilde{u}^{\star,1}_{\neq}) )_0 \rVert_{L^{\infty}_t L^2_y}^{\frac{1}{2}}   \\
		  &\leq 8 \nu ^{-\frac{4}{3}} \lVert  \omega ^{\star}_{\neq} - \tilde{\omega}^{\star}_{\neq} \rVert_{\mathfrak{X}} \left(\lVert  \omega ^{\star}_{\neq} \rVert_{\mathfrak{X}}+ \lVert  \tilde{\omega}^{\star}_{\neq} \rVert_{\mathfrak{X}}\right). 
\end{align*} 
and similarly from \eqref{eq:A.FHE L∞H1}
\[  \lVert  \partial_y \omega ^{\star}_0 - \partial_y \tilde{\omega}^{\star}_0  \rVert_{L^{\infty}_t L^2_y} \leq C \log  \nu ^{-\frac{1}{3}} \nu ^{-\frac{3}{2}} \lVert  \omega ^{\star}_{\neq} - \tilde{\omega}^{\star}_{\neq} \rVert_{\mathfrak{X}} ( \lVert  \omega ^{\star}_{\neq} \rVert_{\mathfrak{X}} + \lVert  \tilde{\omega}_{\neq}^{\star} \rVert_{\mathfrak{X}})
\] 
Plugging in the size condition from \(\mathfrak{X}\) and the assumption on \( F_{\neq}\) \eqref{eq:1.Ass:Smallness of F≠} we get 
\[ \lVert  u^{\star}_0 - \tilde{u}^{\star}_0 \rVert_{L^{\infty}_{t,y}}  \leq 8 C_1 \varepsilon \nu ^{-\frac{1}{2}} \lVert  \omega ^{\star}_{\neq} - \tilde{\omega}^{\star}_{\neq} \rVert_{\mathfrak{X}}
\] 
and thus 
\[  \lVert  (u^{\star}_0 - \tilde{u}^{\star}_0) \partial_x \tilde{\Omega}_{\neq} \rVert_{L^{\infty}_t L^2_{x,y}}  \leq 8 C_1 \varepsilon \nu ^{-\frac{5}{6}}  \lVert   \lvert \partial_x \rvert^{\frac{2}{3}} \tilde{\Omega} \rVert_{L^{\infty}_t \ell^2_k X_k} \lVert  \tilde{\omega}^{\star}_{\neq} - \omega ^{\star}_{\neq} \rVert_{\mathfrak{X}}. 
\] 
For the second term, we use Lemma \ref{lem:C.Estimate on Uψ} to obtain 
\[  \lVert (u^{\star,2}_{\neq} - \tilde{u}^{\star,2}_{\neq}) e^{ \nu t \partial_{yy}} \tilde{u}''_{\mathrm{in},0} \rVert_{L^{\infty}_t H^1_{x,y}} \leq C \varepsilon \nu ^{-\frac{1}{6}} \lVert  \omega ^{\star}_{\neq} - \tilde{\omega}^{\star}_{\neq} \rVert_{\mathfrak{X}}
\] 
and finally for the nonlinearities we use Lemma \ref{lem:C.Estimate on Nonzero nonlinearity} to get 
\[   \lVert ((u^{\star} - \tilde{u}^{\star})_{\neq} \cdot \nabla \omega ^{\star}_{\neq} )_{\neq} + (\tilde{u}^{\star}_{\neq} \cdot \nabla (\omega ^{\star} - \tilde{\omega}^{\star})_{\neq})_{\neq}  \rVert_{L^2_{x,y}} \leq C \nu ^{-\frac{5}{6}} \lVert  \omega ^{\star}_{\neq} - \tilde{\omega}^{\star}_{\neq} \rVert_{\mathfrak{X}} \left( \lVert  \tilde{\omega}^{\star}_{\neq} \rVert_{\mathfrak{X}} + \lVert  \omega ^{\star}_{\neq} \rVert_{\mathfrak{X}}\right). 
\] 
and as before 
\begin{align*}
	  \lVert  (u^{\star,2}_{\neq} - \tilde{u}^{\star,2}_{\neq}) (\partial_y \omega ^{\star}_0 &- e^{ \nu t \partial_{yy}} \tilde{u}''_{{\mathrm{in}},0}) + \tilde{u}^{\star,2}_{\neq} \partial_y (\omega ^{\star}_0 - \tilde{\omega}^{\star}_0) \rVert_{L^{\infty}_t L^2_{x,y}} \\
	  &\leq C \varepsilon \lVert  \omega ^{\star}_{\neq} - \tilde{\omega}^{\star}_{\neq} \rVert_{\mathfrak{X}}  + C \nu ^{-\frac{5}{3}} \log  \nu ^{-\frac{1}{3}} \lVert  \omega ^{\star}_{\neq} - \tilde{\omega}^{\star}_{\neq} \rVert_{\mathfrak{X}}( \lVert  \omega ^{\star}_{\neq} \rVert_{\mathfrak{X}} + \lVert  \tilde{\omega}^{\star}_{\neq} \rVert_{\mathfrak{X}})^2\\
	  &\leq C \varepsilon \lVert  \omega ^{\star}_{\neq} - \tilde{\omega}^{\star}_{\neq} \rVert_{\mathfrak{X}}
\end{align*} 
where we have used the smallness assumption of \eqref{eq:1.Ass:Smallness of F≠} and the size of \( \omega ^{\star}_{\neq}\) and \( \tilde{\omega}^{\star}_{\neq}\). 

With the application of the Lemma \ref{lem:2.RTE without nonlocal term} we get  
\[  \lVert  \Omega ^e_{\neq} \rVert_{L^{\infty}_t \ell^2_k X_k} + \nu ^{\frac{1}{6}} \lVert  V \Omega ^e_{\neq} \rVert_{L^{\infty}_t L^2_{x,y}}  \leq C_1  \lVert  \omega ^{\star}_{\neq} - \tilde{\omega}^{\star}_{\neq} \rVert_{\mathfrak{X}}\left( 8 \varepsilon \nu ^{-\frac{5}{6}} \lVert   \lvert \partial_x \rvert^{\frac{2}{3}} \tilde{\Omega} \rVert_{L^{\infty}_t \ell^2_k X_k} + C \varepsilon +C \nu ^{-\frac{5}{6}}( \lVert  \omega ^{\star}_{\neq} \rVert_{\mathfrak{X}} + \lVert  \tilde{\omega}^{\star}_{\neq} \rVert_{\mathfrak{X}})\right). 
\]  
Plugging in the bootstrap along with smallness assumption of \eqref{eq:1.Ass:Smallness of F≠} and \(\varepsilon _F \leq \frac{1}{50 C C_1^2}\) gives us  
\[  \lVert  \Omega ^e_{\neq} \rVert_{L^{\infty}_t \ell^2_k X_k} \leq \frac{1}{4} \lVert  \tilde{\omega}^{\star}_{\neq} - \omega ^{\star}_{\neq} \rVert_{\mathfrak{X}}.  
\]  
A similar argument for \( y \partial_x \nabla^\perp \Delta ^{-1} \Omega_{\neq}^e\) completes the proof. 
\end{proof}

\section{Nonlinear Enhanced Dissipation and Inviscid Damping}\label{sec:4.Nonlinear Enhanced Dissipation and Inviscid Damping}

The aim of this section is to prove nonlinear weak enhanced dissipation and inviscid damping in the \(L^2_{t,x,y}\) sense for \eqref{eq:1.Forced NS of ω}. In particular, we prove the following proposition:
\begin{proposition}[Weak Enhanced Dissipation and Inviscid Damping]\label{prop:4.Weak Enhanced Dissipation and Inviscid Damping}
	Fix \( \nu < e^{-3}\) and let \( \omega\) solve \eqref{eq:1.Forced NS of ω} where \( (\omega ^{\star}_{\neq} , u^{\star}_0)\) is the quasi-stationary state from Proposition \ref{prop:3.Existence of Quasi-stationary State} and \( F^\mathrm{I}_{\neq} = F^1_{\neq} + F^2_{\neq} + F^3_{\neq} \) and \( G^\mathrm{I}_0 = G^\mathrm{I,1}_0 + G^\mathrm{I,2}_0.\) There exists a universal constant \( C_3 \geq 1\) and \(\varepsilon _F< 1\) such that if the initial data satisfies \eqref{eq:1.Ass:Smallness of ω̃in} and the forcings satisfy \eqref{eq:1.Ass:Smallness for low-regular integrable} and \eqref{eq:1.Ass:Smallness for low-regular integrable zero mode} then we have
	\begin{itemize}
		\item Weak Enhanced Dissipation:
		      \begin{equation}\label{eq:4.WED for ω}
			      \nu ^{\frac{1}{6}} \lVert  \omega_{\neq} \rVert_{L^2_t H^{\log}_x L^2_y} + \lVert  \omega_{\neq} \rVert_{L^{\infty}_{t}H^{\log}_x L^2_y} \leq C_3 \varepsilon \nu ^{\frac{1}{2}} , 
		      \end{equation}
		\item Inviscid damping:
		      \begin{equation}\label{eq:4.ID for ω}
			      \lVert  u^2_{\neq} \rVert_{L^2_t L^{\infty}_{x,y}}  + \lVert   \lvert \partial_x \rvert^{\frac{1}{2}} u^2_{\neq} \rVert_{L^2_{t}H^{\log}_x L^{\infty}_y} + \lVert  \partial_x u^1_{\neq} \rVert_{L^2_{t} H^{\log}_x L^2_y} \leq  C_3 \varepsilon \nu ^{\frac{1}{2}} . 
		      \end{equation}
	\end{itemize}
\end{proposition}

We now recall the nonlinear equation \eqref{eq:1.Forced NS of ω} along with Remark \ref{rmk:1.Structure on G} and rewrite it in the following form:
\begin{equation}
	\begin{cases} \partial_t \omega_{\neq} + (y +  u^{\star}_0   ) \partial_x \omega_{\neq} - \nu \Delta \omega_{\neq}  =F^\mathrm{I}_{\neq}  - \partial_t \omega ^{\star}_{\neq} - \mathcal{N} - \mathcal{T}  - \mathcal{R} ,         \\
		\partial_t u^1_0 - \nu \partial_{yy} u^1_0  = \partial_y H^\mathrm{I}_0  - \partial_y (u^2_{\neq} u^1_{\neq})_0 - \partial_y ( u^2_{\neq} u^{\star,1}_{\neq} )_0 - \partial_y (u^{\star,2}_{\neq} u^1_{\neq})_0 , \\
		u^1_0|_{t = 0} =0,                                                                                                                                \\
		\omega_{\neq}|_{t = 0} = \omega _{\mathrm{in}},\end{cases}
\end{equation}
where
\begin{align*}
	F^\mathrm{I}_{\neq} &:= F^1_{\neq} + F^2_{\neq} + F^3_{\neq} , \\
	H^\mathrm{I}_0 &:= H^\mathrm{I,1}_0 + H^\mathrm{I,2}_0 , \\
	\omega _{\mathrm{in}} &:= \tilde{\omega}_{\mathrm{in}, \neq} - \omega ^{\star}_{\neq} (0), \\
	\mathcal{N} & := \mathcal{N}_1 + \mathcal{N}_2 + \mathcal{N}_3 := ( T^{\star}_{\partial_x \omega} u^1_{\neq} + u^2_{\neq} \partial_y \omega_{\neq})_{\neq} + (u^{\star}_{\neq}\cdot \nabla \omega_{\neq})_{\neq}  + (u_{\neq} \cdot \nabla \omega ^{\star}_{\neq})_{\neq} ,             \\
	\mathcal{T} &:= \mathcal{T}_1 + \mathcal{T}_2 : =  u^1_0 \partial_x \omega_{\neq} + T_{u^1_{\neq}}  \partial_x \omega_{\neq},\\
	\mathcal{R} & :=\mathcal{R}_1 + \mathcal{R}_2 + \mathcal{R}_3  + \mathcal{R}_4 + \mathcal{R}_5 :=  u^2_{\neq} \partial_y \omega _0 + u^{\star,2}_{\neq} \partial_y \omega _0  + u^2_{\neq} (\partial_y \omega ^{\star}_{0} - e^{ \nu t \partial_{yy}} \tilde{u}_{\mathrm{in},0}'') + u^1_0 \partial_x \omega ^{\star} +  u^2_{\neq} e^{ \nu t \partial_{yy}} \tilde{u}_{\mathrm{in},0}''. 
\end{align*}
and \( \omega _0 = \partial_y u^1_0\) is the mean of the vorticity.

For the zero-mode, we can represent the solution as 

\begin{equation}\label{eq:4.Duhamel for u10}
	u^1_0(t,y) =  - \int_{0}^t e^{ \nu(t - s) \partial_{yy}}\partial_y ( - H^\mathrm{I}_0 + u^2_{\neq} u^1_{\neq} +  u^2_{\neq} u^{\star,1}_{\neq}  + u^{\star,2}_{\neq} u^1_{\neq})_0 (s,y) \mathrm{\,d} s.
\end{equation}

whereas for \( \omega_{\neq}\), we aim to use the results in Section \ref{sec:D.Semigroup Estimates} pertaining to the linear equation \eqref{eq:D.LNS} where we set \( \mathbb{H} := H^{\star}_0 -(u^{\star,2}_{\neq} u^{\star,1}_{\neq})_0\), \( \mathbb{H}^1 := H^\mathrm{I,1}_0\), \(\mathbb{H}^2 := H^\mathrm{I,2}_0\), \( V_{\mathrm{in}} := y + \tilde{u}_{\mathrm{in},0}\) and the forcings 
\begin{align*}
	\mathbb{F}^1 &:=F^1_{\neq} -  \mathcal{N}_1 - \mathcal{R}_1 , \\
	\mathbb{F}^2 & := F^2_{\neq} - \partial_t \omega ^{\star}_{\neq} - \mathcal{N}_2 - \mathcal{N}_3 - \mathcal{T}_1 - \mathcal{T}_2  - \mathcal{R}_2 - \mathcal{R}_3 - \mathcal{R}_4 , \\
\mathbb{F}^3 &:= F^3_{\neq} - \mathcal{R}_5. 
\end{align*} 

Let us define the quantity that tracks the initial data and the forcing sources: 
\[    \mathcal{E} := \lVert  \omega _{\mathrm{in}} \rVert_{H^{\log}_x L^2_y}  + \nu^{-\frac{1}{2}} \lVert  \partial_t \omega^{\star}_{\neq} \rVert_{L^2_t \ell^2_k X_k}+ \nu^{-\frac{1}{6}} \lVert  F^{\star} \rVert_{L^{\infty}_t H^1_{x,y}} + \lVert  F^1_{\neq} \rVert_{L^1_t H^{\log}_x L^2_y} + \nu^{-\frac{1}{6}}   \lVert  F^2_{\neq} \rVert_{L^2_t H^{\log}_x L^2_y} + \lVert \nabla  F^3_{\neq} \rVert_{L^2_t H^{\log}_x L^2_y}. 
\] 
\begin{remark}\label{rmk:4.Size of E}
	Given the assumptions on \( \tilde{\omega} _{\mathrm{in}, \neq }\) in Assumption \ref{eq:1.Ass:Smallness of ω̃in} and the estimate on \( \omega ^{\star}_{\neq}\) in Proposition \ref{prop:3.Existence of Quasi-stationary State}, we have 
	\[  \lVert  \omega _{\mathrm{in}} \rVert_{H^{\log}_x L^2_y} \leq \lVert  \tilde{\omega}_{\mathrm{in}, \neq } \rVert_{H^{\log}_x L^2_y} + \lVert  \omega ^{\star}_{\neq}(0) \rVert_{H^{\log}_x L^2_y}  \leq (1 + C_2) \varepsilon \nu ^{\frac{1}{2}}   
	\] 
	Combining this with the assumptions on the forcings \eqref{eq:1.Ass:Smallness of F≠} and \eqref{eq:1.Ass:Smallness for low-regular integrable} we get 
	\begin{equation}\label{eq:4.Size of E}
		 \mathcal{E} \leq  6 C_2  \varepsilon \nu ^{\frac{1}{2}}. 
	\end{equation}
\end{remark}

Now suppose for some \(T> 0,\) the following inequalities are satisfied:
\begin{itemize}
	\item Uniform bound on the zero modes:
	      \begin{equation}\label{eq:4.Bootstrap UB u10}
		      \lVert u^1_0 \rVert_{L^{\infty}[0,T]L^{\infty}_y}  \leq 4 \mathcal{C}_1 \varepsilon  \nu ^{\frac{2}{3}}, 
	      \end{equation}
		  	      \begin{equation}\label{eq:4.Bootstrap L2 u10}
		      \lVert u^1_0 \rVert_{L^{2}[0,T]L^{\infty}_y}  \leq 4 \mathcal{C}_1  \varepsilon \nu ^{\frac{1}{6} }, 
	      \end{equation}
	      \begin{equation}\label{eq:4.Bootstrap UB ω₀}
		      \lVert  \partial_y \omega _0 \rVert_{L^2[0,T]L^2_{y}}  \leq 4 \mathcal{C}_1 \varepsilon . 
	      \end{equation}
	\item Weak Enhanced Dissipation:
	      \begin{equation}\label{eq:4.Bootstrap ED ωL∞L²}
		      \lVert  \omega_{\neq} \rVert_{L^{\infty}[0,T]H^{\log}_x L^2_y} \leq 4 \mathcal{C}_1   \mathcal{E},
	      \end{equation}
	      \begin{equation}\label{eq:4.Bootstrap ED ωL²xy}
		      \lVert   \lvert  \partial_x \rvert^{\frac{1}{3}} \omega_{\neq} \rVert_{L^2[0,T]H^{\log}_x L^2_y} \leq 4 \mathcal{C}_1 \nu ^{-\frac{1}{6}} \mathcal{E},
	      \end{equation}
	      \begin{equation}\label{eq:4.Bootstrap ED ∇ωL²xy}
		      \lVert  \nabla \omega_{\neq} \rVert_{L^2[0,T]H^{\log}_x L^2_y} \leq 4 \mathcal{C}_1 \nu ^{-\frac{1}{2}} \mathcal{E},
	      \end{equation}
	      \begin{equation}\label{eq:4.Bootstrap ED ωL²L∞}
		      \lVert  \omega_{\neq} \rVert_{L^2[0,T]L^{\infty}_{x,y}} \leq 4 \mathcal{C}_1 \nu ^{-\frac{1}{2}} \mathcal{E},
	      \end{equation}
	\item  Inviscid Damping:
	      \begin{equation}\label{eq:4.Bootstrap ID u²L∞xy}
		      \lVert  u^2_{\neq} \rVert_{L^2[0,T]L^{\infty}_{x,y}} \leq 4 \mathcal{C}_1 \mathcal{E},
	      \end{equation}
	      \begin{equation}\label{eq:4.Bootstrap ID ∂ₓu²L²ₓL∞y}
		      \lVert  \lvert \partial_x \rvert^{\frac{1}{2}} u^2_{\neq} \rVert_{L^2[0,T]H^{\log}_x L^{\infty}_y} \leq 4 \mathcal{C}_1 \mathcal{E},
	      \end{equation}
	      \begin{equation}\label{eq:4.Bootstrap ID ∂ₓuL²L²}
		      \lVert    \partial_x  u_{\neq} \rVert_{L^2[0,T]H^{\log}_x L^2_y} \leq 4 \mathcal{C}_1 \mathcal{E},
	      \end{equation}
	\item  Uniform bound on \(u^1_{\neq}:\)
	      \begin{equation}\label{eq:4.Bootstrap UB u1≠}
		      \lVert  u^1_{\neq} \rVert_{L^{\infty}[0,T]L^{\infty}_{x,y}} \leq 4 \mathcal{C}_1 \mathcal{E}.
	      \end{equation}
\end{itemize}
The constant \( \mathcal{C}_1\) will be determined later.
\begin{proposition}\label{prop:4.Bootstrap for ω}
	Assume that \( \mathcal{E} \leq \varepsilon  \nu ^{\frac{1}{2}} \) and that for some \( T > 0\), the estimates \eqref{eq:4.Bootstrap UB u10}-\eqref{eq:4.Bootstrap UB u1≠} hold. Then there exists \(\varepsilon _F \) sufficiently small (and independent of \(T\)) such that for all \(\nu < e^{-3}\) and \( \varepsilon < \varepsilon _F\), these estimates hold with all the occurrences of \(4\) on the right-hand side replaced by \(3.\)
\end{proposition}

The proposition implies Proposition \ref{prop:4.Weak Enhanced Dissipation and Inviscid Damping} by the standard bootstrap argument. We will now collect some lemmas that provide estimates for the zero modes and the nonlinear terms.

\subsection{Estimates on \texorpdfstring{\(u^1_0\)}{u10}}\label{subsec:4.Estimates on u10.}

\begin{lemma}\label{lem:4.Estimate on u10}
	Under the bootstrap assumptions for any \( t \in [0, T]\) it holds that
	\begin{equation}\label{eq:4.Bootstrap on u10 L∞ty}
		\lVert  u^1_0 \rVert_{L^{\infty}[0,T] L^{\infty}_y } \leq  2 \varepsilon \nu ^{\frac{2}{3}} +  32 \mathcal{C}_1  \nu ^{\frac{1}{6}} \mathcal{E}\left( \mathcal{C}_1 \nu ^{-\frac{1}{2}}\mathcal{E} + \nu ^{-\frac{2}{3}} \lVert  y \partial_x  u^{\star}_{\neq}  \rVert_{L^{\infty}_t L^2_{x,y}} +   \nu ^{-\frac{5}{6}}\lVert  \omega ^{\star} \rVert_{L^{\infty}_t \ell^2_k X_k}\right).
	\end{equation}
	and  
	\begin{equation}\label{eq:4.Bootstrap on u10 L∞tL²y}
		\lVert  u^1_0 \rVert_{L^2[0,T]L^{\infty}_y} \leq  12 \varepsilon \nu ^{\frac{1}{6}} +  110\mathcal{C}_1 \nu ^{-\frac{1}{3}} \mathcal{E}  \left(\mathcal{C}_1  \nu^{-\frac{1}{2}}\mathcal{E} + \nu ^{-\frac{2}{3}}  \lVert  y \partial_x u^{\star}_{\neq} \rVert_{L^{\infty}_t L^2_{x,y}} +\nu ^{-\frac{5}{6}} \lVert  \omega ^{\star}_{\neq} \rVert_{L^{\infty}_t \ell^2_k X_k}\right).  
	\end{equation} 
\end{lemma}
\begin{proof}
	Let us recall the Duhamel solution of \(u^1_0\) in \eqref{eq:4.Duhamel for u10}
	\[ u^1_0(t) = \int_{0}^t \partial_y e^{ \nu(t - s) \partial_{yy}} (H^\mathrm{I,1}_0 +  H^\mathrm{I,2}_0  -  \mathcal{N}^1_0 - \mathcal{N}^2_0 - \mathcal{N}^3_0)(s)\mathrm{\,d} s
	\]
	where \( \mathcal{N}^1_0 := (u^2_{\neq} u^1_{\neq})_0 \), \( \mathcal{N}^2_0 := (u^2_{\neq} u^{\star,1}_{\neq})_0\), and \( \mathcal{N}^3_0 := (u^{\star,2}_{\neq} u^1_{\neq})_0\).

	Taking the \( L^{\infty}_y\) norm and using the heat-kernel bounds and \eqref{eq:A.FHE L∞L∞ u}, we get for \(t \leq T\)
	\begin{align*}
		\lVert  u^1_0 (t)\rVert_{L^{\infty}_y} & \leq \lVert \partial_y   H^\mathrm{I,1}_0 \rVert_{L^1_t L^{2}_y}^{\frac{1}{2}} \lVert \partial_{yy} H^\mathrm{I,1}_0 \rVert_{L^1_t L^2_y}^{\frac{1}{2}} + \nu^{-\frac{1}{2}} \lVert  H^\mathrm{I,2}_0 \rVert_{L^2_{t,y}}^{\frac{1}{2}} \lVert  \partial_y H^\mathrm{I,2}_0 \rVert_{L^2_{t,y}}^{\frac{1}{2}}  + \\
		& \qquad\qquad  \lVert  \partial_y \mathcal{N}^1_0 \rVert_{L^1[0,T]L^{\infty}_y} + 4\nu ^{-1} \lVert  \mathcal{N}^2_0 \rVert_{L^{\infty}_t L^2_y}^{\frac{1}{2}} \lVert  y \mathcal{N}^2_0 \rVert_{L^{\infty}_t L^2_y}^{\frac{1}{2}} + 4\nu ^{-1} \lVert  \mathcal{N}^3_0  \rVert_{L^{\infty}_t L^2_y}^{\frac{1}{2}} \lVert  y \mathcal{N}^3_0 \rVert_{L^{\infty}_t L^2_y}^{\frac{1}{2}} \\
		                                     & = \mathrm{H}_1 + \mathrm{H}_2  +  \mathrm{I}_1 + \mathrm{I}_2 + \mathrm{I}_3 .
	\end{align*}
	From the Assumption \eqref{eq:Smallness of H^10, H^2_0} on zero-mean forcings, we have 
	\begin{equation}\label{eq:4.G1+G2 for uLinftyt,y}
		\mathrm{H}_1  + \mathrm{H}_2 \leq \lVert \partial_y   H^\mathrm{I,1}_0 \rVert_{L^1_t L^{2}_y}^{\frac{1}{2}} \lVert \partial_{yy} H^\mathrm{I,1}_0 \rVert_{L^1_t L^2_y}^{\frac{1}{2}} + \nu^{-\frac{1}{2}} \lVert  H^\mathrm{I,2}_0 \rVert_{L^2_{t,y}}^{\frac{1}{2}} \lVert  \partial_y H^\mathrm{I,2}_0 \rVert_{L^2_{t,y}}^{\frac{1}{2}}  \leq  2 \varepsilon \nu ^{\frac{2}{3}}. 
	\end{equation}
	For \(\mathrm{I}_1\) we use the fact that \( \partial_y (u^2_{\neq} u^1_{\neq})_0= (u^2_{\neq} \omega_{\neq})_0\) and the Sobolev embedding to obtain
	\[   \mathrm{I}_1 \leq  \left\lVert  \lVert  u^2_{\neq} \rVert_{L^{\infty}_y} \lVert  \omega_{\neq} \rVert_{L^{\infty}_y} \right\rVert_{L^1_t L^1_x}  \leq  2  \lVert  u^2_{\neq} \rVert_{L^2_{t,x,y}}^{\frac{1}{2}} \lVert  \partial_x u^1_{\neq} \rVert_{L^2_{t,x,y}}^{\frac{1}{2}} \lVert  \omega_{\neq} \rVert_{L^2_{t,x,y}}^{\frac{1}{2}} \lVert  \nabla \omega_{\neq} \rVert_{L^2_{t,x,y}}^{\frac{1}{2}} \leq 32\mathcal{C}_1^2 \nu ^{-\frac{1}{3}}\mathcal{E}^2. \]
	For \( \mathrm{I}_2\), we have the following calculations
	\begin{align*}
		\lVert  \mathcal{N}^2_0 \rVert_{L^{\infty}_t L^2_y}   & \leq \lVert  u^2_{\neq} \rVert_{L^{\infty}_t L^2_x L^{\infty}_y} \lVert  u^{\star,1}_{\neq} \rVert_{L^{\infty}_t L^2_{x,y}} \leq  4 \mathcal{C}_1 \nu ^{-\frac{1}{6}} \mathcal{E}\lVert  \omega ^{\star}_{\neq} \rVert_{L^{\infty}_t \ell^2 X_k},    \\
		\lVert  y \mathcal{N}^2_0 \rVert_{L^{\infty}_t L^2_y} & \leq  \lVert  u^2_{\neq} \rVert_{L^{\infty}_t L^2_{x} L^{\infty}_y} \lVert  y u^{\star,1}_{\neq} \rVert_{L^{\infty}_t L^2_{x,y}} \leq 4  \mathcal{C}_1  \mathcal{E} \lVert  y \partial_x u^{\star,1}_{\neq}  \rVert_{L^{\infty}_t L^2_{x,y}}
	\end{align*}
	where we have used Gagliardo-Nirenberg to write 
	\[ \lVert  u^2_{\neq} \rVert_{L^{\infty}_t L^2_x L^{\infty}_y} \leq \lVert  u^2_{\neq} \rVert_{L^{\infty}_t L^2_{x,y}}^{\frac{1}{2}}  \lVert  \partial_x u^1_{\neq} \rVert_{L^{\infty}_t L^2_{x,y}}^{\frac{1}{2}} \leq \lVert  \omega_{\neq} \rVert_{L^{\infty}_t L^2_{x,y}} 
	\] 
	and bootstrap \eqref{eq:4.Bootstrap ED ωL∞L²} and Lemma \ref{lem:3.Estimate for ω*}. Using a similar calculation for \( \mathrm{I}_3\), we conclude
	\[ \lVert  u^1_0 \rVert_{L^{\infty}_{t,y}} \leq 2 \varepsilon \nu ^{\frac{2}{3}} +  32 \mathcal{C}_1   \mathcal{E}\left( \mathcal{C}_1 \nu ^{-\frac{1}{3}}\mathcal{E} + \nu ^{-\frac{1}{2}}\lVert  y \partial_x u^{\star,1}_{\neq}  \rVert_{L^{\infty}_t L^2_{x,y}} +   \nu ^{-\frac{2}{3}}\lVert  \omega ^{\star} \rVert_{L^{\infty}_t \ell^2 X_k}\right).
	\]
	For the second estimate, we use \eqref{eq:A.FHE L²L∞ u} to write
	\begin{align*}
		\lVert  u^1_0 \rVert_{L^2_t L^{\infty}_y} & \leq \nu^{-\frac{1}{2}}  \lVert  H^\mathrm{I,1}_0 \rVert_{L^1_t L^2_y}^{\frac{1}{2}} \lVert  \partial_y H^\mathrm{I,1}_0 \rVert_{L^1_t L^2_y}^{\frac{1}{2}} + 6\nu^{-1} \lVert  H^\mathrm{I,2}_0 \rVert_{L^2_{t,y}}^{\frac{1}{2}} \lVert  y H^\mathrm{I,2}_0 \rVert_{L^2_{t,y}}^{\frac{1}{2}} \\
		& \qquad\qquad +  3\nu ^{-\frac{3}{4}}\lVert  \mathcal{N}^1_0 \rVert_{L^{\frac{4}{3}}_t L^2_y} +6 \nu ^{-1} \lVert  \mathcal{N}^2_0 \rVert_{L^2_{t,y}}^{\frac{1}{2}} \lVert  y \mathcal{N}^2_0 \rVert_{L^2_{t,y}}^{\frac{1}{2}} +6 \nu ^{-1} \lVert  \mathcal{N}^3_0 \rVert_{L^2_{t,y}}^{\frac{1}{2}} \lVert  y \mathcal{N}^3_0 \rVert_{L^2_{t,y}}^{\frac{1}{2}} \\
		                                          & = \mathrm{H}_1 + \mathrm{H}_2 +  \mathrm{J}_1 + \mathrm{J}_2 + \mathrm{J}_3 .
	\end{align*} 
	For the forcings, we have 
	\begin{equation}\label{eq:4.G1+G2 L2Linfty u}
		\mathrm{H}_1 + \mathrm{H}_2 \leq  6\nu^{-\frac{1}{2}}  \lVert  H^\mathrm{I,1}_0 \rVert_{L^1_t L^2_y}^{\frac{1}{2}} \lVert  \partial_y H^\mathrm{I,1}_0 \rVert_{L^1_t L^2_y}^{\frac{1}{2}} + 6\nu^{-1} \lVert  H^\mathrm{I,2}_0 \rVert_{L^2_{t,y}}^{\frac{1}{2}} \lVert  y H^\mathrm{I,2}_0 \rVert_{L^2_{t,y}}^{\frac{1}{2}}  \leq    12 \varepsilon \nu ^{\frac{1}{6}}. 
	\end{equation}
	For \(\mathrm{J}_1\) to estimate the nonlinear term we use Cauchy-Schwarz to write
	\[ \lVert  \mathcal{N}^1_0 \rVert_{L^{\frac{4}{3}}_t L^2_y} \leq \lVert  u^2_{\neq} \rVert_{L^4_t L^2_{x,y}} \lVert  u^1_{\neq} \rVert_{L^2_{t,x} L^{\infty}_y}.
	\]
	We now use space-time interpolation to write
	\[  \lVert  u^2_{\neq} \rVert_{L^4_t L^2_{x,y}}  \leq  \lVert  u^2_{\neq} \rVert_{L^2_{t,x,y}}^{\frac{1}{2}} \lVert  u^2_{\neq} \rVert_{L^{\infty}_t    L^2_{x,y}}^{\frac{1}{2}}. 
	\] 
	With the bootstrap assumptions \eqref{eq:4.Bootstrap ID ∂ₓuL²L²}, \eqref{eq:4.Bootstrap ID ∂ₓu²L²ₓL∞y} and \eqref{eq:4.Bootstrap ED ωL∞L²} we obtain
	\[ \lVert  \mathcal{N}^1_0 \rVert_{L^{\frac{4}{3}}_t L^2_y} \leq \sqrt{ 2} \lVert  u^2_{\neq} \rVert_{L^2_{t,x,y}}^{\frac{1}{2}} \lVert  \omega_{\neq} \rVert_{L^{\infty}_t L^2_{x,y}}^{\frac{1}{2}} \lVert  u^1_{\neq} \rVert_{L^2_{t,x,y}}^{\frac{1}{2}} \lVert  \omega_{\neq} \rVert_{L^2_{t,x,y}}^{\frac{1}{2}} \leq 32 \mathcal{C}_1^2 \nu ^{-\frac{1}{12}} \mathcal{E}^2. 
	\]
	In particular we have
	\[  \mathrm{J}_1 \leq 100 \mathcal{C}_1^2 \nu^{-\frac{5}{6}}\mathcal{E}^2.
	\]
	Finally for \( \mathcal{N}^2_0\), we have from straightforward calculation via \eqref{eq:4.Bootstrap ID ∂ₓu²L²ₓL∞y} 
	\[  \lVert  \mathcal{N}^2_0 \rVert_{L^2_{t,y}}  \leq \lVert  u^2_{\neq} \rVert_{L^2_{t,x} L^{\infty}_y} \lVert  u^{\star,1}_{\neq} \rVert_{L^{\infty}_t L^2_{x,y}} \leq 4     \mathcal{C}_1 \nu ^{-\frac{1}{6}} \lVert  \omega ^{\star}_{\neq} \rVert_{\ell^2_k X_k} \mathcal{E}  
	\]
	and similarly for \( y \mathcal{N}^2_0\), we use \eqref{eq:4.Bootstrap ID ∂ₓu²L²ₓL∞y} and \eqref{eq:3.Main.Non-zero mode estimate for ω*}
	\[ \lVert  y \mathcal{N}^2_0 \rVert_{L^2_{t,y}}  \leq \lVert  u^2_{\neq} \rVert_{L^2_{t,x} L^{\infty}_y} \lVert  y \partial_x u^{\star,1}_{\neq} \rVert_{L^{\infty}_t L^2_{x,y}} \leq  4 \mathcal{C}_1 \lVert  y\partial_x u^{\star}_{\neq} \rVert_{L^{\infty}_t L^2_{x,y}} \mathcal{E} 
	\]
	Combining these two we get
	\[  \lVert  \mathcal{N}^2_0 \rVert_{L^2_{t,y}} ^{\frac{1}{2}} \lVert  y \mathcal{N}^2_0 \rVert_{L^2_{t,y}}^{\frac{1}{2}} \leq  4 \mathcal{C}_1 \nu ^{-\frac{1}{12}} \lVert  \omega ^{\star}_{\neq} \rVert_{L^{\infty}_t \ell^2_k X_k}^{\frac{1}{2}} \lVert  y\partial_x u^{\star}_{\neq} \rVert_{L^{\infty}_t L^2_{x,y}}^{\frac{1}{2}}\mathcal{E}.
	\]
	For \(\mathcal{N}^3_0\), the process is similar to that of \(\mathcal{N}^2_0\) whereas for \(y \mathcal{N}^{3}_0\), we use Gagliardo-Nirenberg
	\[  \lVert  y\mathcal{N}^{3}_0 \rVert_{L^2_{t,y}}  \leq \lVert  yu^{\star,2}_{\neq} \rVert_{L^{\infty}_t L^2_{x} L^{\infty}_y} \lVert  u^1_{\neq} \rVert_{L^2_{t,x,y}} \leq  \sqrt{2}   \lVert  yu^{\star,2}_{\neq} \rVert_{L^{\infty}_t L^2_{x,y}}^{\frac{1}{2}} \lVert  (y u^{\star,2}_{\neq})' \rVert_{L^{\infty}_t L^2_{x,y}}^{\frac{1}{2}} \lVert  u^1_{\neq} \rVert_{L^2_{t,x,y}}.
	\]
	Writing \( (yu^{\star,2}_{\neq})' = -y \partial_x u^{\star,1}_{\neq} + u^{\star,2}_{\neq},\)
	\[ \lVert  y \mathcal{N}^3_0 \rVert_{L^2_{t,y}}  \leq \sqrt{2} \lVert  y u^{\star,2}_{\neq} \rVert_{L^{\infty}_tL^2_{x,y}}^{\frac{1}{2}} ( \lVert  y \partial_x u^{\star,1}_{\neq} \rVert_{L^{\infty}_t L^2_{x,y}}^{\frac{1}{2}} + \lVert  u^{\star,2}_{\neq} \rVert_{L^{\infty}_t L^2_{x,y}}^{\frac{1}{2}}) \lVert  u^1_{\neq} \rVert_{L^2_{t,x,y}}.
	\]
	Then using \eqref{eq:4.Bootstrap ID ∂ₓuL²L²} and \eqref{eq:4.Bootstrap ED ωL²xy}, we get
	\[ \lVert  y \mathcal{N}^3_0 \rVert_{L^2_{t,y}}  \leq  16 \mathcal{C}_1 \mathcal{E} \left( \lVert  y \partial_x u^{\star}_{\neq} \rVert_{L^{\infty}_t L^2_{x,y}} +\nu ^{-\frac{1}{6}} \lVert  \omega ^{\star}_{\neq} \rVert_{L^{\infty}_t \ell^2_k X_k}\right)
	\]
	We thus have
	\[ \lVert  \mathcal{N}^3_0 \rVert_{L^2_{t,y}} ^{\frac{1}{2}} \lVert  y \mathcal{N}^3_0 \rVert_{L^2_{t,y}}^{\frac{1}{2}} \leq 16 \mathcal{C}_1 \mathcal{E}  \left( \lVert  y \partial_x u^{\star}_{\neq} \rVert_{L^{\infty}_t L^2_{x,y}} +\nu ^{-\frac{1}{6}} \lVert  \omega ^{\star}_{\neq} \rVert_{L^{\infty}_t \ell^2_k X_k}\right). 
	\]
	Then we conclude the estimate using \eqref{eq:A.FHE L²L∞ u} as
\begin{align*}
		 \mathrm{J}_2 + \mathrm{J}_3 &\leq 6 \nu ^{-1} \lVert  \mathcal{N}^2_0 \rVert_{L^{2}_{t,y}} ^{\frac{1}{2}} \lVert  y \mathcal{N}^2_0 \rVert_{L^2_{t,y}}^{\frac{1}{2}} +  6\nu ^{-1} \lVert  \mathcal{N}^3_0 \rVert_{L^{2}_{t,y}} ^{\frac{1}{2}} \lVert  y \mathcal{N}^3_0 \rVert_{L^2_{t,y}}^{\frac{1}{2}} \\
		 &\leq  108 \mathcal{C}_1 \nu ^{-\frac{1}{3}} \mathcal{E}  \left( \nu ^{-\frac{2}{3}}\lVert  y \partial_x u^{\star}_{\neq} \rVert_{L^{\infty}_t L^2_{x,y}} +\nu ^{-\frac{5}{6}} \lVert  \omega ^{\star}_{\neq} \rVert_{L^{\infty}_t \ell^2_k X_k}\right). 
\end{align*} 
\end{proof}

\subsection{Estimates on \texorpdfstring{\(\partial_y\omega_0\)}{∂yω₀}}\label{subsec:4.Estimates on ∂yω₀}
\begin{lemma}\label{lem:4.Estimate on ∂yω₀}
	Under the bootstrap assumptions for any \( t \in [0, T]\) it holds that
	\[ \lVert  \partial_y \omega _0 \rVert_{L^2_{t,y}} \leq 2 \varepsilon +  16  \mathcal{C}_1 \nu ^{-\frac{1}{2}}  \mathcal{E}   \left(\mathcal{C}_1 \nu ^{-\frac{1}{2}} \mathcal{E} + \nu ^{-\frac{5}{6}} \lVert  \omega ^{\star}_{\neq} \rVert_{L^{\infty}_t \ell^2 X_k} \right).
	\]
\end{lemma}
\begin{proof}
	Taking two derivatives on the equation of \(u^1_0\) in \eqref{eq:1.Forced NS of ω}, we obtain the equation for \(\partial_y \omega _0\)
	\[ \begin{cases}  \partial_t \omega '_0 - \nu \partial_{yy} \omega _0' =\partial_{yyy} H^\mathrm{I,1}_0 + \partial_{yyy} H^\mathrm{I,2}_0  - \partial_{yyy} \mathcal{N}^1_0 - \partial_{yyy} \mathcal{N}^2_0 - \partial_{yyy} \mathcal{N}^3_0   , \\
			\omega'_0|_{t=0} = 0\end{cases}
	\]
	where \( \mathcal{N}^1_0 := (u^2_{\neq} u^1_{\neq})_0,\) \(\mathcal{N}^2_0 = (u^{\star,2}_{\neq} u^1_{\neq})_0\) and \( \mathcal{N}^3_0 := (u^2_{\neq} u^{\star,1}_{\neq})_0\).

	Then \eqref{eq:A.FHE L²L²} implies
\begin{align*}
		 \lVert  \partial_y \omega _0 \rVert_{L^2_{t,y}}  &\leq \nu^{-\frac{1}{2}} \lVert  \partial_{yy} H^\mathrm{I,1}_0 \rVert_{L^1_t L^2_y} + \nu^{-1} \lVert  \partial_y H^\mathrm{I,2}_0 \rVert_{L^2_{t,y}} +  \nu ^{-1} \lVert  \partial_y \mathcal{N}^1_0 \rVert_{L^2_{t,y}} + \nu ^{-1} \lVert  \partial_y \mathcal{N}^2_0  +  \partial_y \mathcal{N}^3_0 \rVert_{L^2_{t,y}} \\
		 & = : \mathrm{H}_1 + \mathrm{H}_2 +  \mathrm{I}_1 + \mathrm{I}_2 .
\end{align*} 
For the forcing terms, we have from Assumption \eqref{eq:Smallness of H^10, H^2_0} that 
\[  \mathrm{H}_1 + \mathrm{H}_2 \leq    \nu^{-\frac{1}{2}} \lVert  \partial_{yy} H^\mathrm{I,1}_0 \rVert_{L^1_t L^2_y} + \nu^{-1} \lVert  \partial_y H^\mathrm{I,2}_0 \rVert_{L^2_{t,y}}  \leq  \varepsilon \nu ^{-\frac{1}{2} + 1 - \frac{1}{2}} + \varepsilon \nu^{-1 + \frac{4}{3} - \frac{1}{3}}\leq  2 \varepsilon. 
\] 

	We will use the following identity to absorb the derivative inside the nonlinearities:
	\[  \partial_y (v^2_{\neq} f_{\neq})_0 = (v^2_{\neq} \partial_y f_{\neq})_0 + (\partial_y v^2_{\neq} f_{\neq})_0 = (v_{\neq} \cdot \nabla f_{\neq})_0
	\]
	for a scalar \(f\) and \(v\) satisfying \( \partial_x v^1 = - \partial_y v^2\). Using this and \eqref{eq:4.Bootstrap ID ∂ₓu²L²ₓL∞y} and \eqref{eq:4.Bootstrap ED ωL²xy}
	\[ 	\lVert  \partial_y \mathcal{N}^1_0 \rVert_{L^2_{t,y}} = \lVert  (u^2_{\neq} \omega_{\neq})_0 \rVert_{L^2_{t,y}}\leq  \lVert  u^2_{\neq} \rVert_{L^2_{t,x} L^{\infty}_y} \lVert  \omega_{\neq} \rVert_{L^{\infty}_t L^2_{x,y}} \leq 16  \mathcal{C}_1^2  \mathcal{E}^2. 
	\] 
	Similarly, using 
	\[  \partial_y (\mathcal{N}^2_0 + \mathcal{N}^3_0)  = (u^{\star,2}_{\neq} \omega_{\neq} + u^2_{\neq} \omega^{\star}_{\neq})_0  
	\] 
	we obtain
	\begin{align*} 
		\lVert  \partial_y \mathcal{N}^2_0  + \partial_y \mathcal{N}^3_0\rVert_{L^2_{t,y}} &   \leq  \lVert  u^{\star,2}_{\neq} \rVert_{L^{\infty}_t L^2_x L^{\infty}_y} \lVert  \omega_{\neq} \rVert_{L^2_{t,x,y}} +  \lVert  u^2_{\neq} \rVert_{L^2_{t,x} L^{\infty}_y} \lVert  \omega ^{\star}_{\neq} \rVert_{L^{\infty}_t L^2_{x,y}} \\
		&\leq 8 \mathcal{C}_1 \nu ^{-\frac{1}{3}} \lVert  \omega ^{\star}_{\neq} \rVert_{L^{\infty}_t \ell^2 X_k} \mathcal{E} +  4 \mathcal{C}_1 \nu ^{-\frac{1}{3}} \lVert  \omega ^{\star}_{\neq} \rVert_{L^{\infty}_t \ell^2 X_k} \mathcal{E}. 
	\end{align*}
\end{proof}
\subsection{Estimate on Nonlinearities}\label{subsec:4.Estimate on Nonlinearities}
\begin{lemma}\label{lem:4.Estimate on Nonlinearities}
	There exists a universal constant \(C \geq 1\) such that
	\begin{equation}\label{eq:4.Bootstrap of L1t terms}
		\lVert  \mathcal{N}_1 + \mathcal{R}_1 + F^1_{\neq}  \rVert_{L^1[0,T] H^{\log}_x L^2_y}  \leq  C  \mathcal{C}_1^2 \nu ^{-\frac{1}{2}} \mathcal{E}^2  +(1 + C \mathcal{C}_1^2 \varepsilon) \mathcal{E} ,
	\end{equation}
	\begin{equation}\label{eq:4.Bootstrap of L2t terms}
			\lVert \partial_t \omega ^{\star}_{\neq} + F^2_{\neq} +   \mathcal{N}_2 + \mathcal{N}_3 + \mathcal{T}_1+  \lvert  \partial_x \rvert^{-\frac{1}{3}}\mathcal{T}_2 +    \mathcal{R}_3 \rVert_{L^2[0,T] H^{\log}_x L^2_y} \leq C(  C_2  \mathcal{C}_1  \varepsilon + \mathcal{C}_1^2 \nu ^{-\frac{1}{2}} \mathcal{E}) \nu ^{\frac{1}{6}} \mathcal{E} + 2 \nu ^{\frac{1}{6}} \mathcal{E}, 
	\end{equation} 
	\begin{equation}\label{eq:4.Bootstrap of L2t R2 and R4}
		\lVert     \mathcal{R}_2  + \mathcal{R}_4  \rVert_{L^2[0,T] H^{\log}_x L^2_y} \leq C C_2 \mathcal{C}_1 \varepsilon \mathcal{E}, 
	\end{equation}
	\begin{equation}\label{eq:4.Bootstrap of T2 and R5}
		 \lVert  \nabla (\mathcal{R}_5 + F^3_{\neq})\rVert_{L^2_t H^{\log}_x L^2_y}  \leq C \mathcal{C}_1 \varepsilon \mathcal{E} + \mathcal{E}. 
	\end{equation}
\end{lemma}
\begin{proof}
	The proof of \(\lVert \mathcal{N}_1 \rVert_{L^1_t H^{\log}_x L^2_y}\) is similar to Lemma 3.3 in \cite{MZ20}. We split 
	\begin{align*}
		\mathcal{N}_1 &= (T^{\star}_{\partial_x \omega_{\neq}} u^1_{\neq})_{\neq} + (u^2_{\neq} \partial_y \omega_{\neq})_{\neq} \\
		&=  (T^{\star}_{\partial_x \omega_{\neq}} u^1_{\neq})_{\neq} + (T _{u^2_{\neq}} \partial_y \omega_{\neq} )_{\neq} + ( T^{\star}_{\partial_y \omega_{\neq}} u^2_{\neq})_{\neq} = : \mathcal{N}_{1,1} + \mathcal{N}_{1,2} + \mathcal{N}_{1,3}. 
	\end{align*} 
	For \( \mathcal{N}_{1,1}\), we use the bootstrap assumptions \eqref{eq:4.Bootstrap ID ∂ₓuL²L²} and \eqref{eq:4.Bootstrap ED ωL²L∞} to get 
	\[  \lVert  \mathcal{N}_{1,1} \rVert_{L^1_t H^{\log}_x L^2_y} \leq \lVert  \partial_x u^1_{\neq} \rVert_{L^2_t H^{\log}_x L^2_y} \lVert  \omega_{\neq} \rVert_{L^2_t L^{\infty}_{x,y}} \lesssim   \nu ^{-\frac{1}{2}} \mathcal{C}_1^2  \mathcal{E}^2 . 
	\] 
	For \( \mathcal{N}_{1,2}\), we use the \eqref{eq:4.Bootstrap ID u²L∞xy} and \eqref{eq:4.Bootstrap ED ∇ωL²xy} to get 
	\[  \lVert  \mathcal{N}_{1,2} \rVert_{L^1_t H^{\log}_x L^2_y}  \lesssim \lVert  u^2_{\neq} \rVert_{L^2_t L^{\infty}_{x,y}} \lVert  \nabla \omega_{\neq} \rVert_{L^2_t H^{\log}_x L^2_y} \lesssim  \nu ^{-\frac{1}{2}} \mathcal{C}_1^2 \mathcal{E}^2 . 
	\] 
	For \( \mathcal{N}_{1,3}\), we use the bootstrap assumptions \eqref{eq:4.Bootstrap ID ∂ₓu²L²ₓL∞y} and \eqref{eq:4.Bootstrap ED ∇ωL²xy} to get 
	\[  \lVert  \mathcal{N}_{1,3} \rVert_{L^1_t H^{\log}_x L^2_y}  \lesssim  \lVert   \lvert \partial_x \rvert^{\frac{1}{2}} u^2_{\neq} \rVert_{L^2_t H^{\log}_x L^{\infty}_y} \lVert  \nabla \omega_{\neq} \rVert_{L^2_t L^2_{x,y}} \lesssim  \nu ^{-\frac{1}{2}} \mathcal{C}_1^2 \mathcal{E}^2. 
	\]

	For \(\mathcal{R}_1 = u^2_{\neq} \partial_y \omega _0 \), we use the bootstrap assumption \eqref{eq:4.Bootstrap UB ω₀} and \eqref{eq:4.Bootstrap ID ∂ₓu²L²ₓL∞y} to write
	\begin{align*}
		\lVert  \mathcal{R}_1 \rVert_{L^1_tH^{\log}_x L^2_y} & \leq   \lVert  u^2_{\neq} \rVert_{L^2_t H^{\log}_x L^{\infty}_y} \lVert  \partial_y \omega _0 \rVert_{L^2_{t,y}} \leq 16 \mathcal{C}_1 ^2  \varepsilon \mathcal{E}. 
	\end{align*}
	Combining the above estimates we obtain \eqref{eq:4.Bootstrap of L1t terms}. 

	For \(\mathcal{N}_2 = (u^{\star}_{\neq} \cdot \nabla \omega_{\neq})_{\neq}\), we use the Bony decomposition in the horizontal variable (see \cite{MZ20} for more details) and Sobolev Embedding \(\lVert f_{\neq} \rVert_{L^{\infty}_{x,y}} \leq  \sqrt{2} \lVert  \nabla f \rVert_{H^{\log}_x L^2_y}\) and \eqref{eq:3.Def of l2Xk} to get 
	\begin{align*}
		\lVert  \mathcal{N}_2  \rVert_{L^2_t H^{\log}_x L^2_y} & \leq \lVert  \partial_x u^{\star,1}_{\neq} \rVert_{L^{\infty}_t H^{\log}_x L^2_y} \lVert  \omega_{\neq} \rVert_{L^2_t L^{\infty}_{x,y}} + \lVert  u^{\star,1}_{\neq} \rVert_{L^{\infty}_{t,x,y}} \lVert  \partial_x \omega_{\neq} \rVert_{L^2_tH^{\log}_x L^2_y}                                                            \\
		                                                       & \qquad\qquad + \lVert  u^{\star,2}_{\neq} \rVert_{L^{\infty}_{t,x,y}} \lVert  \partial_y \omega_{\neq} \rVert_{L^2_tH^{\log}_x L^2_y} + \lVert   \lvert \partial_x \rvert^{\frac{1}{2}} u^{\star,2}_{\neq} \rVert_{L^{\infty}_t H^{\log}_x L^{\infty}_y} \lVert  \partial_y \omega_{\neq} \rVert_{L^2_{t,x,y}}              \\
		                                                       & \leq 2 \lVert  \partial_x u^{\star,1}_{\neq} \rVert_{L^{\infty}_t H^{\log}_x L^2_y} \lVert  \nabla \omega_{\neq} \rVert_{L^2_t H^{\log}_x L^2_y} + 2 \lVert   \lvert \partial_x \rvert^{\frac{3}{2}} u^{\star}_{\neq} \rVert_{L^{\infty}_t H^{\log}_x L^2_y} \lVert  \nabla \omega_{\neq} \rVert_{L^2_t H^{\log}_x L^2_y} \\
		                                                       & \leq  4\nu ^{-\frac{1}{6}}\lVert   \lvert \partial_x \rvert^{\frac{2}{3}} \omega^{\star}_{\neq} \rVert_{L^{\infty}_t \ell^2 X_k} \lVert  \nabla \omega_{\neq} \rVert_{L^2_t H^{\log}_x L^2_y}
	\end{align*}
	Via the same argument, we get
	\begin{align*}
		\lVert  \mathcal{N}_3 \rVert_{L^2_t H^{\log}_x L^2_y} & \leq 2 \lVert  \partial_x u_{\neq} \rVert_{L^2_t H^{\log}_x L^2_y} \lVert \nabla \omega ^{\star}_{\neq}  \rVert_{L^{\infty}_t H^{\log}_x L^2_y}  + 2\lVert   \lvert \partial_x \rvert^{\frac{1}{2}} u^2_{\neq} \rVert_{L^2_t H^{\log}_x L^{\infty}_y} \lVert  \nabla \omega ^{\star}_{\neq} \rVert_{L^{\infty}_t H^{\log}_x L^2_y} \\
		                                                      & \leq 2 \nu ^{-\frac{2}{3}} \lVert   \lvert \partial_x \rvert^{\frac{2}{3}}\omega ^{\star}_{\neq} \rVert_{L^{\infty}_t \ell^2 X_k} \left(\lVert  \partial_x u_{\neq} \rVert_{L^2_t H^{\log}_x L^2_y}  +\lVert   \lvert \partial_x \rvert^{\frac{1}{2}} u^2_{\neq} \rVert_{L^2_t H^{\log}_x L^{\infty}_y}  \right).
	\end{align*}
	Then using the bootstrap assumption \eqref{eq:4.Bootstrap ED ∇ωL²xy}, \eqref{eq:4.Bootstrap ID ∂ₓuL²L²}, \eqref{eq:4.Bootstrap ID ∂ₓu²L²ₓL∞y} and the size result on \(\omega ^{\star}\) in Proposition \ref{prop:3.Existence of Quasi-stationary State} with the size assumption on \(F^{\star}_{\neq}\) \eqref{eq:1.Ass:Smallness of F≠} to obtain
	\[ \lVert  \mathcal{N}_2 + \mathcal{N}_3 \rVert_{L^2_t H^{\log}_x L^2_y} \leq  32 C_2 \mathcal{C}_1  \varepsilon\nu ^{\frac{1}{6}} \mathcal{E}.
	\]
	For the transport term \( \mathcal{T}_1  = u^1_0 \partial_x \omega_{\neq}\) we use the bootstrap assumptions \eqref{eq:4.Bootstrap UB u10} and \eqref{eq:4.Bootstrap ED ∇ωL²xy} to obtain 
	\[  \lVert  \mathcal{T}_1 \rVert_{L^2_t H^{\log}_x L^2_y} \leq   \lVert  u^1_0 \rVert_{L^{\infty}_{t}L^{\infty}_y} \lVert  \nabla \omega_{\neq} \rVert_{L^2_t H^{\log}_x L^2_y} \leq  16 \mathcal{C}_1^2 \varepsilon \nu ^{\frac{1}{6}} \mathcal{E}. 
	\] 

	For \(\mathcal{R}_2 = u^{\star,2}_{\neq} \partial_y \omega _0\) we use the bootstrap assumptions \eqref{eq:4.Bootstrap UB ω₀} and the size result on \(\omega ^{\star}\) in Proposition \ref{prop:3.Existence of Quasi-stationary State} to obtain
	\[ \lVert  \mathcal{R}_2 \rVert_{L^2_t H^{\log}_x L^2_y} \leq  \lVert  u^{\star,2}_{\neq} \rVert_{L^{\infty}_t H^{\log}_x L^{\infty}_y} \lVert  \partial_{y} \omega _0 \rVert_{L^2_{t,y}}  \leq C_2 \lVert  F^{\star}_{\neq} \rVert_{L^{\infty}_t H^1_{x,y}} \lVert  \partial_y \omega _0 \rVert_{L^2_{t,y}} \leq 4 \mathcal{C}_1 C_2 \varepsilon \nu ^{\frac{1}{6}} \mathcal{E}. 
	\]
	and for \(\mathcal{R}_3 = u^2_{\neq} (\partial_y \omega ^{\star}_{0} - e^{ \nu t \partial_{yy}} \tilde{u}_{\mathrm{in},0}'')\), we use the estimate on \( \partial_y \omega ^{\star}_{0} - e^{ \nu t \partial_{yy}} \tilde{u}_{\mathrm{in},0}''\) in Proposition \ref{prop:3.Existence of Quasi-stationary State} and bootstrap assumption \eqref{eq:4.Bootstrap ID ∂ₓu²L²ₓL∞y} to get
	\[  \lVert  \mathcal{R}_3  \rVert_{L^2_t H^{\log}_x L^2_y} \leq \lVert  u^2_{\neq} \rVert_{L^2_t H^{\log}_x L^{\infty}_y} \lVert   \partial_y \omega ^{\star}_{0} - e^{ \nu t \partial_{yy}} \tilde{u}_{\mathrm{in},0}'' \rVert_{L^{\infty}_t L^2_y}  \leq  4 C_ 2  \mathcal{C}_1 \varepsilon \nu ^{\frac{1}{6}}  \mathcal{E}.
	\]
	and for \(\mathcal{R}_4  = u^1_0 \partial_x \omega ^{\star}_{\neq}\) we use the bootstrap on \(u^1_0\) \eqref{eq:4.Bootstrap L2 u10} and the size result on \(\omega ^{\star}\) in Proposition \ref{prop:3.Existence of Quasi-stationary State} with the size assumption on \(F^{\star}_{\neq}\) \eqref{eq:1.Ass:Smallness of F≠} to obtain
	\begin{align*}
		\lVert  \mathcal{R}_4  \rVert_{L^2_t H^{\log}_x L^2_y} & \leq \lVert  u^1_0 \rVert_{L^2_t L^{\infty}_y} \lVert  \partial_x \omega ^{\star} \rVert_{L^{\infty}_t H^{\log}_x L^2_y} \leq 4 \mathcal{C}_1 C_2  \varepsilon \nu ^{\frac{1}{6}}  \nu^{-\frac{1}{6}} \lVert  F^{\star}_{\neq} \rVert_{L^{\infty}_t H^1_{x,y}} \leq 4 \mathcal{C}_1 C_2  \varepsilon \nu ^{\frac{1}{6}} \mathcal{E}. 
	\end{align*}

	Let us now estimate \( \mathcal{T}_2 = T_{u^1_{\neq}} \partial_x \omega_{\neq} \) and \(\mathcal{R}_5 = u^2_{\neq} e^{ \nu t \partial_{yy}} \tilde{u}_{\mathrm{in},0}''\) which uses some structure on these terms. 
	For \(\mathcal{T}_2  = T_{u^1_{\neq}} \partial_x \omega_{\neq} \), since \( u^1_{\neq}\) is in low-frequency, we have 
	\[  \lVert  \lvert  \partial_x \rvert^{-\frac{1}{3}} \mathcal{T}_2  \rVert_{L^2_t H^{\log}_x L^2_y}  \lesssim  \lVert  u^1_{\neq} \rVert_{L^{\infty}_{t,x,y}} \lVert   \lvert \partial_x \rvert^{-\frac{1}{3}} \partial_x \omega_{\neq} \rVert_{L^2_t H^{\log}_x L^2_y} \lesssim  \lVert  u^1_{\neq} \rVert_{L^{\infty}_{t,x,y}} \lVert   \lvert \partial_x \rvert^{\frac{2}{3}} \omega_{\neq}	 \rVert_{L^2_t H^{\log}_x L^2_y}. 
	\] 
	Now note that from \eqref{eq:4.Bootstrap ED ωL²xy} and \eqref{eq:4.Bootstrap ED ∇ωL²xy} we have 
	\[ \lVert   \lvert \partial_x \rvert^{\frac{2}{3}} \omega_{\neq} \rVert_{L^2_t H^{\log}_x L^2_y} \leq  \lVert   \lvert \partial_x \rvert^{\frac{1}{3}} \omega_{\neq} \rVert_{L^2_t H^{\log}_x L^2_y}^{\frac{1}{2}} \lVert  \partial_x \omega_{\neq} \rVert_{L^2_t H^{\log}_x L^2_y}^{\frac{1}{2}} \leq    4 \mathcal{C}_1   \nu^{-\frac{1}{3}} \mathcal{E}. 
	\] 
	Plugging this in the estimate for \( \mathcal{T}_2\) gives along with the bootstrap assumption \eqref{eq:4.Bootstrap UB u1≠} 
	\[  \lVert   \lvert \partial_x \rvert^{-\frac{1}{3}} \mathcal{T}_2	 \rVert_{L^2_t H^{\log}_x L^2_y}  \lesssim  16 \mathcal{C}_1 ^2 \nu^{-\frac{1}{3}} \mathcal{E}^2. 
	\] 

	For \( \mathcal{R}_5 = u^2_{\neq} e^{ \nu t \partial_{yy}} \tilde{u}_{\mathrm{in},0}''\) we use the divergence-free property to get 
\begin{align*}
		  \lVert  \nabla \mathcal{R}_5 \rVert_{L^2_t H^{\log}_x L^2_y}  &\leq \lVert  \nabla u^2_{\neq} \rVert_{L^2_t H^{\log}_x L^2_y} \lVert  e^{ \nu t \partial_{yy}} \tilde{u}_{\mathrm{in},0}'' \rVert_{L^{\infty}_{t,y}}  + \lVert  u^2_{\neq} \rVert_{L^2_t H^{\log}_x L^{\infty}_y} \lVert  e^{ \nu t \partial_{yy}} \tilde{u}_{\mathrm{in},0}''' \rVert_{L^{\infty}_{t} L^2_y} \\
		  &\leq \lVert  \partial_x u_{\neq} \rVert_{L^2_t H^{\log}_x L^2_y} \lVert  \tilde{u}_{\mathrm{in},0} \rVert_{H^3} + \lVert u^2_{\neq}  \rVert_{L^2_t H^{\log}_x L^{\infty}_y} \lVert  \tilde{u}_{\mathrm{in},0} \rVert_{H^3} . 
\end{align*} 
	Then the bootstrap assumptions \eqref{eq:4.Bootstrap ID ∂ₓuL²L²} and \eqref{eq:4.Bootstrap ID ∂ₓu²L²ₓL∞y} along with the smallness Assumption \ref{eq:1.Ass:Smallness of ω̃in} gives us 
	\[  \lVert  \nabla \mathcal{R}_5 \rVert_{L^2_t H^{\log}_x L^2_y}  \leq 8 \mathcal{C}_1 \varepsilon \mathcal{E}. 
	\] 

	Finally, the estimate for \( \partial_t \omega ^{\star}_{\neq}\) follows directly from the definition of \(\ell^2_k X_k\) norm \eqref{eq:3.Def of l2Xk} and \eqref{eq:2.Definition of Xk} as 
	\[  \lVert  \partial_t \omega ^{\star}_{\neq} \rVert_{L^2_t H^{\log}_x L^2_y}  \leq  \nu^{-\frac{1}{3}} \lVert  \partial_t \omega ^{\star}_{\neq} \rVert_{L^2_t \ell^2_k X_k} \leq \nu ^{\frac{1}{6}} \mathcal{E}
 	\] 
	and similarly for the external forcings terms \( F^1_{\neq} , F^2_{\neq}\) and \(F^3_{\neq}\). 
\end{proof}

\subsection{Closure of bootstrap}\label{subsec:4.Closure of bootstrap}
Given the above lemmas, we are now in position to prove Proposition \ref{prop:4.Weak Enhanced Dissipation and Inviscid Damping}. 
\begin{proof}[Proof of Proposition \ref{prop:4.Weak Enhanced Dissipation and Inviscid Damping}]
	Using Lemma \ref{lem:4.Estimate on u10} and \eqref{eq:3.Main.Main.RTE Estimate on ω*} we get 
\begin{align*}
		  \lVert  u^1_0 \rVert_{L^{\infty}[0,T] L^{\infty}_y}  &\leq 32 \mathcal{C}_1  \nu ^{\frac{1}{6}} \mathcal{E}\left( \mathcal{C}_1 \nu ^{-\frac{1}{2}}\mathcal{E} + \nu ^{-\frac{2}{3}} \lVert  y \partial_x  u^{\star}_{\neq}  \rVert_{L^{\infty}_t L^2_{x,y}} +   \nu ^{-\frac{5}{6}}\lVert  \omega ^{\star} \rVert_{L^{\infty}_t \ell^2_k X_k}\right) + 2 \varepsilon \nu ^{\frac{2}{3}} \\
		  &\leq 32 \mathcal{C}_1 \nu ^{\frac{1}{6}} \mathcal{E}\left( \mathcal{C}_1 \nu ^{-\frac{1}{2}} \mathcal{E} + 2 C_2 \nu ^{-\frac{2}{3}} \lVert  F^{\star}_{\neq} \rVert_{L^{\infty}_t H^1_{x,y}}\right) + 2 \varepsilon \nu ^{\frac{2}{3}}
\end{align*} 
and similarly we have 
\[  \lVert  u^1_0 \rVert_{L^2[0,T] L^{\infty}_y} \leq 100\mathcal{C}_1 \nu ^{-\frac{1}{3}} \mathcal{E}  \left(\mathcal{C}_1  \nu^{-\frac{1}{2}}\mathcal{E} +2 C_2 \nu ^{-\frac{2}{3}} \lVert  F^{\star}_{\neq} \rVert_{L^{\infty}_t H^1_{x,y}}\right) + 2 \varepsilon \nu ^{\frac{1}{6}}. 
\] 
For \( \partial_y \omega _0\) we use Lemma \ref{lem:4.Estimate on ∂yω₀} and \eqref{eq:3.Main.Main.RTE Estimate on ω*} we get 
\begin{align*}
	  \lVert  \partial_y \omega _0 \rVert_{L^2[0,T] L^2_y}  &\leq 16  \mathcal{C}_1 \nu ^{-\frac{1}{2}}  \mathcal{E}   \left(\mathcal{C}_1 \nu ^{-\frac{1}{2}} \mathcal{E} + \nu ^{-\frac{5}{6}} \lVert  \omega ^{\star}_{\neq} \rVert_{L^{\infty}_t \ell^2 X_k} \right) + 2 \varepsilon \\
	    &\leq 16  \mathcal{C}_1 \nu ^{-\frac{1}{2}}  \mathcal{E}   \left(\mathcal{C}_1 \nu ^{-\frac{1}{2}} \mathcal{E} +   C_2 \nu ^{-\frac{2}{3}} \lVert  F^{\star}_{\neq} \rVert_{L^{\infty}_t H^1_{x,y}}\right) + 2 \varepsilon .
\end{align*} 

Let us move onto closing the bootstraps for the non-zero modes. To do that, we first verify the a priori assumptions needed for the estimates of the semigroup \( S(t,s)\). 

From the assumptions on \( H^{\star}_0\) \eqref{eq:1.Ass:Smallness of H*0} we get 
\[  \lVert  H^{\star}_0 \rVert_{L^{\infty}_t L^2_y} + \nu ^{-\frac{1}{6}}  \sum_{n = 1}^3 \lVert  (\nu ^{\frac{1}{3}}\partial_y )^n H^{\star}_0 \rVert_{L^{\infty}_t L^2_y} \leq \varepsilon \nu ^{\frac{4}{3}} . 
\] 
Similarly using the estimates on \( u^{\star}_{\neq}\) from \eqref{eq:3.Main.Main.RTE Estimate on ω*} and smallness of \(F_{\neq}\) \eqref{eq:1.Ass:Smallness of F≠}, we get 
\[  \lVert  (u^{\star,2}_{\neq} u^{\star,1}_{\neq})_0 \rVert_{L^{\infty}_t L^2_y} +  \nu ^{-\frac{1}{6}}  \sum_{n = 1}^3 \lVert  (\nu ^{\frac{1}{3}}\partial_y )^n (u^{\star,2}_{\neq} u^{\star,1}_{\neq})_0  \rVert_{L^{\infty}_t L^2_y} \leq C_2^2  \varepsilon ^2 \nu ^{\frac{4}{3}} . 
\] 
For \(\varepsilon\) small enough, we have Assumption \eqref{ass:D.Ass for G} for \( \mathbb{H}^{\infty}: = H^{\star}_0 - (u^{\star,2}_{\neq} u^{\star,1}_{\neq})_0\). 
Assumption \ref{ass:D.Ass for V_in} is obtained from \eqref{eq:1.Ass:Smallness of ω̃in} as \( V_{\mathrm{in}} = y + \tilde{u}_{\mathrm{in},0}\) and 
\[  \lVert  V_{\mathrm{in}}' - 1 \rVert_{W^{2,\infty}_y}  \leq \lVert  \tilde{u}_{\mathrm{in},0} \rVert_{H^4} \leq \varepsilon . 
\] 

\medskip 

We can now apply Proposition \ref{prop:D.Semigroup Estimates} with \(c_0 =0\).  
Then Lemma \ref{lem:4.Estimate on Nonlinearities} implies 
\begin{align*}
	  \lVert  \mathbb{F}^1 \rVert_{L^1[0,T] H^{\log}_x L^2_y} &\leq C \mathcal{C}_1^2 \nu^{-\frac{1}{2}} \mathcal{E}^2 + \mathcal{E}  , \\
	  \lVert  \lvert \partial_x \rvert^{-\frac{1}{3}} \mathbb{F}^2 \rVert_{L^2[0,T]H^{\log}_x L^2_y} &\leq C \mathcal{C}_1 ( C_2 \varepsilon  + \mathcal{C}_1 \nu^{-\frac{1}{2}} \mathcal{E}) \nu ^{\frac{1}{6}} \mathcal{E} + 2\nu ^{\frac{1}{6}} \mathcal{E}  ,   \\
	  \lVert  \nabla (\mathcal{R}_5 + F^3_{\neq}) \rVert_{L^2_t H^{\log}_x L^2_y} &\leq \mathcal{E}(1 + C \mathcal{C}_1 \varepsilon). 
\end{align*}  
So from Proposition \ref{prop:D.Semigroup Estimates}, we get 
\begin{align*}
	\lVert  \omega_{\neq} \rVert_{L^{\infty}[0,T]H^{\log}_x L^2_y} & \lesssim  \lVert  \omega _{\mathrm{in},\neq} \rVert_{H^{\log}_x L^2_y} + \lVert  \mathbb{F}^1 \rVert_{L^1[0,T] H^{\log}_x L^2_y} +   \nu ^{-\frac{1}{6}} \lVert  \lvert  \partial_x \rvert^{-\frac{1}{3}}\mathbb{F}^2 \rVert_{L^2[0,T] H^{\log}_x L^2_y} + \lVert  \nabla \mathbb{F}^3 \rVert_{L^2_t H^{\log}_x L^2_y} \\
	&\leq  C \mathcal{E} +  C \mathcal{C}_1^2 \nu^{-\frac{1}{2}} \mathcal{E}^2 + \mathcal{E}  +  C \mathcal{C}_1 ( C_2 \varepsilon  + \mathcal{C}_1 \nu^{-\frac{1}{2}} \mathcal{E})   \mathcal{E}  +   2 \mathcal{E} +  \mathcal{E}(1 + C \mathcal{C}_1 \varepsilon). 
\end{align*} 
By using similar arguments we deduce that 
\begin{align*}
	\nu ^{\frac{1}{6}} \lVert  \lvert \partial_x \rvert^{\frac{1}{3}} \omega_{\neq} \rVert_{L^2[0,T] H^{\log}_x L^2_y} &+ \nu ^{\frac{1}{2}} \lVert  \nabla \omega_{\neq} \rVert_{L^2[0,T] H^{\log}_x L^2_y} + \nu ^{\frac{1}{2}} \lVert  \omega_{\neq} \rVert_{L^2[0,T]L^{\infty}_{x,y} } + \lVert  u^2_{\neq} \rVert_{L^2[0,T] L^{\infty}_{x,y}} \\
	&+ \lVert   \lvert \partial_x \rvert^{\frac{1}{2}}u^2_{\neq} \rVert_{L^2[0,T] H^{\log}_x L^{\infty}_y} + \lVert  \partial_x u_{\neq} \rVert_{L^2[0,T] H^{\log}_x L^2_y} + \lVert  u^1_{\neq} \rVert_{L^{\infty}[0,T] L^{\infty}_{x,y}} \\
	&\leq C \mathcal{E} +  C \mathcal{C}_1^2 \nu^{-\frac{1}{2}} \mathcal{E} ^2 +   C \mathcal{C}_1  C_2 \varepsilon     \mathcal{E} +  C \mathcal{C}_1 \varepsilon\mathcal{E} . 
\end{align*} 
Taking \( \mathcal{C}_1 \geq 2 C \) and \( \varepsilon\) small enough completes the proof of Proposition \ref{prop:4.Weak Enhanced Dissipation and Inviscid Damping}. 
\end{proof}  

\appendix
\renewcommand{\thesection}{\Alph{section}}

\section{Forced Heat Equation Estimates.}\label{sec:A.Forced Heat Equation Estimates}
\begin{lemma}\label{lem:A.FHE estimate for u}
	Let \(f\) be measurable and \(u\) be a solution to the forced heat equation
	\[ \begin{cases} \partial_t u - \nu u'' = f' , \\
			u|_{t =0} = u_{\mathrm{in}}.\end{cases}
	\]

	If \(u_{\mathrm{in}}  =0 \) then
	\begin{equation}\label{eq:A.FHE L²L∞ u}
		\lVert  u \rVert_{L^2_t L^{\infty}_y} \leq \min\left\{ 3  \nu ^{-\frac{3}{4}}\lVert  f \rVert_{L^{\frac{4}{3}}_t L^2_y}\,,\,  6\nu ^{-1} \lVert  f \rVert_{L^2_{t,y}}^{\frac{1}{2}} \lVert  y f \rVert_{L^2_{t,y}}^{\frac{1}{2}}\,,\, \nu^{-\frac{1}{2}} \lVert  f \rVert_{L^1_t L^2_y}^{\frac{1}{2}} \lVert  f' \rVert_{L^1_t L^2_y}^{\frac{1}{2}} \right\}
	\end{equation}

	If \(u_{\mathrm{in}} \in L^{\infty}_y\) then \( u\) satisfies
	\begin{equation}\label{eq:A.FHE L∞L∞ u}
		\lVert  u \rVert_{L^{\infty}_{t,y}} \leq \lVert  u_{\mathrm{in}} \rVert_{L^{\infty}_y} +   \min\left\{4\nu ^{-1} \lVert  f \rVert_{L^{\infty}_t L^2_y}^{\frac{1}{2}} \lVert  yf \rVert_{L^{\infty}_t L^2_y}^{\frac{1}{2}}  \,,\, \nu^{-\frac{1}{2}} \lVert f \rVert_{L^2_{t,y}}^{\frac{1}{2}} \lVert f' \rVert_{L^2_{t,y}}^{\frac{1}{2}}\,,\,  \lVert  f' \rVert_{L^1_t L^2_y}^{\frac{1}{2}} \lVert  f'' \rVert_{L^1_t L^2_y}^{\frac{1}{2}} \right\}.
	\end{equation}
	If \(u'_{\mathrm{in}} \in H^1\) then \(\partial_t u\) satisfies
	\begin{align}\label{eq:A.FHE L²L∞ ∂ₜu}
		\begin{split}
			\lVert  \partial_t u \rVert_{L^2_t L^{\infty}_y} & \leq \nu ^{\frac{1}{2}} \lVert  u'_{\mathrm{in}} \rVert_{H^1_y} +   \nu ^{-\frac{1}{2}} \lVert  f(0) \rVert_{L^2_y}^{\frac{1}{2}} \lVert  f'(0) \rVert_{L^{2}_y}^{\frac{1}{2}}   + 6 \nu ^{-1} \lVert  \partial_t f  \rVert_{L^2_{t,y}}^{\frac{1}{2}} \lVert  y \partial_t f  \rVert_{L^2_{t,y}}^{\frac{1}{2}}.
		\end{split}
	\end{align}
\end{lemma}
\begin{proof}
	\textup{\textbf{Case 1: \eqref{eq:A.FHE L²L∞ u}}}

	The Duhamel formulation for \(u\) is given as 
	\begin{equation}\label{eq:A.Duhamel for u}
		u(t,x) =e^{ \nu t \partial_{yy}} u_{\mathrm{in}} +  \int_{0}^t (e^{ \nu s \partial_{yy}} f'(t -s))(x) \mathrm{\,d} s
	\end{equation}
	where the heat operator is defined as 
	\[   (e^{ \nu t \partial_{yy}} g)(x)  := \int_{ \mathbb{R}}  \frac{e^{ -\frac{ \lvert x-y \rvert^2}{4   \nu t}}}{(4 \pi \nu t)^{\frac{1}{2}}} g(y) \mathrm{\,d} y. 
	\]  
	In the derivative case, we can also write 
	\[  ( e^{ \nu t\partial_{yy} }  g')(x) := - \int_{\mathbb{R}}  \frac{(x-y)e^{ -\frac{ \lvert x-y \rvert^2}{4   \nu t}}}{ 4 \sqrt{ \pi }( \nu t)^{\frac{3}{2}}} g(y) \mathrm{\,d} y. 
	\] 

	Let us first prove \eqref{eq:A.FHE L²L∞ u}. Since \( u_{\mathrm{in}}\) is presumed to be \(0\), we neglect the initial data contribution. 
	Then using the heat kernel estimate 
	\[\lVert e^{ \nu s \partial_{yy}} f'(t-s) \rVert_{L^{\infty}_y} \leq (2^7 \pi)^{-\frac{1}{4}} (\nu s)^{-\frac{3}{4}} \lVert  f(t-s) \rVert_{L^2_y} \] 
	and fractional integration, we get
	\begin{equation}\label{eq:A.Inter L2Linf for u}
		\lVert u(t) \rVert_{L^2_t L^{\infty}_y}  \leq (2^7 \pi)^{-\frac{1}{4}}  \left\lVert  \int_{0}^t (\nu s)^{-\frac{3}{4}} \lVert  f(t-s) \rVert_{L^2_y} \mathrm{\,d} s \right\rVert_{L^2_t} \leq  3 \nu^{-\frac{3}{4}} \lVert  f \rVert_{L^{\frac{4}{3}}_t L^2_y}.
	\end{equation}

	We can also put the derivative on the heat kernel. In this case, the Duhamel formulation of \(u\) is given as
	\[ u(t) = \int_{0}^t \partial_y e^{\nu s \partial_{yy}} f(t - s) \mathrm{\,d} s.
	\]
	We now write the derivative heat kernel on the physical side and interchange integrals to get a convolution in time:
	\[  \lvert u(t,x) \rvert \leq \int_{0}^t \left[\frac{ \lvert y \rvert e^{ -\frac{y^2}{4\nu s}}}{4 \sqrt{ \pi}(\nu s)^{\frac{3}{2}}}  \star_y  \lvert f(t - s,y) \rvert\right](x) \mathrm{\,d} s \leq \int_{\mathbb{R}} \left[\frac{ \lvert x -y \rvert e^{ - \frac{ \lvert x-y \rvert^2}{4\nu s}}}{4 \sqrt{ \pi}(\nu s)^{\frac{3}{2}}}  \star_s  \lvert f(s , y) \rvert\right](t) \mathrm{\,d} y.
	\]
	Let \( H(s)  =  \frac{1}{4 \sqrt{ \pi}\nu} s^{-\frac{3}{2}} e^{ - \frac{1}{4s}} \mathbf{1}_{s \geq  0 } \). Then the approximate identity \( H_\varepsilon(s) := \varepsilon ^{-1} H(\varepsilon ^{-1} s)\) associated with \(H(s)\) exactly reproduces the derivative heat-kernel:
	\[ H_{\nu ^{-1}  \lvert x -y \rvert^2}(s)   =  \frac{\nu ^{-1}/ (4 \sqrt{\pi})}{\nu ^{-1}  \lvert x-y \rvert^2} \left(\frac{s}{\nu ^{-1}  \lvert x-y \rvert^2}\right)^{-\frac{3}{2}} e^{ - \frac{ \lvert x-y \rvert^2}{4\nu s}} = \frac{ \lvert x-y \rvert}{4 \sqrt{ \pi}(\nu s)^{\frac{3}{2}}} e^{-\frac{ \lvert x-y \rvert^2}{4\nu s}}.
	\]
	Since \(H(s)\) is majorised by  \(\mathcal{H}(s) :=  H( 1 / 6)\mathbf{1}_{ \lvert s \rvert \leq  \frac{1}{6}}  + H( \lvert s \rvert	) \mathbf{1}_{ \lvert s \rvert \geq  \frac{1}{6}} \) which is a positive, radial and non-increasing function so from the theory of approximate identities, we have
	\[ \sup_{y \in \mathbb{R}}\,  \lvert  H_{\nu ^{-1} y^2} \star _s  f  \rvert (t) \leq    \lVert  \mathcal{H}  \rVert_{L^1} Mf(t) \leq  \frac{7}{6} \nu ^{-1} Mf(t).
	\]
	where \(Mf(t)\) is the centered maximal function of \(f\) evaluated at \(t\).
	Using this fact, we can now proceed as follows:
	\begin{align*}
		\lVert u \rVert_{L^2_t L^{\infty}_y} & \leq \left\lVert  \sup_{x \in \mathbb{R}}\, \int_{\mathbb{R}} (H_{\nu ^{-1} (x-y)^2} \star_s  \lvert   f(s , y) \rvert )(t)\mathrm{\,d} y \right\rVert_{L^2_t}  \leq \left\lVert   \int_{\mathbb{R}} \sup_{x \in \mathbb{R}}\, (H_{\nu ^{-1} (x-y)^2} \star_s  \lvert   f(s , y) \rvert )(t)\mathrm{\,d} y \right\rVert_{L^2_t} \\
		                                     & \leq \frac{7}{6} \nu ^{-1} \left\lVert \int_{\mathbb{R}} M(  f(\cdot,y))(t) \mathrm{\,d} y \right\rVert_{L^2_t}   \leq \frac{14}{6} \nu ^{-1} \int_{\mathbb{R}}  \lVert    f \rVert_{L^2_t} \mathrm{\,d} y  \leq \frac{14}{6} \nu ^{-1} \lVert    f \rVert_{L^1_y L^2_t}.
	\end{align*}
	Finally, we use \(\lVert \psi \rVert_{L^1} \leq \sqrt{2\pi } \lVert \psi \rVert_{L^2}^{\frac{1}{2}} \lVert y \psi \rVert_{L^2}^{\frac{1}{2}}\) which implies
	\begin{equation}\label{eq:A.Inter L2Linf for u2}
		\left\lVert \int_{0}^t e^{ \nu s \partial_{yy}}   f'(t - s) \mathrm{\,d}s \right\rVert_{L^2_tL^{\infty}_y} \leq  6  \nu ^{-1} \lVert    f \rVert_{L^2_{t,y}}^{\frac{1}{2}} \lVert  y   f\rVert_{L^2_{t,y}}^{\frac{1}{2}}.
	\end{equation}

	Lastly, we also have from Gagliardo-Nirenberg 
	\begin{equation}\label{eq:A.Inter L2Linf for L1}
		 \lVert  u \rVert_{L^2_t L^{\infty}_y} \leq \lVert \lVert  u \rVert_{L^2_y}^{\frac{1}{2}} \lVert  u' \rVert_{L^2_y}^{\frac{1}{2}} \rVert_{L^2_t} \leq \lVert  u \rVert_{L^2_{t,y}} ^{\frac{1}{2}} \lVert  u'\rVert_{L^2_{t,y}}^{\frac{1}{2}} \leq \nu^{-\frac{1}{2}} \lVert  f \rVert_{L^1_{t}L^2_y}^{\frac{1}{2}} \lVert  f' \rVert_{L^1_t L^2_y}^{\frac{1}{2}}
	\end{equation} 
	where we have used 
	\[  \lVert  u \rVert_{L^2_t L^2_y} = \lVert  \xi e^{ - \nu s \xi ^2} \star_s \hat{f}(s) \rVert_{L^2_t L^2_{\xi}}  \leq \lVert  \xi e^{ - \nu s \xi ^2} \rVert_{L^2_t} \lVert  \hat{f} \rVert_{L^1_{t}L^2_{\xi}} = \frac{1}{\sqrt{ 2 \nu}} \lVert  f \rVert_{L^1_{t}L^2_y}. 
	\] 
	Thus \eqref{eq:A.Inter L2Linf for u}, \eqref{eq:A.Inter L2Linf for u2} and \eqref{eq:A.Inter L2Linf for L1} complete the proof of \eqref{eq:A.FHE L²L∞ u}.

	\medskip 
	\textup{\textbf{Case 2: \eqref{eq:A.FHE L∞L∞ u}}} 

	We now prove \eqref{eq:A.FHE L∞L∞ u}. We first decompose the solution of \eqref{eq:A.Duhamel for u} as
	\[ u = e^{ \nu t \partial_{yy}} u_{\mathrm{in}}+ u_< + u_> = e^{ \nu t \partial_{yy}} u_{\mathrm{in}} + \int_{0}^R \partial_y e^{ \nu s \partial_{yy}}   f(t - s) \mathrm{\,d} s + \int_{R}^t \partial_y e^{ \nu s \partial_{yy}} f(t - s) \mathrm{\,d} s
	\]
	for some \(R\) to be optimised later. For \(u_>\), we use the derivative heat kernel formulation to get 
	\begin{align*}
		u_>(t,x) & =  -\int_{R}^t \int_{\mathbb{R}} \frac{(x-y) e^{-\frac{(x-y)^2}{4\nu s}}}{4 \sqrt{\pi }(\nu s)^{\frac{3}{2}}} f(t-s,y) \mathrm{\,d}y   \mathrm{\,d} s                                                                                                                                                                                            \\
		         & =   - \int_{R}^t \int_{\mathbb{R}}  \frac{(x - y)e^{-\frac{(x-y)^2}{4\nu s}}- x e^{-\frac{x^2}{4\nu s}}}{4 \sqrt{ \pi }(\nu s)^{\frac{3}{2}}}  f(t - s, y) \mathrm{\,d} y \mathrm{\,d} s  - \int_{R}^t \frac{x e^{-\frac{x^2}{4\nu s}}}{4\sqrt{\pi}(\nu s)^{\frac{3}{2}}} \int_{\mathbb{R}} f(t - s, y)  \mathrm{\,d}y \mathrm{\,d} s                         \\
		         & \leq \int_{R}^{\infty} \frac{\lVert \frac{(x - y)e^{ -\frac{(x - y)^2}{4\nu s} } - xe^{-\frac{x^2}{4\nu s}} }{y}\rVert_{L^2_y}}{4 \sqrt{ \pi }(\nu s )^{\frac{3}{2}}}  \lVert  yf(t -s,y) \rVert_{L^2_y} \mathrm{\,d} s +  \lVert f\rVert_{L^{\infty}_t L^1_y} \lVert \frac{x e^{-\frac{x^2}{4\nu s}}}{4 \sqrt{\pi }(\nu s)^{\frac{3}{2}}} \rVert_{L^{1}_s} \\
		         & \leq \lVert  yf \rVert_{L^{\infty}_t L^2_y} \int_{R}^{\infty}   \frac{\int_{0}^1 \lVert (z e^{-\frac{z^2}{4\nu s}})'(x - \theta y) \rVert_{L^2_y} \mathrm{\,d} \theta}{4 \sqrt{ \pi }(\nu s)^{\frac{3}{2}}} \mathrm{\,d} s + \frac{1}{2\nu }\lVert  f \rVert_{L^{\infty}_t L^1_y}                          \\
		         & \leq  \lVert  yf \rVert_{L^{\infty}_t L^2_y} \int_{R}^{\infty} \frac{\sqrt{3} ( 2 \pi  \nu s)^{\frac{1}{4}}\mathrm{d}s}{4 \sqrt{ \pi }(\nu s)^{\frac{3}{2}}}  + \frac{1}{2 \nu} \lVert  f \rVert_{L^{\infty}_t L^1_y} \leq \sqrt{3} (2 \pi^{-1})^{\frac{1}{4}} \nu ^{-\frac{5}{4}} R^{-\frac{1}{4}} \lVert  yf \rVert_{L^{\infty}_t L^2_y} + \frac{1}{2 \nu} \lVert  f \rVert_{L^{\infty}_t L^1_y}.
	\end{align*}
	For \(u_<\), we lose the derivative to gain integrability: 
	\[   u_<(t,x) \leq \int_{0}^R \lVert  e^{ \nu s \partial_{yy}} f'(t - s) \rVert_{L^{\infty}_y} \mathrm{\,d} s \leq  \frac{1}{(2^7 \pi)^{\frac{1}{4}}} \int_{0}^R \frac{1}{(\nu s)^{\frac{3}{4}}} \lVert  f(t - s) \rVert_{L^2_y} \mathrm{\,d} s  \leq (2 \pi^{-1})^{\frac{1}{4}} \nu ^{-\frac{3}{4}}R^{\frac{1}{4}} \lVert  f \rVert_{L^{\infty}_t L^2_y}.
	\]
	Setting \( \nu R = \left(\frac{\lVert  yf \rVert_{L^{\infty}_t L^2_y}}{ \lVert  f \rVert_{L^{\infty}_t L^2_y}} \right)^2\) gives us
	\[ \lVert u_< + u_> \rVert_{L^{\infty}_{t,y}}  \leq  (1 + \sqrt{3}) (2 \pi^{-1} )^{\frac{1}{4}}\nu ^{-1} \lVert  f \rVert_{L^{\infty}_t L^2_y}^{\frac{1}{2}} \lVert  yf \rVert_{L^{\infty}_t L^2_y}^{\frac{1}{2}} + (2 \nu) ^{-1} \lVert  f \rVert_{L^{\infty}_t L^1_y}.
	\]
	Finally using \(\lVert e^{ \nu t \partial_{yy}} u_{\mathrm{in}} \rVert_{L^{\infty}_{t,y}} \leq \lVert  u_{\mathrm{in}} \rVert_{L^{\infty}_y}\) and \( \lVert  f \rVert_{L^1_y} \leq  \sqrt{2 \pi}\lVert  f \rVert_{L^2}^{\frac{1}{2}} \lVert yf \rVert_{L^2}^{\frac{1}{2}}\), we obtain
	\[ \lVert u \rVert_{L^{\infty}_{t,y}}  \leq \lVert u_{\mathrm{in}} \rVert_{L^{\infty}_{y}} + 4 \nu ^{-1} \lVert  f \rVert_{L^{\infty}_t L^2}^{\frac{1}{2}} \lVert  yf \rVert_{L^{\infty}_tL^2_y}^{\frac{1}{2}}.
	\]
	The remaining estimates follow from Gagliardo-Nirenberg applied to \(u - e^{ \nu t \partial_{yy}}u_{\mathrm{in}}\) and the following energy bounds: 
	\[  \lVert  u \rVert_{L^{\infty}_t L^2_y} \leq \lVert  u_{\mathrm{in}} \rVert_{L^2_y} +  \min\left\{ \nu^{-\frac{1}{2}} \lVert  f \rVert_{L^2_{t,y}} \,,\,  \lVert  f' \rVert_{L^1_t L^2_y} \right\}. 
	\]  
	This completes the proof for \eqref{eq:A.FHE L∞L∞ u}.
	 
	\medskip 
	\textup{\textbf{Case 3: \eqref{eq:A.FHE L²L∞ ∂ₜu}}} 

	For \(\partial_t u\), we take the time-derivative of the heat equation to get 
	\[ \partial_t (\partial_t u) - \nu (\partial_t u)'' = \partial_t f' 
	\]
	which has the initial data
	\[ \partial_t u|_{t = 0} - \nu u''|_{t = 0} = f'(0).
	\]
	Thus the Duhamel formulation of \(\partial_t u\) is given as
	\[ \partial_t u(t) = e^{ \nu t \partial_{yy}} ( \nu u''_{\mathrm{in}} + f'(0))  + \int_{0}^t e^{ \nu s \partial_{yy}} \partial_t f'( t- s)  \mathrm{\,d} s.
	\]
	The second term is handled by setting \( f := \partial_t f\) in \eqref{eq:A.FHE L²L∞ u} so we just focus on the first term. For the heat kernel, we have
	\[ \begin{cases} \lVert  e^{ \nu t \partial_{yy}} f'(0) \rVert_{L^{\infty}_y} \leq (2^3 \pi)^{-\frac{1}{4}}  (\nu t)^{-\frac{1}{4}} \lVert  f'(0) \rVert_{L^{2}_y} , \\
			\lVert  e^{ \nu t \partial_{yy}} f'(0) \rVert_{L^{\infty}_y} \leq (2^7 \pi )^{-\frac{1}{4}}  (\nu t)^{-\frac{3}{4}} \lVert  f(0) \rVert_{L^2_y}.\end{cases}
	\]
	Then
\begin{align*}
		 \lVert  e^{ \nu t \partial_{yy}}f'(0) \rVert_{L^2_t L^{\infty}_y}^2 &\leq (2^3 \pi)^{-\frac{1}{2}} \int_{0}^R ( \nu t) ^{-\frac{1}{2}} \lVert f'(0) \rVert_{L^{2}_y}^2 +(2^7 \pi)^{-\frac{1}{2}}\int_{R}^{\infty} (\nu t)^{-\frac{3}{2}} \lVert  f(0) \rVert_{L^2_y}^2   \\
		 &\leq  (2 \pi)^{-\frac{1}{2}} \nu ^{-\frac{1}{2}}R^{\frac{1}{2}} \lVert  f'(0) \rVert_{L^{2}_y}^2 + (2^5 \pi)^{-\frac{1}{2}}\nu ^{-\frac{3}{2}} R^{-\frac{1}{2}} \lVert  f(0) \rVert_{L^2_y}^2.
\end{align*} 
	Setting \(  R = \nu ^{-1} \left( \frac{\lVert f(0) \rVert_{L^2}}{\lVert  f'(0) \rVert_{L^{2}_y}}\right)^{2}\) gives
	\[ \lVert  e^{ \nu t \partial_{yy}} f'(0) \rVert_{L^2_t L^{\infty}_y} \leq \nu ^{-\frac{1}{2}}  \lVert f(0) \rVert_{L^2}^{\frac{1}{2}} \lVert  f'(0) \rVert_{L^2}^{\frac{1}{2}}.
	\]
	Similarly, we also have 
	\[ \nu  \lVert  e^{ \nu t \partial_{yy}} u''_{\mathrm{in}} \rVert_{L^2_t L^{\infty}_y}  \leq \nu ^{\frac{1}{2}} \lVert  u'_{\mathrm{in}} \rVert_{L^2_y}^{\frac{1}{2}} \lVert  u''_{\mathrm{in}} \rVert_{L^2_y}^{\frac{1}{2}}. 
	\] 
	We have completed the proof of \eqref{eq:A.FHE L²L∞ ∂ₜu}.
\end{proof}

\begin{lemma}\label{lem:A.FHE estimate for ω}
	Let \(f  \in H^2(\mathbb{R})\) and \( w \) be a solution to the forced heat equation
	\[  \begin{cases} \partial_t w - \nu w'' = f''  , \\
			w|_{ t =0} = w_{\mathrm{in}}.\end{cases}
	\]
	where \( 0 \leq  \nu \leq  1.\)

	If \(w_{\mathrm{in}} = 0\) then \(w\) satisfies
	\begin{itemize}
		\item Pointwise Bounds:
		      \begin{itemize}
			      \item \(L^{\infty}_y\) bound:
			            \begin{equation}\label{eq:A.FHE L∞L∞}
				            \lVert w \rVert_{L^{\infty}_{t,y}}  \leq  2\nu ^{-1} \lVert  f \rVert_{L^{\infty}_t L^2_y}^{\frac{1}{2}} \lVert  f' \rVert_{L^{\infty}_t L^2_y}^{\frac{1}{2}}
			            \end{equation}
					\item \(\dot{H}^1_y\) bound: 
						\begin{equation}\label{eq:A.FHE L∞H1}
							\lVert  w' \rVert_{L^{\infty}_t L^2_y} \leq  \min\left\{ \nu ^{-\frac{2}{3}} \lVert  f'' \rVert_{L^{\infty}_tL^2_y} + \nu ^{-1}\log  \nu ^{-\frac{1}{3}}  \lVert  f' \rVert_{L^{\infty}_tL^2_y} + \nu ^{-\frac{7}{6}} \lVert  f \rVert_{L^{\infty}_tL^2_y}\,,\, 2 \nu ^{-1} \lVert  f  \rVert_{L^{\infty}_tL^2_y}^{\frac{1}{2}} \lVert  f '' \rVert_{L^{\infty}_tL^2_y}^{\frac{1}{2}}\right\}. 
						\end{equation}
		      \end{itemize}
		\item Integration bounds:
		     \begin{equation}\label{eq:A.FHE L²L²}
							\lVert  w \rVert_{L^2_{t,y}} \leq  \min\left\{\nu^{-\frac{1}{2}} \lVert  f' \rVert_{L^1_{t}L^2_y} \,,\,  \nu ^{-1} \lVert  f \rVert_{L^2_{t,y}}. \right\}
			    \end{equation} 
	\end{itemize}
	If \(w_{\mathrm{in}} \in H^2_y\) and \( f \in L^{\infty}_t H^2_y\) and \( \partial_t f \in L^2_t H^1_y\) then we have 
	\begin{equation}\label{eq:A.FHE L∞L² L²L² ∂ₜw}
		\lVert  \partial_t w(t) \rVert_{L^2}^2 + \nu\int_{0}^t \lVert (\partial_t w')(s) \rVert_{L^2_{y}}^2  \mathrm{\,d} s \leq  2\nu ^2 \lVert w''_{\mathrm{in}} \rVert_{L^2}^2 +  2 \lVert  f''(0) \rVert_{L^2}^2 + \nu ^{-1} \lVert  \partial_t f' \rVert_{L^2_{t,y}}^2.
	\end{equation}
\end{lemma}
\begin{proof}
	Using the representation in \eqref{eq:A.Duhamel for u}, we can write the solution for \(w\) with zero initial data as 
	\begin{equation}\label{eq:A.Duhamel for w}
		w (t) = \int_{0}^t e^{ \nu s \partial_{yy}}  f'' (t - s) \mathrm{\,d} s.
	\end{equation}
	
	\medskip 
	\textup{\textbf{Case 1: \eqref{eq:A.FHE L∞L∞}}.}

	We first split the formula \eqref{eq:A.Duhamel for w} in time to write 
	\[  w(t) = \int_{0}^T  e^{ \nu s \partial_{yy}}  f'' (t - s) \mathrm{\,d} s + \int_{T}^t e^{ \nu s \partial_{yy}}  f'' (t - s) \mathrm{\,d} s. 
	\] 
	Then using the following heat kernel estimates 
	\[   \lVert  e^{ \nu t \partial_{yy}} f'' \rVert_{L^{\infty}_y}  \leq  (2^7 \pi)^{-\frac{1}{4}}  \min \,  \{ (\nu t)^{-\frac{3}{4}} \lVert f'  \rVert_{L^{\infty}_t L^2_y} , (\nu t)^{-\frac{5}{4}} \lVert  f \rVert_{L^{\infty}_t L^2_y}\}
	\]
	and optimising in the choice of \( T\), we get
	\[  \lVert  w  \rVert_{L^{\infty}_{t,y}}  \leq (2^5 \pi^{-1} )^{\frac{1}{4}} \nu ^{-1} \lVert  f  \rVert_{L^{\infty}_t L^2_y}^{\frac{1}{2}} \lVert  f'  \rVert_{L^{\infty}_t L^2_y}^{\frac{1}{2}}.
	\]
	
	\medskip 
	\textup{\textbf{Case 2: \eqref{eq:A.FHE L∞H1}}}

	For \(w'\) we have 
	\[  w'(t) = \int_{0}^t e^{ \nu s \partial_{yy}} f'''(t - s) \mathrm{\,d} s 
	\] 
	and so using 
		\[  \lVert  e^{ \nu s \partial_{yy}} f''' \rVert_{L^2_y} \leq \frac{1}{2} \times    \begin{cases}
			(\nu s )^{-\frac{1}{2}} \lVert  f'' \rVert_{L^{\infty}_tL^2_y}  & 0\leq s \leq T,  \\
			( \nu s) ^{-1} \lVert  f' \rVert_{L^{\infty}_tL^2_y}            & T\leq s \leq T', \\
			(\nu s) ^{-\frac{3}{2}} \lVert  f \rVert_{L^{\infty}_tL^{2}_y} & T' \leq s .\end{cases}
	\]
	and setting \(\nu T = \nu ^{\frac{2}{3}}\) and \( \nu T ' = \nu ^{\frac{1}{3}}\), we obtain 
	\[  \lVert  w' \rVert_{L^{\infty}_t L^2_y}  \leq    \nu ^{-\frac{2}{3}} \lVert  f'' \rVert_{L^{\infty}_tL^2_y} + \nu ^{-1} \lVert  f' \rVert_{L^{\infty}_tL^2_y} \log  \nu ^{-\frac{1}{3}} + \nu ^{-\frac{7}{6}} \lVert  f \rVert_{L^{\infty}_tL^2_y}. 
	\]  
		A time-split argument as done previously gives us 
	\[  \lVert  w' \rVert_{L^{\infty}_t L^2_y} \leq 2 \nu^{-1} \lVert  f \rVert_{L^{\infty}_t L^2_y}^{\frac{1}{2}} \lVert  f'' \rVert_{L^{\infty}_t L^2_y}^{\frac{1}{2}}. 
	\] 
	
	\medskip 
	\textup{\textbf{Case 3: \eqref{eq:A.FHE L²L²}}}

	For the \(L^2_t\) bound in \eqref{eq:A.FHE L²L²}, we use Duhamel formulation in the Fourier variables. Taking the Fourier transform of \eqref{eq:A.Duhamel for w}, we can write 
	\[  \hat{w}(t,\xi) = - \xi ^2 \int_{0}^t e^{ - \nu s \xi ^2} \hat{f}(t - s, \xi ) \mathrm{\,d} s . 
	\]
	Using Young's inequality for the convolution in time 
	\begin{align*}
		\lVert  \hat{w}(t,\xi) \rVert_{L^2_t} & \leq  \lVert \xi ^2 e^{ - \nu s \xi ^2} \star_s \hat{f}(s,\xi) \rVert_{L^2_t}  \leq   \lVert  \xi ^2 e^{ - \nu t \xi ^2} \rVert_{L^1_t} \lVert  \hat{f}(t,\xi) \rVert_{L^2_t}  \leq   \nu ^{-1} \lVert  \hat{f}(t,\xi) \rVert_{L^2_t}.
	\end{align*}
	Parseval then implies 
	\[ \lVert  w \rVert_{L^2_{t,y}}  \leq \nu ^{-1} \lVert  f \rVert_{L^2_{t,y}}.
	\] 
	Similarly, we also have 
	\[  \lVert  \hat{w}(t,\xi) \rVert_{L^2_t}  \leq \lVert  \xi  e^{ - \nu t \xi ^2} \rVert_{L^2_t} \lVert  \hat{f'}(s,\xi) \rVert_{L^1_t}  \leq   \nu ^{-\frac{1}{2}} \lVert  \hat{f'}(t,\xi) \rVert_{L^1_t}.
	\] 
	Finally by Minkowski's inequality and Parseval's formula it follows that 
	\[  \lVert  w \rVert_{L^2_{t,y}}  \leq \nu^{-\frac{1}{2}} \lVert  f' \rVert_{L^1_t L^2_y}. 
	\] 
	
	\medskip 
	\textup{\textbf{Case 4: \eqref{eq:A.FHE L∞L² L²L² ∂ₜw}}}

	For the time-derivative estimate in \eqref{eq:A.FHE L∞L² L²L² ∂ₜw}, we take the time-derivative of the heat equation of \(w\) to get 
	\[\begin{cases}  \partial_t (\partial_t w) -  \nu (\partial_t w)'' = \partial_t f'', \\
	\partial_t w |_{t = 0 } = \nu w_{\mathrm{in}}'' + f''(0) \end{cases}  
	\]
	Then via the energy method, we have
	\[ \lVert  \partial_t w(t) \rVert_{L^2}^2 + \nu\int_{0}^t \lVert (\partial_t w')(s) \rVert_{L^2_{y}}^2  \mathrm{\,d} s \leq  2\nu ^2 \lVert w''_{\mathrm{in}} \rVert_{L^2}^2 +  2 \lVert  f''(0) \rVert_{L^2}^2 + \nu ^{-1} \lVert  \partial_t f' \rVert_{L^2_{t,y}}^2.
	\]
\end{proof}

\begin{remark}[The log loss is unavoidable]\label{rmk:A.The log loss is unavoidable}
	In fact, the log cannot be completely removed in \eqref{eq:A.FHE L∞H1}. To see this, let \( N \geq  1\) be arbitrarily large, fix \( \hat{\phi} \in C^{\infty}_c (-\frac{1}{2}, \frac{1}{2})\) with \(\lVert  \phi \rVert_{L^2} = 1\). For \( j \leq  2N\) define \(\phi _j := ( \hat{\phi}(\xi - 2^j))^\vee\) so that the Fourier supports of \(\phi _j\) are all disjoint. 

	Define the intervals 
	\[  I_j := \left[ t_{\star} - \frac{2}{2^{2j} \nu} , t_{\star} - \frac{1}{2^{2j} \nu}\right], \qquad \text{for }j = N , \ldots, 2N. 
	\]
	where \(t_{\star} \geq  \frac{1}{2  \nu}\) and define
	\[  f(t,y) = \sum_{N \leq  j \leq 2N} 2^{N-j}\phi _j(y) \mathbf{1}_{I_j}(t)   .
	\]
	Since at each time \(t\), only one of the \(\phi _j \) is active so we have
	\[  \lVert  f(t,y) \rVert_{L^{\infty}_t L^2} =\sup_{j \in [N, 2N]}\,   \lVert 2^{N-j} \phi _j \rVert_{L^2} =1.
	\]
	For the derivative, we have
	\[  \lVert  f'(t,y) \rVert_{L^{\infty}_t L^2} = \sup_{j \in [N, 2N]}\, \lVert 2^{N-j}\phi'_j \rVert_{L^2} = \sup_{j \in [N, 2N]}\,    \lVert 2^{N-j}  \xi \hat{\phi}(\xi - 2^j) \rVert_{L^2} \sim \sup_{j \in [N, 2N]}\, 2^ N \lVert  \phi \rVert_{L^2} = 2^ N  . 
	\]
	Similarly, we also have 
	\[  \lVert f''(t,y) \rVert_{L^{\infty}_t L^2_y}  \sim 2^{3N}. 
	\] 
	Let us now compute the heat solution at \(t = t_{\star}\). We have
	\begin{align*}
		i\hat{w'}(t_{\star}, \xi) & = \int_{0}^{t_{\star}} e^{ - \nu s \xi ^2} \xi ^3 \hat{f}(t_{\star} - s, \xi) \mathrm{\,d}s  = \int_{0}^{t_{\star}} e^{ - \nu s \xi ^2} \xi ^3 \sum_{ j \in [N, 2N]} 2^{N -j} \hat{\phi}_j \mathbf{1}_{t_{\star} - I_j}(s)\mathrm{\,d}s \\
		&= \sum_{j \in [N, 2N]} \int_{\frac{1}{2^{2j} \nu}} ^{\frac{2}{2^{2j}\nu}} e^{ - \nu s \xi ^2}\xi ^3 2^{N-j} \hat{\phi}_j(\xi) \mathrm{\,d} s  = \sum_{j\in [N, 2N]} \hat{\phi}_j (\xi)\xi ^3 2^{N-j}  \int_{\frac{1}{2^{2j}\nu}}^{\frac{2}{2^{2j}\nu}}  e^{ - \nu s \xi ^2} \mathrm{\,d} s \\
		&=\nu ^{-1} \sum_{j\in [N, 2N]} 2^{N-j }\xi\hat{\phi}_j  e^{ - \frac{\xi ^2}{2^{2j}}}(1 - e^{ - 2^{ -2j} \xi ^2}) \sim \nu ^{-1} 2^ N \sum_{j\in [N, 2N]} \hat{\phi}_j .
	\end{align*}
	As such taking the \(L^2_y\) norm and using the disjoint support, we get
	\[  \lVert  \hat{w'}(t_{\star}, \xi) \rVert_{L^2}^2 \sim \nu ^{-2}2^{2 N } \sum_{j\in [N, 2N]}  \lVert  \hat{\phi}_j \rVert_{L^2}^2 =  \nu ^{-2} 2^{2 N } \sum_{j\in [N, 2N]}\lVert  \phi \rVert_{L^2}^2 \sim \nu ^{-2}N 2^{2 N } .
	\]
	In particular, we obtain
	\[  \lVert  w' \rVert_{L^{\infty}_t L^2} \gtrsim  \nu ^{-1}2 ^ N   \sqrt{N}\sim \nu^{-1} \lVert  f' \rVert_{L^{\infty}_t L^2_y} \sqrt{\log _2 \lVert  f' \rVert_{L^{\infty}_t L^2_y}}. 
	\]
\end{remark}

\section{Properties of \texorpdfstring{\(\chi\)}{χ}.}\label{sec:B.Properties of χ}
\begin{lemma}
	Let \( \lVert  V' - 1 \rVert_{W^{1,\infty}_y} \leq \frac{1}{2}\) and denote \( \chi(y):= (V(y)- i \lambda) ^{-1} \). Then it holds that
	\begin{align*}
		 & \lVert  \chi \rVert_{L^{\infty}_{y}} \leq  C \lambda ^{-1} ,        &  & \lVert  \chi \rVert_{L^2_y} \leq C \lambda ^{-\frac{1}{2}} ,          \\
		 & \lVert  \nabla \chi \rVert_{L^{\infty}_{y}} \leq  C \lambda ^{-2} , &  & \lVert  \nabla \chi \rVert_{  L^2_y} \leq C \lambda ^{-\frac{3}{2}} .
	\end{align*}
	In particular, this implies for \( f,h \in H^1(\mathbb{R}) : \)
	\begin{align}
		 & \lvert  \langle  f, \chi \rangle \rvert \leq C  \lvert k \rvert ^{-\frac{1}{2}} \lVert  f \rVert_{H^1_k} &  & \lvert  \langle  fh, \chi \rangle \rvert \leq C  \lvert k \rvert ^{-1} \lVert  f \rVert_{H^1_k} \lVert  h \rVert_{H^1_k}.
	\end{align}
\end{lemma}
\begin{proof}
	Note that
	\[  \chi (y) = \frac{1}{V(y) - i \lambda} , \quad \chi'(y) = -\frac{V'(y)}{(V(y) - i \lambda)^2} = -V' \chi ^2.
	\]
	Via a straightforward calculation, we get
	\begin{align*}
		\lVert   \chi \rVert_{L^2}      & \leq  \lVert  V' \chi  \rVert_{L^2} \lVert (V')^{-1}  \rVert_{L^\infty} \lesssim  \lVert  (y - i \lambda) ^{-1} \rVert_{L^2} \lesssim \lambda ^{-\frac{1}{2}}, \\
		\lVert \chi'   \rVert_{L^2}     & \lesssim   \lVert  V' \chi ^2 \rVert_{L^2} \lesssim  \lVert  (y - i \lambda) ^{-2} \rVert_{L^2} \lesssim \lambda ^{-\frac{3}{2}},                                      \\
		\lVert  \chi' \rVert_{L^\infty} & \lesssim  \lVert  V' \chi ^2 \rVert_{L^\infty} \lesssim  \lVert  \chi \rVert_{L^\infty}^2 \lesssim  \lambda ^{-2}.
	\end{align*}

	For the second inequality, using the fact that \( \mathbb{R}{\rm e\,} z > 0 \implies z^{-1} = \int_{0}^\infty e^{ - z t} \mathrm{\,d} t \), we have
	\begin{align*}
		\langle  f, \chi \rangle & = \int_{\mathbb{R}}  \frac{f(y)}{V(y) -i \lambda} \mathrm{\,d} y  = i  \int_{\mathbb{R}} f(y) \int_{0}^\infty e^{ - it (V(y) - i \lambda)}  \mathrm{\,d} t \mathrm{\,d} y  = i\int_{0}^\infty \int_{ \mathbb{R}}  f(y) e^{ - it (V- i \lambda ) } \mathrm{\,d} y \mathrm{\,d} t \\
		                         & =  \int_{0}^\infty ie^{ - t \lambda } \int_{\mathbb{R}} f(y) e^{ - i tV(y)}  \mathrm{\,d} y  \mathrm{\,d} t .
	\end{align*}
	Define \( g(t) = \int_{\mathbb{R}} f(y) e^{ - it V} \mathrm{\,d} y.\) Then we have
	\[   \lvert  \langle  f, \chi \rangle \rvert \leq  \left\lvert \int_{0}^\infty i e^{ - t \lambda} g(t) \right\rvert  \leq \lVert  g \rVert_{L^1(\mathbb{R})}.
	\]
	For \( g(t)\) we have the following Fourier-transform representation:
	\[   g(t) = \int_{\mathbb{R}} f(y) e^{ - i t V(y)}  \mathrm{\,d} y  \stackrel{s = V(y)}{=} \int_{V(-\infty)}^{V(\infty)}  f(V^{-1}(s)) e^{ - i t s}\frac{\mathrm{d}s}{V'(V^{-1}(s))} =  \int_{V(-\infty)}^{V(\infty)}  \frac{ f(V^{-1} (s))}{V' (V^{-1}(s))}e^{ - it s} \mathrm{\,d} s \]
	so that
	\[  \hat{g}(s) = \frac{f}{V'} (V^{-1} (s))
	\]
	and similarly
	\[  \widehat{it g}(s) = \partial_s \left( \frac{f}{V'} (V^{-1} (s))\right)  = \left(\frac{f}{V'}\right)'(V^{-1}(s)) \cdot (V^{-1}(s))' = \left(\left(\frac{f}{V'}\right)'  \frac{1}{V'}\right)\left(V^{-1}(s)\right).
	\]
	So using Plancherel's theorem, we have
	\begin{align*}
		\lVert  g(t) \rVert_{L^2}   & = \lVert  \tfrac{f}{V'} (V^{-1}(s)) \rVert_{L^2(V(-\infty) , V(\infty))} = \lVert  \tfrac{f}{ \sqrt{ \lvert V' \rvert}} \rVert_{L^2}  \lesssim  \lVert  f \rVert_{L^2} ,                                 \\
		\lVert  t g(t) \rVert_{L^2} & = \lVert  (\tfrac{f}{V'})' \tfrac{1}{V'}(V^{-1} (s)) \rVert_{L^2(V(-\infty) , V(\infty))} = \lVert  (\tfrac{f}{V'})' \tfrac{ 1}{\sqrt{ \lvert V' \rvert}} \rVert_{L^2} \lesssim  \lVert  f \rVert_{H^1}.
	\end{align*}
	As such, we have for any \( k \in \mathbb{Z}_+ : \)
	\begin{align*}
		\lvert  \langle  f, \chi \rangle \rvert \leq \lVert  g \rVert_{L^1} & = \lVert   \lvert k, t \rvert ^{-1}  \lvert k, t \rvert g \rVert_{L^1} \leq  \lVert   \lvert k,t \rvert^{-1} \rVert_{L^2} \lVert   \lvert k,t \rvert g \rVert_{L^2}                                                                 \\
		                                                                    & \lesssim k^{-\frac{1}{2}} \left( k \lVert  g \rVert_{L^2} + \lVert  t g(t) \rVert_{L^2} \right) \lesssim  k ^{-\frac{1}{2}} ( k \lVert  f \rVert_{L^2} + \lVert  f \rVert_{H^1} )\lesssim  k^{-\frac{1}{2}}  \lVert \nabla_k f \rVert_{L^2}.
	\end{align*}
	Finally using the Sobolev embedding \( \lVert  f \rVert_{L^{\infty}} \lesssim  \lVert  f \rVert_{L^2}^{\frac{1}{2}} \lVert  f' \rVert_{L^2}^{\frac{1}{2}}\) we have
	\begin{align*}
		k^{\frac{1}{2}} \lvert \langle  fh , \chi \rangle \rvert & \lesssim  \lVert  \nabla_k (fh)  \rVert_{L^2} \leq k \lVert  fh \rVert_{L^2} + \lVert  (fh)' \rVert_{L^2}                                                                                                                                                                              \\
		                                                         & \leq \lVert k f \rVert_{L^2} \lVert  h \rVert_{L^\infty} + \lVert  f' \rVert_{L^2}\lVert  h \rVert_{L^\infty} + \lVert  f \rVert_{L^\infty} \lVert h' \rVert_{L^2}                                                                                                                  \\
		                                                         & \lesssim  (\lVert k f \rVert_{L^2} + \lVert  f' \rVert_{L^2}) \lVert  h \rVert_{L^2}^{\frac{1}{2}} \lVert h' \rVert_{L^2}^{\frac{1}{2}}  + \lVert h' \rVert_{L^2} \lVert  f \rVert_{L^2}^{\frac{1}{2}} \lVert  f' \rVert_{L^2}^{\frac{1}{2}}                                        \\
		                                                         & \lesssim  k^{-\frac{1}{2}}  (\lVert  kf \rVert_{L^2} + \lVert  f' \rVert_{L^2}) \lVert  kh \rVert_{L^2}^{\frac{1}{2}} \lVert  h' \rVert_{L^2}^{\frac{1}{2}} + k^{-\frac{1}{2}} \lVert  h' \rVert_{L^2} \lVert  kf  \rVert_{L^2}^{\frac{1}{2}} \lVert  f' \rVert_{L^2}^{\frac{1}{2}} \\
		                                                         & \lesssim  k^{-\frac{1}{2}} \lVert  \nabla_kf  \rVert_{L^2} \lVert  \nabla_k h \rVert_{L^2}.  \qedhere
	\end{align*}
\end{proof}

\section{Nonlinear Estimates.}\label{sec:C.Nonlinear Estimates.}
\begin{lemma}\label{lem:C.Estimate on Uψ}
	Fix \( k \geq 1\) and let \(U \in H^1(\mathbb{R})\) and \(\Delta _k \psi  = w\). Then we have
	\begin{equation}\label{eq:C.Elliptic Estimate on Uψ}
		\nu ^{\frac{1}{6}}  \lvert k \rvert^{\frac{4}{3}} \lVert U \psi  \rVert_{H^1_k} \leq  3\lVert  U \rVert_{H^1_y} \lVert w  \rVert_{X_k}
	\end{equation}
	where \(H^1_k\) and \(X_k\) are defined as in \eqref{eq:2.Definition of Xk}.
\end{lemma}
\begin{proof}
	The claim follows from Holder's inequality and Gagliardo-Nirenberg inequality for \(L^{\infty}(\mathbb{R})\). Indeed,
	\begin{align*}
		 \lVert  U \psi \rVert_{H^1_k} & \leq  \lVert U \rVert_{H^1_y} \lVert  \psi \rVert_{L^{\infty}} +  \lVert U \rVert_{L^{\infty}} \lVert  \psi \rVert_{H^1_k} \leq  3  \lVert  U \rVert_{H^1_y} \lVert  \psi \rVert_{H^1_k} \leq  3 \nu ^{-\frac{1}{6}}  \lvert k \rvert ^{-\frac{4}{3}} \lVert U \rVert_{H^1_y} \lVert  w \rVert_{X_k}. \qedhere
	\end{align*}
\end{proof}

\begin{lemma}\label{lem:C.Estimate on Nonzero nonlinearity}
	For \( w,\tilde{w} \in \ell^2_k( X_k)\) as defined in \eqref{eq:3.Def of l2Xk}, set \( \tilde{u}_k := \nabla^\perp_k \Delta _k ^{-1} \tilde{w}_k\). Then for any \( m > 0\), 
	\begin{equation}\label{eq:C.Nonzero nonlinearity estimate}
		 \lVert  \lvert k \rvert^m \nabla_k \cdot (\tilde{u}_{\neq} w_{\neq})_k \rVert_{ \ell^2_k L^2_y}   \leq  C \nu ^{-\frac{5}{6}} \lVert  \lvert k \rvert^m w \rVert_{\ell^2 X_k} \lVert  \lvert k \rvert^m \tilde{w} \rVert_{\ell^2 X_k}.
	\end{equation}
	where \(f_k := \frac{1}{ \lvert \mathbb{T} \rvert}\int_{\mathbb{T}}e^{ -   i k x} f(x) \mathrm{\,d} x, f_{\neq} = f -f_0\) and \( \nabla_k \cdot f _k = ik f^1_k + \partial_y f^2_k\).
\end{lemma}
\begin{proof}
	We fix \( m =0\) as for positive \(m\), the approach is similar using the inequality \(  \lvert k \rvert^m \lesssim _m  \lvert l \rvert^m +  \lvert k-l \rvert^m\). Expanding the summand term, we write
	\[ \nabla_k \cdot (\tilde{u}_{\neq} w_{\neq})_k = ik \sum_{l \neq 0,k} \tilde{u}^1_l w_{k-l} + \partial_y \sum_{l \neq 0,k } \tilde{u}^2_l w_{k-l}  =: \mathrm{I}_1 + \mathrm{I}_2.
	\]
	By straightforward calculation and Gagliardo-Nirenberg, we have
	\begin{align*}
		\lVert  \mathrm{I}_1(k) \rVert_{L^2} & \leq  \lvert k \rvert \sum_{l \neq 0 , k} \lVert  \tilde{u}^1_l \rVert_{L^{\infty}_y} \lVert  w_{k-l} \rVert_{L^2} \lesssim  \lvert k \rvert \sum_{l \neq 0,k} \lVert  \tilde{u}^1_l \rVert_{L^2_y}^{\frac{1}{2}}  \lVert  \partial_y \tilde{u}^1_l \rVert_{L^2}^{\frac{1}{2}} \lVert  w_{k-l} \rVert_{L^2}                                      \\
		                                     & \lesssim   \lvert k \rvert \sum_{l \neq 0,k} \lVert  \tilde{u}^1_l \rVert_{L^2_y}^{\frac{1}{2}}  \lVert  \tilde{w}_{l} \rVert_{L^2}^{\frac{1}{2}} \lVert  w_{k-l} \rVert_{L^2}                                                                                                                                                                   \\
		                                     & \lesssim   \sum_{l \neq 0,k}  \lvert l \rvert \lVert  \tilde{u}^1_l \rVert_{L^2_y}^{\frac{1}{2}}  \lVert  \tilde{w}_{l} \rVert_{L^2}^{\frac{1}{2}} \lVert  w_{k-l} \rVert_{L^2}  + \sum_{l \neq 0,k}   \lVert  \tilde{u}^1_l \rVert_{L^2_y}^{\frac{1}{2}}  \lVert  \tilde{w}_{l} \rVert_{L^2}^{\frac{1}{2}} \lVert (k-l)  w_{k-l} \rVert_{L^2} .
	\end{align*}
	Recalling the definition of \(X_k\) in \eqref{eq:2.Definition of Xk} and splitting \( \lvert k \rvert \leq  \lvert l \rvert +  \lvert k-l \rvert\), we have
	\begin{align*}
		\lVert  \mathrm{I}_1 (k)\rVert_{L^2} & \lesssim  \sum_{l \neq 0,k}  \nu ^{-\frac{1}{12} - \frac{1}{6}}   \lvert l \rvert^{1 - \frac{2}{3} - \frac{1}{3}} \lVert \tilde{w}_l \rVert_{X_l}\,  \nu ^{-\frac{1}{3}}  \lvert k-l \rvert^{-\frac{2}{3}} \lVert w_{k-l} \rVert_{X_{k-l}}   \\
		                                     & \qquad\qquad + \sum_{ l \neq 0, k}  \nu ^{-\frac{1}{12} - \frac{1}{6}}   \lvert l \rvert^{ - \frac{2}{3} - \frac{1}{3}} \lVert \tilde{w}_l \rVert_{X_l} \, \nu ^{-\frac{1}{2}}  \lvert k-l \rvert^{1-1} \lVert  w_{k-l} \rVert_{X_{k-l}}     \\
		                                     & \lesssim  \sum_{l \neq 0,k} \nu ^{-\frac{7}{12}} \lVert  \tilde{w}_l \rVert_{X_l} \lVert  (k-l)^{-\frac{2}{3}}w_{k-l} \rVert_{X_{k-l}} + \nu ^{-\frac{3}{4}}  \lVert  l^{-1} \tilde{w}_l \rVert_{X_l} \lVert  w_{k-l} \rVert_{X_{k-l}}       \\
		                                     & \lesssim  \nu ^{-\frac{3}{4}} ( \lVert  l^{-\frac{2}{3}} \tilde{w}_l \rVert_{X_l} \star_l \lVert  w_{l} \rVert_{X_l} )(k) + \nu ^{-\frac{3}{4}} ( \lVert  l^{-\frac{2}{3}} w_l \rVert_{X_l} \star_l \lVert  \tilde{w}_{l} \rVert_{X_l} )(k).
	\end{align*}
	Taking the \(\ell^2_k\) norm and using Young's inequality gives us
	\begin{align*}
		\lVert  \mathrm{I}_1 \rVert_{\ell^2_k L^2} & \lesssim  \nu ^{-\frac{3}{4}} ( \lVert  l^{-\frac{2}{3}}\tilde{w}_l \rVert_{\ell^1 X_l} \lVert  w_l \rVert_{\ell^2 X_l} + \lVert  l^{-\frac{2}{3}}w_l \rVert_{\ell^1 X_l} \lVert  \tilde{w}_l \rVert_{\ell^2 X_l})                                          \\
		                                           & \lesssim  \nu ^{-\frac{3}{4}} \lVert  l^{-\frac{2}{3}} \rVert_{\ell^2_l} \lVert  \tilde{w}_l \rVert_{\ell^2 X_l} \lVert  w_l \rVert_{\ell^2 X_l} \lesssim  \nu ^{-\frac{3}{4}} \lVert  \tilde{w}_k \rVert_{\ell^2_k X_k} \lVert  w_k \rVert_{\ell^2_k X_k}.
	\end{align*}
	We do a similar calculation for \( \mathrm{I}_2\). Using Gagliardo-Nirenberg, we have
	\begin{align*}
		\lVert  \mathrm{I}_2(k) \rVert_{L^2_y} & \leq \sum_{l \neq 0 ,k} \lVert  \partial_y \tilde{u}^2_l \rVert_{L^{\infty}} \lVert w_{k-l}   \rVert_{L^2} + \lVert  \tilde{u}^2_l \rVert_{L^{\infty}} \lVert  \partial_y w_{k-l} \rVert_{L^2}                                                                                                                                                    \\
		                                       & \lesssim  \sum_{l \neq 0,k}  \lVert  \partial_y \tilde{u}^2_l \rVert_{L^{2}}^{\frac{1}{2}} \lVert  \partial_{yy} \tilde{u}^2_l \rVert_{L^{2}}^{\frac{1}{2}}\lVert w_{k-l}   \rVert_{L^2} + \lVert  \tilde{u}^{2}_l \rVert_{L^2}^{\frac{1}{2}} \lVert  \partial_y \tilde{u}^2_l \rVert_{L^2}^{\frac{1}{2}} \lVert  \partial_y w_{k-l} \rVert_{L^2}
	\end{align*}
	Using the divergence-free property and the definition of \(X_k\) norm,
	\begin{align*}
		\lVert  \mathrm{I}_2(k) \rVert_{L^2_y} & \leq  \sum_{l \neq 0,k}  \lvert l \rvert  \lVert   \tilde{u}^1_l \rVert_{L^{2}}^{\frac{1}{2}} \lVert  \tilde{w}_l \rVert_{L^2}^{\frac{1}{2}} \lVert w_{k-l}   \rVert_{L^2} +\sum_{l \neq 0,k}  \lvert l \rvert^{\frac{1}{2}} \lVert  \tilde{u}_l \rVert_{L^2} \lVert  \partial_y w_{k-l} \rVert_{L^2}                                                  \\
		                                       & \lesssim  \sum_{l\neq 0,k} \nu ^{-\frac{7}{12}} \lVert  \tilde{w}_l \rVert_{X_{l}} \lVert  (k-l)^{-\frac{2}{3}} w_{k-l}\rVert_{X_{k-l}} +\sum_{l \neq 0,k} \nu ^{-\frac{1}{6}}  \lvert l \rvert^{\frac{1}{2} - \frac{4}{3}} \lVert  \tilde{w}_l \rVert_{X_l} \, \nu ^{-\frac{2}{3}}  \lvert k-l \rvert^{-\frac{1}{3}} \lVert  w_{k-l} \rVert_{X_{k-l}} \\
		                                       & \lesssim  \nu ^{-\frac{7}{12}} (\lVert  \tilde{w}_l \rVert_{X_l} \star_l \lVert  l^{-\frac{2}{3}}w_l \rVert_{X_l})(k) + \nu ^{-\frac{5}{6}}( \lVert  l^{-\frac{5}{6}}\tilde{w}_l \rVert_{X_l} \star_l \lVert  l^{-\frac{1}{3}}w_l  \rVert_{X_l} )(k).
	\end{align*}
	Taking the \(\ell^2_k\) norm and using Young's inequality gives us
	\[  \lVert  \mathrm{I}_2 \rVert_{\ell^2_k L^2_y} \lesssim \nu ^{-\frac{5}{6}}  \lVert  \tilde{w} \rVert_{\ell^2 X_k} \lVert  w \rVert_{\ell^2 X_k}.
	\]
	Finally combining the above estimates gives us
	\[ \lVert  \nabla_k \cdot (\tilde{u}_{\neq} w_{\neq})_k \rVert_{\ell^2 L^2_y} \lesssim \lVert  \mathrm{I}_1 \rVert_{\ell^2_k L^2} + \lVert \mathrm{I}_2 \rVert_{\ell^2_k L^2_y} \lesssim  \nu ^{-\frac{5}{6}} \lVert  \tilde{w} \rVert_{\ell^2 X_k} \lVert  w \rVert_{\ell^2 X_k}. \qedhere
	\]
\end{proof}
\begin{lemma}\label{lem:C.Estimate on zero nonlinearity}
	Let \( w,\tilde{w} \in \ell^2_k(X_k)\) as defined in \eqref{eq:3.Def of l2Xk} and set \( u_k = \nabla_k ^\perp \Delta ^{-1}_k w_k\) and  \( \tilde{u}_k = \nabla_k ^\perp \Delta ^{-1}_k \tilde{w}_k\). Then we have
	\begin{equation}\label{eq:C.Zero nonlinearity Estimate} 
		\nu ^{\frac{1}{3}}\lVert  (\tilde{u}^2_{\neq} u^1_{\neq})_0 \rVert_{L^2} + \nu^{\frac{1}{6}}\sum_{n \leq  3} \lVert  (\nu ^{\frac{1}{3}} \partial_y)^n(\tilde{u}^2_{\neq} u^1_{\neq})_0    \rVert_{L^2}   \leq  C \lVert  \tilde{w} \rVert_{\ell^2 X_k} \lVert  w \rVert_{\ell^2 X_k}.
	\end{equation}
\end{lemma}

\begin{proof}
	We proceed as in Lemma \ref{lem:C.Estimate on Nonzero nonlinearity}. Via Gagliardo-Nirenberg, the divergence-free property and the \eqref{eq:2.Definition of Xk}
	\begin{align*}
		\lVert  (\tilde{u}^2_{\neq} u^1_{\neq})_0 \rVert_{L^2} & \leq \sum_{k \neq 0} \lVert \partial_y \tilde{u}^2_k \rVert_{L^2_y} \lVert  u^1_{-k} \rVert_{L^2_y}  + \lVert  \tilde{u}^2_k \rVert_{L^{\infty}_y} \lVert  u^1_{-k} \rVert_{L^2_y}  \\
		&\leq \sum_{k \neq 0}  \lVert  k\tilde{u}^1_k \rVert_{L^2_y} \lVert  u^1_{-k} \rVert_{L^2_y} + \lVert \tilde{u}^2_k \rVert_{L^2_y}^{\frac{1}{2}}  \lVert  k  \tilde{u}^1_{k} \rVert_{L^2_y}^{\frac{1}{2}} \lVert  u^1_{-k} \rVert_{L^2_y} \\
		&\leq \sum_{k \neq 0} ( \nu^{-\frac{1}{3}}  \lvert k \rvert^{-\frac{5}{3}} + \nu^{-\frac{1}{3}}   \lvert k \rvert^{-\frac{13}{6}}) \lVert  \tilde{w}_k \rVert_{X_k} \lVert  w_{-k} \rVert_{X_k} \lesssim  \nu^{-\frac{1}{3}} \lVert  w \rVert_{\ell^2_k X_k} \lVert  \tilde{w} \rVert_{\ell^2_k X_k}. 
	\end{align*}
	The same process can be repeated for the remaining derivatives. We present the calculations below for \(1 \leq  n \leq  3: \)
	\begin{align*}
		\lVert  \partial^n_y (\tilde{u}^2_{\neq} u^1_{\neq})_0 \rVert_{L^2} & \lesssim  \sum_{k \neq 0} \lVert  \partial_y^n \tilde{u}^2_{k} \rVert_{L^2_y} \lVert  u^1_{-k} \rVert_{L^{\infty}_y} + \sum_{k \neq 0} \lVert  \tilde{u}^2_k \rVert_{L^{\infty}_y} \lVert  \partial_y^n u^1_{-k} \rVert_{L^2_y} + \sum_{k \neq 0} \sum_{i =1}^{n-1} \lVert  \partial_y^i \tilde{u}^2_{k} \rVert_{L^{\infty}_y} \lVert  \partial_y^{n-i} u^1_{-k} \rVert_{L^2_y}     \\
		& \lesssim  \sum_{k \neq 0} \lVert  \partial_y^{n-1} k \tilde{u}^1_{k} \rVert_{L^2_y} \lVert  u^1_{-k} \rVert_{L^{2}_y}^{\frac{1}{2}} \lVert  w_{-k} \rVert_{L^2_y}^{\frac{1}{2}} +\sum_{k \neq 0} \lVert  \tilde{u}^2_k \rVert_{L^2_y}^{\frac{1}{2}} \lVert  k \tilde{u}^1_k \rVert_{L^2_y}^{\frac{1}{2}} \lVert  \partial_y^{n-1} w_{-k} \rVert_{L^2} \\
		& \qquad\qquad  +   \sum_{k \neq 0} \sum_{i =1}^{n-1} \lVert  \partial_y^{i -1}   k \tilde{u}^1_{k} \rVert_{L^{2}_y}^{\frac{1}{2}}\lVert  \partial_y^{i-1} k \tilde{w}_{k} \rVert_{L^{2}_y}^{\frac{1}{2}} \lVert  \partial_y^{n-i -1} w_{-k} \rVert_{L^2_y}     \\  
		&\lesssim \sum_{k \neq 0}  (   \nu^{- \frac{n}{4} - \frac{1}{12}}  \lvert k \rvert^{\frac{n}{2} - \frac{5}{3}} + \nu^{-\frac{n}{3} - \frac{1}{6}}  \lvert k \rvert^{\frac{n}{3} - \frac{11}{6}})  \lVert  \tilde{w}_k \rVert_{X_k} \lVert  w_{-k} \rVert_{X_k} \\
		&\lesssim \nu^{-\frac{n}{3} - \frac{1}{6}} \lVert \tilde{w} \rVert_{\ell^2_k X_k} \lVert  w \rVert_{\ell^2_k X_k}. 
	\end{align*}  
\end{proof}
\section{Semigroup Estimates}\label{sec:D.Semigroup Estimates}
In this section, we will study the following linearised equation and establish the linear enhanced dissipation for the linearised system of \eqref{eq:1.Forced NS of ω}.

For \( t > s,\) let \(\omega\) solve the following linearised Navier-Stokes equation:
\begin{equation}\label{eq:D.LNS}
	\begin{cases}  \partial_t \omega + V(t,y)\partial_x \omega - \nu \Delta \omega   = \mathbb{F}^1 + \mathbb{F}^2 + \mathbb{F}^3 , \\
		\partial_t V - \nu V'' = \partial_y \mathbb{H},                       \\
		V|_{t =0} = V_{\mathrm{in}},                                                     \\
		\omega(s,x,y) = g(x,y) .\end{cases}
\end{equation}
with \( \int_{\mathbb{T}} g(x,y) \mathrm{\,d} x = 0\). 

We make the following assumptions on the forcings \( \mathbb{F}^i(t,x,y), \mathbb{H}(t,y)\) and the initial data \(V_{\mathrm{in}}\). 

\begin{assumption}\label{ass:D.Ass for G}
	For some \(\varepsilon  \) to be fixed later, we have
	\begin{itemize}
		\item \textup{\textbf{(Smallness on zero-mean Forcing):}} \( \mathbb{F}^1 , \mathbb{F}^2, \mathbb{F}^3\) are integrable zero-mean forcings that satisfy 
		\[  \nu ^{\frac{1}{6}}  \lVert  \mathbb{F}^1 \rVert_{L^1_t H^{\log}_x L^2_y} + \lVert   \lvert \partial_x \rvert^{-\frac{1}{3}}\mathbb{F}^2 \rVert_{L^2_t H^{\log}_x L^2_y} + \nu ^{\frac{1}{6}} \lVert \nabla   \mathbb{F}^3 \rVert_{L^2_{t}H^{\log}_x L^2_y }  \leq \varepsilon \nu ^{\frac{2}{3}}. 
		\] 
		\item \textup{\textbf{(Smallness on mean Forcing):}} \(\mathbb{H} \in L^{\infty}_t H^3 \) satisfies
		      \[ \lVert  \mathbb{H} \rVert_{L^{\infty}_t L^2_y} + \nu ^{-\frac{1}{6}} \sum_{n =1}^3  \lVert  (\nu ^{\frac{1}{3}}\partial_y)^n \mathbb{H}  \rVert_{L^{\infty}_t L^2_y} \leq \varepsilon  \nu ^{\frac{4}{3}},
		      \] 
	\end{itemize}
\end{assumption}

\begin{assumption}\label{ass:D.Ass for V_in}
	For some \(\varepsilon  \) to be fixed later, we have
	\begin{itemize}
		\item \textup{\textbf{(Smallness on Initial Data):}} \(V_{\mathrm{in}}'-1 \in W^{2,\infty}_y\) and satisfies
		      \[ \lVert  V_{\mathrm{in}} ' - 1 \rVert_{ W^{2,\infty}_y} \leq \varepsilon.
		      \]
	\end{itemize}
\end{assumption}
Note that Assumption \ref{ass:D.Ass for G} and Assumption \ref{ass:D.Ass for V_in} along with results in Lemma \ref{lem:2.Estimates on V} and Appendix: \nameref{sec:A.Forced Heat Equation Estimates} implies
\begin{equation}\label{eq:D.Ass for V}
	\lVert  V' - 1 \rVert_{L^{\infty}_{t,y}} + \lVert  V'' \rVert_{L^{\infty}_{t,y}} + \nu ^{\frac{1}{3}}\lVert  V''' \rVert_{L^{\infty}_{t,y}} \lesssim   \varepsilon .
\end{equation}

Given the above assumptions, we have the following:
\begin{proposition}\label{prop:D.Semigroup Estimates}
	Given \(g \in H^{\log}_x L^2_y(\mathbb{T}\times \mathbb{R})\) with \( \int_{\mathbb{T}} g(x,y) \mathrm{\,d}x = 0 \), there exist constants \( \varepsilon _0 , c_1 , C_0\) such that for all \(0 <  \nu < 1\), \(  0 < \varepsilon < \varepsilon _0\), \( 0 \leq  c_0 < c_1\) and \(0 \leq  s \leq  t < \infty, \) it holds that: 
	\begin{equation}\label{eq:D.ED w L∞L²}
		\lVert  e^{c_0 \nu ^{\frac{1}{3}}t} \omega(t) \rVert_{H^{\log}_x L^2_y} \leq C_0 B_s ,
	\end{equation}
	\begin{equation}\label{eq:D.ED ∇w L²L²}
		\lVert  e^{c_0 \nu ^{\frac{1}{3}}s'} \nabla  \omega(s')\rVert_{L^2_{s'}[s,t] H^{\log}_x L^2_y} \leq C_0 \nu ^{-\frac{1}{2}} B_s ,
	\end{equation}
	\begin{equation}\label{eq:D.ED w L²L∞}
		\lVert  e^{c_0 \nu ^{\frac{1}{3}}s'}    \omega(s') \rVert_{L^2_{s'}[s,t] L^{\infty}_{x,y}} \leq C_0 \nu ^{-\frac{1}{2}}B_s ,
	\end{equation}
	\begin{equation}\label{eq:D.ED u L²L∞}
		\lVert  e^{c_0 \nu ^{\frac{1}{3}}s'} \partial_x \Delta ^{-1} \omega(s') \rVert_{L^2_{s'}[s,t] L^{\infty}_{x,y}} \leq C_0 B_s ,
	\end{equation}
	\begin{equation}\label{eq:D.ED ∂ₓu L²L∞}
		\lVert  e^{c_0 \nu ^{\frac{1}{3}}s'}  \lvert \partial_x \rvert^{\frac{1}{2}} \partial_x \Delta ^{-1} \omega(s') \rVert_{L^2_{s'}[s,t] H^{\log}_x L^{\infty}_y} \leq C_0  B_s ,
	\end{equation}
	\begin{equation}\label{eq:D.ED ∂ₓyu L²L²}
		\lVert  e^{c_0\nu ^{\frac{1}{3}}s'}  (\partial_{xx}, \partial_{xy}) \Delta ^{-1} \omega(s')\rVert_{L^2_{s'}[s,t] H^{\log}_x L^{2}_y} \leq C_0 B_s ,
	\end{equation}
	\begin{equation}\label{eq:D.ED ∂yu L∞L∞}
		\lVert  e^{c_0 \nu ^{\frac{1}{3}}s'}   \partial_{y} \Delta ^{-1}\omega(s') \rVert_{L^{\infty}_{s'}[s,t] L^{\infty}_{x,y}} \leq C_0  B_s ,
	\end{equation}
	where \(B_s\) is the bootstrap control
	\begin{align*}
		B_s &:= \lVert  e^{c_0 \nu ^{\frac{1}{3}}s}g(x,y) \rVert_{H^{\log}_x L^2_y}  + \lVert e^{c _0 \nu ^{\frac{1}{3}}s'} \mathbb{F}^1 \rVert_{L^1[s,t] H^{\log}_x L^2_y} \\
		&\qquad\qquad + \nu^{-\frac{1}{6}} \lVert  e^{c _0 \nu ^{\frac{1}{3}}s'}  \lvert \partial_x \rvert^{-\frac{1}{3}} \mathbb{F}^2  \rVert_{L^2[s,t] H^{\log}_x L^2_y} +  \lVert e^{c _0 \nu ^{\frac{1}{3}}s'} \nabla  \mathbb{F}^3  \rVert_{L^2[s,t] H^{\log}_x L^2_y} .
	\end{align*} 
\end{proposition}

\subsection{Change of coordinate}\label{subsec:D.Change of coordinate}
We introduce the change of coordinate: Let \( v:= V(t,y)\) and \(z := x - tv\) and
\[  f(t,z,v) := \omega (t,x,y), \qquad F^i(t,z,v) :=  \mathbb{F}^i(t,x,y), \qquad i = 1,2,3.
\]
Thus
\[  \partial_t \omega  = \partial_t f - V \partial_z f + V_t (\partial_v - t \partial_z) f
\]
and
\[  \Delta \omega  = \partial_{zz} f +  (V')^2( \partial_v - t \partial_z)^2 f + V'' (\partial_v - t \partial_z )f .
\]
This gives that
\begin{align}\label{eq:D.Eq for f}
	\begin{split} 
	\partial_t f  +   V_t(y) (\partial_v - t \partial_z) f & - \nu \partial_{zz}f - \nu (V'(y))^2( \partial_v - t \partial_z)^2 f  - \nu V''(y) (\partial_v - t \partial_z )f = F^1 + F^2 + F^3.
	\end{split}
\end{align}   

Taking the Fourier transform in \(z\) and using \( V_t - \nu V'' = \mathbb{H}'\), we get
\begin{align}\label{eq:D.Eq for fk}
	\begin{split} 
			&\partial_t f_k + \nu k^2 f_k  - \nu (V' \circ V^{-1}(v))^2(\partial_v - ikt )^2f_k +  (\mathbb{H}' \circ V^{-1}(v))(\partial_v -ikt) f_k =  F^1_k + F^2_k + F^3 _k .
	\end{split}
\end{align} 

\subsection{Fourier multiplier}\label{subsec:D.Fourier multipliers}
To obtain the enhanced dissipation, we introduce the following ghost-type multiplier which is widely used in studying the asymptotic stability of Couette flow. For any \(k \neq 0\), let
\[  A^\circ _k(t,\eta) = \left( 1 + \pi + \arctan \left(\frac{\eta - kt}{k}\right) + \arctan (\delta {\,\rm sgn}(k) (\eta - kt))\right)
\]
where \( \delta = (\nu  \lvert k \rvert^{-1})^{\frac{1}{3}}\). 

We also define
\[  \mathrm{A}_k(t,\eta) = e^{c_0 \nu ^{\frac{1}{3}}t}  \ln (e +  \lvert k \rvert) A^\circ _k(t,\eta).
\]
It is easy to check that \( \mathrm{A}_k \sim e^{c_0 \nu ^{\frac{1}{3}}t}\ln (e +  \lvert k \rvert)\). Now define \( \mathrm{A}_k\) as a Fourier multiplier, let
\[  \mathcal{F}_{(z,v) \to (k , \eta )} (\mathrm{A}_k (t, \partial_z , \partial_v)f(t,z,v)) = \mathcal{F}_{v \to \eta} ( \mathrm{A}_k (t, \partial_v) f_k(t,v)) = \mathrm{A}_k(t,\eta) \hat{f}_k(t,\eta).
\]
In order to study the dissipation terms, we have the following result on the kernel of the Fourier multipliers
\begin{lemma}[Physical Side Representation]\label{lem:D.Physical Side Representation}
	It holds that
	\begin{equation}\label{eq:D.Fourier of Ak}
		\mathcal{F}^{-1}_{\eta \to v}(A^\circ _k \hat{f}_k) = \frac{i {\,\rm sgn}(k)}{2 v}e^{iktv} (e^{ -  \lvert kv \rvert } + e^{ -  \lvert \frac{v}{\delta} \rvert })\star_v f_k(v) + (\pi  + 1) f_k 
	\end{equation}
	where the convolution is understood in terms of a principal value integral. 
\end{lemma}
\begin{proof} 
	See Lemma 3.2 in \cite{LZ24}. 
\end{proof}  
Using this we have the following inequality:
\begin{lemma}[Diffusion term]\label{lem:D.Diffusion term}
	For \(k \neq 0 \), it holds that
	\begin{align*}
		\mathbb{R}{\rm e\,}\langle  \mathrm{A}_k(t, \partial_v) ( V' \circ V^{-1})^{2}(\partial_v - ikt)^2 f_{k} , \mathrm{A}_k f_k \rangle    + & \lVert  (V' \circ V^{-1}) \mathrm{A}_k(t, \partial_v) (\partial_v - ikt) f_k \rVert_{L^2}^2                                                                                         \\
	& \lesssim  \varepsilon \nu ^{-\frac{1}{3}} \lVert  \mathrm{A}_k(t, \partial_v) (\partial_v -ikt) f_k \rVert_{L^2} \lVert  \mathrm{A}_k(t, \partial_v) f_k \rVert_{L^2}.
	\end{align*}
\end{lemma}
\begin{proof}
	By direct calculation, we obtain
	\begin{align*}
		 &\mathbb{R}{\rm e\,} \langle  \mathrm{A}_k (t,\partial_v)(V' \circ V^{-1}(v))^2 ( \partial_v -ikt)^2 f_k(t,v) , \mathrm{A}_k f_k \rangle_{L^2_v}  + \lVert  \left(V' \circ V^{-1}(v)\right) \mathrm{A}_k (t,\partial_v)(\partial_v - ikt ) f_k(v)  \rVert_{L^2_v}^2 \\
		 & =  \mathbb{R}{\rm e\,}\left\langle  \left[ \left(V'\circ V^{-1}(v)\right)^2 , \mathrm{A}_k\right] (\partial_v - ikt) f_k , \mathrm{A}_k (\partial_v - ikt) f_k  \right\rangle                                                                                                \\
		 & \qquad\qquad\qquad\qquad  -\mathbb{R}{\rm e\,} \langle  \mathrm{A}_k\left( \partial_v (V' \circ V^{-1}(v))^2\right) (\partial_v -ikt )f_k , \mathrm{A}_k f_k \rangle = \mathrm{I} + \mathrm{II}.
	\end{align*}
	We can use Lemma \ref{lem:D.Physical Side Representation} and do integration by parts to write 
	\begin{align*}
		 & \left[ \left(V'\circ V^{-1}(v)\right)^2 ,A^\circ _k\right] (\partial_v - ikt) f_k (v)                                                                                                                                                                                 \\
		 & = \frac{i {\,\rm sgn}(k)}{2} \int_{\mathbb{R}} e^{ -  \lvert k(v - v') \rvert + ikt(v -v')} \left( \frac{\left(V'\circ V^{-1}(v)\right)^2  - \left(V'\circ V^{-1}(v')\right)^2}{v - v'}\right) ( \partial_{v'} - ikt) f_k (v') \mathrm{\,d} v'                           \\
		 & \qquad\qquad + \frac{i {\,\rm sgn}(k)}{2} \int_{\mathbb{R}} e^{ -  \lvert \frac{v - v'}{\delta} \rvert + ikt(v -v')} \left( \frac{\left(V'\circ V^{-1}(v)\right)^2 - \left(V'\circ V^{-1}(v')\right)^2  }{v - v'}\right) ( \partial_{v'} - ikt) f_k (v') \mathrm{\,d} v' \\
		 & = \frac{2 i {\,\rm sgn}(k)}{2} \int_{\mathbb{R}} e^{ ikt (v - v')}\left( e^{ -  \lvert k( v - v') \rvert} + e^{ -  \lvert \delta ^{-1} (v - v') \rvert}\right)                                                                                                           \\
		 & \qquad\qquad\qquad\qquad\qquad\qquad\qquad\qquad \cdot  \left( \frac{\left(V'\circ V^{-1}(v)\right)^2 - \left(V'\circ V^{-1}(v')\right)^2  }{v - v'}\right) (ikt - ikt) f_k (v') \mathrm{\,d} v'                                                                              \\
		 & \qquad - \frac{i {\,\rm sgn}(k)}{2} \int_{ \mathbb{R}} e^{ikt (v - v')} \left(   \lvert k \rvert {\,\rm sgn}(v - v') e^{ -  \lvert k(v - v') \rvert}  +   \delta ^{-1} {\,\rm sgn}(v - v') e^{ -  \lvert \delta ^{-1}(v - v') \rvert} \right)               \\
		 & \qquad\qquad\qquad\qquad  \qquad\qquad\qquad\qquad \cdot  \left( \frac{\left(V'\circ V^{-1}(v)\right)^2 - \left(V'\circ V^{-1}(v')\right)^2  }{v - v'}\right) f_k(v') \mathrm{\,d} v'                                                                                    \\
		 & \qquad - \frac{ i {\,\rm sgn}(k)}{2} \int_{\mathbb{R}} e^{ ikt (v - v')} \left( e^{ -  \lvert k( v - v') \rvert} + e^{ -  \lvert \delta ^{-1} (v - v') \rvert}\right)                                                                                                    \\
		 & \qquad\qquad\qquad\qquad \qquad\qquad\qquad\qquad \cdot \partial_{v'} \left( \frac{\left(V'\circ V^{-1}(v)\right)^2 - \left(V'\circ V^{-1}(v')\right)^2  }{v - v'}\right)  f_k (v') \mathrm{\,d} v'
	\end{align*}
	Using the bound
	\begin{align*}
		\left\lvert  \frac{ \left(V'\circ V^{-1}(v)\right)^2 - \left(V'\circ V^{-1}(v')\right)^2}{v - v'} \right\rvert               & \lesssim   \left\lVert  \partial_v (V' \circ V^{-1}(v)) \right\rVert_{L^{\infty}_v}  \lVert  V' \circ V^{-1} (v) \rVert_{L^{\infty}_y} \\
		                                                                                                                             & \lesssim  \lVert  V'' \rVert_{L^{\infty}_y} \lVert  V' \rVert_{L^{\infty}_y} \lesssim  \varepsilon  ,                                  \\
		\left\lvert  \partial_{v'} \frac{ \left(V'\circ V^{-1}(v)\right)^2 - \left(V'\circ V^{-1}(v')\right)^2}{v - v'} \right\rvert & \lesssim  \lVert  V'' \rVert_{L^{\infty}}^2 + \lVert  V''' \rVert_{L^{\infty}} \lesssim \varepsilon   \nu ^{-\frac{1}{3}}.
	\end{align*}
	and taking the \(L^2_{v}\) norms we get
	\begin{align*}
		\left\lVert \left[ \left(V'\circ V^{-1}(v)\right)^2 , \mathrm{A}^\circ _k\right] (\partial_v - ikt) f_k  \right\rVert_{L^2} & \lesssim  \varepsilon   \lVert  ( \lvert k \rvert e^{ -  \lvert k v \rvert} + \delta ^{-1} e^{ -  \lvert \frac{v}{\delta} \rvert} )\star_v  \lvert f_k \rvert\rVert_{L^2} \\
		& \qquad\qquad\qquad\qquad +  \varepsilon \nu ^{-\frac{1}{3}} \lVert  (e^{ -  \lvert kv \rvert} +  e^{ -  \lvert \delta ^{-1} v \rvert}) \star  \lvert f_k \rvert   \rVert_{L^2} \\
		& \lesssim  \varepsilon   \lVert  f_k \rVert_{L^2} + \varepsilon \nu ^{-\frac{1}{3}}( \lvert k \rvert ^{-1} + \delta) \lVert  f_k \rVert_{L^2}. 
	\end{align*}
	It follows from \(\delta \leq  1 : \)
	\begin{align*}
		\mathrm{I} & \lesssim  \left\lVert  \left[ \left(V'\circ V^{-1}(v)\right)^2 , \mathrm{A}_k\right] (\partial_v - ikt) f_k \right\rVert_{L^2_v} \left\lVert  \mathrm{A}_k(\partial_v - ikt) f_k \right\rVert_{L^2} \lesssim   \varepsilon \nu ^{-\frac{1}{3}}  \lVert \mathrm{A}_k  f_k \rVert_{L^2} \left\lVert  \mathrm{A}_k ( \partial_v -ikt) f_k \right\rVert_{L^2} .
	\end{align*}
	Finally for \(\mathrm{II}\), we recall that \(\mathrm{A}_k\) is a ghost type multiplier so using
	\[ \lVert  \partial_v(V' \circ V^{-1}(v))^2 \rVert_{L^{\infty}_v} = \lVert  \partial_v (V'(y))^2 \rVert_{L^{\infty}_v} \sim  \lVert  (V''(y) \cdot (V'(y))^{-1}) \rVert_{L^{\infty}_y} \lesssim  \varepsilon
	\]
	we obtain
	\[  \mathrm{II} \lesssim  \varepsilon  \lVert  \mathrm{A}_k (\partial_v - ikt) f_k \rVert_{L^2} \lVert   \mathrm{A}_k f_k \rVert_{L^2}. \qedhere
	\]
\end{proof}

\begin{lemma}[Mean-Forcing term]\label{lem:D.Mean-Forcing term}
	For \( k \neq 0 \) it holds that
	\[    \lvert \langle  \mathrm{A}_k \left((\partial_y \mathbb{H}\circ V^{-1}) ( \partial_v -ikt) f_k\right) , \mathrm{A}_k f_k \rangle_{L^2_v} \rvert    \leq C \varepsilon \nu ^{\frac{2}{3}} \lVert  \mathrm{A}_k (\partial_v - ikt)f_k \rVert_{L^2} \lVert  \mathrm{A}_k f_k \rVert_{L^2}. 
	\]
\end{lemma}
\begin{proof}
	It follows from straightforward calculation as done in Lemma \ref{lem:D.Diffusion term} that 
	\begin{align*}
		\lvert \langle  \mathrm{A}_k (t,\partial_v)  &\left((\partial_y \mathbb{H} \circ V^{-1}(v)) ( \partial_v -ikt)\right) f_k(t,v) , \mathrm{A}_k f_k \rangle_{L^2_v}  \rvert  \\
		&\lesssim e^{c_0 \nu ^{\frac{1}{3}}t} \ln (e +  \lvert k \rvert) \lVert  \partial_y \mathbb{H} \rVert_{L^{\infty}_{t,y}}  \lVert (\partial_v - ikt) f_k \rVert_{L^2_v} \lVert  \mathrm{A}_k f_k \rVert_{L^2_v} \\
		&\lesssim  \lVert \partial_y \mathbb{H} \rVert_{L^{\infty}_{t,y}} \lVert \mathrm{A}_k (\partial_v -ikt )f_k \rVert_{L^2_v} \lVert  \mathrm{A}_k f_k \rVert_{L^2_v}. 
	\end{align*}
	Then Assumption \ref{ass:D.Ass for G} implies
	\[  \lvert \langle  \mathrm{A}_k (t,\partial_v)\left((\partial_y \mathbb{H} \circ V^{-1}(v)) ( \partial_v -ikt)\right) f_k(t,v) , \mathrm{A}_k f_k \rangle_{L^2_v}  \rvert \lesssim  \varepsilon \nu ^{\frac{2}{3}} \lVert  \mathrm{A}_k (\partial_v - ikt)f_k \rVert_{L^2} \lVert  \mathrm{A}_k f_k \rVert_{L^2}.
	\]
\end{proof} 

Finally, we estimate the inner-products arising due to the forcings. 
\begin{lemma}[Forcing terms]\label{lem:D.Forcing terms}
	For \( k \neq 0\), it holds that 
	\begin{align*}
		& \left\lvert  \langle  \mathrm{A}_k  (F^1_k  +  F^2_k   ), \mathrm{A}_k f_k \rangle \right\rvert  \lesssim   \lVert  \mathrm{A}_k F^1_k	 \rVert_{L^2_{v}} \lVert  \mathrm{A}_k f_k \rVert_{L^2_{v}} +  \lVert  \mathrm{A}_k k^{-\frac{1}{3}} F^2_k	 \rVert_{L^2_{v}} \lVert  \mathrm{A}_k  k^{\frac{1}{3}} f_k \rVert_{L^2_{v}}.
	\end{align*}  
	We also have 
	\[   \lvert \langle  \mathrm{A}_k F^3_k , \mathrm{A} _k f_k \rangle \rvert \lesssim  \lVert  \mathrm{A}_k (- \Delta _L)^{\frac{1}{2}} F^3_k \rVert_{L^2_v}  \lVert  \mathrm{A}_k (- \Delta _L)^{-\frac{1}{2}} f_k \rVert_{L^2_v}
	\] 
	where \(\Delta _L :=  - k ^2 + (\partial_{v} - ikt)^2\). 
\end{lemma}
\begin{proof} 
	The claim for \( F^1\) and \(F^2\) holds directly from Cauchy-Schwarz. For \(F^3\) we multiply and divide the positive multiplier \( (-\Delta _L)^{\frac{1}{2}}\) to get 
	\[   \lvert  \langle \mathrm{A}_k F^3_k , \mathrm{A}_k f_k \rangle \rvert  =  \lvert  \langle  \mathrm{A}_k (- \Delta _L)^{\frac{1}{2}} F^3_k , \mathrm{A}_k (-\Delta _L)^{-\frac{1}{2}} f_k \rangle \rvert \leq \lVert  \mathrm{A}_k (-\Delta _L)^{\frac{1}{2}} F^3_k	 \rVert_{L^2_{v}} \lVert  \mathrm{A}_k (-\Delta _L)^{-\frac{1}{2}}  f_k \rVert_{L^2_{v}}. 
	\]  
\end{proof}  

\subsection{Energy Estimate}\label{subsec:D.Energy Estimate}
In this subsection, we provide the energy estimate for the system \eqref{eq:D.Eq for fk}.

\begin{lemma}\label{lem:D.Energy Dissipation Inequality}
	For \(k \neq 0 \) and \( 0 \leq s \leq t\), there exists a universal \(c_1 > 0\) such that for all \( 0 \leq  c_0  \leq  c_1 : \)
	\begin{equation}\label{eq:D.Pointwise ED for fk}
		\lVert  \mathrm{A}_k  (t, \partial_v) f_{k}(t) \rVert_{L^2_{v}}^2 \lesssim  B_{s,k}
	\end{equation}
	where 
	\[ B_{s,k} :=  \lVert  \mathrm{A}_k  f_{k}(s) \rVert_{L^2_{v}}^2 +  \lVert  \mathrm{A}_k  F^1_k 	 \rVert_{L^1[s,t]L^2_{v}} ^2 +  \nu^{-\frac{1}{3}} \lVert  \lvert k\rvert^{-\frac{1}{3}} \mathrm{A} _k F^2_k 	 \rVert_{L^2[s,t]L^2_{v}} ^2 +  \lVert  \mathrm{A}_k  (-\Delta _L)^{\frac{1}{2}} F^3_k  \rVert_{L^2[s,t]L^2_{v}}^2. 
	\] 
	and \(\Delta _L = -k^2  + (\partial_v -iks')^2\).

	It also holds that
	\begin{equation}\label{eq:D.Integrated ED for fk}
		\nu \lVert  \mathrm{A}_k  (s' , \partial_v) (ik , \partial_v - iks') f_{k} (s', v) \rVert_{L^2_{s'} [ s, t] L^2_{v}}^2 \lesssim   B_{s,k} ,
	\end{equation}
	and
	\begin{equation}\label{eq:D.Inviscid Damping for fk}
		\lVert  \mathrm{A} _k (s' , \partial_v) k   ( - \Delta _L) ^{-\frac{1}{2}} f_{k} \rVert_{L^2_{s'}[s,t]L^2_{v}}^2 \lesssim  B_{s,k} . 
	\end{equation}
\end{lemma}
\begin{proof}
	We use a standard energy argument to prove the results of this lemma. Using \eqref{eq:D.Eq for fk}, we get
	\begin{align*}
		\frac{1}{2} & \frac{\mathrm{d}}{\mathrm{d}t} \lVert  \mathrm{A}_k (t, \partial_v) f_k \rVert_{L^2}^2 = \mathbb{R}{\rm e\,} \langle  \mathrm{A}_k \partial_t f_k , \mathrm{A}_k f_k \rangle + \mathbb{R}{\rm e\,} \langle  (\partial_t \mathrm{A}_k) f_k , \mathrm{A}_k f_k  \rangle                                                                   \\
		            & = \nu \mathbb{R}{\rm e\,} \langle  \mathrm{A}_k ( - k^2 + ( V' \circ V^{-1})^2(\partial_v - ikt )^2 )f_k , \mathrm{A} _k f_k  \rangle - \mathbb{R}{\rm e\,}\langle  \mathrm{A}_k (\mathbb{H}' \circ V^{-1})( \partial_v - ikt) f_k , \mathrm{A}_k f_k \rangle                                                                           \\ 
					& \qquad\qquad  +  c_0 \nu ^{\frac{1}{3}} \lVert  \mathrm{A}_k f_k \rVert_{L^2}^2  + \mathbb{R}{\rm e\,} \langle  e^{c_0 \nu ^{\frac{1}{3}}t} \ln (e +  \lvert k \rvert) \partial_t \mathrm{A}^\circ _k f_k , \mathrm{A}_k f_k  \rangle  + \mathbb{R}{\rm e\,} \langle  \mathrm{A}_k (F^1_k + F^2_k + F^3_k  ) , \mathrm{A}_k f_k \rangle\\
		            & = \mathrm{I}_1 + \mathrm{I}_2 + \mathrm{I}_3 + \mathrm{I}_4 + \mathrm{I}_5 .
	\end{align*}
	For \(\mathrm{I}_1\) we use Lemma \ref{lem:D.Diffusion term} to get
	\[  \mathrm{I}_1 \leq   - \nu k^2 \lVert  \mathrm{A}_k f_k \rVert_{L^2}^2 - \nu \lVert  (V' \circ V^{-1}) \mathrm{A}_k (\partial_v -ikt) f_k  \rVert_{L^2}^2  +C \varepsilon \nu ^{\frac{2}{3}} \lVert  \mathrm{A}_k (\partial_v -ikt) f_k \rVert_{L^2} \lVert  \mathrm{A}_k f_k \rVert_{L^2}.
	\]
	For \(\mathrm{I}_2\) we use Lemma \ref{lem:D.Mean-Forcing term} to get
	\[  \mathrm{I}_2   \leq  C  \varepsilon \nu ^{\frac{2}{3}}    \lVert  \mathrm{A}_k (\partial_v - ikt)f_k \rVert_{L^2} \lVert  \mathrm{A}_k f_k \rVert_{L^2} . 
	\] 
	For \( \mathrm{I}_4\), we get from direct calculation
	\begin{align*}
		\mathbb{R}{\rm e\,} \langle  e^{c_0 \nu ^{\frac{1}{3}}t} & \ln  (e +  \lvert k \rvert) \partial_t \mathrm{A}^\circ _k f_k , \mathrm{A}_k f_k  \rangle                                                                                                                                                             \\
		                                                         & = - \left\langle  e^{c_0 \nu ^{\frac{1}{3}}t} \ln (e +  \lvert k \rvert) \left( \frac{k^2}{ k^2 + (\eta - kt)^2}  + \frac{\delta |k|}{1 + \delta ^2(\eta -kt)^2}\right) \hat{f}_k (t, \eta) , \mathrm{A}_k (t, \eta) \hat{f}_k (t, \eta) \right\rangle \\
		                                                         & \leq -  \frac{1}{8} \lVert  k ( - \Delta _L) ^{-\frac{1}{2}} \mathrm{A}_k f_k \rVert_{L^2}^2  - \frac{1}{8}\left\lVert  \sqrt{ \frac{\delta |k| }{ 1 + \delta ^2 (\eta - kt)^2}} \mathrm{A}_k f_k \right\rVert_{L^2}^2
	\end{align*}
		The estimate for \(\mathrm{I}_5\) follows from Lemma \ref{lem:D.Forcing terms} 
\begin{align*}
		  \mathrm{I}_5 &\lesssim    \lVert  \mathrm{A}_k F^1_k	 \rVert_{L^2_{v}} \lVert  \mathrm{A}_k f_k \rVert_{L^2_{v}}   +  \lVert k^{-\frac{1}{3}} \mathrm{A}_k  F^2_k \rVert_{L^2_v} \lVert k^{\frac{1}{3}} \mathrm{A}_k  f_k \rVert_{L^2_v} +    \lVert  \mathrm{A}_k (-\Delta _L)^{\frac{1}{2}} F^3_k	 \rVert_{L^2_{v}} \lVert  \mathrm{A}_k (-\Delta _L)^{-\frac{1}{2}}  f_k \rVert_{L^2_{v}}.
\end{align*} 
	Combining the above estimates and using \(\nu < 1\), we have 
	\begin{align*}
		\frac{1}{2}&\frac{\mathrm{d}}{\mathrm{d}t} \lVert  \mathrm{A}_k f_k \rVert_{L^2}^2  + \nu k^2 \lVert  \mathrm{A}_kf_k \rVert_{L^2}^2  + \nu \lVert  (V' \circ V^{-1}) ( \partial_v - ikt) \mathrm{A}_k f_k \rVert_{L^2}^2                                                                                                                        \\
		& \qquad\qquad\qquad\qquad   +\frac{1}{8} \lVert  k (- \Delta _L )^{-\frac{1}{2}} \mathrm{A}_k f_k  \rVert_{L^2}^2  + \frac{1}{8} \left\lVert  \sqrt{ \frac{\delta |k| }{ 1 + \delta ^2 (\eta - kt)^2}} \mathrm{A}_k f_k \right\rVert_{L^2}^2                  \\
		& \leq  C  \varepsilon \nu ^{\frac{2}{3}}    \lVert  \mathrm{A}_k (\partial_v -ikt)f_k \rVert_{L^2} \lVert  \mathrm{A}_k f_k \rVert_{L^2} +  (c_0 + \frac{1}{16}) \nu ^{\frac{1}{3}}\lVert k^{\frac{1}{3}} \mathrm{A}_k  f_k \rVert_{L^2}^2 + (C \varepsilon + \frac{1}{16})\lVert  k (-\Delta _L)^{-\frac{1}{2}} \mathrm{A}_k f_k \rVert_{L^2}^2    \\ 
		&\qquad \qquad  + \lVert  \mathrm{A}_k F^1_k	 \rVert_{L^2_{v}} \lVert  \mathrm{A}_k f_k \rVert_{L^2_{v}}  + C \nu^{-\frac{1}{3}} \lVert k^{-\frac{1}{3}} \mathrm{A}_k F^2_k	 \rVert_{L^2_{v}} ^2 + C \lVert  \mathrm{A}_k (-\Delta _L)^{\frac{1}{2}} F^3_k	 \rVert_{L^2_{v}}^2 
	\end{align*}

	To lower bound the left-hand side into a more useful energy quantity, we use the following numerical inequality
	\[  \nu ( \eta - kt)^2 + \frac{\delta |k| }{1 + \delta ^2(\eta - kt)^2} = \delta |k| \left( (\delta ( \eta -kt))^2  + \frac{1}{1 + (\delta (\eta - kt))^2}\right)  \geq  \delta |k|
	\]
	where we used \(x^2 + \langle x \rangle ^{-2} \geq 1\) and \(\nu = \delta ^3  \lvert k \rvert \). This and the fact that \(\lVert  V' - 1 \rVert_{ L^{\infty}_{t,y}} \lesssim \varepsilon\)  implies
	\[ \frac{1}{8} \delta |k| \lVert  \mathrm{A}_k f_k \rVert_{L^2}^2  + \frac{\nu}{2} \lVert ( \partial_v - ikt) \mathrm{A}_k f_k \rVert_{L^2}^2 \leq  \nu \lVert  (V' \circ V^{-1}) ( \partial_v - ikt) \mathrm{A}_k f_k \rVert_{L^2}^2 +\frac{1}{8} \left\lVert  \sqrt{ \frac{\delta |k| }{ 1 + \delta ^2 (\eta - kt)^2}} \mathrm{A}_k f_k \right\rVert_{L^2}^2.
	\]
	and so using Young's inequality and writing \( \delta  \lvert k \rvert = \nu ^{\frac{1}{3}}  \lvert k \rvert^{\frac{2}{3}}\), we get 
	\begin{align*}
		\frac{1}{2}&\frac{\mathrm{d}}{\mathrm{d}t} \lVert  \mathrm{A}_k f_k \rVert_{L^2}^2  + \nu k^2 \lVert  \mathrm{A}_kf_k \rVert_{L^2}^2  +  \frac{1}{8} \nu ^{\frac{1}{3}} \lVert k^{\frac{1}{3}}  \mathrm{A}_k f_k \rVert_{L^2}^2 + \frac{1}{8}\lVert  k (- \Delta _L )^{-\frac{1}{2}} \mathrm{A}_k f_k  \rVert_{L^2}^2 + \frac{1}{2}\nu \lVert \mathrm{A}_k ( \partial_v - ikt ) f_k \rVert_{L^2}^2 \\
		& \leq  C \varepsilon \nu  \lVert  \mathrm{A}_k (\partial_v - ikt ) f_k \rVert_{L^2}^2 + ( C \varepsilon  +  c_0 + \frac{1}{16} )\nu ^{\frac{1}{3}} \lVert  k^{\frac{1}{3}}\mathrm{A}_k f_k \rVert_{L^2}^2    +( C \varepsilon + \frac{1}{16})\lVert  k (-\Delta _L)^{-\frac{1}{2}} \mathrm{A}_k f_k \rVert_{L^2}^2 \\
		& \qquad   + \lVert  \mathrm{A}_k F^1_k	 \rVert_{L^2_{v}} \lVert  \mathrm{A}_k f_k \rVert_{L^2_{v}} + C \nu^{-\frac{1}{3}} \lVert k^{-\frac{1}{3}} \mathrm{A}_k F^2_k	 \rVert_{L^2_{v}} ^2 + C \lVert  \mathrm{A}_k (-\Delta _L)^{\frac{1}{2}} F^3_k	 \rVert_{L^2_{v}}^2  
	\end{align*}
	Taking \( \varepsilon \) and \(c_0\) small enough lets us absorb some of the terms on the left-hand side:
	\begin{align*}
		\frac{1}{32}&\frac{\mathrm{d}}{\mathrm{d}t} \lVert  \mathrm{A}_k f_k \rVert_{L^2}^2  +\frac{1}{32} \nu k^2 \lVert  \mathrm{A}_kf_k \rVert_{L^2}^2  +  \frac{1}{32} \nu ^{\frac{1}{3}} \lVert k^{\frac{1}{3}}  \mathrm{A}_k f_k \rVert_{L^2}^2 + \frac{1}{32}\lVert  k (- \Delta _L )^{-\frac{1}{2}} \mathrm{A}_k f_k  \rVert_{L^2}^2 + \frac{1}{32}\nu \lVert \mathrm{A}_k ( \partial_v - ikt ) f_k \rVert_{L^2}^2 \\ 
		& \leq     \lVert  \mathrm{A}_k F^1_k	 \rVert_{L^2_{v}} \lVert  \mathrm{A}_k f_k \rVert_{L^2_{v}} + C \nu^{-\frac{1}{3}} \lVert k^{-\frac{1}{3}} \mathrm{A}_k F^2_k	 \rVert_{L^2_{v}} ^2 + C \lVert  \mathrm{A}_k (-\Delta _L)^{\frac{1}{2}} F^3_k	 \rVert_{L^2_{v}}^2 
	\end{align*} 
Integrating in time from \(0 \leq  s \leq  t:\)
\begin{align*}
		    \lVert & \mathrm{A}_k f_k \rVert_{L^{\infty}[s,t] L^2_v}^2  + \nu  \lVert  k \mathrm{A}_k f_k  \rVert_{L^2[s,t]L^2_v}^2  +   \nu ^{\frac{1}{3}} \lVert  k^{\frac{1}{3}}\mathrm{A}_k f_k  \rVert_{L^2[s,t]L^2_v}^2\\
			& \qquad\qquad \qquad\qquad + \lVert  k (- \Delta _L )^{-\frac{1}{2}} \mathrm{A}_k f_k  \rVert_{L^2[s,t]L^2_v}^2 + \nu \lVert \mathrm{A}_k ( \partial_v - iks') f_k \rVert_{L^2[s,t]L^2_v}^2 \\
		  & \lesssim   \lVert  \mathrm{A} _k f_{k}(s) \rVert_{L^2_v}^2 +  \lVert  \mathrm{A} _kF^1_k 	 \rVert_{L^1[s,t]L^2_v} \lVert  \mathrm{A}_k  f_{k} \rVert_{L^{\infty}[s,t]L^2_v} +  \nu^{-\frac{1}{3}} \lVert k^{-\frac{1}{3}} \mathrm{A} _k F^2_k 	 \rVert_{L^2[s,t]L^2_v} ^2 +  \lVert  \mathrm{A}_k  (-\Delta _L)^{\frac{1}{2}} F^3_k 	 \rVert_{L^2[s,t]L^2_v}^2 .
\end{align*}  
So using Young's inequality and collecting like-terms on the left-hand side, we conclude 
\begin{align*}
		   \lVert & \mathrm{A}_k f_k \rVert_{L^{\infty}[s,t] L^2}^2  + \nu  \lVert  k \mathrm{A}_k f_k  \rVert_{L^2[s,t]L^2}^2  +   \nu ^{\frac{1}{3}} \lVert  k^{\frac{1}{3}}\mathrm{A}_k f_k  \rVert_{L^2[s,t]L^2}^2\\
			& \qquad\qquad \qquad\qquad + \lVert  k (- \Delta _L )^{-\frac{1}{2}} \mathrm{A}_k f_k  \rVert_{L^2[s,t]L^2}^2 + \nu \lVert \mathrm{A} _k( \partial_v - iks') f_k \rVert_{L^2[s,t]L^2}^2 \\
		  & \lesssim   \lVert  \mathrm{A}_k  f_{k}(s) \rVert_{L^2_v }^2 +  \lVert  \mathrm{A}_k F^1_k 	 \rVert_{L^1[s,t]L^2_v } ^2 +  \nu^{-\frac{1}{3}} \lVert k^{-\frac{1}{3}} \mathrm{A} _k F^2_k 	 \rVert_{L^2[s,t]L^2_v } ^2 +  \lVert  \mathrm{A} _k (-\Delta _L)^{\frac{1}{2}} F^3_k 	 \rVert_{L^2[s,t]L^2_v }^2.
\end{align*} 
\end{proof}

\begin{proof}[Proof of Proposition \ref{prop:D.Semigroup Estimates}]
	The proof of the proposition simply follows from Lemma \ref{lem:D.Energy Dissipation Inequality} and the procedure in \cite{LZ24} with the wave operators replaced with identity operators.
\end{proof}

\textup{\textbf{Disclosure of AI assistance:}} The authors used the AI tools (ChatGPT 6.1) to proofread the manuscript and find references relevant to the paper.
  
\printbibliography

\end{document}